\documentclass[12pt,a4paper]{amsart}
\usepackage[T1]{fontenc}
\usepackage[utf8]{inputenc}
\usepackage{lmodern}
\usepackage{amsmath,amssymb,amsthm}
\usepackage{microtype}
\usepackage{xcolor}
\newcommand{\revision}[1]{#1}
\newcommand{\currentrevision}[1]{#1}
\newcommand{\hopfrevision}[1]{#1}

\usepackage[a4paper,textwidth=154mm,textheight=232mm,centering]{geometry}
\usepackage[hidelinks]{hyperref}
\numberwithin{equation}{section}
\newtheorem{theorem}{Theorem}[section]
\newtheorem{lemma}[theorem]{Lemma}
\newtheorem{proposition}[theorem]{Proposition}
\newtheorem{corollary}[theorem]{Corollary}
\theoremstyle{definition}
\newtheorem{question}[theorem]{Question}
\theoremstyle{remark}
\newtheorem{remark}[theorem]{Remark}
\newcommand{\R}{\mathbb R}
\newcommand{\C}{\mathbb C}
\newcommand{\sphere}{\mathbb S}
\newcommand{\dd}{\,d}
\DeclareMathOperator{\ind}{ind}
\DeclareMathOperator{\supp}{supp}
\DeclareMathOperator{\dist}{dist}
\DeclareMathOperator{\tr}{tr}
\DeclareMathOperator{\Lip}{Lip}
\renewcommand{\[}{\begin{equation}}
\renewcommand{\]}{\end{equation}}

\hypersetup{pdfauthor={Yuanyang Hu},pdftitle={Finite Morse index Allen-Cahn solutions in dimension three: nodal ends and energy asymptotics}}
\title[Finite Morse index Allen-Cahn solutions]{Finite Morse index Allen-Cahn solutions in dimension three: nodal ends and energy asymptotics}
\author[Yuanyang Hu]{\NoCaseChange{Yuanyang Hu}\\
\NoCaseChange{School of Mathematics and Statistics, Henan University}\\
\NoCaseChange{475004 Kaifeng, China}}
\date{}


\begin{document}
\begin{abstract}
We study bounded entire solutions of the Allen-Cahn equation with finite Morse index in dimension three. For the quartic potential, we establish the three-dimensional
case of the finite-end conjecture formulated by Florit-Simon. We also prove
quadratic energy and area growth and integrability of the squared second
fundamental form of the zero set outside a compact set. We derive an energy expansion
through the constant term in terms of the logarithmic heights of the ends.
For general double-well potentials, we prove finiteness of both the ends and
the exterior connected components when the potential is real analytic near
its interior critical point and the range of the solution stays away from
both wells. We further obtain a dichotomy for the mean energy density,
uniformly in the centres of large balls, and finite-end criteria under
power-growth conditions. The proofs combine exterior stability with curvature estimates and the Kelvin transformation.
\end{abstract}
\maketitle
{\footnotesize\tableofcontents}

\section{Introduction and main results}\label{sec:main}
\subsection{Finite ends for the quartic potential}
Write $\Delta=\sum_{i=1}^3\partial_i^2$. We first consider the Allen-Cahn equation
\[\label{quartic:eq:ac}
-\Delta u+W'(u)=0\quad\text{in }\R^3,\qquad
W(s)=\frac14(1-s^2)^2\quad\text{for }s\in\R.
\]
For $x\in\R^3$ and $R>0$, let $B_R(x)=\{y\in\R^3:|y-x|<R\}$
and $B_R=B_R(0)$. Given a bounded classical solution $u$ of
\eqref{quartic:eq:ac}, put $Z_u=\{x\in\R^3:u(x)=0\}$ and
define
\[\label{eq:energy}
E(u;G)=\int_G\left(\frac12|\nabla u|^2+W(u)\right)\dd x
\quad\text{for measurable }G\subset\R^3.
\]
The quadratic form associated with \eqref{quartic:eq:ac} is
\[\label{quartic:eq:qu}
Q_u(\xi)=\int_{\R^3}\left(|\nabla\xi|^2+(3u^2-1)\xi^2\right)\dd x
\quad\text{for }\xi\in C_c^\infty(\R^3).
\]
Here and below test functions are real. The Morse index $\ind(u)$
is the supremum of the dimensions of the subspaces of
$C_c^\infty(\R^3)$ on which $Q_u$ is negative definite. We say
that $u$ is stable in an open set $G\subset\R^3$ if $Q_u(\xi)\ge0$
for every $\xi\in C_c^\infty(G)$. Since $u$ is bounded, approximation
extends the stability inequality to $H^1$ functions with compact
support in $G$. For $j=1,2,3$, write
$\sphere^j=\{x\in\R^{j+1}:|x|=1\}$.
For $D\subset\R^3$ with $D\ne\varnothing$, set
$\dist(x,D)=\inf_{y\in D}|x-y|$ for $x\in\R^3$. Set $\dist(x,\varnothing)=+\infty$.
We use $\mathcal H^2$ for two-dimensional Hausdorff measure and
$|G|$ for the Lebesgue measure of a measurable set $G\subset\R^3$.
The notation $C_c^{0,1}(G)$ denotes compactly supported Lipschitz
functions on $G$. Matrix norms are Hilbert--Schmidt norms.

At a regular point $x\in Z_u$, meaning $\nabla u(x)\ne0$, set
$\nu(x)=\nabla u(x)/|\nabla u(x)|$ and
$A(x)=-D\nu(x)|_{T_x Z_u}$, where $T_x Z_u$ is the tangent plane.
We identify the second fundamental form with this endomorphism.
Let $H=\tr A$ and $K=\det A$ be the mean curvature (the sum of
the principal curvatures) and Gaussian curvature, respectively.
Write $dS$ for the induced area measure. A radius $R$ is transverse if $Z_u$ is smooth near
$Z_u\cap\partial B_R$ and the intersection is transverse at each
point. This includes the case of an empty intersection. An end of
$Z_u$ is a family of unbounded connected components $K_R$ of
$Z_u\setminus\overline B_R$, indexed by all sufficiently large $R$,
such that $K_S\subset K_R$ for $S>R$. Two families define the same
end if they agree for every sufficiently large $R$.

How does finite Morse index constrain the geometry of $Z_u$? In the plane, Wang and Wei~\cite{WW} proved that finite-index solutions have finitely many ends and linear energy growth. In three dimensions, Gui, Wang and Wei
\cite{GWW} established finite ends for axially symmetric solutions.
Florit-Simon~\cite[Theorem~1.4]{FS} proved that finite-index solutions satisfying quadratic energy growth have finitely many parallel planar or catenoidal ends, with logarithmic graph asymptotics. Assuming quadratic energy growth, Liu, Wang, Wei and Wu~\cite{LWWW} bounded the number of ends by twice the positive Morse index and proved axial symmetry for solutions of index one. The connection with complete embedded minimal surfaces of finite total curvature was developed by del Pino, Kowalczyk and Wei~\cite{DPKW}. 

\revision{For the same quartic potential in higher dimensions, Long and
Zou~\cite[Theorem~A]{LongZou} prove that bounded entire solutions with
finite Morse index have $O(R^{n-1})$ energy growth for $4\le n\le9$,
with a constant independent of the centre of the ball. Their work concerns
the same implication from finite index to natural energy growth in a
different dimension range. Here we study dimension three and the nodal
ends and energy asymptotics in that dimension.}

Florit-Simon~\cite[Conjecture~B]{FS} formulated the finite-end
conjecture for the quartic Allen-Cahn equation in dimensions $n\ge3$:
every finite Morse index entire solution taking values in $[-1,1]$
has a zero set with finitely many connected components outside some ball.
Theorem~\ref{thm:growth} gives an affirmative answer in dimension three. It establishes the quadratic energy bound from boundedness and finite Morse index, and obtains quadratic area growth and integrability of the squared second fundamental form of the exterior zero set. The energy bound supplies the additional hypothesis in the structure theorem of Florit-Simon~\cite[Theorem~1.4]{FS} and in the index estimate and symmetry theorem of Liu, Wang, Wei and Wu~\cite[Theorem~1.1]{LWWW}.

\begin{theorem}\label{thm:growth}
Let $u$ be a bounded entire solution of \eqref{quartic:eq:ac} with
$\ind(u)<\infty$. Then $Z_u$ has finitely many ends. In addition, there is $C_1>0$ such that
\[\label{eq:main-energy}
E(u;B_R)\le C_1R^2\quad\text{for }R\ge1.
\]
Moreover, there are $R_*>0$, $C_2>0$ and an integer $N\ge0$ such
that $Z_u$ is smooth on $\R^3\setminus\overline B_{R_*}$,
\[\label{eq:main-geometry}
\begin{gathered}
\int_{Z_u\setminus\overline B_{R_*}}|A|^2\dd S<\infty,\\
\mathcal H^2(Z_u\cap(B_R\setminus\overline B_{R_*}))\le C_2R^2
\quad\text{for }R\ge R_*,
\end{gathered}
\]
and, for every transverse radius $R\ge R_*$,
$Z_u\setminus\overline B_R$ has exactly $N$ connected components,
each unbounded and with one end at infinity.
\end{theorem}

\subsection{Finite ends for general potentials}
Let $W$ satisfy the following conditions, which allow $W''(0)=0$:
\[\label{general:eq:potential}
\begin{gathered}
W\in C^2([-1,1]),\qquad W(s)>0\quad\text{for }-1<s<1,\\
W(-1)=W(1)=W'(-1)=W'(1)=0,\qquad W''(-1)=W''(1)=2,\\
\{s\in(-1,1):W'(s)=0\}=\{0\}.
\end{gathered}
\]
Put $f=-W'$ on $[-1,1]$ and consider
\[\label{general:eq:pde}
-\Delta u=f(u),\qquad |u(x)|<1
\quad\text{for }x\in\R^3.
\]
Define $L_u=-\Delta-f'(u)$. The function $f$ is positive on $(0,1)$ and negative on $(-1,0)$.
In particular, $W(0)$ is the maximum of $W$ on $[-1,1]$.
For this equation write $Z_u=\{u=0\}$, $e_u=|\nabla u|^2/2+W(u)$ and $E(u;G)=\int_G e_u\dd x$.
Write
\[\label{general:eq:index}
Q_u(\xi)=\int_{\R^3}\bigl(|\nabla\xi|^2-f'(u)\xi^2\bigr)\dd x
\quad\text{for }\xi\in C_c^\infty(\R^3).
\]
Define the Morse index and stability as in Section~\ref{sec:main}, using $Q_u$ from \eqref{general:eq:index}. If $u$ is defined on an exterior domain $\Omega$, take $\xi\in C_c^\infty(\Omega)$ and integrate over $\Omega$.

For $R>0$ let $N_u(R)$ denote the number, possibly infinite, of connected components of $Z_u\setminus\overline B_R$, including bounded components.

\begin{theorem}\label{general:thm:analytic}
Suppose that $W$ satisfies \eqref{general:eq:potential} and that $u$ solves \eqref{general:eq:pde}
with $\ind(u)<\infty$ and $\|u\|_\infty<1$.
If $W$ is real analytic on a neighbourhood of zero, then $Z_u$ has finitely many ends. Moreover,
\[
\int_{\R^3}|\nabla u|^2\dd x<\infty,\qquad
\lim_{|x|\to\infty}u(x)=0 .
\]
There is also $R_0>0$ such that
\[\label{general:eq:analytic-components}
N_u(R)<\infty\quad\text{for every }R\ge R_0.
\]
\end{theorem}

\subsection{Energy asymptotics}
We return to the quartic potential in \eqref{quartic:eq:ac}.
By Theorem~\ref{thm:growth}, the quadratic energy bound
\eqref{eq:main-energy} holds. Theorem~1.1 of Liu, Wang, Wei and Wu~\cite{LWWW} therefore applies. If $1\le m=\ind(u)<\infty$,
then the number $N$ of ends satisfies $N\le2m$. For $m=1$
their theorem gives $N=2$ and axial symmetry. These consequences
use the energy bound established in Theorem~\ref{thm:growth}.

We next determine how the logarithmic heights of the ends enter the energy expansion in large balls. For the quartic potential, use the one-dimensional function
$g(t)=\tanh(t/\sqrt2)$ for $t\in\R$, and set
\[
\sigma_0=\int_\R g'(t)^2\dd t=\frac{2\sqrt2}{3},
\qquad
M_2=\int_\R t^2g'(t)^2\dd t .
\]
These integrals are finite by exponential decay of $g'$.
For $x\in\R^3$ define
\[
e_u(x)=\frac12|\nabla u(x)|^2+W(u(x)),\qquad
\delta_u(x)=W(u(x))-\frac12|\nabla u(x)|^2.
\]
For an orthogonal decomposition $x=(y,z)\in\R^2\times\R$,
write $r=|y|$ and $\mathcal D_R=\{(y,z):|y|<R,\ z\in\R\}$
for $R>0$. In these coordinates let
$\mathcal E_z(y)=\int_\R(\frac12u_z^2+W(u))(y,z)\dd z$.
For every $R>0$ define the Radon measure $\mu_R$ on $\R^3$
by $\mu_R(G)=R^{-2}E(u;RG)$ for Borel sets $G$, where
$RG=\{Rx:x\in G\}$.

For a nonconstant solution under the hypotheses of Theorem~\ref{thm:growth}, \eqref{eq:main-energy} supplies the quadratic energy assumption of Florit-Simon~\cite[Theorem~1.4]{FS}; boundedness of the energy density extends the estimate to $0<R<1$. Liu, Wang, Wei and Wu restate this result in~\cite[Theorem~2.1]{LWWW}, where hypothesis (1.2) requires quadratic energy growth for $R\ge1$. By the structure theorem, in orthogonal coordinates $(y,z)$ the ends
are ordered graphs $z=\zeta_i(y)$ over $\{|y|>r_0\}$, with
$N\ge1$ and constants $b_i,c_i\in\R$, $1\le i\le N$, and
$\alpha>0$. The logarithmic expansion and the gap between successive
slopes are
\[\label{eq:asympt-graphs}
\begin{gathered}
\zeta_i(y)=b_i+c_i\log r+O(r^{-\alpha})
   \quad\text{as }r\to\infty,\quad 1\le i\le N,\\
c_{i+1}-c_i>\sqrt2\quad\text{for }1\le i<N.
\end{gathered}
\]
The ordering of the heights fixes the sign of the slope differences in the cited theorem. We use these previously established coefficients and coordinates to state the energy expansion below.

\begin{theorem}\label{thm:asymptotics}
Let $u$ satisfy the hypotheses of Theorem~\ref{thm:growth}
and be nonconstant. With the coefficients and coordinates in
\eqref{eq:asympt-graphs}, one has $\sum_{i=1}^N c_i=0$.
The discrepancy $\delta_u$ is nonnegative and integrable on
$\R^3$, and $\mathcal E_z-N\sigma_0\in L^1(\R^2)$ with
\[\label{eq:main-vertical}
\int_{\R^2}(N\sigma_0-\mathcal E_z(y))\dd y
=\frac{\pi\sigma_0}{2}\sum_{i=1}^Nc_i^2.
\]
There is a finite constant $L_{\mathrm c}$ such that
\[\label{eq:main-cylinder}
E(u;\mathcal D_R)
=\pi N\sigma_0 R^2+\pi\sigma_0\sum_{i=1}^Nc_i^2\log R
  +L_{\mathrm c}+o(1)
\quad\text{as }R\to\infty,
\]
where
\[\label{eq:main-cylinder-constant}
L_{\mathrm c}=\pi\sigma_0\sum_{i=1}^N
             \left(c_i b_i-\frac{c_i^2}{2}\right)
             -\frac12\int_{\R^3}\delta_u\dd x .
\]
For the energy in balls, as $R\to\infty$, we have
\[\label{eq:main-ball-expansion}
\begin{split}
\pi N\sigma_0R^2-E(u;B_R)
={}&\pi\sigma_0\sum_{i=1}^N
         \left(c_i\log R+b_i-\frac{c_i}{2}\right)^2\\
 &+\frac{\pi\sigma_0}{4}\sum_{i=1}^N c_i^2
   +\pi N M_2+\frac12\int_{\R^3}\delta_u\dd x+o(1).
\end{split}
\]
In particular, $E(u;B_R)/(\pi R^2)\to N\sigma_0$ as
$R\to\infty$, and the measures $\mu_R$ satisfy
\[\label{eq:main-measure}
\mu_R\rightharpoonup
N\sigma_0\mathcal H^2\lfloor\{z=0\}
\quad\text{as }R\to\infty
\]
against all test functions in $C_c(\R^3)$.
\end{theorem}

\subsection{Energy growth for general potentials}
For the potential \eqref{general:eq:potential}, let $g:\R\to(-1,1)$ be the increasing function determined by
$g'=\sqrt{2W(g)}$ and $g(0)=0$. Equivalently,
$t=\int_0^{g(t)}(2W(s))^{-1/2}\dd s$. The integral diverges
at both wells by \eqref{general:eq:potential}, so $g(\pm\infty)=\pm1$.
It solves $g''=W'(g)$. Its energy is
\[
\sigma_W=\int_{-1}^{1}\sqrt{2W(s)}\dd s
=\int_\R g'(t)^2\dd t .
\]
Define
\[\label{general:eq:profiles}
\mathcal F=\{-1,1\}\cup
\{x\mapsto g(e\cdot x+b):e\in\sphere^2,\ b\in\R\}.
\]
Constants in this set are interpreted as constant functions.
The set $\mathcal T_\infty(u)$ consists of the limits in
$C^2_{\mathrm{loc}}(\R^3)$ of sequences $u(x_j+\cdot)$ with
$|x_j|\to\infty$.

If $W''(0)=0$, the solution
$u\equiv0$ is stable and has energy $W(0)|B_R|$ in $B_R$. Thus the quadratic upper bound of Theorem~\ref{thm:growth} requires a different formulation for general potentials. This observation
suggests distinguishing solutions whose translates approach
zero from those whose translates approach the wells or a
heteroclinic.

\begin{theorem}\label{general:thm:macro}
Suppose that $W$ satisfies \eqref{general:eq:potential} and that $u$ solves \eqref{general:eq:pde}
with $\ind(u)<\infty$. Exactly one of the following holds.

\begin{enumerate}
\item[(i)] $0\in\mathcal T_\infty(u)$,
$\mathcal T_\infty(u)\cap\mathcal F=\varnothing$,
$\|u\|_\infty<1$, and $W''(0)=0$. For every $\varepsilon>0$,
\[\label{general:eq:sublinear-exception}
\lim_{R\to\infty}\sup_{x\in\R^3}
\frac{|\{u^2+|\nabla u|^2>\varepsilon^2\}\cap B_R(x)|}{R}=0 .
\]
Moreover,
\[\label{general:eq:centered-density}
\lim_{R\to\infty}\sup_{x\in\R^3}
\left|\frac{E(u;B_R(x))}{|B_R|}-W(0)\right|=0 .
\]

\item[(ii)] $0\notin\mathcal T_\infty(u)$ and
$g(e\cdot x)\in\mathcal T_\infty(u)$ for some $e\in\sphere^2$.
In particular, $\sup u=1$ and $\inf u=-1$. We have
\[\label{general:eq:wells-density}
\lim_{R\to\infty}\sup_{x\in\R^3}
\frac{E(u;B_R(x))}{|B_R|}=0 .
\]
In addition,
\[\label{general:eq:uniform-nodal-lower}
\liminf_{R\to\infty}\inf_{x\in Z_u}
       \frac{E(u;B_R(x))}{R^2}\ge\pi\sigma_W .
\]
For every fixed $a\in\R^3$ the limit of $E(u;B_R(a))/R^2$
exists in $[\pi\sigma_W,\infty]$ and is independent of $a$.
\end{enumerate}
In both cases,
\[\label{general:eq:grad-density}
\lim_{R\to\infty}\sup_{x\in\R^3}
\frac{1}{|B_R|}\int_{B_R(x)}|\nabla u|^2\dd y=0.
\]
\end{theorem}

The lower bound $\pi\sigma_W$ in
\eqref{general:eq:uniform-nodal-lower} is attained in the limit
by the planar solution $g(e\cdot x)$. Theorem~\ref{general:thm:macro}
also covers the case $W''(0)<0$: stability of every
translated limit then forces alternative (ii).

We use $\mathcal D^{1,2}(\R^3)$ for the completion of
$C_c^\infty(\R^3)$ in the gradient $L^2$ norm, identified by
Sobolev's inequality with functions in $L^6$ whose weak gradients
are in $L^2$. For $x\ne0$ let
$u_{\mathrm{rad}}(x)=|x|^{-1}x\cdot\nabla u(x)$ and
$\nabla_\tau u=\nabla u-(x/|x|)u_{\mathrm{rad}}$.
Constants $C_1,C_2,\ldots$ are local to each proof, unless
otherwise stated.

\subsection{Outline of the proofs}
The energy expansion in Theorem~\ref{thm:asymptotics} uses the logarithmic graph
asymptotics in Florit-Simon~\cite[Theorem~1.4]{FS} and the
profile estimates in Liu, Wang, Wei and Wu
\cite[Propositions~2.2 and~4.1]{LWWW}, after applying
Theorem~\ref{thm:growth}. In the vertical cylinders, the
coefficient of $\log R$ comes from the squared horizontal
derivatives of the heights. To pass to balls, we compute the
energy in $\mathcal D_R\setminus B_R$. The logarithmic heights
can be replaced there by $b_i+c_i\log R$ with an error tending
to zero in energy. The horizontal and vertical dilation
identities for the stress tensor identify the remaining finite
constant in terms of $\int\delta_u$. The radial monotonicity
formula then gives \eqref{eq:sharp-defect} at every centre.

The rigidity results of Liu, Luo, Wang, Wei, Wei and Wu~\cite{LLWWW}
and Chan, Fern\'andez-Real, Figalli, Florit-Simon and
Serra~\cite{CFFFS} classify stable entire solutions of
\eqref{quartic:eq:ac} in three dimensions. We use this classification
on limits of translates of $u$. The local estimates in
\cite[Theorem~2.3]{CFFFS}, based on Wang--Wei~\cite{WWlayers}, then
give bounds for the second fundamental form and the mean curvature
of $Z_u$ outside a ball.

To control the curvature of $Z_u$ outside a ball, we use exterior stability to derive an inequality on this surface with an error weighted by $|x|^{-13/4}$. The spectral theorem of B\'erard and Castillon
\cite{BC} gives finite topology and intrinsic quadratic area growth
for each connected component after a compact extension of its metric.
The intrinsic quadratic area bound makes the weighted error integrable and allows us to bound the integral of $|A|^2$. The
parametrization theorems of M\"uller and \v Sver\'ak~\cite{MS}
give global graphs for components far from the origin and control
the extrinsic area of every end. To show that there are finitely
many components, we use a directional derivative of $u$ and a
logarithmic cutoff. This is the type of localization proposed by
Wang~\cite{W2021}. The quadratic area estimate and the exponential
decay of the energy density then prove \eqref{eq:main-energy}.

We use the interior elliptic estimates and maximum principles
in~\cite{GT}. Unless a dependence is stated explicitly, all constants below may
depend on $u$ but are independent of the test functions and outer
radii.

For general potentials, exterior stability and compactness of translates
yield the two alternatives in Theorem~\ref{general:thm:macro}.
For Theorem~\ref{general:thm:analytic}, exterior stability forces every
positive or negative component outside $B_R$ to meet the annulus
$R<|x|<R+1$ for large $R$. Analyticity gives finitely many sign components
in this annulus. The Kelvin transformation provides the bound on the
number of ends. The related finite-end criteria and estimates for
Jacobi fields are developed in Section~\ref{sec:kelvin-jacobi}.
Section~\ref{attached:sec:examples} gives examples with singular
zeros and slow decay for general potentials. The example in
Proposition~\ref{attached:prop:singular-line} uses the stationary Hopf
construction of Chen, Holmer and
Shen~\cite{CHS2026Counterexample,CHS2026Tower}.

\section{Exterior estimates and the number of components}\label{sec:quartic}
In Sections~\ref{sec:quartic}--\ref{sec:asymptotics}, $W$ is the quartic potential in \eqref{quartic:eq:ac}.
\subsection{Exterior estimates and stability on the zero set}

\begin{lemma}\label{lem:stable}
Suppose that $u$ solves either \eqref{quartic:eq:ac} or \eqref{general:eq:pde} under the corresponding potential assumptions and that $\ind(u)<\infty$. Then $u$ is stable in
$\R^3\setminus\overline B_{R_0}$ for some $R_0>0$.
\end{lemma}

\begin{proof}
Suppose that for every $R>0$ there is
$\xi\in C_c^\infty(\R^3\setminus\overline B_R)$ with $Q_u(\xi)<0$.
Fix $m\ge1$. At step $i$, for $1\le i\le m$, choose $R$ so that
$\bigcup_{j<i}\operatorname{supp}\xi_j\subset B_R$.
This constructs tests $\xi_1,\ldots,\xi_m$
with pairwise disjoint supports and $Q_u(\xi_i)<0$ for $1\le i\le m$.
For real coefficients $a_1,\ldots,a_m$, disjointness of the supports gives
$Q_u(\sum_i a_i\xi_i)=\sum_i a_i^2 Q_u(\xi_i)$. The nonzero tests are
linearly independent, so their span is an $m$-dimensional negative
definite subspace. Since $m$ is arbitrary, this contradicts $\ind(u)<\infty$.
The argument applies to any quadratic form of the type
\eqref{general:eq:index} with a locally bounded real potential.
\end{proof}

Throughout this section, $W$ is the quartic potential in
\eqref{quartic:eq:ac}, $f=-W'$, and $u$ is a bounded entire solution
of that equation with finite Morse index.

Write $g_{\mathrm E}$ for the Euclidean metric, $I$ for the
identity on a tangent plane, and $\Delta_{Z_u}$ for the
Laplace--Beltrami operator. By the definitions $H=\tr A$ and $K=\det A$, the Gauss equation and the formula for the Laplacian of the immersion give
\[\label{quartic:eq:gauss}
 |A|^2=H^2-2K,\qquad \Delta_{Z_u} x=H\nu
 \quad\text{for }x\text{ in the regular part of }Z_u.
\]
For a Riemannian manifold $\mathcal M$, $\nabla_{\mathcal M}$
and $\nabla_{\mathcal M}^2$ denote the gradient and Hessian of
functions with respect to its metric. A colon between two symmetric tensors denotes their
contraction with the induced metric.
The constants $C_1,\ldots,C_{22}$ in this section are positive.
We retain their assigned values throughout the section, increasing
them if necessary before fixing a radius.
Unless a dependence on the component is specified, the constants
in this section are independent of the test function and of the
connected component of $Z_u$.

Recall the one-dimensional profile
\[\label{quartic:eq:g}
 g(t)=\tanh(t/\sqrt2)\quad\text{for }t\in\R.
\]

\begin{lemma}\label{quartic:lem:exterior}
Suppose that $u$ is a bounded, nonconstant solution of \eqref{quartic:eq:ac} with
finite Morse index. Then $-1<u<1$ on $\R^3$. There is $R_0>0$ such that
$u$ is stable on $\R^3\setminus\overline B_{R_0}$ and $Z_u$ is smooth
there. After increasing $R_0$, there are constants $C_1,C_2>0$ such that
\[\label{quartic:eq:geom}
 |A(x)|\leq C_1|x|^{-1},\qquad
 |H(x)|\leq C_1|x|^{-2}
 \quad\text{for }x\in Z_u\setminus B_{R_0},
\]
and
\[\label{quartic:eq:area}
 \mathcal H^2\bigl(Z_u\cap(B_R\setminus B_{R_0})\bigr)\leq C_2R^3
 \quad\text{for }R\geq2R_0.
\]
For every $a\in(0,1)$, there is $R_a>0$ such that
\[\label{quartic:eq:gradient}
 |\nabla u(x)|\geq\frac{1-a^2}{2\sqrt2}
 \quad\text{for }|x|\geq R_a\text{ and }|u(x)|\leq a.
\]
\end{lemma}

\begin{proof}
Since $u$ is bounded and $W$ is polynomial, interior elliptic
estimates on unit balls give a uniform bound for $|D^\ell u|$ in
$\R^3$ for every fixed nonnegative integer $\ell$.
If $m=\sup_{\R^3}u>1$, choose $x_k\in\R^3$ with $u(x_k)\to m$. After passing to a subsequence,
$u(x_k+\cdot)$ converges in $C^\ell_{\rm loc}(\R^3)$ for every fixed
nonnegative integer $\ell$ to a function $v$ with $v(0)=m$ and
$v\le m$ on $\R^3$. Equation
\eqref{quartic:eq:ac} would then give $\Delta v(0)=m^3-m>0$ at a maximum, a
contradiction. Applying this argument to $-u$ yields $|u|\leq1$.
The nonnegative functions $1-u$ and $1+u$ solve, respectively,
$\Delta(1-u)=u(u+1)(1-u)$ and
$\Delta(1+u)=u(u-1)(1+u)$. By the Harnack inequality, an interior zero of either function would make it identically zero. Thus $-1<u<1$ for a nonconstant solution.

By Lemma~\ref{lem:stable}, there is $R_s>0$ such that $u$ is
stable in $U_s=\R^3\setminus\overline B_{R_s}$. Fix $R_s$ and take $R_0>2R_s$ in the estimates below.

For every sequence $x_k\in\R^3$ with $|x_k|\to\infty$, a subsequence
of $u(x_k+\cdot)$ converges in $C^\ell_{\rm loc}(\R^3)$ for every
fixed nonnegative integer $\ell$ to a bounded entire solution
$v$ of \eqref{quartic:eq:ac}. Each fixed compactly supported test function, translated by
$x_k$, has support in $U_s$ for large $k$. For any $\xi\in C_c^\infty(\R^3)$, exterior stability gives
$\int(|\nabla\xi|^2+(3u(x_k+\cdot)^2-1)\xi^2)\dd x\ge0$ for large $k$.
Passing to the limit on $\operatorname{supp}\xi$ gives $Q_v(\xi)\ge0$.
By the classification in~\cite[Theorem~1.1]{LLWWW} and
\cite[Theorem~1.1]{CFFFS}, each such limit is $1$, $-1$, or a function
$x\mapsto g(e\cdot x+s)$ with $e\in\sphere^2$ and $s\in\R$.
If \eqref{quartic:eq:gradient} failed, we could choose $x_k$ with
$|x_k|\to\infty$, $|u(x_k)|\leq a$, and
$|\nabla u(x_k)|<(1-a^2)/(2\sqrt2)$. The corresponding limit $v$
satisfies $|v(0)|\leq a<1$, so $v(x)=g(e\cdot x+s)$.
Since $g'=(1-g^2)/\sqrt2$, we obtain
$|\nabla v(0)|=(1-v(0)^2)/\sqrt2\geq(1-a^2)/\sqrt2$,
contradicting convergence of the gradients at the origin.

Fix $\varepsilon>0$. If \eqref{quartic:eq:fixedflatness} failed, there would be a sequence $(x_k)$ with $|x_k|\to\infty$ such that
$\sup_{y\in B_2}|u(x_k+y)-g(e\cdot y+s)|\ge\varepsilon$
for every $e\in\sphere^2$ and $s\in\R$. Passing to a subsequence as above gives a stable limit $v$ in $C^1_{\rm loc}(\R^3)$. If $v(y)=g(e\cdot y+s)$, choose the direction $e$ and shift $s$ of this representation. If $v\equiv1$ or $v\equiv-1$, fix $e\in\sphere^2$ and choose $s>0$ sufficiently large if $v\equiv1$, and $s<0$ with $|s|$ sufficiently large if $v\equiv-1$, so that $\sup_{B_2}|v-g(e\cdot y+s)|<\varepsilon/2$. In either case, local uniform convergence contradicts the lower bound for sufficiently large $k$.
For every $\varepsilon>0$, there is $R_\varepsilon>0$ such that every
$x\in\R^3$ with $|x|\geq R_\varepsilon$ admits $e_x\in\sphere^2$ and
$s_x\in\R$ such that
\[\label{quartic:eq:fixedflatness}
 \sup_{y\in B_2(x)}
 \bigl|u(y)-g(e_x\cdot(y-x)+s_x)\bigr|<\varepsilon.
\]
The estimate \eqref{quartic:eq:fixedflatness} supplies the
approximation hypothesis of~\cite[Theorem~2.3]{CFFFS}. For each $x\in Z_u$ with $|x|$ sufficiently large, apply
\cite[Theorem~2.3]{CFFFS} on $B_{|x|/32}(x)$ with radius parameter
$|x|/64$. The ball lies in the stable region $U_s$, and increasing
$R_0$ ensures that \eqref{quartic:eq:fixedflatness} holds at every
centre required in the theorem. With radius parameter $|x|/64$, the cited bounds on $|A|$ and $|H|$
are of orders $|x|^{-1}$ and $|x|^{-2}$, respectively, as in
\eqref{quartic:eq:geom}. By \eqref{quartic:eq:gradient} at $u=0$ and the uniform bound
on $D^2u$, there is a fixed radius $r_0>0$ such that in
$B_{r_0}(x)$, with $x\in Z_u$ and $|x|\ge R_0$, the derivative
in direction $\nu(x)$ is positive and bounded away from zero.
Thus $Z_u\cap B_{r_0}(x)$ is a graph over its orthogonal projection onto
the tangent plane at $x$, with slope bounded independently of $x$.
Indeed, each line parallel to $\nu(x)$ meets $B_{r_0}(x)$ in an interval,
along which $u$ is strictly increasing. Choose a maximal $r_0/2$-separated set of centres in
$Z_u\cap(B_R\setminus B_{R_0})$. The disjoint balls of radius $r_0/4$
are contained in $B_{R+r_0}$, so volume comparison bounds their number
by a constant times $R^3$. Balls of radius $r_0$ about these centres
cover the zero set in the annulus; the uniform slope bound gives
a uniform area bound in each ball. This proves \eqref{quartic:eq:area}.
\end{proof}

Throughout the remaining auxiliary lemmas, $u$ satisfies the hypotheses
of Lemma~\ref{quartic:lem:exterior}. Retain $R_s$ and $U_s$ from its proof.
For a sufficiently large radius $R_0$, set
$\Sigma_0=Z_u\setminus\overline B_{R_0}$. We record the local
normal-coordinate estimates needed to transfer stability to $\Sigma_0$
using exterior test functions. Define
\[\label{quartic:eq:D}
 d_0(y)=\frac{|y|}{16},\qquad T(y)=3\log d_0(y)
 \quad\text{for }y\in\Sigma_0.
\]
Increase $R_0$ so that $d_0>1$ there. For each such $y$, follow the ray
$y+t\nu(y)$ in either normal direction until $y$ ceases to be the unique
nearest point of $Z_u$ or $|t|=T(y)$, whichever occurs first.
Let $b_+(y)>0$ and $b_-(y)<0$ be the resulting signed endpoints. Define
\[\label{quartic:eq:N}
 \begin{split}
 \mathcal N&=\{(y,t):y\in\Sigma_0,\
                  b_-(y)-1<t<b_+(y)+1\},\\
 \mathcal X(y,t)&=y+t\nu(y)\quad\text{for }(y,t)\in\mathcal N.
 \end{split}
\]
Whenever $\Gamma\subset\Sigma_0$ is a surface patch with
$\Gamma\times\{t\}\subset\mathcal N$ on which $\mathcal X(\cdot,t)$
is an embedding, write $Z_t=\mathcal X(\Gamma\times\{t\})$.
Give $Z_t$ the normal $\nu_t(\mathcal X(y,t))=\nu(y)$, and set
$A_t=-D\nu_t|_{T Z_t}$, $H_t=\tr A_t$. All quantities on $Z_t$
are evaluated at $\mathcal X(y,t)$.

\begin{lemma}\label{quartic:lem:tubes}
After increasing $R_0$, the map $\mathcal X$ in \eqref{quartic:eq:N} is a local
diffeomorphism, and $b_\pm$ are locally Lipschitz. There is $C_3>0$ such
that
\[\label{quartic:eq:endpoints}
 \begin{gathered}
 \frac12\log d_0(y)\leq b_+(y)\leq3\log d_0(y),\qquad
 -3\log d_0(y)\leq b_-(y)\leq-\frac12\log d_0(y),\\
 |\nabla_{Z_u} b_+(y)|+|\nabla_{Z_u} b_-(y)|\leq C_3
 \quad\text{for a.e. }y\in\Sigma_0.
 \end{gathered}
\]
Set $v(y,t)=\partial_t(u\circ \mathcal X)(y,t)$ and
$v_+(y,t)=\max\{v(y,t),0\}$ for $(y,t)\in\mathcal N$.
For $(y,t)\in\mathcal N$,
\[\label{quartic:eq:tangential}
 \begin{split}
 |\nabla_{Z_t}u|+|\nabla_{Z_t}^2u|&\leq C_3d_0(y)^{-2},\\
 |\nabla_{Z_t}H_t|&\leq C_3d_0(y)^{-4/3},\\
 |\nabla u|+|D^2u|&\leq C_3\bigl(\mathrm e^{-\sqrt2|t|}+d_0(y)^{-2}\bigr).
 \end{split}
\]
Moreover,
\[\label{quartic:eq:profilederivative}
 |v(y,t)-g'(t)|\leq C_3d_0(y)^{-2}\mathrm e^{\sqrt2|t|}
 \quad\text{for }|t|\leq\tfrac12\log d_0(y),
\]
and
\[\label{quartic:eq:strip}
 v(y,t)_+\leq C_3d_0(y)^{-2}
 \quad\text{for }t\in(b_-(y)-1,b_-(y)]\cup[b_+(y),b_+(y)+1).
\]
The metric Jacobian of $\mathcal X$ is
$J(y,t)=\det(I-tA(y))$, and
\[\label{quartic:eq:jacobian}
 |J(y,t)-1|+\|(I-tA(y))^{-1}-I\|
 \leq C_3\frac{\log d_0(y)}{d_0(y)}
 \quad\text{for }(y,t)\in\mathcal N.
\]
\end{lemma}

\begin{proof}
For $y\in\Sigma_0$, apply \cite[Theorem~2.3]{CFFFS} on
$B_{d_0(y)/2}(y)$ with radius parameter $d_0(y)/4$.
The ball lies in $U_s$ for $R_0$ sufficiently large, and the
approximation hypothesis follows from \eqref{quartic:eq:fixedflatness}.
The local estimates also give
$\|A\|_{C^{0,1}}\leq C_3d_0(y)^{-1}$ and
$\|H\|_{C^{0,1/2}}\leq C_3d_0(y)^{-2}$ on fixed-size patches in the graph charts supplied by that theorem. In these fixed-size charts centred at $y$, the parameter $d_0(y)$ is
the constant $|y|/16$, independent of the point in the chart.
In these charts, distinct sheets are separated by at least
$\sqrt2\log(d_0(y)/4)-C_3$, and the error in the local
superposition of one-dimensional profiles is at most $C_3d_0(y)^{-2}$
in $C^2$, by~\cite[(2.4)--(2.5)]{CFFFS}.
The proofs of~\cite[Lemmas~4.2, 4.4 and 4.5]{CFFFS} use these
estimates, the geometric bounds on the charts and
$|\nabla_{Z_u}T(y)|\le3/(16d_0(y))\le1$, by
\eqref{quartic:eq:D} and $|\nabla_{Z_u}d_0(y)|\le1/16$. More precisely, the endpoint and profile derivative estimates
follow from~\cite[(4.6)--(4.7)]{CFFFS}, the tangential derivative
and decay estimates from~\cite[Lemma~4.4]{CFFFS}, and the bound on
the added unit strips from~\cite[(4.21)]{CFFFS}.
On $B_{d_0(y)/2}(y)$, exterior stability and \eqref{quartic:eq:fixedflatness} hold by Lemma~\ref{quartic:lem:exterior}. The cited endpoint, profile, tangential derivative and strip estimates give
\eqref{quartic:eq:endpoints}--\eqref{quartic:eq:strip}
with the scale $d_0(y)$ in \eqref{quartic:eq:D}.
For $(y,t)\in\mathcal N$, every nearest zero $z$ to $\mathcal X(y,t)$
satisfies $|z-y|\leq2|t|\leq6\log d_0(y)+2$.
The graph and profile estimates of~\cite[Theorem~2.3]{CFFFS} apply
in a ball centred at $y$ whose radius is a fixed positive multiple of
$d_0(y)$. Since $(6\log d_0(y)+2)/d_0(y)\to0$ as $|y|\to\infty$,
for large $R_0$, the ball contains every nearest zero $z$ and the normal segments joining $\mathcal X(y,t)$ to the zero set.
By \eqref{quartic:eq:geom}, $\|tA(y)\|\le C_1(3\log d_0(y)+1)/|y|$.
Take $R_0$ so large that $\|tA(y)\|<1/2$ for every $(y,t)\in\mathcal N$. The identity
$(I-tA)^{-1}-I=(I-tA)^{-1}tA$ and the determinant formula for $J$
then give \eqref{quartic:eq:jacobian}.
\end{proof}

\begin{lemma}\label{quartic:lem:surface-stability}
There are $R_0>0$ and $C_4>0$ such that
\[\label{quartic:eq:surface-stability}
 \int_{\Sigma_0} |A|^2\phi^2\dd S
 \leq\frac32\int_{\Sigma_0}|\nabla_{Z_u}\phi|^2\dd S
       +C_4\int_{\Sigma_0}|y|^{-13/4}\phi^2\dd S
\]
for every compactly supported Lipschitz function
$\phi:\Sigma_0\to\R$.
\end{lemma}

\begin{proof}
We adapt the local calculation in~\cite[Section~4.2]{CFFFS}
to the stable exterior of a finite-index solution.
Equip $\mathcal N$ from \eqref{quartic:eq:N} with the metric
$\mathcal X^*g_{\mathrm E}$ and volume measure
$dV_{\mathcal N}=J(y,t)\,dS\,dt$. Recall from
Lemma~\ref{quartic:lem:tubes} that
$v=\partial_t(u\circ\mathcal X)$ and $v_+=\max\{v,0\}$ on
$\mathcal N$.
Choose $\chi\in C^\infty(\R;[0,1])$ with $\chi=0$ on
$(-\infty,1/4]$ and $\chi=1$ on $[1/2,\infty)$. Define
\[\label{quartic:eq:testtube}
 \begin{aligned}
 \Phi(y,t)&=\phi(y)\chi(b_+(y)+1-t)\chi(t-b_-(y)+1),\\
 \xi(y,t)&=\Phi(y,t)v(y,t)_+\quad\text{for }(y,t)\in\mathcal N.
 \end{aligned}
\]
By \eqref{quartic:eq:endpoints}, the functions $b_\pm$ are locally
Lipschitz, and \eqref{quartic:eq:testtube} gives
$\Phi,\xi\in H^1(\mathcal N)$ with compact support in $\mathcal N$. Increase $R_0$ so that
$|y|-3\log d_0(y)-1>R_s$ for $|y|>R_0$. All normal segments in
\eqref{quartic:eq:N} then have their images in $U_s$.

For $\xi$ defined in \eqref{quartic:eq:testtube}, choose bounded smooth annuli
$\Omega\Subset\Omega'\Subset U_s$ with
$\mathcal X(\supp\xi)\Subset\Omega$. Strict domain monotonicity for the first
Dirichlet eigenvalue gives
\[
 \lambda_1(-\Delta+3u^2-1,\Omega)
 >\lambda_1(-\Delta+3u^2-1,\Omega')\geq0.
\]
Since the first Dirichlet eigenvalue on $\Omega$ is positive,
the Dirichlet problem $(-\Delta+3u^2-1)p=0$ in $\Omega$,
$p=1$ on $\partial\Omega$, has a unique solution by the Fredholm
alternative. Since $\lambda_1(-\Delta+3u^2-1,\Omega)>0$ and $p=1$ on $\partial\Omega$,
the maximum principle gives $p\ge0$ in $\Omega$.
The Harnack inequality then gives $p>0$ in the connected domain $\Omega$. Set
$\mathcal N_\Omega=\mathcal X^{-1}(\Omega)$. Since $\mathcal X$ is a local isometry for the metric
$\mathcal X^*g_{\mathrm E}$, we have
$(-\Delta_{\mathcal N}+3(u\circ\mathcal X)^2-1)(p\circ\mathcal X)=0$
on $\mathcal N_\Omega$, which contains $\supp\xi$. Integration by parts gives
\[\label{quartic:eq:pullback-stability}
 Q_{\mathcal N}(\xi)
 :=\int_{\mathcal N}\bigl(|\nabla_{\mathcal N}\xi|^2
                      +(3(u\circ \mathcal X)^2-1)\xi^2\bigr)\dd V_{\mathcal N}
 =\int_{\mathcal N_\Omega}(p\circ \mathcal X)^2
       \left|\nabla_{\mathcal N}\frac{\xi}{p\circ \mathcal X}\right|^2
       \dd V_{\mathcal N}\geq0.
\]
The positive function $p\circ\mathcal X$ yields $Q_{\mathcal N}(\xi)\ge0$
by \eqref{quartic:eq:pullback-stability}, without requiring global injectivity of $\mathcal X$.

Let $L_{\mathcal N}=-\Delta_{\mathcal N}+3(u\circ \mathcal X)^2-1$.
Differentiating \eqref{quartic:eq:ac} in the normal coordinate,
as in~\cite[Lemma~4.3]{CFFFS}, gives
\[\label{quartic:eq:Lv}
 L_{\mathcal N}v
 =-|A_t|^2v+2A_t:\nabla_{Z_t}^2u
                   +\nabla_{Z_t}H_t\cdot\nabla_{Z_t}u
 \quad\text{on }\mathcal N.
\]
Indeed, on each normal coordinate patch,
$\Delta_{\mathcal N}=\partial_{tt}-H_t\partial_t+\Delta_{Z_t}$,
$\partial_tH_t=|A_t|^2$, and differentiating the tangential metric gives
$[\partial_t,\Delta_{Z_t}]u
=2A_t:\nabla_{Z_t}^2u+\nabla_{Z_t}H_t\cdot\nabla_{Z_t}u$.
Testing \eqref{quartic:eq:Lv} with $\Phi^2v_+$ and using the positive-part chain
rule yields
\[\label{quartic:eq:positivepart}
 Q_{\mathcal N}(\Phi v_+)
 =\int_{\mathcal N}v_+^2|\nabla_{\mathcal N}\Phi|^2\dd V_{\mathcal N}
   +\int_{\mathcal N}\Phi^2v_+L_{\mathcal N}v\dd V_{\mathcal N}.
\]
Apply the inequality
$2|A_t|v_+|\nabla_{Z_t}^2u|
\leq\tfrac18|A_t|^2v_+^2+8|\nabla_{Z_t}^2u|^2$
and the bounds \eqref{quartic:eq:tangential} to the contribution of
$2A_t:\nabla_{Z_t}^2u+\nabla_{Z_t}H_t\cdot\nabla_{Z_t}u$
in \eqref{quartic:eq:positivepart}. The sum of the two error integrals is bounded above by
$\tfrac18\int_{\mathcal N}|A_t|^2\Phi^2v_+^2\dd V_{\mathcal N}$
plus a remainder, estimated using $8|\nabla_{Z_t}^2u|^2$ and
$v_+|\nabla_{Z_t}H_t|\,|\nabla_{Z_t}u|$ multiplied by $\Phi^2$,
which is bounded by
\[
 C_5\int_{\Sigma_0}\bigl(d_0^{-4}+d_0^{-10/3}\bigr)\log d_0\,\phi^2\dd S
 \leq C_6\int_{\Sigma_0}d_0^{-13/4}\phi^2\dd S.
\]
Here $b_+(y)-b_-(y)+2\le6\log d_0(y)+2$ by
\eqref{quartic:eq:endpoints}. Inserting the error bound
$C_6\int_{\Sigma_0}d_0^{-13/4}\phi^2\dd S$ into
\eqref{quartic:eq:positivepart} and using
\eqref{quartic:eq:pullback-stability} gives
\[\label{quartic:eq:preprojection}
 0\leq\int_{\mathcal N}v_+^2
       \left(|\nabla_{\mathcal N}\Phi|^2
                         -\frac78|A_t|^2\Phi^2\right)\dd V_{\mathcal N}
       +C_6\int_{\Sigma_0}d_0^{-13/4}\phi^2\dd S.
\]

Recall $\sigma_0=\int_\R g'(t)^2\dd t=2\sqrt2/3$.
On $|t|\le\frac12\log d_0(y)$, the error $|v-g'|$ is bounded by
$C_3d_0(y)^{-2+1/\sqrt2}$. On $(b_-(y)-1,b_+(y)+1)\setminus
[-\tfrac12\log d_0(y),\tfrac12\log d_0(y)]$, \eqref{quartic:eq:tangential} bounds the integral of
$v_+^2$ by a constant times $d_0^{-\sqrt2}+d_0^{-4}\log d_0$.
On the central interval, $g'$ is bounded and
$|v-g'|\le C_3d_0^{-2+1/\sqrt2}$, so the integral of
$|v^2-g'^2|$ there is $O(d_0^{-2+1/\sqrt2}\log d_0)$.
The same bound holds with $v_+^2$ in place of $v^2$, since $g'\ge0$
and $|v_+-g'|\le|v-g'|$.
The integral of $g'^2$ outside the central interval tends to zero
as $d_0\to\infty$. Together with the bounds outside that interval,
this proves
\[\label{quartic:eq:normalmass}
 \int_{-\frac12\log d_0(y)}^{\frac12\log d_0(y)}v(y,t)^2\dd t
 =\sigma_0+o(1),\qquad
 \int_{b_-(y)-1}^{b_+(y)+1}v(y,t)_+^2\dd t=\sigma_0+o(1)
 \quad\text{as }|y|\to\infty,
\]
uniformly in $y\in\Sigma_0$. Since $g'(t)\geq 2^{-1/2}\mathrm e^{-\sqrt2|t|}$
for all $t\in\R$, we see from \eqref{quartic:eq:profilederivative}
that $|v(y,t)-g'(t)|/g'(t)\leq \sqrt2 C_3d_0(y)^{-2+\sqrt2}$
when $|t|\leq\frac12\log d_0(y)$. As $-2+\sqrt2<0$,
we have $v(y,t)>0$ for $y\in\Sigma_0$ and $|t|\le\frac12\log d_0(y)$ once $R_0$ is sufficiently large. By \eqref{quartic:eq:strip}, \eqref{quartic:eq:endpoints}, and
\eqref{quartic:eq:jacobian}, integration over the two added unit strips gives
\[
\begin{aligned}
 &\left(\int_{b_-(y)-1}^{b_-(y)}
       +\int_{b_+(y)}^{b_+(y)+1}\right)
 v(y,t)_+^2|\nabla_{\mathcal N}\Phi(y,t)|^2J(y,t)\dd t\\
 &\hspace{12mm}\leq C_7d_0(y)^{-4}
       \bigl(\phi(y)^2+|\nabla_{Z_u}\phi(y)|^2\bigr)
\end{aligned}
\]
for almost every $y\in\Sigma_0$.
On $b_-(y)\le t\le b_+(y)$, $\Phi(y,t)=\phi(y)$.
The tangential gradient in the metric of $\mathcal N$ satisfies
$|\nabla_{\mathcal N}\Phi|\le\|(I-tA)^{-1}\|_{\rm op}
|\nabla_{Z_u}\phi|$ there, where $\|\cdot\|_{\rm op}$ denotes
the operator norm. In particular,
$\|(I-tA)^{-1}\|_{\rm op}\le1+\|(I-tA)^{-1}-I\|=1+o(1)$
by \eqref{quartic:eq:jacobian}, uniformly along the fibres.
By \eqref{quartic:eq:jacobian} and
\eqref{quartic:eq:normalmass}, integration in $t$ therefore
bounds $\int_{b_-(y)}^{b_+(y)}v_+^2|\nabla_{\mathcal N}\Phi|^2J\dd t$
by $(\sigma_0+o(1))|\nabla_{Z_u}\phi(y)|^2$,
uniformly as $|y|\to\infty$. Adding the two strip bounds gives
\[\label{quartic:eq:projectiongradient}
 \int_{\mathcal N}v_+^2|\nabla_{\mathcal N}\Phi|^2\dd V_{\mathcal N}
 \leq\frac{9\sigma_0}{8}\int_{\Sigma_0}|\nabla_{Z_u}\phi|^2\dd S
                       +C_8\int_{\Sigma_0}d_0^{-4}\phi^2\dd S
\]
for sufficiently large $R_0$. Since $d_0(y)\geq R_0/16$ on
$\Sigma_0$, the contribution
$C_7d_0^{-4}|\nabla_{Z_u}\phi|^2$ can be absorbed into the coefficient
$9\sigma_0/8$ by one choice of $R_0$ for all test functions $\phi$.

For the integral of $|A_t|^2v_+^2\Phi^2$, restrict integration to
$|t|\leq\frac12\log d_0(y)$, where $\Phi=\phi$ and $v>0$. If $\kappa_1,\kappa_2$ are the principal curvatures at $y$,
those at $\mathcal X(y,t)$ are $\kappa_i/(1-t\kappa_i)$ for $i=1,2$,
by $A_t=A(I-tA)^{-1}$. Since $\sup|tA|\to0$ uniformly
as $R_0\to\infty$ on $\mathcal N$, the product
$|A_t|^2J(y,t)$ is bounded below by $(1-o(1))|A(y)|^2$.
Integrating over the central interval and using
\eqref{quartic:eq:normalmass} gives
\[\label{quartic:eq:projectioncurvature}
 \int_{\mathcal N}|A_t|^2v_+^2\Phi^2\dd V_{\mathcal N}
 \geq\frac{7\sigma_0}{8}\int_{\Sigma_0}|A|^2\phi^2\dd S.
\]
Substituting \eqref{quartic:eq:projectiongradient} and
\eqref{quartic:eq:projectioncurvature} into \eqref{quartic:eq:preprojection}, and using
$(7/8)^2\geq3/4$, proves \eqref{quartic:eq:surface-stability}, because
$d_0(y)=|y|/16$.
\end{proof}

\subsection{Finiteness of the components and ends}

Choose $R_0>C_1/2$ beyond the radii in Lemmas~\ref{quartic:lem:exterior},
\ref{quartic:lem:tubes} and \ref{quartic:lem:surface-stability}.
By Sard's theorem applied to $x\mapsto |x|$ on the regular exterior
zero set, choose such an $R_0$ with $Z_u$ transverse to $\partial B_{R_0}$. In this subsection, set
\[\label{quartic:eq:Sigma}
 \Sigma=Z_u\cap\{x\in\R^3:|x|\geq R_0\}.
\]
The boundary $\partial\Sigma=Z_u\cap\partial B_{R_0}$ is compact
and smooth by transversality. Each component $S$ of $\Sigma$ is closed
in $\R^3$, and when $S\cap\partial\Sigma=\varnothing$ it is
complete without boundary in the induced metric.

\begin{lemma}\label{quartic:lem:finite-type}
Each connected component $S$ of $\Sigma$ has finite topology and
satisfies $\int_S|A|^2\dd S<\infty$. If $S$ has boundary, its
metric can be extended across finitely many disks to a complete
surface with finite absolute Gaussian curvature. There is
$C_9>0$ such that every component $S$ disjoint from $\partial\Sigma$
satisfies the following estimate, with $b=\dist(0,S)$:
\[\label{quartic:eq:totalcurvature}
 \int_S|A|^2\dd S
 \leq C_4\int_S|x|^{-13/4}\dd S
 \leq C_9 b^{-1/4}.
\]
\end{lemma}

\begin{proof}
First, summing \eqref{quartic:eq:area} over the annuli
$2^jb\le|x|<2^{j+1}b$, $j\ge0$, gives
\[\label{quartic:eq:tail}
 \int_{\Sigma\setminus B_b}|x|^{-13/4}\dd S\leq C_{10}b^{-1/4}
 \quad\text{for }b\geq R_0.
\]
Indeed, for each $j\ge0$, \eqref{quartic:eq:area} gives
$\int_{\Sigma\cap\{2^jb\le|x|<2^{j+1}b\}}|x|^{-13/4}\dd S
\le8C_2(2^jb)^{-1/4}$. Summing over $j\ge0$ proves
\eqref{quartic:eq:tail}.

Define
\[
 V(x)=\frac23C_4|x|^{-13/4}-\frac23H(x)^2
 \quad\text{for }x\in\Sigma.
\]
By \eqref{quartic:eq:gauss}, the surface inequality \eqref{quartic:eq:surface-stability}
is equivalent to nonnegativity of
\[\label{quartic:eq:surfaceform}
 \int_\Sigma\left(|\nabla_\Sigma\phi|^2+\frac43K\phi^2+V\phi^2\right)\dd S
\]
on compactly supported functions away from $\partial\Sigma$.
Equation \eqref{quartic:eq:tail} gives $V_+\in L^1(\Sigma)$.
Recall that Theorem~1.1 of B\'erard and Castillon~\cite{BC} gives
finite topology and at most quadratic intrinsic area growth for a
complete connected noncompact orientable surface $M$ without boundary
if $-\Delta_M+aK_M+V$ is nonnegative, $a>1/4$, and
$V_+=\max\{V,0\}\in L^1(M)$. Here $K_M$ is its Gaussian curvature.

Every component $S$ disjoint from $\partial\Sigma$ is noncompact.
Otherwise $|x|^2$ would attain its maximum at a point $x\in S$,
and at the maximum point $x$, \eqref{quartic:eq:gauss} and
\eqref{quartic:eq:geom} give
\[\label{quartic:eq:radiuslaplacian}
 0\geq\Delta_S|x|^2=4+2H x\cdot\nu
 \geq4-\frac{2C_1}{|x|}>0.
\]
If $S$ is bounded with boundary on $\partial B_{R_0}$, its compact
closure and $|x|>R_0$ at interior points likewise force a maximum
of $|x|^2$ in the interior, contrary to
\eqref{quartic:eq:radiuslaplacian}. For a component $S$ disjoint from
$\partial\Sigma$, the normal $\nu$ supplies an orientation.
Since $S$ is complete, noncompact and oriented and $V_+\in L^1(S)$, Theorem~1.1 of B\'erard and Castillon applied to \eqref{quartic:eq:surfaceform} on $S$, with $a=4/3$, gives finite topology and intrinsic quadratic area growth. Fix $x_0\in S$ and let $r_S(x)$ denote intrinsic distance to
$x_0$. For $R>1$, let $\phi_R=1$ on $\{r_S\le R\}$,
$\phi_R=0$ on $\{r_S\ge R^2\}$, and
$\phi_R(x)=\log(R^2/r_S(x))/\log R$ otherwise. The intrinsic area bound $\operatorname{Area}(\{r_S<s\})\le C_{10,S}s^2$
for $s\ge1$, and $|\nabla_S\phi_R|\le(r_S\log R)^{-1}$ on
$\{R<r_S<R^2\}$, give by summation over at most
$1+\lceil\log_2 R\rceil$ dyadic annuli
$\int_S|\nabla_S\phi_R|^2\dd S\le 16 C_{10,S}/\log R$ for $R>2$.
Consequently
\[
 0\leq\phi_R\leq1,\qquad
 \phi_R\to1\text{ locally uniformly on }S,\qquad
 \int_S|\nabla_S\phi_R|^2\dd S\to0
 \quad\text{as }R\to\infty.
\]
Applying \eqref{quartic:eq:surface-stability} to $\phi_R$,
use $\phi_R\to1$ pointwise and Fatou's lemma to bound
$\int_S|A|^2$ by $\liminf_{R\to\infty}\int_S|A|^2\phi_R^2$.
The gradient integral tends to zero, and
$|x|^{-13/4}\phi_R^2\le |x|^{-13/4}$, which is integrable by
\eqref{quartic:eq:tail}. Dominated convergence gives
$\int_S|A|^2\le C_4\int_S|x|^{-13/4}$.
As $S\subset\Sigma\setminus B_b$, the second inequality
in \eqref{quartic:eq:totalcurvature} follows from
\eqref{quartic:eq:tail}.
For each fixed $S$, the intrinsic area-growth constant enters only
the term $\int_S|\nabla_S\phi_R|^2\dd S$, which tends to zero.
Thus \eqref{quartic:eq:totalcurvature} retains the constant $C_4$ from
\eqref{quartic:eq:surface-stability}, and $C_9$ is independent of $S$.

The compact smooth one-dimensional manifold $\partial\Sigma$ has finitely many components. For each connected component $S$ with $S\cap\partial\Sigma\ne\varnothing$, attach a disk to each
boundary circle and extend the metric smoothly over the resulting compact
region. The resulting complete surface $\widehat S$ has the original
metric on $S$. Let $\widehat V$ be a smooth extension of $V|_S$
to $\widehat S$.

Choose smooth functions $\chi_0,\chi_1$ on $\widehat S$ with
$\chi_0^2+\chi_1^2=1$, with $\chi_0$ compactly supported and $\chi_1=0$
near the added disks. Let $K_{\widehat S}$ be the Gaussian curvature
of the extended metric. Using $\widehat V$, define
\[
 Q_{\widehat S}(\psi)
 =\int_{\widehat S}\left(
 |\nabla_{\widehat S}\psi|^2
 +\frac43K_{\widehat S}\psi^2+\widehat V\psi^2\right)\dd S
 \quad\text{for }\psi\in C_c^\infty(\widehat S).
\]
The partition identity gives
\[\label{quartic:eq:partition}
 Q_{\widehat S}(\psi)
 =Q_{\widehat S}(\chi_0\psi)+Q_{\widehat S}(\chi_1\psi)
  -\int_{\widehat S}\bigl(|\nabla\chi_0|^2+|\nabla\chi_1|^2\bigr)\psi^2\dd S
 \quad\text{for }\psi\in C_c^\infty(\widehat S).
\]
Choose $\chi_1$ to vanish on an open neighbourhood of the added disks
and of $\partial S$, so that $\chi_1\psi$ has compact support in
$S\setminus\partial S$ for every $\psi\in C_c^\infty(\widehat S)$. Then
$Q_{\widehat S}(\chi_1\psi)\geq0$.
The potential $\frac43K_{\widehat S}+\widehat V$ is bounded on
$\supp\chi_0$, and the function
$|\nabla\chi_0|^2+|\nabla\chi_1|^2$ has compact support.
Set
$P_0=\chi_0^2(\frac43K_{\widehat S}+\widehat V)_-
+|\nabla\chi_0|^2+|\nabla\chi_1|^2$, where $s_-=\max\{-s,0\}$.
The function $P_0$ is nonnegative, bounded and compactly supported.
Since $Q_{\widehat S}(\chi_1\psi)\ge0$ and
$Q_{\widehat S}(\chi_0\psi)\ge
-\int\chi_0^2(\frac43K_{\widehat S}+\widehat V)_-\psi^2\dd S$,
\eqref{quartic:eq:partition} gives
$Q_{\widehat S}(\psi)+\int_{\widehat S}P_0\psi^2\dd S\ge0$.
Since $(\widehat V+P_0)_+\in L^1(\widehat S)$ and the operator
$-\Delta_{\widehat S}+\frac43K_{\widehat S}+\widehat V+P_0$
is nonnegative, Theorem~1.1 of
B\'erard and Castillon~\cite{BC} gives finite topology for
$\widehat S$ and the intrinsic area bound
$\operatorname{Area}(B^{\widehat S}_r(x_0))\le C_{10,S}r^2$ for $r\ge1$,
where $B^{\widehat S}_r(x_0)$ is a geodesic ball with fixed centre.
Use the logarithmic cutoffs $\phi_R$ with $r_S(x)$ replaced by the distance to $x_0$ on $\widehat S$. The intrinsic quadratic area bound gives $\int_{\widehat S}|\nabla\phi_R|^2\dd S\to0$.
Choose a smooth function $\chi$ on $\widehat S$ with
$0\le\chi\le1$, vanishing near the added disks and equal to one
outside a compact set. The restriction of $\chi\phi_R$ to $S$ is
an admissible test in \eqref{quartic:eq:surface-stability}. In view of
\eqref{quartic:eq:tail}, we obtain
\[
\int_S|A|^2\chi^2\phi_R^2\dd S
\le 3\int_{\widehat S}|\nabla\chi|^2\dd S
 +3\int_{\widehat S}|\nabla\phi_R|^2\dd S
 +C_4\int_S |x|^{-13/4}\dd S.
\]
The integral of $|\nabla\chi|^2$ is finite by compact support,
the integral of $|\nabla\phi_R|^2$ tends to zero, and
$\int_S|x|^{-13/4}\dd S<\infty$ by \eqref{quartic:eq:tail}. By Fatou's lemma,
$\int_S|A|^2\chi^2\dd S<\infty$. Since $A$ is smooth on the
remaining compact part of $S$, we conclude that
$\int_S|A|^2\dd S<\infty$. In particular,
$\int_{\widehat S}|K_{\widehat S}|\dd S<\infty$, because
$|K|\le |A|^2/2$ on $S$ and the extended metric is smooth on the disks.
Since the added disks form a compact subset of $\widehat S$, its ends
agree with those of $S$, and finite topology of $\widehat S$ gives
finite topology of $S$ after removing the interiors of these finitely many disks.
\end{proof}

\begin{lemma}\label{quartic:lem:graph}
There are $R_1>R_0$ and $C_{11}>0$ such that every connected component $S$ of $\Sigma$
with $b=\dist(0,S)\geq R_1$ is an entire graph over a plane through the
origin. Its graph function has Lipschitz constant at most $C_{11}/b$,
and its gradient tends to zero at infinity. The constant $C_{11}$ is
independent of $S$.
\end{lemma}

\begin{proof}
By \eqref{quartic:eq:totalcurvature}, choose $R_1>R_0$ with
$C_9R_1^{-1/4}\le4\pi$. Then $\int_S|A|^2\dd S\le4\pi$ whenever
$b=\dist(0,S)\ge R_1$. If $\int_S|A|^2\dd S=0$, the complete
connected surface $S$ is an affine plane and the assertion follows directly. If
$0<\int_S|A|^2\dd S\le4\pi$, put
$\varepsilon_S=(8\pi)^{-1}\int_S|A|^2\dd S$. Then
$0<\varepsilon_S\leq1/2$. The conformal parametrization theorem
of M\"uller and \v Sver\'ak~\cite[Theorem~4.3.1]{MS} gives a conformal
parametrization $\Psi_S:\R^2\to S$. The distortion constant in the conformal parametrization theorem is bounded uniformly for $0<\varepsilon_S\leq1/2$,
so there is $C_{12}\geq1$, independent of $S$, such that
\[\label{quartic:eq:bilipschitz}
 C_{12}^{-1}|z-w|\leq|\Psi_S(z)-\Psi_S(w)|\leq C_{12}|z-w|
 \quad\text{for }z,w\in\R^2.
\]
These are ambient Euclidean distances.

Since $S$ is a component of the closed set $\Sigma$, $S$ is
closed in $\R^3$ and the distance $b$ is attained. Translate the parameter
so that $|\Psi_S(0)|=b$. By \eqref{quartic:eq:bilipschitz},
$|\Psi_S(z)|\ge C_{12}^{-1}|z|-b$ as well as $|\Psi_S(z)|\ge b$.
For $|z|\ge2C_{12}b$, $|\Psi_S(z)|\ge |z|/(2C_{12})$;
for $|z|<2C_{12}b$, $|\Psi_S(z)|\ge b>(b+|z|)/(1+2C_{12})$. This gives
\[\label{quartic:eq:radialf}
 |\Psi_S(z)|\geq C_{13}^{-1}(b+|z|)
 \quad\text{for }z\in\R^2.
\]
Write $\Psi_S^*g_{\mathrm E}=\mathrm e^{2\lambda}|dz|^2$, let
$\Delta_z=\partial_{z_1}^2+\partial_{z_2}^2$, and set $F_S=\Delta_z \Psi_S$.
By conformality and \eqref{quartic:eq:gauss},
$F_S=\mathrm e^{2\lambda}(H\nu)\circ \Psi_S$.
Taking difference quotients in \eqref{quartic:eq:bilipschitz} gives
$C_{12}^{-1}\leq \mathrm e^{\lambda(z)}\leq C_{12}$ for $z\in\R^2$.
Using $F_S=\mathrm e^{2\lambda}(H\nu)\circ\Psi_S$,
$\mathrm e^{\lambda}\le C_{12}$, and
\eqref{quartic:eq:geom} and \eqref{quartic:eq:radialf}, we obtain
\[\label{quartic:eq:forcingf}
 |F_S(z)|\leq C_{14}(b+|z|)^{-2}
 \quad\text{for }z\in\R^2.
\]

Define the vector-valued function $G:\R^2\to\R^3$ by
\[\label{quartic:eq:potential}
 G(z)=\frac1{2\pi}\int_{\R^2}
       \bigl(\log|z-y|-\log|y|\bigr)F_S(y)\dd y
 \quad\text{for }z\in\R^2.
\]
For fixed $z$, the difference of logarithms is $O_z(|y|^{-1})$ as
$|y|\to\infty$. Since $|F_S(y)|\le C_{14}(b+|y|)^{-2}$ by
\eqref{quartic:eq:forcingf}, the integral converges absolutely at
infinity. At $y=0$ and $y=z$, the logarithmic singularities are integrable
in dimension two, since $F_S$ is locally bounded.
The derivative of the logarithmic kernel with respect to $z$ is
$(z-y)/|z-y|^2$. Differentiation of \eqref{quartic:eq:potential}
gives an absolutely convergent integral and the estimate
\[\label{quartic:eq:DG}
 |DG(z)|\leq C_{15}\frac{1+\log(1+|z|/b)}{b+|z|}
 \quad\text{for }z\in\R^2.
\]
To verify \eqref{quartic:eq:DG} when $|z|\geq2b$, split the integral into
$|y|\leq|z|/2$, $|z-y|\leq|z|/2$, the remaining portion of
$|y|\leq2|z|$, and $|y|>2|z|$. Write $r=|z|$. On $|y|\le r/2$, the kernel is at most $2/r$,
and $\int_0^{r/2}s(b+s)^{-2}\dd s\le\log(1+r/b)$.
On $|z-y|\le r/2$, we have $|y|\ge r/2$, hence
$|F_S(y)|\le4C_{14}/r^2$, while the integral of $|z-y|^{-1}$
is $\pi r$. On the remaining part of $|y|\le2r$ both
$|z-y|$ and $|y|$ are at least $r/2$, giving an integral of order $r^{-1}$.
For $|y|>2r$, the integrand is at most $2C_{14}|y|^{-3}$,
whose integral is at most a constant times $r^{-1}$.
These estimates give the bound in \eqref{quartic:eq:DG}. When $|z|<2b$, the integral over $|y|\le4b$ is bounded
by $C_{14}b^{-2}\int_{|y-z|\le6b}|y-z|^{-1}\dd y$.
Over $|y|>4b$ we have $|z-y|\ge |y|/2$, so the integrand
is bounded by $2C_{14}|y|^{-3}$. Both integrals are $O(b^{-1})$,
with constants independent of $S$. In particular,
\[\label{quartic:eq:DGuniform}
 \|DG\|_{L^\infty(\R^2)}\leq C_{17}/b,\qquad
 DG(z)\to0\quad\text{as }|z|\to\infty.
\]

Since $\Delta_z G=F_S$ distributionally, $\Psi_S-G$ is entire harmonic.
Weyl's lemma makes $\Psi_S-G$ a smooth harmonic function.
Each component of each first derivative is harmonic and bounded
by \eqref{quartic:eq:bilipschitz} and \eqref{quartic:eq:DGuniform}.
Liouville's theorem makes these first derivatives constant, so
\[\label{quartic:eq:affinef}
 \Psi_S(z)=\mathsf Mz+d+G(z)\quad\text{for }z\in\R^2,
\]
where $\mathsf M:\R^2\to\R^3$ is linear and $d\in\R^3$. By
\eqref{quartic:eq:DGuniform}, $D\Psi_S(z)\to\mathsf M$ as $|z|\to\infty$.
Thus conformality and the lower
differential bound in \eqref{quartic:eq:bilipschitz} pass to $\mathsf M$; its two
singular values lie in $[C_{12}^{-1},C_{12}]$.

Let $P=\mathsf M(\R^2)$, and let $\pi_P$ be orthogonal projection onto $P$.
After composing with the inverse of $\mathsf M:\R^2\to P$, projection of
\eqref{quartic:eq:affinef} becomes
\[
 \mathsf M^{-1}\pi_P(\Psi_S(z)-d)=z+\mathsf M^{-1}\pi_PG(z)
 \quad\text{for }z\in\R^2.
\]
Increase $R_1$ so that $R_1>2C_{12}C_{17}$.
For $b\ge R_1$, equation \eqref{quartic:eq:DGuniform} gives
a uniform bound $C_{12}C_{17}/b<1/2$ for the norm of the derivative
of $\mathsf M^{-1}\pi_PG$ on $\R^2$. Write $F(z)=z+\mathsf M^{-1}\pi_PG(z)$. The derivative bound yields
$|F(z)-F(w)|\ge |z-w|/2$ for $z,w\in\R^2$, proving injectivity
and properness. Since $DF$ is invertible, the inverse function theorem
makes $F(\R^2)$ open; properness makes it closed. Hence
$F(\R^2)=\R^2$.
Consequently $S$ is an entire graph over $P$.
Fix a unit normal $e$ to $P$, let $h:P\to\R$ be the height in direction $e$, and write $p(z)=\pi_P\Psi_S(z)$.
Differentiation of $h(p(z))=e\cdot\Psi_S(z)$ gives
$D_Ph(p(z))Dp(z)=e^{\mathsf T}DG(z)$.
Since $Dp(z)=\mathsf M DF(z)$, its inverse has operator norm at most
$2C_{12}$ by the lower bound on $DF$. Therefore
$|\nabla_Ph(p(z))|\le2C_{12}|DG(z)|$.
Equation \eqref{quartic:eq:DGuniform} gives $\Lip(h)\le C_{11}/b$;
properness of $p(z)$, together with $DG(z)\to0$, gives
$\nabla_Ph(p)\to0$ as $|p|\to\infty$. For a unit vector $\omega\in P$ and $r>0$,
$h(r\omega)=h(0)+\int_0^r\nabla_Ph(s\omega)\cdot\omega\dd s$.
The uniform convergence $\nabla_Ph(p)\to0$ as $|p|\to\infty$
gives
\[\label{quartic:eq:sublinear}
 h(p)=o(|p|)\quad\text{as }|p|\to\infty\text{ in }P.
\]
\end{proof}

\begin{lemma}\label{quartic:lem:phase}
There are $R_2\geq R_0$ and constants $C_{18},C_{19}>0$ such that
\[\label{quartic:eq:phasedecay}
 1-|u(x)|+|\nabla u(x)|\leq C_{18}
 \exp\!\left(-C_{19}^{-1}\dist(x,Z_u\cup\overline B_{R_2})\right)
 \quad\text{for }x\in\R^3.
\]
\end{lemma}

\begin{proof}
Fix $a\in(1/\sqrt3,1)$. There are $R_2$ and $\ell>0$ such that
\[\label{quartic:eq:bandwidth}
 |u(x)|\leq a,\quad |x|\geq R_2
 \quad\Longrightarrow\quad \dist(x,Z_u)\leq\ell.
\]
If \eqref{quartic:eq:bandwidth} failed, we could choose $x_n\in\R^3$ with
$|x_n|\to\infty$, $|u(x_n)|\leq a$, and $\dist(x_n,Z_u)\to\infty$.
By the compactness and classification argument in the proof of
Lemma~\ref{quartic:lem:exterior}, a subsequence of $u(x_n+\cdot)$ converges
locally in $C^1$ to $g(e\cdot y+s)$ for some $e\in\sphere^2$ and
$s\in\R$. Since $a<1$, the limit takes a value in $[-a,a]$ at the
origin and has a regular zero. Take $y_-=(-s-1)e$ and $y_+=(-s+1)e$. Then
$g(e\cdot y_-+s)=g(-1)<0<g(1)=g(e\cdot y_++s)$.
Local uniform convergence implies $u(x_n+y_-)<0<u(x_n+y_+)$
for sufficiently large $n$. The intermediate value theorem gives a zero
of $u$ on the segment joining $x_n+y_-$ to $x_n+y_+$, contradicting $\dist(x_n,Z_u)\to\infty$.

Put $d_x=\dist(x,Z_u\cup\overline B_{R_2})$. If $d_x>2\ell$, then $B_{d_x/2}(x)$ lies outside
$\overline B_{R_2}$ and all its points have distance greater than
$\ell$ from $Z_u$. By \eqref{quartic:eq:bandwidth}, $|u|>a$ and
$u$ has constant sign in $B_{d_x/2}(x)$. Define
$w(y)=1-|u(y)|$ for $y\in B_{d_x/2}(x)$. Equation \eqref{quartic:eq:ac}
then gives
\[\label{quartic:eq:well}
 \Delta w=|u|(1+|u|)w\geq a(1+a)w.
\]
Let $\mu=a(1+a)$ and $r=d_x/(2\sqrt3)$.
The cube $\mathcal C_x=\{y\in\R^3:|y_i-x_i|<r,\ 1\le i\le3\}$
lies in $B_{d_x/2}(x)$.
Define
\[
 \Psi(y)=\sum_{i=1}^3\frac{\cosh(\sqrt\mu(y_i-x_i))}{\cosh(\sqrt\mu r)}
 \quad\text{for }|y_i-x_i|<r,\ 1\leq i\leq3.
\]
By its definition, $(\Delta-\mu)\Psi=0$ in $\mathcal C_x$
and $\Psi\ge1$ on $\partial\mathcal C_x$. Since $0\le w\le1$,
$w-\Psi\le0$ on $\partial\mathcal C_x$, and
\eqref{quartic:eq:well} gives $(\Delta-\mu)(w-\Psi)\ge0$
in $\mathcal C_x$.
The maximum principle therefore yields
$w(x)\le\Psi(x)\le6\mathrm e^{-\sqrt\mu r}$. For $d_x$
sufficiently large, the distance function satisfies
$d_y=\dist(y,Z_u\cup\overline B_{R_2})\ge d_x-1$ for
$y\in B_1(x)$. Applying the pointwise bound at each such $y$ gives
\[
 \sup_{y\in B_1(x)}w(y)
 \leq6\exp\!\left(-\frac{\sqrt\mu}{2\sqrt3}(d_x-1)\right).
\]
The interior gradient estimate for
$\Delta w=|u|(1+|u|)w$ on $B_1(x)$ now proves
\eqref{quartic:eq:phasedecay} for large $d_x$, together with the
pointwise estimate for $w(x)$. On the set $d_x\le D$ for a fixed sufficiently large $D$, the left-hand
side of \eqref{quartic:eq:phasedecay} is bounded by
$1+\|\nabla u\|_{L^\infty(\R^3)}$ and the exponential factor is at least
$\exp(-D/C_{19})$. Enlarging $C_{18}$ therefore gives the estimate there.
\end{proof}

\begin{lemma}\label{quartic:lem:domain}
Let $e\in\sphere^2$, put $q=\partial_eu$, and suppose that $q$ is negative
somewhere in $\R^3\setminus\overline B_{R_0}$. If a connected component
$\Omega$ of $\{q>0\}$ satisfies, for some $C_{20}>0$,
\[\label{quartic:eq:weightedgrowth}
 \int_{\Omega\cap B_R}q^2\dd x\leq C_{20}R^2
 \quad\text{for }R\geq1,
\]
then $\overline\Omega\cap\overline B_{R_0}\neq\varnothing$.
\end{lemma}

\begin{proof}
Suppose instead that $\overline\Omega\cap\overline B_{R_0}=\varnothing$,
and define
$w=q\mathbf1_\Omega$. Since $q=0$ on $\partial\Omega$, the function
$w$ is locally Lipschitz and
$\nabla w=\mathbf1_\Omega\nabla q$ almost everywhere. It vanishes in
a neighbourhood of $\overline B_{R_0}$. Differentiating
\eqref{quartic:eq:ac} gives $L_uq=0$, where $L_u=-\Delta+3u^2-1$.
For $v\in H^1_{\rm loc}(\R^3)$ and compactly supported
$\zeta\in H^1(\R^3)$, define the bilinear form
\[
 B_u(v,\zeta)=\int_{\R^3}
 \bigl(\nabla v\cdot\nabla\zeta+(3u^2-1)v\zeta\bigr)\dd x.
\]

Testing $L_uq=0$ with $w\eta^2$, and using
$qw=w^2$ and $\nabla q\cdot\nabla w=|\nabla w|^2$, gives
\[\label{quartic:eq:domainidentity}
 Q_u(w\eta)=\int_\Omega q^2|\nabla\eta|^2\dd x
 \quad\text{for }\eta\in C_c^{0,1}(\R^3).
\]
For $R>\exp(1)$, let $\eta_R$ equal one on $B_R$, zero outside $B_{R^2}$,
and $\log(R^2/|x|)/\log R$ on the intervening annulus.
Define $I_q(r)=\int_{\Omega\cap B_r}q^2\dd x$ for $r>0$.
Since $|\nabla\eta_R|=1/(|x|\log R)$ on $R<|x|<R^2$
and is zero elsewhere almost everywhere, the integral reduces to
$(\log R)^{-2}\int_R^{R^2}r^{-2}\dd I_q(r)$.
Integration by parts in $\int_R^{R^2}r^{-2}\dd I_q(r)$ gives
$R^{-4}I_q(R^2)-R^{-2}I_q(R)+2\int_R^{R^2}r^{-3}I_q(r)\dd r$.
By \eqref{quartic:eq:weightedgrowth}, $I_q(r)\le C_{20}r^2$
for $r\ge R$. The boundary term $R^{-4}I_q(R^2)$ is at most $C_{20}$,
and $2\int_R^{R^2}r^{-3}I_q(r)\dd r\le2C_{20}\log R$.
Since $I_q(R)\ge0$, these estimates give the upper bound
$C_{20}+2C_{20}\log R$, which implies
\[\label{quartic:eq:logcutoff}
 \int_\Omega q^2|\nabla\eta_R|^2\dd x
 =\frac1{(\log R)^2}\int_R^{R^2}r^{-2}\dd I_q(r)
 \leq\frac{3C_{20}}{\log R}
 \quad\text{for }R>\exp(1).
\]

For a nonnegative $\zeta\in C_c^\infty(\R^3\setminus\overline B_{R_0})$,
test $L_uq=0$ with $\zeta\min\{w/\varepsilon,1\}$.
The term arising from differentiating $\min\{w/\varepsilon,1\}$, namely
$\varepsilon^{-1}\int_{\{0<w<\varepsilon\}}\zeta|\nabla w|^2\dd x$,
is nonnegative. In the other two integrals,
$\min\{w/\varepsilon,1\}$ converges pointwise to $\mathbf1_\Omega$
and is bounded by one. Since $w=q$ and $\nabla w=\nabla q$
almost everywhere on $\Omega$, dominated convergence gives
$B_u(w,\zeta)\le0$. There exists a nonnegative $\zeta\in
C_c^\infty(\R^3\setminus\overline B_{R_0})$ with $B_u(w,\zeta)<0$.
Indeed, if $B_u(w,\zeta)=0$ for every nonnegative smooth compactly
supported $\zeta$ in the exterior, linearity and decomposition of an
arbitrary test into a difference of two nonnegative smooth tests give
$L_uw=0$ weakly there.
Harnack's inequality for the nonnegative function $w$ and the
connected exterior domain would imply $w>0$ throughout the domain
or $w\equiv0$ there. The open set where $q<0$ has $w=0$, whereas
$w>0$ on $\Omega$, a contradiction.

Fix $\zeta\geq0$ with $B_u(w,\zeta)<0$. For sufficiently small fixed
$t>0$, we have $2tB_u(w,\zeta)+t^2Q_u(\zeta)<0$. Once $B_R$ contains
$\supp\zeta$, equations \eqref{quartic:eq:domainidentity} and
\eqref{quartic:eq:logcutoff} give
\[
 Q_u(w\eta_R+t\zeta)
 =Q_u(w\eta_R)+2tB_u(w,\zeta)+t^2Q_u(\zeta)<0
\]
for all sufficiently large $R$. The test function has compact support
in the stable exterior; approximation by smooth functions contradicts
exterior stability.
\end{proof}

\begin{proposition}\label{prop:finite-components}
If $u$ satisfies the hypotheses of Theorem~\ref{thm:growth}, then
$Z_u$ is smooth outside a compact set and has finitely many ends.
For every sufficiently large transverse radius $R$, the set
$Z_u\setminus\overline B_R$ consists of exactly one unbounded
connected component for each end. If $u$ is nonconstant, the exterior
surface $\Sigma$ in \eqref{quartic:eq:Sigma} has finitely many
connected components, each of finite topology and finite
$\int_S |A|^2\dd S$.
\end{proposition}

\begin{proof}
The constants $1$ and $-1$ have empty zero sets. For $u\equiv0$, a nonzero $\xi\in C_c^\infty(\R^3)$ and
$\xi_L(x)=\xi(x/L)$ satisfy
$Q_0(\xi_L)=L\int|\nabla\xi|^2-L^3\int\xi^2<0$ for all sufficiently
large $L$. Pairwise disjoint translates of $\xi_L$ give arbitrarily
large negative definite subspaces, so $\ind(0)=\infty$. We may therefore assume that $u$ is nonconstant.
In particular, Lemmas~\ref{quartic:lem:exterior} and
\ref{quartic:lem:finite-type} apply to its exterior zero set.

Suppose that $\Sigma$ has infinitely many connected components.
Only finitely many components of $\Sigma$ meet any fixed compact set.
To see this, cover the intersection of $\Sigma$ with that compact set by finitely many
connected surface charts, using boundary charts on $\partial\Sigma$.
In particular, only finitely many components meet $\partial\Sigma$.
Increase $R_1$ so that $C_{11}/R_1\leq1$.
By Lemma~\ref{quartic:lem:graph}, every component $S$ with
$\dist(0,S)\geq R_1$ is an entire graph whose gradient tends to zero
at infinity and whose Lipschitz constant is at most one.
Only finitely many components satisfy $\dist(0,S)<R_1$.

Let $P_1$ and $P_2$ be the planes associated with two distinct graphs.
We claim that $P_1=P_2$. Suppose instead that $P_1\ne P_2$. Choose $\omega\in P_2$ with
$e_1\cdot\omega\ne0$, where $e_1$ is a unit normal to $P_1$.
Write the two graphs as $\{p+h_i(p)e_i:p\in P_i\}$ for
$i=1,2$, where $e_i$ is a unit normal to $P_i$, and define
$\gamma(t)=t\omega+h_2(t\omega)e_2$ for $t\in\R$.
Let $\pi_{P_1}$ be orthogonal projection onto $P_1$.
By \eqref{quartic:eq:sublinear},
\[
 e_1\cdot\gamma(t)-h_1(\pi_{P_1}\gamma(t))
 =t(e_1\cdot\omega)+o(|t|)
 \quad\text{as }t\to\pm\infty.
\]
The continuous function $t\mapsto e_1\cdot\gamma(t)-h_1(\pi_{P_1}\gamma(t))$
has opposite signs for sufficiently large positive and negative $t$,
since $e_1\cdot\omega\ne0$. It therefore vanishes for some $t\in\R$. Then $\gamma(t)$ belongs to both graphs, contradicting the
choice of different components.

Choose a common unit normal $e$ and write $P=e^\perp$. Index these graphs
by $j\in\mathcal J$. Every graph is then of the form
\[\label{quartic:eq:orderedgraphs}
 \Gamma_j=\{p+h_j(p)e:p\in P\},\qquad \Lip(h_j)\leq1
 \quad\text{for }j\in\mathcal J.
\]
For distinct $i,j\in\mathcal J$, $h_i-h_j$ is continuous and never
zero on the connected plane $P$. Thus either $h_i<h_j$ everywhere
on $P$ or $h_j<h_i$ everywhere on $P$.
Since there are infinitely many such components, the locally finite
set $\{h_j(0):j\in\mathcal J\}$ is unbounded in at least one direction.
Reverse $e$ if necessary so that $\{h_j(0):j\in\mathcal J\}$
is unbounded above.
Choose one graph and enumerate the graphs with height at $p=0$
greater than or equal to its height as
$\Gamma_1,\Gamma_2,\ldots$ in increasing order. Denote their height
functions by $h_1,h_2,\ldots$; then
\[\label{quartic:eq:tailgraphs}
 h_j(p)<h_{j+1}(p)\quad\text{for }p\in P, j\geq1,
 \qquad h_j(0)\to+\infty\quad\text{as }j\to\infty.
\]

Each of the finitely many components $S$ with $\dist(0,S)<R_1$
lies below every sufficiently high graph in this sequence. In fact, choose one point
$p+te$ of that component. By \eqref{quartic:eq:orderedgraphs} and
\eqref{quartic:eq:tailgraphs}, $h_j(p)\geq h_j(0)-|p|>t$ for large $j$.
The continuous function $p+te\mapsto t-h_j(p)$ has a constant sign on
a connected component disjoint from $\Gamma_j$. Consequently $t-h_j(p)<0$ at every point $p+te$ of that component. For $|p+te|\le R_2$, we have $t\le R_2$ and
$h_j(p)\ge h_j(0)-R_2$. Hence $h_j(0)>2R_2$ places
$\overline B_{R_2}$ strictly below $\Gamma_j$.
After deleting finitely many initial indices and relabelling, we have
\[
 Z_u\cap\{p+te:p\in P,\ t>h_1(p)\}
 =\bigcup_{j\geq2}\Gamma_j.
\]

Let $q=\partial_eu$. On each $\Gamma_j$, $q$ is nonzero: $\nabla u$
is normal to the graph and the graph normal has a nonzero $e$ component.
The region $\{p+te:h_j(p)<t<h_{j+1}(p),\ p\in P\}$ is connected
and contains no zero of $u$, so $u$ has a fixed sign there. If $u>0$ between $\Gamma_j$ and $\Gamma_{j+1}$, then
$q>0$ on $\Gamma_j$ and $q<0$ on $\Gamma_{j+1}$, since $u$ vanishes
on both graphs and $q$ is nonzero there. If $u<0$ between the graphs,
the signs of $q$ are reversed. Hence $q$ alternates in sign on the graphs.
Choose $j\geq2$ for which $q>0$ on $\Gamma_j$, and define
\[
 \mathcal U_j
 =\{p+te:p\in P,\ h_{j-1}(p)<t<h_{j+1}(p)\}.
\]
Let $\Omega$ be the connected component of $\{q>0\}$ containing
$\Gamma_j$. Since the two entire graphs
$\Gamma_{j-1}$ and $\Gamma_{j+1}$ separate $\R^3$ and $q<0$ on
both, we have $\Omega\subset\mathcal U_j$.
Every point of $\overline B_{R_2}$ lies strictly below
$\Gamma_1$, hence below $\Gamma_{j-1}$ for $j\ge2$.
Since $\overline{\mathcal U_j}\subset\{p+te:t\ge h_{j-1}(p)\}$,
we have $\overline{\mathcal U_j}\cap\overline B_{R_2}=\varnothing$.

For $x\in\mathcal U_j$, every segment from $x$ to a zero outside
$\mathcal U_j$ or to $\overline B_{R_2}$ crosses
$\Gamma_{j-1}\cup\Gamma_{j+1}$. Since the zeros in
$\overline{\mathcal U_j}$ are precisely
$\Gamma_{j-1}\cup\Gamma_j\cup\Gamma_{j+1}$, it follows that
\[
 \dist(x,Z_u\cup\overline B_{R_2})
 =\min_{i\in\{j-1,j,j+1\}}\dist(x,\Gamma_i)
 \quad\text{for }x\in\mathcal U_j.
\]
For each $i\in\{j-1,j,j+1\}$, the Lipschitz bound in
\eqref{quartic:eq:orderedgraphs} gives
\[\label{quartic:eq:graphdistance}
 \dist(p+te,\Gamma_i)\geq\frac{|t-h_i(p)|}{\sqrt2}
 \quad\text{for }p\in P, t\in\R
\]
since for every $p'\in P$,
$|t-h_i(p)|\le |t-h_i(p')|+|p-p'|\le\sqrt2|p+te-(p'+h_i(p')e)|$.
To use \eqref{quartic:eq:graphdistance}, compute the integral in the $e$ direction:
\[
 \int_\R
 \mathrm e^{-\sqrt2 C_{19}^{-1}|t-h_i(p)|}\dd t
 =\sqrt2 C_{19}
 \quad\text{for }p\in P,\ i\in\{j-1,j,j+1\}.
\]
Combining the exponential decay in \eqref{quartic:eq:phasedecay} with the distance to the three adjacent graphs, we obtain
$q(x)^2\le C_{18}^2\sum_{i=j-1}^{j+1}
\mathrm e^{-2C_{19}^{-1}\dist(x,\Gamma_i)}$ in $\Omega$.
Integrating first in $t$ and then over $P\cap B_R$ gives
\[\label{quartic:eq:slabgrowth}
 \begin{split}
 \int_{\Omega\cap B_R}q^2\dd x
 &\leq C_{21}\sum_{i=j-1}^{j+1}\int_{B_R}
                \mathrm e^{-2C_{19}^{-1}\dist(x,\Gamma_i)}\dd x\\
 &\leq C_{22}R^2
 \end{split}
 \quad\text{for }R\geq1.
\]
$q=\partial_eu$ is negative on $\Gamma_{j-1}$ outside $\overline B_{R_0}$, and \eqref{quartic:eq:slabgrowth} verifies the growth hypothesis of Lemma~\ref{quartic:lem:domain} for $\Omega$. That lemma gives $\overline\Omega\cap\overline B_{R_0}\ne\varnothing$, contrary to $\Omega\subset\mathcal U_j$ and $\overline{\mathcal U_j}\cap\overline B_{R_2}=\varnothing$, where $R_2\ge R_0$. We conclude that
$\Sigma$ has finitely many connected components. By
Lemma~\ref{quartic:lem:finite-type}, each of them has finite
topology and finite integral of $|A|^2$. Thus the total number $N$
of ends is finite.

By Lemma~\ref{quartic:lem:finite-type}, each of the finitely many components
of $\Sigma$ has finite topology and compact boundary. Choose a compact subsurface
$\mathcal K\subset\Sigma$, containing $\partial\Sigma$, such that
$\Sigma\setminus\mathcal K$ consists of $N$ annular ends.
Let $E_1,\ldots,E_N$ be their closures in $\Sigma$.
Each $E_\alpha$ is homeomorphic to $\mathbb S^1\times[0,\infty)$
and has its boundary in $\mathcal K$.
Choose $R_*>R_0$ with $\mathcal K\subset B_{R_*}$, and fix a
transverse radius $R\geq R_*$.
Properness makes $E_\alpha\cap\overline B_R$ compact for every
$\alpha\in\{1,\ldots,N\}$.
For each $\alpha$, choose a homeomorphism
$\Theta_\alpha:\sphere^1\times[0,\infty)\to E_\alpha$.
By compactness of $E_\alpha\cap\overline B_R$, there is
$T_\alpha>0$ such that
$E'_\alpha=\Theta_\alpha(\sphere^1\times[T_\alpha,\infty))$
lies in $E_\alpha\setminus\overline B_R$.
The set $E'_\alpha$ is connected and unbounded: for any $M>0$,
$\Theta_\alpha^{-1}(E_\alpha\cap\overline B_M)$ is compact,
so the ray $\Theta_\alpha(\{\omega\}\times[T_\alpha,\infty))$
leaves $\overline B_M$ for sufficiently large parameter, for every
$\omega\in\sphere^1$.
Moreover $E_\alpha\setminus E'_\alpha\subset
\Theta_\alpha(\sphere^1\times[0,T_\alpha])$, which is compact.
Any component of $E_\alpha\setminus\overline B_R$ disjoint from
$E'_\alpha$ would then have compact closure and boundary on
$\partial B_R$. The function $|x|^2$ would attain an interior maximum
on that component, contradicting the strict positivity in
\eqref{quartic:eq:radiuslaplacian}. Therefore
$E_\alpha\setminus\overline B_R$ is connected and has one end at
infinity. Since $\mathcal K\subset B_R$, the sets
$E_\alpha\setminus\overline B_R$, $1\le\alpha\le N$, are exactly
the connected components of $Z_u\setminus\overline B_R$.
Each is unbounded and has one end at infinity. Transverse radii are arbitrarily
large by Sard's theorem. Let $R_j\to\infty$ be an increasing sequence of transverse radii.
If $R_j\le R<R_{j+1}$, the component at radius $R$ of a compatible
family is the component of $Z_u\setminus\overline B_R$ containing
the selected unbounded component at radius $R_{j+1}$. Thus these
radii determine the end space, and the number of ends is $N$.
\end{proof}

\section{Area and energy growth}\label{sec:growth}

\begin{lemma}\label{lem:end-area}
Let $S$ be a connected smooth oriented properly embedded surface in $\R^3$
with compact smooth boundary (possibly empty), complete for its
induced length metric. Let $A$ be its second fundamental form and
suppose that $\int_S|A|^2\dd S<\infty$.
If $S$ has boundary, suppose also that its metric admits a complete
smooth extension across finitely many disks. Then there is
$C_1>0$ such that
\[\label{eq:end-area}
\mathcal H^2(S\cap B_R)\le C_1R^2
\quad\text{for }R\ge1.
\]
\end{lemma}

\begin{proof}
If $S$ is compact, then $\mathcal H^2(S\cap B_R)\le\mathcal H^2(S)R^2$
for $R\ge1$.
Assume $S$ is noncompact. Denote by $M$ the surface obtained by
adjoining the disks, or set $M=S$ if the boundary is empty. Write $K_M$ for the Gaussian curvature of the extended metric.
On $S$, the Gauss equation gives $|K_M|=|K|\le|A|^2/2$.
On the finite union of compact disks, $K_M$ is bounded by smoothness
of the metric. Hence $\int_M|K_M|\dd S<\infty$.
Endow $M$ with the orientation extending that of $S$.
By Huber's theorem~\cite{Huber}, a complete oriented surface of
integrable negative Gaussian curvature is conformally a compact
Riemann surface with finitely many points removed. In particular,
there are finitely many annular neighbourhoods of these punctures
on $M$. Choose the annular neighbourhoods disjoint from the compact union
of added disks, by taking sufficiently small neighbourhoods of the
punctures in the compact Riemann surface.

Let $S'$ denote one such end neighbourhood, parametrized conformally
by $F:\{z\in\R^2:|z|>1\}\to S'\subset\R^3$. Write
$F^*g_{\mathrm E}=\mathrm e^{2\lambda(z)}|dz|^2$.
Since $\int_{S'}|A|^2\dd S<\infty$, the integrals over
$F(\{|z|>L_0\})$ tend to zero as $L_0\to\infty$.
Choose $L_0>1$ so that $\int_{F(\{|z|>L_0\})}|A|^2\dd S<\pi/2$.
Restrict the parametrization to the region $|z|>L_0$ and rescale its
domain by $z\mapsto L_0z$. The new parametrization is $F(L_0z)$,
its image is $F(\{|z|>L_0\})$, and its logarithmic conformal factor is
$\lambda(L_0z)+\log L_0$. Retain the symbols $F,S',\lambda$
for the rescaled parametrization, its image and its logarithmic conformal factor.
Then $\int_{S'}|A|^2\dd S<\pi/2$.
The induced metric $\mathrm e^{2\lambda}|dz|^2$ is complete at infinity:
a curve with $|z|\to\infty$ maps by $F$ to a curve approaching the
corresponding puncture, leaving every compact subset of $M$.
Since the image curve leaves every compact subset of the complete
Riemannian surface $M$, it has infinite length. Its length equals
that of the parameter curve in the metric $\mathrm e^{2\lambda}|dz|^2$.
Let $\varphi$ be the Gauss map of $S'$ composed with $F$, in the
Grassmannian normalization of~\cite[Theorem~4.2.1]{MS}. In that
normalization,
$\int_{|z|>1}|D\varphi|^2\dd z=\frac12\int_{S'}|A|^2\dd S$.
Consequently
$\int_{|z|>1}|D\varphi\wedge D\varphi|\dd z
\le\frac14\int_{S'}|A|^2\dd S<\pi/8$,
which gives the integral smallness condition used in
\cite[Theorem~4.2.1]{MS}. Hence that theorem supplies an integer
$k\ge1$ and a constant $\ell\in\R$ such that
\[\label{eq:end-conformal}
\frac{|F(z)|}{|z|^k}\to\frac{\mathrm e^\ell}{k},
\qquad
\frac{\mathrm e^{\lambda(z)}}{|z|^{k-1}}\to\mathrm e^\ell
\quad\text{as }|z|\to\infty.
\]
The second limit in \eqref{eq:end-conformal} follows from the
conformal factor representation in Theorem~4.2.1 of M\"uller and \v Sver\'ak,
which gives $\lambda(z)-(k-1)\log|z|=\ell+o(1)$ as $|z|\to\infty$:
the harmonic term tends to $\ell$ and the remaining term tends to zero.
Both limits in \eqref{eq:end-conformal} hold uniformly in $z/|z|$.

It follows from \eqref{eq:end-conformal} that for some $L>1$ and
constants $C_2,C_3>0$ we have $|F(z)|\ge C_2|z|^k$ and
$\mathrm e^{2\lambda(z)}\le C_3|z|^{2k-2}$ for $|z|\ge L$.
For $R\ge1$, the set $\{z:|z|\ge L,\ |F(z)|<R\}$
is contained in $\{z:L\le|z|\le(R/C_2)^{1/k}\}$.
The area formula for $F$ gives
$\int_{\{|z|\ge L,\ |F(z)|<R\}}\mathrm e^{2\lambda(z)}\dd z$ for
the area of $F(\{|z|\ge L,\ |F(z)|<R\})$. By the bounds from
\eqref{eq:end-conformal}, that area is at most
\[\label{eq:end-area-integral}
C_3\int_{\{L\le |z|\le (R/C_2)^{1/k}\}} |z|^{2k-2}\dd z
\le \frac{\pi C_3}{k C_2^2}R^2.
\]
The domain of integration is empty if $(R/C_2)^{1/k}<L$.
Apply \eqref{eq:end-area-integral} separately to each of the finitely
many annular neighbourhoods of the punctures of $M$; the constants
$k,\ell,L,C_2,C_3$ may depend on the end.
Let $M_0$ be the complement in $M$ of the finitely many end regions
parametrized by $|z|>L$. This is a compact surface with boundary,
so $M_0\cap S$ has finite area. If the ends are indexed by
$i=1,\ldots,m$, denote their respective constants
$\pi C_3/(kC_2^2)$ in \eqref{eq:end-area-integral} by $a_i$.
Since $R\ge1$, summing the end areas and the area of $M_0\cap S$
gives \eqref{eq:end-area} with
$C_1=\mathcal H^2(M_0\cap S)+\sum_{i=1}^m a_i$.
\end{proof}

\begin{lemma}\label{lem:quadratic-zero-area}
Under the hypotheses of Theorem~\ref{thm:growth}, there are
$R_0>0$ and $C_1>0$ such that
\[\label{eq:zerogrowth}
\mathcal H^2(Z_u\cap(B_R\setminus B_{R_0}))\le C_1R^2
\quad\text{for }R\ge1.
\]
\end{lemma}

\begin{proof}
The constant finite-index solutions $u\equiv1$ and $u\equiv-1$
satisfy $Z_u=\varnothing$, so \eqref{eq:zerogrowth} holds for any
$R_0,C_1>0$. Assume $u$ is nonconstant and choose
the transverse radius $R_0$ in \eqref{quartic:eq:Sigma}. By
Proposition~\ref{prop:finite-components}, $\Sigma$ consists of
finitely many connected components. Each is smooth and properly
embedded, and its induced length metric is complete. By Lemma~\ref{quartic:lem:finite-type}, every component $S$ satisfies $\int_S|A|^2\dd S<\infty$, and for components with boundary the metric extends across finitely many disks. Thus each component satisfies the properness, completeness,
finite $\int_S|A|^2\dd S$ and metric extension hypotheses of
Lemma~\ref{lem:end-area}. Write the components as $S_1,\ldots,S_m$.
By Lemma~\ref{lem:end-area}, for each $i$ there is $a_i>0$
such that $\mathcal H^2(S_i\cap B_R)\le a_iR^2$ for $R\ge1$.
Since $Z_u\cap(B_R\setminus B_{R_0})\subset\bigcup_i(S_i\cap B_R)$,
\eqref{eq:zerogrowth} follows by taking $C_1=\sum_i a_i$
if $m\ge1$, and any positive $C_1$ if $m=0$.
\end{proof}

\begin{lemma}\label{lem:energy-cover}
Suppose that $u$ is a nonconstant solution satisfying the hypotheses
of Theorem~\ref{thm:growth}. Then there is $C_1>0$ such that
$E(u;B_R)\le C_1R^2$ for $R\ge1$.
\end{lemma}

\begin{proof}
Choose $R_2$ larger than the radius in Lemma~\ref{quartic:lem:phase}
and at least three units larger than the radius $R_0$ in
\eqref{eq:zerogrowth}. If $\widehat R_2$ is the radius in Lemma~\ref{quartic:lem:phase}, then
$Z_u\cup\overline B_{\widehat R_2}\subset Z_u\cup\overline B_{R_2}$.
Consequently $\dist(x,Z_u\cup\overline B_{R_2})\le
\dist(x,Z_u\cup\overline B_{\widehat R_2})$ for every $x\in\R^3$,
and \eqref{quartic:eq:phasedecay} remains valid with $R_2$. By \eqref{quartic:eq:gradient}, increase
$R_2$ further so that $|\nabla u|\ge c_0>0$ on
$Z_u\setminus B_{R_2-2}$.
Let $M_0=\|D^2u\|_{L^\infty(\R^3)}$, which is finite by interior
elliptic estimates. Choose $r_0\in(0,1)$ so small that
$M_0r_0<c_0/4$.

There is a uniform area lower bound
\[\label{eq:local-area-lower}
\mathcal H^2(Z_u\cap B_{r_0}(q))\ge\pi r_0^2/16
\quad\text{for }q\in Z_u\setminus B_{R_2}.
\]
Indeed, in coordinates centred at $q$ with last axis
$\nu(q)=\nabla u(q)/|\nabla u(q)|$, write $x=q+p+t\nu(q)$
with $p\in T_qZ_u$. For $|p|<r_0/4$ and $|t|\le r_0/2$,
$|p+t\nu(q)|\le\sqrt5r_0/4<r_0$.
Since $\nabla u(q)\cdot\nu(q)=|\nabla u(q)|\ge c_0$,
the Hessian bound gives
$\partial_t u(q+p+t\nu(q))\ge c_0-M_0r_0>3c_0/4$. Taylor's formula at $q$
also shows that $u(q+p+(r_0/2)\nu(q))>0$ and
$u(q+p-(r_0/2)\nu(q))<0$: the linear terms at $p\pm(r_0/2)\nu(q)$ equal
$\pm(r_0/2)|\nabla u(q)|$, since $p\perp\nabla u(q)$.
Each Taylor remainder has absolute value at most $M_0r_0^2/2<c_0r_0/8$.
Strict monotonicity in $t$ and the opposite signs at $t=\pm r_0/2$
give a unique zero $t=h(p)$ with $|h(p)|<r_0/2$ for each
$|p|<r_0/4$. Since the derivative in $t$ is at least $3c_0/4$ at every zero,
the implicit function theorem and uniqueness of $h(p)$ give a smooth
function $h$ on $\{p\in T_qZ_u:|p|<r_0/4\}$.
The graph $q+p+h(p)\nu(q)$ lies in $B_{r_0}(q)$, and its area
is at least $\int_{|p|<r_0/4}1\dd p=\pi r_0^2/16$. This proves
\eqref{eq:local-area-lower}.

Put $K_0=Z_u\cup\overline B_{R_2}$ and let
$d(x)=\dist(x,K_0)$ for $x\in\R^3$. Since $|u|\le1$, the
inequality $W(u)\le(1-|u|)^2$ and
\eqref{quartic:eq:phasedecay} give constants $C_2,c_1>0$ such that
\[\label{eq:energy-decay}
\frac12|\nabla u(x)|^2+W(u(x))\le C_2\mathrm e^{-c_1d(x)}
\quad\text{for }x\in\R^3.
\]
We estimate the volume of $\{x\in B_R:d(x)<t\}$ for $R\ge1$ and $t>0$.

Fix $R\ge1$ and $t>0$. Choose a maximal $2r_0$-separated set
$\{q_1,\ldots,q_J\}$ in
$Z_u\cap(\overline B_{R+t}\setminus B_{R_2})$, with $J=0$ if $Z_u\cap(\overline B_{R+t}\setminus B_{R_2})=\varnothing$. Compactness of $Z_u\cap(\overline B_{R+t}\setminus B_{R_2})$ gives a finite maximal separated set. Maximality implies that every point of
$Z_u\cap(\overline B_{R+t}\setminus B_{R_2})$ is at distance at most
$2r_0$ from some $q_j$. The separation $|q_i-q_j|\ge2r_0$
for $i\ne j$ implies that the open balls $B_{r_0}(q_j)$ are pairwise disjoint. Choose $R_2$ before the construction so that $R_2-r_0$ exceeds the exterior radius in \eqref{eq:zerogrowth}. The disjoint balls $B_{r_0}(q_j)$ give
$J\pi r_0^2/16\le
\mathcal H^2(Z_u\cap(B_{R+t+r_0}\setminus B_{R_2-r_0}))$
by \eqref{eq:local-area-lower}. By \eqref{eq:zerogrowth},
\[\label{eq:packingcount}
J\le C_3(1+R+t)^2.
\]
If $x\in B_R$ and $d(x)<t$, some point $y$ of $K_0$ satisfies
$|x-y|<t$. When $y\in\overline B_{R_2}$, we have
$x\in B_{R_2+t}$. Otherwise $y\in Z_u\setminus B_{R_2}$
and $|y|<R+t$, so $|y-q_j|\le2r_0$ for some $j$.
In particular $x\in B_{t+2r_0}(q_j)$. Hence
$\{x\in B_R:d(x)<t\}\subset B_{R_2+t}\cup
\bigcup_{j=1}^J B_{t+2r_0}(q_j)$.
Taking volumes and using \eqref{eq:packingcount} gives
\[\label{eq:neighbourhood-volume}
\begin{split}
|\{x\in B_R:d(x)<t\}|
&\le\frac{4\pi}{3}(R_2+t)^3
   +\frac{4\pi}{3}J(t+2r_0)^3\\
&\le C_4(1+R+t)^2(1+t)^3
\end{split}
\quad\text{for }R\ge1,\ t>0.
\]
Finally,
$\mathrm e^{-c_1d(x)}=\int_{d(x)}^\infty c_1\mathrm e^{-c_1t}\dd t$.
Integrating the identity for $\mathrm e^{-c_1d(x)}$ over $B_R$ and
interchanging the nonnegative integrals by Tonelli's theorem, use
\eqref{eq:energy-decay} and \eqref{eq:neighbourhood-volume}, together
with $1+R+t\le 2R(1+t)$ for $R\ge1$, to obtain
\[\label{eq:energy-integral}
\begin{split}
E(u;B_R)
&\le C_2 c_1\int_0^\infty\mathrm e^{-c_1t}
       |\{x\in B_R:d(x)<t\}|\dd t\\
&\le C_5 R^2\int_0^\infty\mathrm e^{-c_1t}(1+t)^5\dd t
\le C_1R^2
\end{split}
\quad\text{for }R\ge1.
\]
\end{proof}

\begin{proof}[Proof of Theorem~\ref{thm:growth}]
The constant solutions $u\equiv\pm1$ have zero energy and empty
zero set. The constant zero has infinite Morse index by the
disjoint-support argument in the proof of
Proposition~\ref{prop:finite-components}. For a nonconstant solution,
Lemma~\ref{lem:energy-cover} proves \eqref{eq:main-energy}.
Proposition~\ref{prop:finite-components} gives finitely many
components of the exterior zero set $\Sigma$.
By Lemma~\ref{quartic:lem:finite-type}, $\int_S|A|^2\dd S<\infty$
on each component $S$ of $\Sigma$; summing over the components
gives $\int_\Sigma|A|^2\dd S<\infty$. Lemma~\ref{lem:quadratic-zero-area}
gives the quadratic area bound in \eqref{eq:main-geometry}.
Choose $R_*$ so that \eqref{eq:main-geometry} holds and $Z_u\setminus\overline B_R$ has exactly $N$ unbounded connected components, each with one end, for every transverse $R\ge R_*$, as in Proposition~\ref{prop:finite-components}.
\end{proof}

\section{Energy asymptotics and the logarithmic coefficients}\label{sec:asymptotics}

Throughout this section, $u$ is a nonconstant bounded entire solution of
\eqref{quartic:eq:ac} with finite Morse index. We first record the
\revision{monotonicity formula of Modica~\cite{ModicaMonotonicity} in the normalization of \eqref{eq:energy}; we include the stress-tensor calculation.}

\begin{lemma}\label{lem:monotone}
For $a\in\R^3$, put $E_a(R)=E(u;B_R(a))$ for $R>0$. Then
\[\label{eq:monotone-derivative}
\frac{d}{dR}\frac{E_a(R)}{R^2}
=\frac{1}{R^2}\int_{\partial B_R(a)}
       (\partial_{r_a}u)^2\dd S
 +\frac{1}{R^3}\int_{B_R(a)}\delta_u(x)\dd x
\quad\text{for }R>0,
\]
where $\partial_{r_a}u(x)=(x-a)\cdot\nabla u(x)/|x-a|$
for $x\ne a$. In particular, $E_a(R)/R^2$ is nondecreasing in $R$.
The number $N$ in Theorem~\ref{thm:growth} is positive.
\end{lemma}

\begin{proof}
By Modica's gradient estimate~\cite{Modica},
$\frac12|\nabla u|^2\le W(u)$ on $\R^3$, so $\delta_u\ge0$.
For $1\le i,j\le3$ define the stress tensor by
\[
T_{ij}=\partial_i u\,\partial_j u-e_u\delta_{ij}
\quad\text{on }\R^3,
\]
where $\delta_{ij}$ is the Kronecker delta. Differentiating and
using \eqref{quartic:eq:ac}, we obtain
$\sum_{i=1}^3\partial_iT_{ij}=0$ for $1\le j\le3$.
Also, $\tr T=-2e_u-\delta_u$. Since $\operatorname{div}(T(x-a))=\tr T$, apply the divergence theorem
on $B_R(a)$. On $\partial B_R(a)$, $(x-a)/R$ is the outward
unit normal, so
\[
R\int_{\partial B_R(a)}
 \big((\partial_{r_a}u)^2-e_u\big)\dd S
=-2E_a(R)-\int_{B_R(a)}\delta_u\dd x.
\]
Since $E_a'(R)=\int_{\partial B_R(a)}e_u\dd S$, rearranging proves
\eqref{eq:monotone-derivative}. All terms are classical, because
bounded solutions of the quartic equation are smooth.

If $N=0$, Theorem~\ref{thm:growth} gives a transverse radius outside
which $Z_u$ is empty. Then $Z_u\cup\overline B_{R_2}$ is contained in some ball $B_M$.
For $|x|>2M$, its distance from $x$ is at least $|x|/2$.
By \eqref{quartic:eq:phasedecay} and $W(u)\le(1-|u|)^2$,
$e_u(x)$ decays exponentially in $|x|$, giving $E(u;\R^3)<\infty$.
Consequently $E_a(R)/R^2\to0$ as $R\to\infty$.
By nonnegativity and \eqref{eq:monotone-derivative},
$E_a(R)=0$ for every $R>0$. Thus $u$ is identically one of the two
wells, contrary to the choice of $u$. Hence $N\ge1$.
\end{proof}

For the energy calculations we use the approximation of Liu, Wang, Wei and Wu~\cite[Propositions~2.2 and~4.1]{LWWW}. We record the cited profile data together with the derivative estimate used below.

\begin{lemma}\label{lem:profile-data}
Use the orthogonal coordinates $(y,z)$, the radius $r_0>1$, and the ordered
zero heights $\zeta_i$ with coefficients $b_i,c_i$ in \eqref{eq:asympt-graphs},
obtained from Florit-Simon~\cite[Theorem~1.4]{FS} and recalled in \cite[Theorem~2.1]{LWWW}.
Write $r=|y|$ and increase $r_0$ if necessary.
For each $i$ there is a smooth function $f_i$ on $\{|y|>r_0\}$ and
a sign $s_i\in\{-1,1\}$, with $s_{i+1}=-s_i$ for $i<N$, such that,
if $q_i(t)=s_i g(t)$, then
\[\label{eq:superposition}
V(y,z)=q_1(-\infty)+\sum_{i=1}^N
   \big(q_i(z-f_i(y))-q_i(-\infty)\big)
\quad\text{for }r>r_0,\ z\in\R
\]
satisfies the following estimates. There exists $\beta>0$ such
that, as $r\to\infty$,
\[\label{eq:height-derivative}
\begin{split}
f_i(y)&=b_i+c_i\log r+O(r^{-\beta}),\\
\nabla f_i(y)&=c_i\frac{y}{r^2}+O(r^{-1-\beta/2}),\\
D^2 f_i(y)&=O(r^{-2})
\quad\text{for }1\le i\le N .
\end{split}
\]
If $\psi=u-V$ and $\mathcal R=\Delta V-W'(V)$, then
\[\label{eq:profile-error}
\|\psi(y,\cdot)\|_{L^2(\R)}+
\|\psi(y,\cdot)\|_{L^\infty(\R)}+
\|\mathcal R(y,\cdot)\|_{L^2(\R)}
\le C_1r^{-2}
\quad\text{for }r>r_0.
\]
\end{lemma}

\begin{proof}
Suppose first that $\ind(u)>0$. Use the graphical representation
\eqref{eq:asympt-graphs} from the cited structure theorem. Each graphical
end has one end at infinity, so the number of graphs is $N$ as in
Theorem~\ref{thm:growth}. On each graph $z=\zeta_i(y)$, regularity of the zero and the graph
normal imply $u_z(y,\zeta_i(y))\ne0$. Between two consecutive zero
heights $u(y,z)$ has a fixed sign as a function of $z$.
Thus the signs of $u_z(y,\zeta_i(y))$ alternate with $i$.

Propositions~2.2 and~4.1 of~\cite{LWWW} give heights $f_i$ for which
$f_i-\zeta_i=O(r^{-2})$ and
$f_i=b_i+c_i\log r+o_{C_b^2}(1)$. Here $o_{C_b^2}(1)$, as used in \cite[Section~2]{LWWW}, denotes a remainder converging to zero also after
applying at most two of the derivatives $r\partial_r$ and
$\partial_\theta$, where $\theta$ is the polar angle of $y$.
The bounds for $u-V$ in \eqref{eq:profile-error} are those of~\cite[Proposition~4.1]{LWWW}; the bound for $\Delta V-W'(V)$ is established in the proof of that proposition. In \eqref{eq:superposition}, $s_i$ is the sign of $u_z(y,\zeta_i(y))$,
which is independent of $y$ in the connected exterior horizontal region.

Set $\beta=\min\{\alpha,2\}$ and
$h_i(y)=f_i(y)-b_i-c_i\log r$. Then $|h_i(y)|\le C_2r^{-\beta}$,
and the $o_{C_b^2}(1)$ estimate for $h_i$ gives
$|D^2h_i(y)|\le C_3r^{-2}$ for sufficiently large $r$. The Hessian estimate holds in Cartesian coordinates because Cartesian first derivatives are linear
combinations of $r^{-1}(r\partial_r)$ and $r^{-1}\partial_\theta$
with bounded angular coefficients. Differentiating these
coefficients once more introduces another factor of $r^{-1}$.

For a unit vector $\omega\in\R^2$, use Taylor's formula between
$y$ and $y+\ell\omega$, with $\ell=r^{1-\beta/2}/4$.
Since $\ell/r=r^{-\beta/2}/4$, for $r\ge1$ all points
$y+t\omega$, $0\le t\le\ell$, have norm between $3r/4$ and $5r/4$.
Since $|D^2h_i(y+t\omega)|\le C_3(3r/4)^{-2}$ for $0\le t\le\ell$,
the Taylor remainder is bounded by $8C_3\ell^2/(9r^2)$. Dividing the Taylor identity by $\ell$ gives
\[
|\omega\cdot\nabla h_i(y)|
\le C_4\big(r^{-\beta}/\ell+\ell r^{-2}\big)
\le C_5r^{-1-\beta/2}
\quad\text{for }r\text{ sufficiently large}.
\]
Taking the supremum over $|\omega|=1$ bounds $|\nabla h_i|$ by
$C_5r^{-1-\beta/2}$. Together with $|h_i|\le C_2r^{-\beta}$,
$|D^2h_i|\le C_3r^{-2}$ and $|D^2\log r|=O(r^{-2})$,
this proves \eqref{eq:height-derivative}.

If $\ind(u)=0$, the stable classification in
\cite{LLWWW,CFFFS} gives, after an orthogonal change of coordinates,
$u(y,z)=s_1g(z-b_1)$. In this case $N=1$, $\zeta_1=f_1=b_1$ and $c_1=0$.
Since $V=u=s_1g(z-b_1)$, we have $\psi=0$ and
$\mathcal R=\Delta V-W'(V)=0$, establishing both
\eqref{eq:height-derivative} and \eqref{eq:profile-error}.
\end{proof}

In the following lemmas, use the coordinates of Lemma~\ref{lem:profile-data}. Here $r=|y|$ and $u_r=(y/r)\cdot\nabla_yu$ for $r>0$; the same horizontal radial derivative convention applies to $V$ and the functions of $y$. Increase $r_0$ if necessary, so that
$f_1<\cdots<f_N$ for $r>r_0$. We use the vertical cylinders
$\mathcal D_R=\{(y,z)\in\R^2\times\R:|y|<R\}$ defined in
Section~\ref{sec:main}. The notation
$\mathcal A_R=\{(y,z):R<|y|<2R,\ z\in\R\}$ denotes a cylindrical
annulus.

\begin{lemma}\label{lem:vertical-tail}
For every $k>0$ there exists $M>0$ such that
\[\label{eq:vertical-tail}
\int_{\mathcal D_R\cap\{|z|>M\log R\}}e_u\dd x
=O(R^{-k})
\quad\text{as }R\to\infty .
\]
In particular, $E(u;\mathcal D_R)$ is finite for every $R>0$.
\end{lemma}

\begin{proof}
By the graphical representation in Lemma~\ref{lem:profile-data},
there is $C_1>0$ such that every $(y',z')\in Z_u$ satisfies
$|z'|\le C_1\log(2+|y'|)$. Let $K_0=Z_u\cup\overline B_{R_2}$, where $R_2$ is the radius in
\eqref{quartic:eq:phasedecay}. Increasing $C_1$ to ensure
$C_1\log2\ge R_2$ gives $|z'|\le C_1\log(2+|y'|)$ for all
$(y',z')\in K_0$.

If $|y|\le R$, $|z|\ge M\log R$, and
$\dist((y,z),K_0)<|z|/2$, there is a point $(y',z')\in K_0$
with $|y'|\le R+|z|/2$ and $|z'|>|z|/2$. In particular,
$|z|/2<C_1\log(2+R+|z|/2)$. For $M>4C_1$ and sufficiently large $R$,
$s/2-C_1\log(2+R+s/2)>0$ for every $s\ge M\log R$,
contradicting the inequality at $s=|z|$.
Indeed the function $s/2-C_1\log(2+R+s/2)$ is increasing
for $s\ge0$ and is positive at $s=M\log R$.

Consequently $\dist((y,z),K_0)\ge |z|/2$ for $|y|\le R$ and
$|z|\ge M\log R$ when $R$ is sufficiently large.
By \eqref{quartic:eq:phasedecay} and $W(u)\le(1-|u|)^2$,
$e_u(y,z)\le C_2e^{-C_3|z|}$ there, with $C_3>0$. Integration over $\{|y|\le R,\ |z|>M\log R\}$
gives an upper bound $C_4R^{2-C_3M}$. Choosing $M$ larger,
according to $k$, proves \eqref{eq:vertical-tail}.
For a fixed $R>0$, choose $R'\ge R$ sufficiently large that
$e_u(y,z)\le C_2e^{-C_3|z|}$ for $|y|\le R'$ and $|z|>M\log R'$. The energy on $\mathcal D_R\cap\{|z|>M\log R'\}$
is then finite by exponential decay, and the energy on the bounded
complement is finite by smoothness of $u$.
\end{proof}

\begin{lemma}\label{lem:psi-energy}
With $\psi$ as in Lemma~\ref{lem:profile-data},
\[\label{eq:psi-shell}
\int_{\mathcal A_R}\big(|\nabla\psi|^2+|\psi|^2\big)\dd x
\le C_1R^{-2}\quad\text{for }R>2r_0.
\]
In particular, $\psi$ and $\nabla\psi$ are square integrable on
$\{y\in\R^2:|y|>2r_0\}\times\R$.
\end{lemma}

\begin{proof}
By \eqref{quartic:eq:ac},
$-\Delta\psi+a\psi=\mathcal R$ on $r>r_0$, where
\[
a(y,z)=\int_0^1 W''(V(y,z)+t\psi(y,z))\dd t.
\]
The functions $u,V$ are bounded, hence so is $a$.
Choose a smooth horizontal cutoff $\eta_R$ equal to one on
$R<|y|<2R$, supported in $R/2<|y|<4R$, with
$|\nabla\eta_R|\le C_2/R$. To test on the unbounded vertical
domain, take a smooth cutoff $\chi_L(z)$ equal to one on
$[-L,L]$, supported in $(-2L,2L)$, with
$|\chi_L'|\le C_3/L$. Integrate the equation against
$\eta_R^2\chi_L^2\psi$ and apply Young's inequality. We obtain
\[
\begin{split}
\int\eta_R^2\chi_L^2|\nabla\psi|^2\dd x
&\le C_4\int
 \big(\eta_R^2\chi_L^2+\chi_L^2|\nabla\eta_R|^2
            +\eta_R^2|\chi_L'|^2\big)|\psi|^2\dd x\\
&\quad+C_4\int\eta_R^2\chi_L^2|\mathcal R|^2\dd x,
\end{split}
\]
where integration is over $r>r_0,\ z\in\R$.
By \eqref{eq:profile-error}, integrating $\|\psi(y,\cdot)\|_2^2+
\|\mathcal R(y,\cdot)\|_2^2\le C_1^2r^{-4}$ over $R/2<r<4R$
gives a bound of order $R^{-2}$. Since the cutoff factors and their
derivatives are uniformly bounded for $R>2r_0$ and $L\ge1$,
the right-hand side is bounded by $C_5R^{-2}$. Fatou's lemma as $L\to\infty$
proves the estimate for $\nabla\psi$ in \eqref{eq:psi-shell}.
The estimate for $\psi$ follows directly from
\eqref{eq:profile-error}. Summing \eqref{eq:psi-shell} for $R=3\cdot2^jr_0$, $j\ge0$
gives a convergent geometric series on $r>3r_0$.
Taking $R\downarrow2r_0$ in \eqref{eq:psi-shell} also bounds
the integral on $2r_0<r<4r_0$ by Fatou's lemma. Hence
$\psi,\nabla\psi\in L^2(\{r>2r_0\}\times\R)$.
\end{proof}

Define
\[
P(y,z)=\sum_{i=1}^N g'(z-f_i(y))^2
\quad\text{for }r>r_0,\ z\in\R.
\]
Here $g$ is the heteroclinic in \eqref{quartic:eq:g}.
We write $e_V=\frac12|\nabla V|^2+W(V)$, and choose $p>2$
strictly smaller than all the numbers $\sqrt2(c_{i+1}-c_i)$
if $N\ge2$. If $N=1$, fix any $p>2$.

\begin{lemma}\label{lem:profile-interaction}
For some $r_1>2r_0$ and $C_1>0$,
\[\label{eq:profile-interaction}
\begin{split}
\int_\R\left|\frac12 V_z^2+W(V)-P\right|\dd z
&\le C_1r^{-p},\\
\left|\int_\R\frac12|\nabla_y V|^2\dd z
          -\frac{\sigma_0}{2}\sum_{i=1}^N|\nabla f_i(y)|^2\right|
&\le C_1r^{-2-p}
\end{split}
\quad\text{for }r>r_1.
\]
In addition,
\[\label{eq:profile-norms}
\|V_z(y,\cdot)\|_2+\|W'(V(y,\cdot))\|_2\le C_2,\qquad
\|\nabla_y V(y,\cdot)\|_2\le C_2/r
\quad\text{for }r>r_1,
\]
where the norms are over $\R_z$.
\end{lemma}

\begin{proof}
Let $a_0=\sqrt2$, and for fixed $y$ put
$D_{ij}=|f_i(y)-f_j(y)|$. By \eqref{eq:height-derivative}
and the strict gaps in \eqref{eq:asympt-graphs}, we have
\[\label{eq:overlap-decay}
\sum_{i<j}(1+D_{ij})e^{-a_0D_{ij}}\le C_3r^{-p}
\quad\text{for }r>r_1
\]
after increasing $r_1$. The sum is zero if $N=1$.
The explicit formula for $g$ gives
$|g'(t)|+|g''(t)|+|W'(g(t))|\le C_4e^{-a_0|t|}$.
The same formula gives $|g(t)-1|\le C_4e^{-a_0t}$ for $t\ge0$
and $|g(t)+1|\le C_4e^{a_0t}$ for $t\le0$.

For fixed $y$, put $m_0=-\infty$, $m_N=+\infty$ and
$m_i=(f_i(y)+f_{i+1}(y))/2$ for $1\le i<N$.
Let $J_i=(m_{i-1},m_i)$ for $1\le i\le N$; these intervals cover
$\R_z$ up to finitely many endpoints.
On $J_i$, write $V=q_i(z-f_i)+\eta_i$. For $j<i$, replace $q_j(z-f_j)$ by $q_j(+\infty)=s_j$,
and for $j>i$ replace it by $q_j(-\infty)=-s_j$.
Since $s_{j+1}=-s_j$, the constant terms in
\eqref{eq:superposition} sum to zero after isolating $q_i(z-f_i)$.
Thus
\[
|\eta_i|+|\partial_z\eta_i|
\le C_5\sum_{j\ne i}e^{-a_0|z-f_j|}
\quad\text{for }z\in J_i.
\]
Since $q_i'^2/2=W(q_i)$, Taylor's formula for $W$ on a bounded
interval and the product rule yield on $J_i$
\[
\left|\frac12V_z^2+W(V)-q_i'(z-f_i)^2\right|
\le C_6 e^{-a_0|z-f_i|}
            \sum_{j\ne i}e^{-a_0|z-f_j|}
 +C_6\sum_{j\ne i}e^{-2a_0|z-f_j|}.
\]
The constants in this estimate depend on $N$.
Splitting the integral of $e^{-a_0(|z-f_i|+|z-f_j|)}$
at $f_i$ and $f_j$ gives $(D_{ij}+a_0^{-1})e^{-a_0D_{ij}}$. Also $J_i$ lies in the
half-line on the $f_i$ side of the midpoint of $f_i$ and $f_j$,
so $\int_{J_i}e^{-2a_0|z-f_j|}\dd z
\le (2a_0)^{-1}e^{-a_0D_{ij}}$ for $j\ne i$.
Replacing $q_i'(z-f_i)^2$ by $P$ adds at most
$\sum_{j\ne i}\int_{J_i}g'(z-f_j)^2\dd z$ to the integrated error,
which is bounded by a constant times
$\sum_{j\ne i}e^{-a_0D_{ij}}$. Summing over $i$ and using
\eqref{eq:overlap-decay} proves the first estimate of
\eqref{eq:profile-interaction}.

Differentiating \eqref{eq:superposition} gives
$\nabla_y V=-\sum_i q_i'(z-f_i)\nabla f_i$.
In its squared norm, integration of each diagonal term yields
$\sigma_0|\nabla f_i|^2$. The product of two distinct derivatives
has integral in absolute value bounded by
$C_7(1+D_{ij})e^{-a_0D_{ij}}$. In view of
\eqref{eq:height-derivative} and \eqref{eq:overlap-decay},
the sum of the mixed terms is bounded by $C_8r^{-2-p}$.
This proves the horizontal energy estimate in \eqref{eq:profile-interaction}.

From $V_z=\sum_i q_i'(z-f_i)$ and
$\nabla_y V=-\sum_i q_i'(z-f_i)\nabla f_i$, the triangle inequality
gives $\|V_z(y,\cdot)\|_2\le N\sqrt{\sigma_0}$ and
$\|\nabla_y V(y,\cdot)\|_2\le\sqrt{\sigma_0}\sum_i|\nabla f_i(y)|$.
By \eqref{eq:height-derivative}, $\|\nabla_y V(y,\cdot)\|_2=O(r^{-1})$ as $r=|y|\to\infty$. For the norm involving $W'(V)$, use the polynomial identity $|W'(s)|^2=4s^2W(s)$. Since $V$ is bounded,
the first estimate in \eqref{eq:profile-interaction} gives
$\int_\R|W'(V)|^2\dd z\le C_9\int_\R W(V)\dd z\le C_{10}$.
\end{proof}

\begin{lemma}\label{lem:balance}
The logarithmic coefficients in \eqref{eq:asympt-graphs}
satisfy
\[\label{eq:slope-balance}
\sum_{i=1}^N c_i=0.
\]
\end{lemma}

\begin{proof}
Use the stress tensor $T$ from Lemma~\ref{lem:monotone}.
The vertical translation flux used below is a balancing formula
in the sense of~\cite[Lemma~11.1]{DPKP}; the case $N=2$ is already given in~\cite[(5.10)--(5.11)]{LWWW}. The following calculation uses all $N$ ends.
For a fixed $r>r_1$, apply the divergence theorem to $Te_3$
on the cylinder $\{|y|<r,\ |z|<L\}$, where $e_3=(0,0,1)$.
The estimate $e_u(y,z)\le C_2 e^{-C_3|z|}$ for $|y|\le r$ and sufficiently large $|z|$, established in the proof of Lemma~\ref{lem:vertical-tail}, gives vanishing cap integrals as $L\to\infty$ and absolute convergence of the lateral integral. Since the outward
normal on the lateral boundary is $(y/r,0)$, the divergence
identity gives
\[\label{eq:vertical-flux}
r\int_0^{2\pi}\int_\R u_r(r,\theta,z)u_z(r,\theta,z)
               \dd z\dd\theta=0
\quad\text{for }r>r_1.
\]
Here $u_r=(y/r)\cdot\nabla_y u$. Integrate
\eqref{eq:vertical-flux} with respect to $r\in(R,2R)$.
Since $\dd y=r\dd r\dd\theta$, \eqref{eq:vertical-flux} gives
$\int_{\mathcal A_R}u_ru_z\dd x=0$ for $R>r_1$.
By \eqref{eq:psi-shell} and \eqref{eq:profile-norms},
\[
\begin{aligned}
\left|\int_{\mathcal A_R}(u_ru_z-V_rV_z)\dd x\right|
&\le \|\nabla\psi\|_{L^2(\mathcal A_R)}
   \big(\|V_z\|_{L^2(\mathcal A_R)}+\|V_r\|_{L^2(\mathcal A_R)}\big)\\
&\quad+\|\nabla\psi\|_{L^2(\mathcal A_R)}^2
\le C_1\quad\text{for }R>r_1 .
\end{aligned}
\]
In fact $\|\nabla\psi\|_{L^2(\mathcal A_R)}=O(R^{-1})$,
$\|V_z\|_{L^2(\mathcal A_R)}=O(R)$ and
$\|V_r\|_{L^2(\mathcal A_R)}=O(1)$.

On the other hand,
$V_r=-\sum_i f_{i,r}q_i'(z-f_i)$ and
$V_z=\sum_i q_i'(z-f_i)$.
The diagonal terms in their product have vertical integral
$-\sigma_0\sum_i f_{i,r}$, while the mixed terms have integral
bounded by $C_2r^{-1-p}$ by the pairwise estimate used in
Lemma~\ref{lem:profile-interaction}. Equation
\eqref{eq:height-derivative} therefore yields
\[
\int_{\mathcal A_R} V_rV_z\dd x
=-2\pi\sigma_0 R\sum_{i=1}^Nc_i+o(R)
\quad\text{as }R\to\infty.
\]
Since $\int_{\mathcal A_R}u_ru_z\dd x=0$ and
$|\int_{\mathcal A_R}(u_ru_z-V_rV_z)\dd x|\le C_1$,
we have $|\int_{\mathcal A_R}V_rV_z\dd x|\le C_1$. Dividing
by $R$ and passing to infinity proves \eqref{eq:slope-balance}.
\end{proof}

\begin{lemma}\label{lem:cylinder-expansion}
There is a finite constant $L_{\mathrm c}\in\R$ such that
\[\label{eq:cylinder-expansion}
E(u;\mathcal D_R)
=\pi N\sigma_0 R^2+\pi\sigma_0
       \left(\sum_{i=1}^Nc_i^2\right)\log R+L_{\mathrm c}+o(1)
\quad\text{as }R\to\infty.
\]
\end{lemma}

\begin{proof}
First compare the energies of $u$ and $V$ on
$\mathcal D_R\setminus\mathcal D_{r_1}$, with $R>r_1$.
Taylor's formula and $u=V+\psi$ yield
\[
e_u-e_V=\nabla V\cdot\nabla\psi+W'(V)\psi+\mathcal B,\qquad
|\mathcal B|\le C_1(|\nabla\psi|^2+|\psi|^2).
\]
By Lemma~\ref{lem:psi-energy}, $\mathcal B$ is absolutely
integrable on the whole exterior cylinder.
Integrate the two linear terms by parts, obtaining
\[\label{eq:linear-energy}
\begin{split}
\int_{\mathcal D_R\setminus\mathcal D_{r_1}}
 (\nabla V\cdot\nabla\psi+W'(V)\psi)\dd x
&=-\int_{\mathcal D_R\setminus\mathcal D_{r_1}}\mathcal R\psi\dd x\\
&\quad+\int_{\{r=R\}\times\R}\partial_r V\,\psi\dd S
 -\int_{\{r=r_1\}\times\R}\partial_r V\,\psi\dd S .
\end{split}
\]
To justify the vertical integration by parts, insert a
cutoff $\chi_L(z)$ as in Lemma~\ref{lem:psi-energy}, and pass
to the limit $L\to\infty$. On each fixed horizontal annulus,
$\psi,\nabla\psi,\nabla V,\mathcal R$ are square integrable
by \eqref{eq:profile-error}, \eqref{eq:psi-shell}, and
\eqref{eq:profile-norms}; hence the term containing $\partial_z\chi_L$ is bounded in absolute
value by $C_1 L^{-1}\|\psi\|_2\|V_z\|_2$, with norms on the fixed
horizontal annulus times $\R$. This tends to zero as $L\to\infty$.

By \eqref{eq:profile-error},
$\int_\R|\mathcal R\psi|\dd z\le C_2r^{-4}$ for $r>r_1$,
which is integrable with respect to $y$ in dimension two.
On the cylinder $r=R$, \eqref{eq:profile-norms} and
\eqref{eq:profile-error} bound the boundary term in
\eqref{eq:linear-energy} in absolute value by $C_3R^{-2}$.
The integral over $\{|y|=r_1\}\times\R$ in \eqref{eq:linear-energy}
is finite by Cauchy--Schwarz: \eqref{eq:profile-error} applies at $r=r_1$,
and the formula $V_r=-\sum_i f_{i,r}q_i'(z-f_i)$ gives a uniform
$L^2(\R_z)$ bound for $V_r$ on the fixed circle $|y|=r_1$.
This integral is independent of $R$.
The volume integrals of $\mathcal R\psi$ and $\mathcal B$ converge
absolutely on $r>r_1$, whereas the outer boundary term tends to zero.
Thus $\int_{\mathcal D_R\setminus\mathcal D_{r_1}}(e_u-e_V)\dd x$
has a finite limit as $R\to\infty$.

By \eqref{eq:profile-interaction} and
\eqref{eq:height-derivative},
\[\label{eq:column-energy}
\int_\R e_V(y,z)\dd z
=N\sigma_0+\frac{\sigma_0}{2r^2}\sum_{i=1}^Nc_i^2
     +O(r^{-2-\gamma})
\quad\text{as }r\to\infty
\]
for $\gamma=\min\{p-2,\beta/2\}>0$. Indeed,
$\int_\R P\dd z=N\sigma_0$, and
$|\nabla f_i|^2=c_i^2/r^2+O(r^{-2-\beta/2})$.
The remainder $O(r^{-2-\gamma})$ in \eqref{eq:column-energy}
is integrable over $r>r_1$, since $\int_{r_1}^\infty r^{-1-\gamma}\dd r<\infty$. Integrating the first two
terms over $r_1<r<R$ yields, respectively,
$\pi N\sigma_0 (R^2-r_1^2)$ and
$\pi\sigma_0\sum_i c_i^2\log(R/r_1)$.
Finally, $E(u;\mathcal D_{r_1})<\infty$ by
Lemma~\ref{lem:vertical-tail}. Combining these identities with
the finite limit in \eqref{eq:linear-energy} proves
\eqref{eq:cylinder-expansion}.
\end{proof}

\begin{lemma}\label{lem:discrepancy}
The vertical energy $\mathcal E_z$ defined in Section~\ref{sec:main}
satisfies $\mathcal E_z-N\sigma_0\in L^1(\R^2)$, and
\[\label{eq:vertical-renormalized}
\int_{\R^2}\big(N\sigma_0-\mathcal E_z(y)\big)\dd y
=\frac{\pi\sigma_0}{2}\sum_{i=1}^N c_i^2 .
\]
Moreover $\delta_u\in L^1(\R^3)$ and the constant in
\eqref{eq:cylinder-expansion} satisfies
\[\label{eq:cylinder-constant}
L_{\mathrm c}=\pi\sigma_0\sum_{i=1}^N
                   \left(c_i b_i-\frac{c_i^2}{2}\right)
                  -\frac12\int_{\R^3}\delta_u\dd x .
\]
\end{lemma}

\begin{proof}
For $y\in\R^2$ put
$\mathcal E_y(y)=\frac12\int_\R|\nabla_y u(y,z)|^2\dd z$.
For $y\ne0$ put $\mathcal J(y)=\int_\R u_r(y,z)^2\dd z$.
For each fixed horizontal compact set, the estimate
$e_u(y,z)\le C_2e^{-C_3|z|}$ from Lemma~\ref{lem:vertical-tail}
holds uniformly there for sufficiently large $|z|$.
Since $|\nabla_y u|^2$ and $u_r^2$ are bounded by $2e_u$,
the defining integrals for $\mathcal E_y$ and $\mathcal J$ are finite.

We need the following integrability estimates to compute the finite term in the energy expansion:
\[\label{eq:column-integrable}
\begin{gathered}
\mathcal E_z-N\sigma_0\in L^1(\R^2),\\
\mathcal E_y-\frac{\sigma_0}{2r^2}\sum_i c_i^2,\quad
\mathcal J-\frac{\sigma_0}{r^2}\sum_i c_i^2
       \in L^1(\{y\in\R^2:|y|>r_1\}).
\end{gathered}
\]
For the vertical energy, Taylor's formula and integration by
parts on $\R_z$ give for almost every $y$ with $r>r_1$,
\[
\left|\mathcal E_z(y)-
      \int_\R\left(\frac12V_z^2+W(V)\right)\dd z\right|
\le \left|\int_\R(W'(V)-V_{zz})\psi\dd z\right|
      +C_1\int_\R(\psi_z^2+\psi^2)\dd z .
\]
The integration by parts follows by approximation with vertical
cutoffs, using the square integrability in
Lemmas~\ref{lem:psi-energy} and~\ref{lem:profile-interaction}.
In view of \eqref{eq:profile-error},
$W'(V)-V_{zz}=\Delta_y V-\mathcal R$. From
\eqref{eq:superposition} and \eqref{eq:height-derivative},
\[
\Delta_y V=\sum_i\left[
 q_i''(z-f_i)|\nabla f_i|^2-q_i'(z-f_i)\Delta_y f_i
\right],
\qquad \|\Delta_y V(y,\cdot)\|_2\le C_2r^{-2}.
\]
By Cauchy--Schwarz and \eqref{eq:profile-error},
$|\int_\R(\Delta_y V-\mathcal R)\psi\dd z|\le C_3r^{-4}$.
The bound $C_3|y|^{-4}$ is integrable on $\{y\in\R^2:|y|>r_1\}$.
The remaining term $C_1\int_\R(\psi_z^2+\psi^2)\dd z$ is integrable
in $y$ by Lemma~\ref{lem:psi-energy}.
The vertical energy estimate in \eqref{eq:profile-interaction} then gives $\mathcal E_z-N\sigma_0\in L^1(\R^2)$.

To prove integrability of the horizontal energy remainder in \eqref{eq:column-integrable}, bound the integral over a dyadic annulus of the absolute horizontal energy error by
\[
\|\nabla_y V\|_{L^2(\mathcal A_R)}
\|\nabla_y\psi\|_{L^2(\mathcal A_R)}
+\frac12\|\nabla_y\psi\|^2_{L^2(\mathcal A_R)}
\le C_4R^{-1}.
\]
The bound follows from \eqref{eq:psi-shell} and \eqref{eq:profile-norms}. Since $u_r=V_r+\psi_r$, the identity
$u_r^2-V_r^2=2V_r\psi_r+\psi_r^2$ and
$|V_r|\le|\nabla_y V|$, $|\psi_r|\le|\nabla_y\psi|$
give $\int_{R<|y|<2R}|\mathcal J(y)-\int_\R V_r^2\dd z|\dd y\le C_5R^{-1}$. Taking $R=2^j$ for sufficiently large integers $j$, both bounds are
summable since $\sum_j2^{-j}<\infty$. Thus the horizontal energy error
and the radial derivative error are integrable in $y$ outside a disk.
The second part of \eqref{eq:profile-interaction} and
\eqref{eq:height-derivative} give the asserted remainder for
$\mathcal E_y$. For $\mathcal J$, expand $V_r^2$ using
$V_r=-\sum_i f_{i,r}q_i'(z-f_i)$. The diagonal integrals are
$\sigma_0 f_{i,r}^2$ and the cross terms are integrable by
\eqref{eq:overlap-decay}. Since
$f_{i,r}=c_i/r+O(r^{-1-\beta/2})$, the last assertion follows.

For the horizontal dilation vector $(y,0)$, the divergence of
$T(y,0)$ is $\sum_{j=1}^2 T_{jj}=-2(\frac12u_z^2+W(u))$,
where $T$ is as in Lemma~\ref{lem:monotone}.
Applying the divergence theorem on a finite cylinder
$\{|y|<R,\ |z|<L\}$ and then letting $L\to\infty$ gives
\[\label{eq:horizontal-dilation}
R\int_{|y|=R}(\mathcal E_z+\mathcal E_y)\dd S_y
=2\int_{|y|<R}\mathcal E_z\dd y
 +R\int_{|y|=R}\mathcal J\dd S_y
\quad\text{for }R>0.
\]
On the caps $z=\pm L$, the integrand in the flux of $T(y,0)$
has absolute value bounded by $2R e_u$. For fixed $R$ it tends to
zero uniformly by Lemma~\ref{lem:vertical-tail}; hence the cap
integrals vanish as $L\to\infty$. Here
$\dd S_y$ denotes arclength on the horizontal circle.
Put $S_c=\sum_{i=1}^N c_i^2$. For $R>r_1$, let $F(R)$
be the integral over $|y|=R$ of
$|\mathcal E_z-N\sigma_0|+
|\mathcal E_y-\sigma_0 S_c/(2R^2)|+
|\mathcal J-\sigma_0 S_c/R^2|$.
By polar integration, $\int_{r_1}^\infty F(R)\dd R<\infty$.
For each sufficiently large integer $j$, there is
$R_j\in[2^j,2^{j+1}]$ such that
$R_jF(R_j)\le2\int_{2^j}^{2^{j+1}}F(s)\dd s$.
In particular $R_jF(R_j)\to0$. Insert these radii in
\eqref{eq:horizontal-dilation} and subtract $2\pi N\sigma_0R_j^2$.
By the definition of $F$ and $R_jF(R_j)\to0$,
$R_j\int_{|y|=R_j}(\mathcal E_z-N\sigma_0)\dd S_y=o(1)$.
The integral $R_j\int_{|y|=R_j}\mathcal E_y\dd S_y$
equals $\pi\sigma_0 S_c+o(1)$, while
$R_j\int_{|y|=R_j}\mathcal J\dd S_y=2\pi\sigma_0 S_c+o(1)$.
The remaining volume integral
$2\int_{|y|<R_j}(\mathcal E_z-N\sigma_0)\dd y$
tends to $2\int_{\R^2}(\mathcal E_z-N\sigma_0)\dd y$
by \eqref{eq:column-integrable}.
This proves \eqref{eq:vertical-renormalized}.

By \eqref{eq:column-integrable}, there is a finite number $L_y$
such that
\[\label{eq:horizontal-energy}
\int_{\mathcal D_R}|\nabla_y u|^2\dd x
=2\pi\sigma_0\sum_i c_i^2\log R+2L_y+o(1)
\quad\text{as }R\to\infty .
\]
Using \eqref{eq:vertical-renormalized} in the sum of the
vertical and horizontal energies, we obtain
\[\label{eq:constant-horizontal}
L_{\mathrm c}=L_y-\frac{\pi\sigma_0}{2}\sum_i c_i^2.
\]

Next use the vertical dilation vector $(0,0,z)$.
Its contraction with the stress tensor has divergence
$T_{33}=-\delta_u-|\nabla_yu|^2$. The corresponding identity is
\[\label{eq:vertical-dilation}
\int_{\mathcal D_R}(\delta_u+|\nabla_yu|^2)\dd x
=-\int_{|y|=R}\int_\R z u_r u_z\dd z\dd S_y
\quad\text{for }R>0.
\]
For fixed $R$, the flux of $T(0,0,z)$ on each cap $z=\pm L$ is bounded
in absolute value by a constant times $L R^2e^{-C_3 L}$,
using the vertical estimate from Lemma~\ref{lem:vertical-tail}.
Thus both cap integrals vanish as $L\to\infty$.

To evaluate the lateral integral, use \eqref{eq:psi-shell}
and polar integration to select radii
$\rho_j\in[2^j,2^{j+1}]$ such that
\[
\int_{|y|=\rho_j}\int_\R|\nabla\psi|^2\dd z\dd S_y
\le C_6\rho_j^{-3}.
\]
By \eqref{eq:profile-norms},
$\int_{|y|=\rho_j}\int_\R|\nabla V|^2\dd z\dd S_y=O(\rho_j)$
as $j\to\infty$.
On $|z|\le M\log\rho_j$, Cauchy--Schwarz therefore bounds
the difference between the lateral integrals of $z u_ru_z$
and $z V_rV_z$ by $C_7\rho_j^{-1}\log\rho_j$.
For $|z|>M\log\rho_j$, the argument in
Lemma~\ref{lem:vertical-tail} bounds the actual energy density
by $C_8e^{-C_9|z|}$, uniformly for $|y|=\rho_j$.
The profile derivative bounds and $|f_i|=O(\log\rho_j)$ give
exponentially small tails for $V_rV_z$ there.
The integral of $|z u_ru_z|$ with respect to $\dd z\dd S_y$ over $|y|=\rho_j$ and
$|z|>M\log\rho_j$ is bounded by a constant times
$\rho_j\int_{M\log\rho_j}^\infty z e^{-C_9z}\dd z$.
For $V_rV_z$, use $|f_i|\le C_{11}(1+\log\rho_j)$,
$|f_{i,r}|\le C_{11}/\rho_j$ and exponential decay of each $q_i'$.
Taking $M$ sufficiently large gives
$\int_{|y|=\rho_j}\int_{|z|>M\log\rho_j}|zV_rV_z|\dd z\dd S_y=o(1)$.
Combining the two tail bounds with the estimate on $|z|\le M\log\rho_j$
gives $\int_{|y|=\rho_j}\int_\R z(u_ru_z-V_rV_z)\dd z\dd S_y=o(1)$
as $j\to\infty$.

The diagonal terms in $V_rV_z$ are
$-f_{i,r}q_i'(z-f_i)^2$. Since $g'^2$ is even,
$\int_\R z q_i'(z-f_i)^2\dd z=\sigma_0 f_i$.
For the cross terms, the weighted convolution estimate
\[
\int_\R |z|e^{-\sqrt2(|z-f_i|+|z-f_j|)}\dd z
\le C_{10}(1+|f_i|+|f_j|+D_{ij})
               (1+D_{ij})e^{-\sqrt2D_{ij}}
\]
follows by integration over the interval between the two heights
and the two complementary half-lines, with $D_{ij}=|f_i-f_j|$.
Since $|f_i|+|f_j|+D_{ij}=O(\log r)$,
the weighted convolution estimate and \eqref{eq:overlap-decay}
bound the sum of the mixed vertical integrals in $zV_rV_z$
in absolute value by $O(r^{-1-p}\log r)$, using $|f_{i,r}|=O(r^{-1})$.
Integration over $|y|=r$ gives $O(r^{-p}\log r)\to0$. By
\eqref{eq:height-derivative} we conclude
\[
-\int_{|y|=\rho_j}\int_\R z u_ru_z\dd z\dd S_y
=2\pi\sigma_0\sum_i(c_i^2\log\rho_j+c_i b_i)+o(1)
\quad\text{as }j\to\infty.
\]
Subtract \eqref{eq:horizontal-energy} at the same radii
from \eqref{eq:vertical-dilation}. This gives
\[
\lim_{j\to\infty}\int_{\mathcal D_{\rho_j}}\delta_u\dd x
=2\pi\sigma_0\sum_i c_i b_i-2L_y.
\]
Since $\delta_u\ge0$ by Modica's estimate and $\rho_j\to\infty$, monotone convergence after taking an increasing subsequence of the radii gives $\int_{\R^3}\delta_u\dd x=2\pi\sigma_0\sum_i c_i b_i-2L_y<\infty$.
Combining $\int_{\R^3}\delta_u\dd x=2\pi\sigma_0\sum_i c_i b_i-2L_y$
with \eqref{eq:constant-horizontal}
proves \eqref{eq:cylinder-constant}.
\end{proof}

\begin{lemma}\label{lem:ball-difference}
For $R>1$ put $a_i(R)=b_i+c_i\log R$ for $1\le i\le N$.
Then
\[\label{eq:ball-difference}
E(u;\mathcal D_R\setminus B_R)
=\pi\sigma_0\sum_{i=1}^N a_i(R)^2+\pi NM_2+o(1)
\quad\text{as }R\to\infty.
\]
\end{lemma}

\begin{proof}
Choose $M>0$ large enough that the integral in
\eqref{eq:vertical-tail} tends to zero. We may also require
that
\[
\int_{\mathcal D_R\cap\{|z|>M\log R\}}
        \sum_{i=1}^N g'(z-a_i(R))^2\dd x=o(1)
\quad\text{as }R\to\infty .
\]
Indeed, $|a_i(R)|\le C_1(1+\log R)$, and $g'$ decays
exponentially, so the integral of the translated profiles over the vertical tail is bounded by
$C_2R^2 e^{-2\sqrt2(M\log R-\max_i |a_i(R)|)}$.
Taking $M$ sufficiently large makes both vertical tail integrals tend to zero.

For $R$ sufficiently large, set
\[
G_R=(\mathcal D_R\setminus B_R)\cap\{|z|\le M\log R\}.
\]
Every point in $G_R$ has
$\sqrt{R^2-M^2(\log R)^2}\le r<R$. The horizontal
projection of $G_R$ therefore has area at most
$\pi M^2(\log R)^2$, and $|G_R|\le 2\pi M^3(\log R)^3$.
In particular, $G_R\subset\mathcal A_{R/2}$ for large $R$.

By \eqref{eq:profile-norms} and \eqref{eq:psi-shell},
\[
\|\nabla V\|_{L^2(G_R)}\le C_3\log R,\qquad
\|\nabla\psi\|_{L^2(G_R)}\le C_4R^{-1}.
\]
Taylor's estimate for the kinetic energy and
Cauchy--Schwarz give
\[
\int_{G_R}
 \left|\frac12|\nabla u|^2-\frac12|\nabla V|^2\right|\dd x
\le C_5\big(R^{-1}\log R+R^{-2}\big)=o(1).
\]
Since $W'$ is bounded on a bounded interval containing the ranges of $u$ and $V$,
$\int_{G_R}|W(u)-W(V)|\dd x\le C_6\int_{G_R}|\psi|\dd x$.
This is $o(1)$ by
$|G_R|=O((\log R)^3)$ and
$\|\psi(y,\cdot)\|_\infty\le C_7r^{-2}$ from
\eqref{eq:profile-error}. Hence replacing $e_u$ by $e_V$
in the integral over $G_R$ changes it by $o(1)$.

On the horizontal projection of $G_R$, the first estimate in
\eqref{eq:profile-interaction} bounds the integral of
$|\frac12 V_z^2+W(V)-P|$ over the full vertical line by
$C_8R^{-p}$. Also, by \eqref{eq:profile-norms},
$\int_\R|\nabla_y V|^2\dd z\le C_9R^{-2}$.
Since the projection has area $O((\log R)^2)$, both errors
integrated over $G_R$ are $o(1)$. Thus
\[
\int_{G_R}e_u\dd x
=\int_{G_R}\sum_{i=1}^N g'(z-f_i(y))^2\dd x+o(1).
\]

For $(y,z)\in G_R$ with $r=|y|$,
$\log r-\log R=O(R^{-2}(\log R)^2)$ uniformly.
Equation \eqref{eq:height-derivative} shows that
\[
\max_{1\le i\le N}|f_i(y)-a_i(R)|
\le C_{10}\big(R^{-\beta}+R^{-2}(\log R)^2\big).
\]
Put $P_0(t)=g'(t)^2$ for $t\in\R$.
Since $P_0'=2g'g''\in L^1(\R)$, the fundamental theorem of calculus
and Tonelli's theorem give
$\|P_0(\cdot-a)-P_0(\cdot-b)\|_1\le
|a-b|\|P_0'\|_1$ for $a,b\in\R$.
With $a=f_i(y)$ and $b=a_i(R)$, the $L^1(\R)$ bound for the shifted
profiles is $|f_i(y)-a_i(R)|\|P_0'\|_1$. Integrating the bound over
the horizontal projection of $G_R$
bounds the error by a constant times
$(\log R)^2(R^{-\beta}+R^{-2}(\log R)^2)$, which tends to zero. Restoring the vertical tails,
which have already been controlled, gives
\[\label{eq:freeze-profile}
E(u;\mathcal D_R\setminus B_R)
=\int_{\mathcal D_R\setminus B_R}
  \sum_{i=1}^N g'(z-a_i(R))^2\dd x+o(1).
\]

For $|z|<R$, the horizontal section of
$\mathcal D_R\setminus B_R$ consists of
$\sqrt{R^2-z^2}\le|y|<R$ and has area $\pi z^2$.
For $|z|\ge R$, the section is the disk $|y|<R$ of area $\pi R^2$.
Thus its area is $\pi\min\{z^2,R^2\}$ for every $z\in\R$. Consequently \eqref{eq:freeze-profile}
equals
\[
\pi\sum_{i=1}^N\int_\R\min\{z^2,R^2\}
                   g'(z-a_i(R))^2\dd z+o(1).
\]
The difference after replacing $\min\{z^2,R^2\}$ by $z^2$
is bounded by $\sum_i\int_{|z|>R} z^2g'(z-a_i(R))^2\dd z$ up to a
constant. Since $|a_i(R)|=O(\log R)$, exponential decay makes this
bound $o(1)$.
Using the change of variable $t=z-a_i(R)$ and the evenness
of $g'(t)^2$, we obtain
\[
\int_\R z^2g'(z-a_i(R))^2\dd z
=\sigma_0 a_i(R)^2+M_2.
\]
This proves \eqref{eq:ball-difference}.
\end{proof}

\begin{proof}[Proof of Theorem~\ref{thm:asymptotics}]
Lemma~\ref{lem:monotone} gives $N\ge1$. The coordinates and coefficients in \eqref{eq:asympt-graphs} come from Florit-Simon~\cite[Theorem~1.4]{FS}; Lemma~\ref{lem:profile-data} supplies the profile estimates for the energy calculations.
Equation \eqref{eq:slope-balance} is
Lemma~\ref{lem:balance}, and \eqref{eq:main-cylinder}
follows from Lemma~\ref{lem:cylinder-expansion}.
Lemma~\ref{lem:discrepancy} gives \eqref{eq:main-vertical},
the integrability of $\delta_u$, and \eqref{eq:main-cylinder-constant}.
Since $B_R\subset\mathcal D_R$, subtract
\eqref{eq:ball-difference} from \eqref{eq:cylinder-expansion}.
Inserting \eqref{eq:cylinder-constant} for $L_{\mathrm c}$ gives
\[
\begin{split}
\pi N\sigma_0R^2-E(u;B_R)
={}&\pi\sigma_0\sum_i
  \big((b_i+c_i\log R)^2-c_i^2\log R-c_i b_i+c_i^2/2\big)\\
 &+\pi NM_2+\frac12\int_{\R^3}\delta_u\dd x+o(1)
\end{split}
\]
as $R\to\infty$. For each $i$, the summand is equal to
$(b_i+c_i\log R-c_i/2)^2+c_i^2/4$.
Substitution gives \eqref{eq:main-ball-expansion}.
In particular,
$E(u;B_R)/(\pi R^2)\to N\sigma_0$.

For the weak convergence of the energy measures in \eqref{eq:main-measure}, we compare the energy density with $P$ on the exterior cylinder. On each dyadic annulus,
\eqref{eq:profile-norms}, \eqref{eq:profile-error}, and
\eqref{eq:psi-shell} give
\[
\int_{\mathcal A_R}|e_u-e_V|\dd x\le C_1
\quad\text{for }R>r_1.
\]
Indeed $\|\nabla V\|_2+\|W'(V)\|_2\le C_2R$ and
$\|\nabla\psi\|_2+\|\psi\|_2\le C_3R^{-1}$ on the annulus;
apply Cauchy--Schwarz to the linear energy terms in the
proof of Lemma~\ref{lem:cylinder-expansion}, and use the
bound on their Taylor remainder. By \eqref{eq:profile-interaction},
$\int_{r>r_1}\int_\R|\frac12 V_z^2+W(V)-P|\dd z\dd y<\infty$
because $p>2$. By \eqref{eq:profile-norms},
$\int_{\mathcal A_R}|\nabla_y V|^2\dd x=O(1)$ for $R>r_1$.
Consequently,
\[\label{eq:measure-error}
\int_{(\mathcal D_R\setminus\mathcal D_{r_1})}|e_u-P|\dd x
\le C_4(1+\log R)
\quad\text{for }R>2r_1.
\]
The energy inside $\mathcal D_{r_1}$ is finite by
Lemma~\ref{lem:vertical-tail}.

Let $\varphi\in C_c(\R^3)$ and choose $L>1$ so that its
support lies in $B_L$. By \eqref{eq:measure-error}, replacing $e_u$ by $P$
outside $\mathcal D_{r_1}$ in the rescaled integral incurs
an error bounded by $C_4\|\varphi\|_\infty R^{-2}(1+\log(LR))$.
The contribution of $\mathcal D_{r_1}$ is at most
$R^{-2}\|\varphi\|_\infty E(u;\mathcal D_{r_1})$.
Both bounds tend to zero, giving
\[
\begin{split}
\int_{\R^3}\varphi\,d\mu_R
&=\frac{1}{R^2}\sum_{i=1}^N
  \int_{\{y\in\R^2:|y|>r_1\}}\int_\R
   \varphi(y/R,z/R)g'(z-f_i(y))^2\dd z\dd y+o(1)\\
&=\sum_{i=1}^N\int_{\{|\eta|>r_1/R\}}\int_\R
 \varphi\left(\eta,\frac{t+f_i(R\eta)}{R}\right)
 g'(t)^2\dd t\dd\eta+o(1)
\end{split}
\]
as $R\to\infty$, after the changes of variables
$\eta=y/R$ and $t=z-f_i(y)$.
For each fixed $\eta\ne0$, $f_i(R\eta)/R\to0$ by
\eqref{eq:height-derivative}, and $|\eta|>r_1/R$ for large $R$.
Hence the integrand, extended by zero for $|\eta|\le r_1/R$,
converges to $\varphi(\eta,0)g'(t)^2$ for every $t\in\R$. It is dominated by
$\|\varphi\|_\infty\mathbf1_{\{|\eta|\le L\}}g'(t)^2$,
an integrable function. Dominated convergence proves
\eqref{eq:main-measure}.
\end{proof}

\begin{corollary}\label{cor:sharp-bound}
Under the hypotheses of Theorem~\ref{thm:asymptotics}, for
every $a\in\R^3$ and $R>0$ we have the sharp bound
\[\label{eq:sharp-bound}
E(u;B_R(a))<\pi N\sigma_0 R^2 .
\]
More precisely,
\[\label{eq:sharp-defect}
\begin{split}
\pi N\sigma_0-\frac{E(u;B_R(a))}{R^2}
={}&\int_{\{|x-a|>R\}}
       \frac{((x-a)\cdot\nabla u(x))^2}{|x-a|^4}\dd x\\
 &+\frac12\int_{\R^3}
       \frac{\delta_u(x)}{\max\{R,|x-a|\}^2}\dd x .
\end{split}
\]
If the Morse index is positive, then
$\int_{\R^3}\delta_u\dd x>0$.
\end{corollary}

\begin{proof}
For fixed $a\in\R^3$ and $R>|a|$, the inclusions
$B_{R-|a|}\subset B_R(a)\subset B_{R+|a|}$ bound $E_a(R)$ between
$E(u;B_{R-|a|})$ and $E(u;B_{R+|a|})$.
Dividing by $R^2$ and applying Theorem~\ref{thm:asymptotics}
gives $E_a(R)/R^2\to\pi N\sigma_0$ as $R\to\infty$.
Integrate \eqref{eq:monotone-derivative} with respect to
the radius from $R$ to infinity. Its first right-hand
term is nonnegative, and polar integration gives
\[
\int_R^\infty \frac{1}{s^2}\int_{\partial B_s(a)}
         (\partial_{r_a}u)^2\dd S\dd s
=\int_{\{|x-a|>R\}}
        \frac{((x-a)\cdot\nabla u(x))^2}{|x-a|^4}\dd x.
\]
Since $\delta_u\ge0$, Tonelli's theorem applies to
$\int_R^\infty s^{-3}\int_{B_s(a)}\delta_u\dd x\dd s$ and gives
\[
\int_R^\infty s^{-3}\int_{B_s(a)}\delta_u(x)\dd x\dd s
=\frac12\int_{\R^3}
          \frac{\delta_u(x)}{\max\{R,|x-a|\}^2}\dd x.
\]
Adding the two nonnegative integrals gives \eqref{eq:sharp-defect}, proves their finiteness, and yields $E(u;B_R(a))\le\pi N\sigma_0R^2$. We next exclude equality.
If equality holds at a finite radius $R$, then
$\partial_{r_a}u=0$ throughout $\{|x-a|>R\}$ by
continuity and the vanishing first integral. Thus
$u(a+r\omega)=h(\omega)$ for every $r>R$ and
$\omega\in\sphere^2$. Substitution into
\eqref{quartic:eq:ac} gives
$\Delta_{\sphere^2}h=r^2 W'(h)$ for every $r>R$.
Varying $r$ shows that $W'(h)=0$. By continuity and
connectedness of $\sphere^2$, $h$ is constant.
The integrand $\delta_u(x)/\max\{R,|x-a|\}^2$ is continuous and
nonnegative, and the denominator is positive. Hence vanishing of
the second integral in \eqref{eq:sharp-defect} gives $\delta_u\equiv0$.
Since $u$ is constant on $\{|x-a|>R\}$, $\delta_u=0$ implies
$W(u)=0$ on $\{|x-a|>R\}$.
Thus $u$ attains one of the values $\pm1$.
The strong maximum principle, applied as in
Lemma~\ref{quartic:lem:exterior}, makes $u$ constant
on $\R^3$, a contradiction. This proves the
strict inequality for nonconstant $u$.

Suppose now that the Morse index is positive and
$\int_{\R^3}\delta_u\dd x=0$. Since $\delta_u$ is continuous
and nonnegative, it vanishes everywhere. By
Lemma~\ref{quartic:lem:exterior}, $-1<u<1$.
Define $v=\sqrt2\,\operatorname{artanh}u$. From
$\delta_u=0$ we obtain $|\nabla v|^2=1$.
The chain rule and \eqref{quartic:eq:ac} give $\Delta v=0$:
indeed,
\[
\Delta v=\sqrt2\left(
\frac{W'(u)}{1-u^2}+
\frac{2u|\nabla u|^2}{(1-u^2)^2}\right)=0 .
\]
Differentiating $|\nabla v|^2=1$ and using $\Delta v=0$
gives $0=\Delta|\nabla v|^2=2|D^2v|^2$.
Thus $v(x)=\omega\cdot x+b$ for some unit vector
$\omega\in\R^3$ and $b\in\R$. In this case
$u(x)=g(\omega\cdot x+b)$ is stable: the function $\partial_\omega u=g'(\omega\cdot x+b)>0$
satisfies $(-\Delta+W''(u))\partial_\omega u=0$.
For $\xi\in C_c^\infty(\R^3)$ the ground-state identity gives
$Q_u(\xi)=\int_{\R^3}(\partial_\omega u)^2
|\nabla(\xi/\partial_\omega u)|^2\dd x\ge0$. This contradicts positive Morse index.
Hence the discrepancy integral is strictly positive in that case.
\end{proof}

\begin{corollary}\label{cor:index-slope}
Under the hypotheses of Theorem~\ref{thm:asymptotics},
if $N\ge2$, then
\[\label{eq:slope-bound}
\lim_{R\to\infty}
\frac{\pi N\sigma_0R^2-E(u;B_R)}{(\log R)^2}
=\pi\sigma_0\sum_{i=1}^N c_i^2
>\frac{\pi\sigma_0 N(N^2-1)}{6}.
\]
If $\ind(u)=1$, then $N=2$, and writing $k=c_2$, we have
\[\label{eq:index-one-slope}
c_1=-k,\qquad k>\frac1{\sqrt2},\qquad
\lim_{R\to\infty}
\frac{2\pi\sigma_0R^2-E(u;B_R)}{(\log R)^2}
=2\pi\sigma_0k^2 .
\]
\end{corollary}

\begin{proof}
If $N\ge2$, the identity \eqref{eq:slope-balance} gives
$N\sum_i c_i^2=\sum_{i<j}(c_j-c_i)^2$.
By \eqref{eq:asympt-graphs},
$c_j-c_i>\sqrt2(j-i)$ for $i<j$. From
$\sum_{1\le i<j\le N}(j-i)^2=N^2(N^2-1)/12$ it follows that
$\sum_i c_i^2>N(N^2-1)/6$.
Dividing \eqref{eq:main-ball-expansion}, in its form for
$\pi N\sigma_0R^2-E(u;B_R)$, by $(\log R)^2$ and letting
$R\to\infty$ gives the limit in \eqref{eq:slope-bound}.
The lower bound for $\sum_i c_i^2$ gives the strict inequality there.
For index one, Theorem~\ref{thm:growth} gives the quadratic energy bound required in Liu, Wang, Wei and Wu~\cite[Theorem~1.1]{LWWW}; their theorem yields $N=2$.
The identity $c_1+c_2=0$ in \eqref{eq:slope-balance} and the inequality $c_2-c_1>\sqrt2$ in \eqref{eq:asympt-graphs} give $c_1=-c_2$ and $c_2>1/\sqrt2$. Taking $k=c_2$ proves
\eqref{eq:index-one-slope}.
\end{proof}

\section{Translations and energy density}\label{sec:general-translations}
In Sections~\ref{sec:general-translations}--\ref{attached:sec:examples}, $W$ satisfies \eqref{general:eq:potential} and $u$ solves \eqref{general:eq:pde}, unless otherwise specified. The hypotheses of each result specify when finite Morse index or finite Dirichlet energy is required.

Throughout this section, assume \eqref{general:eq:potential}--\eqref{general:eq:pde}
and $\ind(u)<\infty$.

For an open set $G\subset\R^3$ and a classical solution
$v:G\to[-1,1]$ of $-\Delta v=f(v)$, put
\[\label{general:eq:translation-K}
q_v=|\nabla v|,\qquad
K_v=|D^2v|^2-|\nabla q_v|^2
\quad\text{almost everywhere in }G.
\]
Here $\nabla q_v$ is the weak gradient of the locally Lipschitz
function $q_v$. For $v:G\to[-1,1]$ and tests supported in $G$,
$Q_v$ denotes \eqref{general:eq:index} with $u$ replaced by $v$ and
integration over $G$. Since $|\nabla q_v|\le|D^2v|$ almost everywhere, $K_v\ge0$. The following stability
identity is the geometric inequality of Sternberg and Zumbrun~\cite{SZ};
we include its proof for the regularity in \eqref{general:eq:potential}. Since $f=-W'$ is Lipschitz on $[-1,1]$, interior estimates~\cite{GT}
give, for each fixed $L>0$ and $0<\alpha<1$, a uniform bound for
$\|u(x+\cdot)\|_{C^{2,\alpha}(\overline B_L)}$ as $x$ varies in $\R^3$.
Compact embedding on each ball and a diagonal subsequence over integer
radii give precompactness in $C^2_{\mathrm{loc}}(\R^3)$.

\begin{lemma}\label{general:lem:translation-K-growth}
If $v$ is stable in an open set $G$, then
\[\label{general:eq:translation-K-stability}
\int_G K_v\eta^2\dd x
\le\int_G|\nabla v|^2|\nabla\eta|^2\dd x
\quad\text{for }\eta\in C_c^{0,1}(G).
\]
There is $C_1>0$, depending on $u$ and $W$, such that
\[\label{general:eq:translation-K-growth}
\int_{B_R(x)}K_u\dd y\le C_1(R+1)
\quad\text{for }x\in\R^3,\ R\ge1.
\]
\end{lemma}

\begin{proof}
For $i\in\{1,2,3\}$, write $v_i=\partial_{x_i}v$.
Each $v_i$ satisfies $(-\Delta-f'(v))v_i=0$ weakly in $G$.
Testing these equations with $\eta^2v_i$ and summing over $i$ gives
\[
\sum_{i=1}^3Q_v(\eta v_i)
=\int_G|\nabla v|^2|\nabla\eta|^2\dd x.
\]
Using $q_v^2=\sum_i v_i^2$ and
$q_v\nabla q_v=\sum_i v_i\nabla v_i$ almost everywhere,
expansion of $|\nabla(\eta q_v)|^2$ and
$\sum_i|\nabla(\eta v_i)|^2$ gives
\[
Q_v(\eta q_v)
=\sum_{i=1}^3Q_v(\eta v_i)-\int_GK_v\eta^2\dd x.
\]
Since $q_v$ is locally Lipschitz and $\eta$ has compact support in $G$, the product $\eta q_v$ is a compactly supported $H^1$ test in $G$. Approximation in $H^1$ with support in a fixed compact subset of $G$
extends stability from smooth tests to $\eta q_v$ by continuity
of the quadratic form on that compact subset. Thus $Q_v(\eta q_v)\ge0$, proving
\eqref{general:eq:translation-K-stability}. The weak
differentiations are justified by local $W^{3,p}$ regularity for
$1<p<\infty$.

By Lemma~\ref{lem:stable}, choose $a>0$ so that $u$ is stable
outside $\overline B_a$. Let $\chi$ be a fixed smooth function with $0\le\chi\le1$,
equal to zero near $\overline B_a$ and equal to one outside
$B_{2a}$. For $x\in\R^3$ and $R\ge1$, choose $\psi$ equal to
one on $B_R(x)$, supported in $B_{2R}(x)$, with
$0\le\psi\le1$ and $|\nabla\psi|\le C_2/R$. Apply
\eqref{general:eq:translation-K-stability} with $\eta=\chi\psi$.
Since $|\nabla(\chi\psi)|^2\le2|\nabla\chi|^2+
2|\nabla\psi|^2$ and
$\int|\nabla\psi|^2\le C_2^2R^{-2}|B_{2R}|$,
the uniform gradient bound and \eqref{general:eq:translation-K-stability} give
\[
\int_{B_R(x)\setminus B_{2a}}K_u\dd y
\le2\int|\nabla u|^2|\nabla\chi|^2\dd y
+2\|\nabla u\|_\infty^2\int|\nabla\psi|^2\dd y
\le C_3+C_4R.
\]
The integral
$\int_{B_R(x)\cap B_{2a}}K_u\dd y$ is bounded by
$\int_{B_{2a}}|D^2u|^2\dd y$, which is finite and independent of $x,R$.
Adding the bound $\int_{B_{2a}}|D^2u|^2\dd y$ to the exterior estimate
proves \eqref{general:eq:translation-K-growth}.
\end{proof}

\begin{lemma}\label{general:lem:translation-zero-K}
Let $v:\R^3\to[-1,1]$ be a stable entire solution of
$-\Delta v=f(v)$. If
\[\label{general:eq:translation-zero-K}
\int_{B_2}K_v\dd x=0,
\]
then $v\in\mathcal F\cup\{0\}$. The value $v\equiv0$ is
possible only when $f'(0)=0$.
\end{lemma}

\begin{proof}
Suppose first that $\nabla v$ vanishes throughout $B_2$.
Then $v=c$ there, where $f(c)=0$. The difference $v-c$ satisfies
$-\Delta(v-c)=a_c(x)(v-c)$, where
$a_c(x)=\int_0^1 f'(c+t(v(x)-c))\dd t$.
Since $c,v(x)\in[-1,1]$, $\|a_c\|_\infty\le\|f'\|_{L^\infty([-1,1])}$.
Unique continuation \cite{Aronszajn} gives $v\equiv c$ in
$\R^3$. By \eqref{general:eq:potential}, the possible values of $c$ are $-1,0,1$.
If $c=0$ and $f'(0)>0$, a nonzero
$\xi\in C_c^\infty(\R^3)$ and $\xi_R(x)=\xi(x/R)$ satisfy
$Q_0(\xi_R)=R\int|\nabla\xi|^2-R^3 f'(0)\int\xi^2<0$ for large $R$.
Thus stability of $v\equiv0$ requires $f'(0)\le0$. Since $W$ attains a maximum
at zero by \eqref{general:eq:potential}, $f'(0)=-W''(0)\ge0$.

Otherwise, choose a ball $B\subset B_2$ on which
$q_v>0$. Put $\nu=\nabla v/q_v$.
The function $K_v$ is continuous on $B\subset\{q_v>0\}$. By \eqref{general:eq:translation-zero-K}, $K_v=0$ there. Put
$\lambda=\nu\cdot D^2v\,\nu$ on $B$. In an orthonormal frame
whose third vector is $\nu$, the equality $|D^2v|^2=|\nabla q_v|^2$ implies
\[
D^2v=\lambda\nu\otimes\nu
\quad\text{on }B.
\]
Indeed, $\nabla q_v=D^2v\,\nu$, and the squared norm of every
other column of $D^2v$ must vanish. For any direction $\tau$, differentiation of $\nu=\nabla v/q_v$
gives $\partial_\tau\nu=q_v^{-1}(I-\nu\otimes\nu)D^2v\,\tau=0$
on $B$. Denote this constant unit vector by $e$. For every
$\tau\in e^\perp$, the derivative
$\partial_\tau v=\tau\cdot\nabla v$ vanishes on $B$ and satisfies
$(-\Delta-f'(v))\partial_\tau v=0$. Unique continuation makes
each $\partial_\tau v$, $\tau\in e^\perp$, vanish in $\R^3$. Thus $v(x)=h(e\cdot x)$ for $x\in\R^3$, with
$h(t)=v(te)$ for $t\in\R$.

Multiplying $h''=W'(h)$ by $h'$ gives a constant $E_h\in\R$
such that
\[\label{general:eq:translation-one-dimensional-integral}
\frac12h'(t)^2-W(h(t))=E_h
\quad\text{for }t\in\R.
\]
For a nonconstant bounded $h$, \eqref{general:eq:translation-one-dimensional-integral}
implies $E_h\le0$, since $E_h>0$ would give
$|h'|\ge\sqrt{2E_h}$. If $E_h=0$, a zero of $h'$ would occur
at a well of $W$, contrary to nonconstancy and uniqueness for the
ordinary differential equation. Hence $h$ is strictly monotone.
If $E_h<0$, nonconstancy gives $-W(0)<E_h<0$.
Let $s_-<0<s_+$ be the two roots of $W(s)=-E_h$ in $(-1,1)$.
By \eqref{general:eq:potential}, $W'(s_-)>0$ and $W'(s_+)<0$.
The first integral confines $h$ to $[s_-,s_+]$.
The travel time from $s_-$ to $s_+$ is
$\int_{s_-}^{s_+}[2(W(s)+E_h)]^{-1/2}\dd s$, finite because both
roots are simple. At a turning point $h''=W'(h)\ne0$.
Uniqueness and invariance of the ODE under time reflection
therefore give a periodic solution. In the periodic case, let $(b,c)$ be a nodal
interval of $h'$. The zero extension $z=h'\mathbf1_{(b,c)}$
belongs to $H^1(\R)$ and satisfies
\[
\int_\R(z'^2-f'(h)z^2)\dd t=0.
\]
At $b,c$, $h''(b),h''(c)\ne0$ because the turning values are $s_-,s_+$.
Choose $\zeta\in C_c^\infty(\R)$ supported near $b$ with $\zeta(b)=1$
and $\zeta(c)=0$. Integration by parts using
$-(h')''-f'(h)h'=0$ shows
$\int_\R(z'\zeta'-f'(h)z\zeta)\dd t=-h''(b)\ne0$.
Hence the quadratic form at $z+\varepsilon_0\zeta$ equals
$-2\varepsilon_0 h''(b)+\varepsilon_0^2\int_\R(\zeta'^2-f'(h)\zeta^2)\dd t$.
Choose $\varepsilon_0$ with the sign of $h''(b)$ and sufficiently small nonzero
absolute value. Then the linear term $-2\varepsilon_0h''(b)<0$
dominates the term of order $\varepsilon_0^2$, so the
one-dimensional quadratic form is negative.
For a compactly supported one-dimensional test $\widetilde z$ with
$\int_\R(\widetilde z'^2-f'(h)\widetilde z^2)\dd t<0$, take
$\varphi\in C_c^\infty(\R^2)$ nonzero. In the coordinates
$(t,y)$ with $t=e\cdot x$ and $y\in e^\perp\cong\R^2$, test with
$\widetilde z(t)\varphi(y/R)$. The longitudinal contribution to
the quadratic form is $R^2\|\varphi\|_{L^2(\R^2)}^2$ times
$\int_\R(\widetilde z'^2-f'(h)\widetilde z^2)\dd t$, while the
transverse contribution is
$\|\nabla\varphi\|_{L^2(\R^2)}^2\|\widetilde z\|_{L^2(\R)}^2$. This contradicts the
stability of $v$ for large $R$.

Hence $h$ is monotone. Its limits $s_\pm^*=\lim_{t\to\pm\infty}h(t)$
are distinct. Since $h''=W'(h)$ is bounded and $h'\in L^1(\R)$,
uniform continuity gives $h'(t)\to0$ at both infinities.
If either $W'(s_\pm^*)\ne0$, then $h''$ would have a fixed sign and
be bounded away from zero near the corresponding infinity, contrary
to $h'\to0$. Thus $W'(s_\pm^*)=0$, and
\eqref{general:eq:translation-one-dimensional-integral} gives
$W(s_-^*)=W(s_+^*)$. By
\eqref{general:eq:potential}, these limits are $-1$ and $1$.
The first integral then identifies $h$ with a translate of
$g$ or of $g(-\,\cdot)$. This proves the lemma.
\end{proof}

\begin{lemma}\label{general:lem:translation-stable-one-sign}
Every bounded stable entire solution $v$ with $0\le v\le1$
is constant. Its value is $0$ or $1$. If $-1\le v\le0$,
its value is $-1$ or $0$.
\end{lemma}

\begin{proof}
For $0\le v\le1$ and $\eta\in C_c^\infty(\R^3)$,
testing the equation with $(v-1)\eta^2$ gives
\[
\int\eta^2|\nabla v|^2\dd x
\le4\int|\nabla\eta|^2\dd x.
\]
Choose $\eta_R\in C_c^\infty(B_{2R})$, $0\le\eta_R\le1$,
equal to one on $B_R$ and with $|\nabla\eta_R|\le C_1/R$.
The preceding test gives $\int_{B_R}|\nabla v|^2\dd x\le C_1R$
after enlarging $C_1$. Apply
\eqref{general:eq:translation-K-stability} to $\eta_R$, and use
the estimate $\int_{B_{2R}}|\nabla v|^2\dd x\le2C_1R$. Then
\[
\int_{B_R}K_v\dd x
\le\frac{C_2}{R^2}\int_{B_{2R}}|\nabla v|^2\dd x
\le\frac{C_3}{R}.
\]
Letting $R\to\infty$ gives $K_v=0$ almost everywhere.
Lemma~\ref{general:lem:translation-zero-K} applies, and the sign
of $v$ excludes every heteroclinic and the negative well.
For $-1\le v\le0$, testing with $(v+1)\eta^2$ instead gives $\int_{B_R}|\nabla v|^2\dd x\le C_1R$; Lemma~\ref{general:lem:translation-zero-K} then leaves
only the constant functions $v\equiv-1$ and $v\equiv0$.
\end{proof}

\begin{lemma}\label{general:lem:translation-sparse-complement}
Let $\{z_j\}$ be a locally finite set in $\R^3$ such that,
for some $C_1>0$,
\[\label{general:eq:translation-center-count}
\#\{j:z_j\in B_R(x)\}\le C_1(R+1)
\quad\text{for }x\in\R^3,\ R\ge1.
\]
Fix $a>0$ and put $A=\bigcup_j\overline B_a(z_j)$.
There is $D>0$ such that all points with
$\operatorname{dist}(x,A)\ge D$ lie in one connected
component of $\R^3\setminus A$.
\end{lemma}

\begin{proof}
Take $D>2a+1$ and a point $p$ with
$\operatorname{dist}(p,A)\ge D$.
For each $j$, the set
$\{e\in\sphere^2:p+te\in\overline B_a(z_j)\text{ for some }t\ge0\}$
is a spherical cap with angular radius
$\arcsin(a/|z_j-p|)$, since $|z_j-p|>a$.
Its area is $2\pi(1-\sqrt{1-a^2/|z_j-p|^2})$,
which is at most $2\pi a^2|z_j-p|^{-2}$. If
$N_p(r)=\#\{j:|z_j-p|<r\}$, then
\[
\sum_j|z_j-p|^{-2}
=2\int_D^\infty\frac{N_p(r)}{r^3}\dd r
\le\frac{3C_1}{D}.
\]
Thus the set $E_p\subset\sphere^2$ of directions whose
rays meet $A$ has area at most $C_3C_1a^2/D$.

Let $q$ be another point at distance at least $D$ from $A$,
and choose $R\ge2|p-q|+1$. For $z=p+Re$, the map
\[
e\longmapsto\frac{z-q}{|z-q|}
\]
is a diffeomorphism of $\sphere^2$. With $d=p-q$, its
Jacobian is
\[
\frac{R^2(R+e\cdot d)}{|Re+d|^3},
\]
which lies between $4/27$ and $12$ since $|d|\le R/2$.
The lower Jacobian bound $4/27$ implies that the inverse image
of $E_q$ has area at most $(27/4)\mathcal H^2(E_q)$.
Thus the union with $E_p$ has area at most
$(1+27/4)C_3C_1a^2/D$. The initial choice of $D>2a+1$ can therefore be made so large that this
quantity is less than $4\pi$, independently of $p,q$.
Choose $e$ outside that union. The rays from $p$ and $q$
through $z=p+Re$ avoid $A$. Their segments $[p,z]$ and
$[q,z]$ therefore give a path joining $p$ to $q$ in
$\R^3\setminus A$.
\end{proof}

\begin{lemma}\label{general:lem:monotonicity}
Every solution of \eqref{general:eq:pde} satisfies
$\frac12|\nabla u|^2\le W(u)$ on $\R^3$. If
$\delta_u=W(u)-\frac12|\nabla u|^2$, then
\[\label{general:eq:monotone}
\frac{d}{dR}\frac{E(u;B_R(a))}{R^2}
=\frac1{R^2}\int_{\partial B_R(a)}(\partial_{r_a}u)^2\dd S
 +\frac1{R^3}\int_{B_R(a)}\delta_u\dd x
\quad\text{for }R>0,\ a\in\R^3 ,
\]
where $\partial_{r_a}u=(x-a)\cdot\nabla u/|x-a|$ for $x\ne a$.
\end{lemma}

\begin{proof}
\revision{We use Modica's monotonicity formula~\cite{ModicaMonotonicity}, verifying it below for the present $C^2$ potential.}
Extend $W$ by $(s-1)^2$ for $s>1$ and $(s+1)^2$ for $s<-1$.
The extension is nonnegative and $C^2$ by \eqref{general:eq:potential}.
Modica's gradient estimate~\cite{Modica} therefore applies to
the bounded entire solution and gives $\delta_u\ge0$.
Define $T_{ij}=\partial_i u\,\partial_j u-e_u\delta_{ij}$
for $1\le i,j\le3$. From \eqref{general:eq:pde},
$\sum_i\partial_iT_{ij}=0$, and $\tr T=-2e_u-\delta_u$.
Integrating the divergence of $T(x-a)$ on $B_R(a)$ gives
\[
R\int_{\partial B_R(a)}((\partial_{r_a}u)^2-e_u)\dd S
=-2E(u;B_R(a))-\int_{B_R(a)}\delta_u\dd x .
\]
Using $\frac{d}{dR}E(u;B_R(a))=\int_{\partial B_R(a)}e_u\dd S$, rearrange the equality to obtain \eqref{general:eq:monotone}.
\end{proof}

\begin{lemma}\label{general:lem:large-profile}
For each $L\ge1$ and $\varepsilon>0$ there are
$\delta>0$ and $r_0>0$ such that
\[\label{general:eq:local-profile}
|x|\ge r_0,\quad \int_{B_2(x)}K_u\dd y\le\delta
\quad\Longrightarrow\quad
\inf_{v\in\mathcal F\cup\{0\}}
   \|u(x+\cdot)-v\|_{C^1(B_L)}<\varepsilon .
\]
\end{lemma}

\begin{proof}
If \eqref{general:eq:local-profile} fails, for every integer $j$ choose $x_j$ with
$|x_j|>j$ and $\int_{B_2(x_j)}K_u\le1/j$ for which the
conclusion fails. A subsequence of $u(x_j+\cdot)$ converges in
$C^2_{\rm loc}(\R^3)$ to an entire solution $v$.
For each fixed compactly supported test, its translate by $x_j$ is
in the stable exterior for large $j$; passing to the limit
in the quadratic form gives stability of $v$.
At every $y\in B_2$ with $|\nabla v(y)|>0$,
$K_{u(x_j+\cdot)}(y)\to K_v(y)$ by $C^2$ convergence and the
formula $\nabla q_v=D^2v\nabla v/|\nabla v|$.
Fatou's lemma on $B_2\cap\{\nabla v\ne0\}$ gives $\int_{B_2\cap\{\nabla v\ne0\}}K_v=0$. On $\{\nabla v=0\}$, the Hessian vanishes
almost everywhere by the Sobolev chain rule for the zero set
of each $\partial_i v$. Hence $\int_{B_2}K_v=0$.
Lemma~\ref{general:lem:translation-zero-K} yields
$v\in\mathcal F\cup\{0\}$, so $\inf_{w\in\mathcal F\cup\{0\}}
\|u(x_j+\cdot)-w\|_{C^1(B_L)}\le
\|u(x_j+\cdot)-v\|_{C^1(B_L)}\to0$, a contradiction.
\end{proof}

\begin{lemma}\label{general:lem:sublinear-K}
Every finite-index solution of \eqref{general:eq:pde} satisfies
\eqref{general:eq:grad-density}, and
\[\label{general:eq:sublinear-K}
\lim_{R\to\infty}\sup_{x\in\R^3}
  R^{-1}\int_{B_R(x)}K_u\dd y=0 .
\]
\end{lemma}

\begin{proof}
Fix $L\ge1$ and $\varepsilon>0$, and take $\delta,r_0$
from Lemma~\ref{general:lem:large-profile}. For $|x|\ge r_0$ with $\int_{B_2(x)}K_u\dd y\le\delta$, choose $v\in\mathcal F\cup\{0\}$ satisfying the $C^1(B_L)$ approximation in \eqref{general:eq:local-profile}. For each $v\in\mathcal F\cup\{0\}$,
$\int_{B_L}|\nabla v|^2\le\pi L^2\sigma_W$:
for $v(y)=g(e\cdot y+b)$, the integral is at most
$\pi L^2\int_\R g'(t)^2\dd t=\pi L^2\sigma_W$ by integration
in the direction $e$.
For the constants the integral is zero. By \eqref{general:eq:local-profile},
$\big||\nabla u(x+y)|^2-|\nabla v(y)|^2\big|
\le\varepsilon(\|\nabla u\|_\infty+
\sup_{w\in\mathcal F\cup\{0\}}\|\nabla w\|_\infty)$
for $y\in B_L$. The two gradient bounds are finite. Thus
\[
\int_{B_L(x)}|\nabla u|^2\dd y
\le\pi\sigma_W L^2+C_1\varepsilon|B_L|
\]
for such $x$, with $C_1$ independent of $L,\varepsilon$ when
$0<\varepsilon<1$.

The exceptional centres in $B_{R+L}(a)$ are those in $B_{r_0}$
and those for which $\int_{B_2(x)}K_u>\delta$.
Their volume is at most
$|B_{r_0}|+\delta^{-1}|B_2|\int_{B_{R+L+2}(a)}K_u\dd y$
by Markov's inequality and Fubini's theorem.
By \eqref{general:eq:translation-K-growth},
$\int_{B_{R+L+2}(a)}K_u\dd y\le \widetilde C_1(R+L+3)$ for $R\ge1$.
For fixed $L,\varepsilon$, the measure of the exceptional centres
is therefore bounded by $C_2(L,\varepsilon)(R+1)$, uniformly in $a$.
Integrating the local energy estimate in the centre $x$
over $B_{R+L}(a)$ and using the uniform bound for $|\nabla u|$ on balls centred at the exceptional points gives
\[
|B_L|\int_{B_R(a)}|\nabla u|^2\dd y
\le |B_{R+L}|\big(\pi\sigma_W L^2+C_1\varepsilon|B_L|\big)
+C_3(L,\varepsilon)(R+1).
\]
Indeed, for each $y\in B_R(a)$ all centres in $B_L(y)$
belong to $B_{R+L}(a)$. Dividing by $|B_L||B_R|$ and taking the supremum over $a$ gives,
as $R\to\infty$, an upper limit at most
$3\sigma_W/(4L)+C_1\varepsilon$, since
$|B_{R+L}|/|B_R|\to1$. First send $\varepsilon\downarrow0$
with $L$ fixed, then send $L\to\infty$ to obtain
\eqref{general:eq:grad-density}.

Apply \eqref{general:eq:translation-K-stability} with the fixed
inner cutoff and the outer cutoff centred at $a$ used in
the proof of Lemma~\ref{general:lem:translation-K-growth}.
Retaining the Dirichlet integral on the right-hand side of the stability estimate gives
\[
\int_{B_R(a)}K_u\dd y
\le C_4+C_5R^{-2}\int_{B_{2R}(a)}|\nabla u|^2\dd y
\quad\text{for }R\ge1,\ a\in\R^3 .
\]
Dividing by $R$ gives an upper bound
$C_4/R+C_5R^{-3}\int_{B_{2R}(a)}|\nabla u|^2\dd y$.
By \eqref{general:eq:grad-density},
$C_4/R+C_5R^{-3}\sup_{a\in\R^3}\int_{B_{2R}(a)}|\nabla u|^2\dd y\to0$
as $R\to\infty$, proving \eqref{general:eq:sublinear-K}.
\end{proof}

\begin{proof}[Proof of Theorem~\ref{general:thm:macro}]
We first determine which of the functions in $\mathcal F\cup\{0\}$ occur as translated limits.
For $R\ge2$, Fubini's theorem gives
$\int_{B_{2R}\setminus B_R}\int_{B_2(x)}K_u\dd y\dd x
\le |B_2|\int_{B_{2R+2}}K_u\dd y=o(R)$ by
\eqref{general:eq:sublinear-K}.
Since $|B_{2R}\setminus B_R|=7|B_1|R^3$, choose centres
$x_j\in B_{2j}\setminus B_j$ with
$\int_{B_2(x_j)}K_u\dd y\to0$. Along a subsequence, $u(x_j+\cdot)$ converges in $C^2_{\mathrm{loc}}(\R^3)$ to a stable solution $v$. The argument on $\{\nabla v\ne0\}$ and $\{\nabla v=0\}$ in Lemma~\ref{general:lem:large-profile} gives $\int_{B_2}K_v=0$. Lemma~\ref{general:lem:translation-zero-K} therefore gives $v\in\mathcal F\cup\{0\}$.

Put $H_u=(u^2+|\nabla u|^2)^{1/2}$ and
$\kappa=\min_{[-1,1]}(s^2+2W(s))^{1/2}>0$.
For $v\equiv0$, $(v^2+|\nabla v|^2)^{1/2}=0$;
for $v\equiv\pm1$, this expression equals $1\ge\kappa$.
For $v=g(e\cdot x+b)$, the first integral gives
$(v^2+|\nabla v|^2)^{1/2}=(v^2+2W(v))^{1/2}\ge\kappa$.
For fixed $0<\varepsilon<\kappa/4$, choose $\delta,r_0>0$
in Lemma~\ref{general:lem:large-profile} with $L=1$ and
approximation tolerance sufficiently small to ensure
$|H_u(x)-(v(0)^2+|\nabla v(0)|^2)^{1/2}|\le\varepsilon$
for the approximating $v$. Thus $H_u(x)\le\varepsilon$ or $H_u(x)\ge\kappa-\varepsilon$ whenever $|x|\ge r_0$ and $\int_{B_2(x)}K_u\dd y\le\delta$.
Choose a maximal one-separated family of centres in
$\{x:\int_{B_2(x)}K_u>\delta\}$.
Maximality gives a cover of $\{x:\int_{B_2(x)}K_u>\delta\}$
by the closed unit balls about the centres. Since the balls of radius
$1/2$ about distinct centres are disjoint, at most $5^3$ centres can
lie within distance two of any fixed point, by volume comparison.
Thus the radius-two balls have uniformly bounded overlap.
Add finitely many centres so that their closed
radius-three balls cover $\overline B_{r_0+1}$.
Let $A$ be the union of all the closed radius-three balls.
For the one-separated centres in $B_R(a)$, every radius-two ball
carries an integral of $K_u$ greater than $\delta$. The overlap
bound implies that their number is at most
$5^3\delta^{-1}\int_{B_{R+2}(a)}K_u\dd y$. Including the finitely
many added centres and using \eqref{general:eq:sublinear-K} gives
$o(R)$ uniformly in $a$ as $R\to\infty$.
In particular it satisfies \eqref{general:eq:translation-center-count}.
The function $H_u$ on each connected component of
$\R^3\setminus A$ takes values in just one of the intervals
$[0,\varepsilon]$ and $[\kappa-\varepsilon,\infty)$.

If translated limits include both zero and a function
$v\in\mathcal F$, for sequences $x_j,y_j$ giving those two limits, both
$\operatorname{dist}(x_j,A)$ and $\operatorname{dist}(y_j,A)$ tend to infinity. Indeed, for every fixed $L>0$,
$\int_{B_L(x_j)}K_u\dd x\to0$ and
$\int_{B_L(y_j)}K_u\dd x\to0$.
For a constant limit, this follows from $C^2$ convergence
and $0\le K_u\le|D^2u|^2$.
For a limit $v(x)=g(e\cdot x+b)$,
$\min_{\overline B_L}|\nabla v|>0$ and $D^2v=g''(e\cdot x+b)e\otimes e$,
so $K_v=0$. The $C^2$ convergence and the formula for $K_u$
on the set where $\nabla u\ne0$ give uniform convergence of
the translated integrands to zero on $\overline B_L$. Indeed, if centres $z_j$ of the one-separated family satisfy
$|z_j-x_j|\le D$ for some fixed $D>0$ along a subsequence, then
$B_2(z_j)\subset B_{D+2}(x_j)$, so
$\delta<\int_{B_2(z_j)}K_u\dd y\le\int_{B_{D+2}(x_j)}K_u\dd y\to0$.
The argument for $y_j$ is identical. The finitely many added centres
are at distances tending to infinity from both sequences. By Lemma~\ref{general:lem:translation-sparse-complement},
the two sequences eventually belong to a common component
of $\R^3\setminus A$, whereas their values of $H_u$ lie in
$[0,\varepsilon]$ and $[\kappa-\varepsilon,\infty)$, respectively. This contradicts the inclusion of the image of that component in a single interval.

If $0\in\mathcal T_\infty(u)$, stability gives $f'(0)\le0$,
and \eqref{general:eq:potential} gives $f'(0)\ge0$.
Thus $W''(0)=0$. If $\|u\|_\infty=1$, choose $x_j$ with $|u(x_j)|\to1$.
Since $|u|<1$ and $u$ is continuous, $|x_j|\to\infty$.
After passage to a subsequence, $u(x_j+\cdot)\to v$ in
$C^2_{\rm loc}(\R^3)$ with $v(0)\in\{-1,1\}$.
The nonnegative function $1-v$ or $1+v$, according to the sign of
$v(0)$, solves a linear equation with a bounded zeroth-order
coefficient, by $f\in C^1([-1,1])$ and $f(\pm1)=0$.
Harnack's inequality gives $v\equiv1$ or $v\equiv-1$.
This contradicts $\mathcal T_\infty(u)\cap\mathcal F=\varnothing$.
We obtain $\|u\|_\infty<1$.

By Lemma~\ref{general:lem:translation-sparse-complement}, there is
$D_0>0$ such that the points at distance at least $D_0$
from $A$ lie in one component of its complement.
The sequence whose translates converge to zero has centres arbitrarily far from $A$, so $H_u\le\varepsilon$ on that component.
Hence $\{H_u>\varepsilon\}$ is contained in the union of
the balls of radius $D_0+3$ about the chosen centres.
Only centres in $B_{R+D_0+3}(a)$ can contribute to
$\{H_u>\varepsilon\}\cap B_R(a)$, and each ball of radius $D_0+3$
has fixed volume. The number of contributing centres is $o(R)$ uniformly in $a$;
multiplying by $|B_{D_0+3}|$ bounds
$|\{H_u>\varepsilon\}\cap B_R(a)|$ by $o(R)$ uniformly in $a$, proving
\eqref{general:eq:sublinear-exception}. The conclusion extends
to arbitrary $\varepsilon>0$ by choosing smaller tolerance.
On $\{H_u\le\varepsilon\}$, the density $e_u$ differs
from $W(0)$ by at most
$\varepsilon^2/2+\sup_{|s|\le\varepsilon}|W(s)-W(0)|$.
On $\{H_u>\varepsilon\}$, $|e_u-W(0)|$ is bounded by a constant
independent of $\varepsilon$. Thus the absolute average difference
on $B_R(a)$ is at most
$\varepsilon^2/2+\sup_{|s|\le\varepsilon}|W(s)-W(0)|$
plus a constant times
$|\{H_u>\varepsilon\}\cap B_R(a)|/|B_R|$.
First let $R\to\infty$ using \eqref{general:eq:sublinear-exception},
then let $\varepsilon\downarrow0$. This proves
\eqref{general:eq:centered-density} in alternative (i).

Now suppose $0\notin\mathcal T_\infty(u)$.
For some $\eta>0$ one has $\sup_{B_1(x)}|u|\ge\eta$
for all $|x|$ sufficiently large. Otherwise there are $x_j$ with $|x_j|>j$ and
$\sup_{B_1(x_j)}|u|<1/j$. A subsequential $C^2_{\rm loc}$ limit $v$
of $u(x_j+\cdot)$ vanishes on $B_1$.
Writing $-\Delta v=a(x)v$ with
$a(x)=\int_0^1f'(tv(x))\dd t$ gives a bounded coefficient, so
unique continuation would give $v\equiv0$. For fixed $L\ge1$, use Lemma~\ref{general:lem:large-profile} with
tolerance $0<\varepsilon<\eta$. Increase the radius $r_0$ in
\eqref{general:eq:local-profile} to ensure
$\sup_{B_1(x)}|u|\ge\eta$ for $|x|\ge r_0$.
Since $L\ge1$ and $\varepsilon<\eta$, the approximating function
at every centre satisfying the hypotheses of \eqref{general:eq:local-profile}
belongs to $\mathcal F$. For every $v\in\mathcal F$,
$\int_{B_L}e_v\le\pi L^2\sigma_W$ by $g'=\sqrt{2W(g)}$ and the bound $\pi L^2$ for cross-sectional areas. The map $(s,p)\mapsto |p|^2/2+W(s)$ is Lipschitz on
$[-1,1]\times\overline B_M$ for any $M$ bounding
$\|\nabla u\|_\infty$ and $\sup_{v\in\mathcal F}\|\nabla v\|_\infty$.
Hence local $C^1$ approximation with error $\varepsilon$
bounds $|e_u(x+y)-e_v(y)|$ by $C_6\varepsilon$ for $y\in B_L$.
Repeating the Fubini argument in
Lemma~\ref{general:lem:sublinear-K}, now for $e_u$, yields
\[
\limsup_{R\to\infty}\sup_{a\in\R^3}
      \frac{E(u;B_R(a))}{|B_R|}
\le\frac{3\sigma_W}{4L}+C_6\varepsilon .
\]
Here $C_6$ is independent of $L,\varepsilon$.
Letting $\varepsilon\downarrow0$ and then $L\to\infty$ proves \eqref{general:eq:wells-density}.

For the quadratic lower bound at zeros, we first estimate the energy density in terms of the distance from the zero set. Fix $R_2$ so that
$u$ is stable outside $\overline B_{R_2}$, and put
$K_0=Z_u\cup\overline B_{R_2}$ and
$d(x)=\operatorname{dist}(x,K_0)$.
If $d(x_j)\to\infty$, the translates about $x_j$ have
constant sign on every fixed ball for large $j$.
Every $C^2_{\rm loc}$ subsequential limit $v$ is stable.
On every fixed ball, the translates have constant sign for large $j$;
hence $v\ge0$ on $\R^3$ or $v\le0$ on $\R^3$.
By Lemma~\ref{general:lem:translation-stable-one-sign},
$v\equiv-1$, $v\equiv0$ or $v\equiv1$.
The assumption $0\notin\mathcal T_\infty(u)$ excludes $v\equiv0$. Consequently $|u|\to1$ uniformly as $d(x)\to\infty$.
Since $W''(\pm1)=2$ and $W'(\pm1)=0$, choose $L_0$ so that
for $d(x)>L_0$ the values of $u(x)$ are sufficiently close to
one of $\pm1$. On $\{x:d(x)>L_0\}$ put $w=1-|u|$ and
$c(x)=-\operatorname{sgn}(u(x))W'(u(x))/(1-|u(x)|)$.
By continuity of $W''$ at the wells and the mean value theorem,
$1\le c(x)\le3$. On each sign region, \eqref{general:eq:pde}
then gives $\Delta w=c(x)w$.
For $d(x)>L_0+1$, set $r=d(x)-L_0-1$.
Every $y\in B_r(x)$ has $d(y)>L_0$, by the Lipschitz property of
$d$. In $B_r(x)$, let $b(y)=2r\sinh|y-x|/(|y-x|\sinh r)$,
with value $b(x)=2r/\sinh r$. Then $\Delta b=b$ and $b=2$
on $\partial B_r(x)$. Since $(-\Delta+1)(w-b)\le0$ and
$w-b\le0$ on the boundary, the maximum principle gives
$w(x)\le 2r/\sinh r$. Interior gradient estimates on unit balls give an exponential bound in $d(x)$ for $|\nabla u(x)|$, after changing the constants. Taylor's formula at the wells thus gives
\[\label{general:eq:phase-energy}
e_u(x)\le C_7\exp(-C_8 d(x))\quad\text{for }x\in\R^3,
\]
where the remaining bounded values of $d$ are covered
by enlarging $C_7$.

Suppose that $Z_u$ is bounded, including the case $Z_u=\varnothing$.
Then $K_0\subset B_M$ for some $M>0$ and
$d(x)\ge|x|/2$ for $|x|\ge2M$. By \eqref{general:eq:phase-energy},
$\int_{\R^3}e_u\dd x<\infty$.
Thus $R^{-2}E(u;B_R)\to0$ as $R\to\infty$.
Since $R^{-2}E(u;B_R)$ is nonnegative and nondecreasing by
Lemma~\ref{general:lem:monotonicity}, $E(u;B_R)=0$ for every $R>0$.
This contradicts $W(u)>0$. Hence $Z_u$ is unbounded. Choose $s_0>0$ with $W(s)\ge W(0)/2$ for $|s|\le s_0$,
and $0<r_*<1$ with $r_*\|\nabla u\|_\infty\le s_0$.
For every $x\in Z_u$ and $y\in B_{r_*}(x)$, we have
$|u(y)|\le s_0$, so
$E(u;B_1(x))\ge |B_{r_*}|W(0)/2=:C_9>0$. Thus
\[\label{general:eq:local-nodal-lower}
E(u;B_s(x))\ge C_9s^2
\quad\text{for }s\ge1,\ x\in Z_u
\]
by \eqref{general:eq:monotone}.

Fix $L\ge1$ and a small approximation tolerance
$\varepsilon>0$. Use Lemma~\ref{general:lem:large-profile} and the
exclusion of the zero function from $\mathcal T_\infty(u)$. Applying the packing estimate for the exceptional centres, there is a family of fixed-radius
closed balls, including a cover of $\overline B_{R_2}$,
whose centres have count $o(S)$ in $B_S(x)$ uniformly
in $x$, such that all points outside these balls satisfy
\eqref{general:eq:local-profile} with approximating function in
$\mathcal F$.
There is a number $S=S(L,\varepsilon)$ such that every
$x\in Z_u$ has a point $y\in Z_u\cap B_S(x)$ outside
these balls. Suppose otherwise for arbitrarily large $S$.
For such $x$, $K_0\cap B_S(x)$ is covered by the balls of the
chosen family that meet $B_S(x)$. If $a_*$ is their fixed radius,
the centres of these balls lie in $B_{S+a_*}(x)$.
Their number is $o(S)$ as $S\to\infty$, uniformly in $x$. For $p\in B_{S/2}(x)$, any point of $K_0$
outside $B_S(x)$ has distance at least $S/2$ from $p$.
Consequently $\exp(-C_8d(p))$ is bounded by
$\exp(-C_8S/2)$ plus the sum of
$\exp(-C_8\operatorname{dist}(p,B))$ over the covering
balls $B$. For a covering ball $B=\overline B_{a_*}(z)$,
$\int_{\R^3}e^{-C_8\operatorname{dist}(p,B)}\dd p
=4\pi\int_0^\infty t^2e^{-C_8\max\{t-a_*,0\}}\dd t<\infty$,
independent of $z$. Integrating
\eqref{general:eq:phase-energy} would give
$E(u;B_{S/2}(x))=o(S)+O(S^3e^{-C_8S/2})$.
For $S\ge2$ and $x\in Z_u$, \eqref{general:eq:local-nodal-lower}
gives $E(u;B_{S/2}(x))\ge C_9 S^2/4$, contradicting the estimate
$o(S)+O(S^3\mathrm e^{-C_8 S/2})$ as $S\to\infty$.
The existence of a uniform $S$ follows.

Since $u(y)=0$ and $\varepsilon<1/2$, the approximating function in $\mathcal F$ has the form $g(e\cdot x+b)$ with $|g(b)|\le\varepsilon$.
Since $g$ is strictly increasing with $g(0)=0$,
$|b|\le\max\{|g^{-1}(-\varepsilon)|,|g^{-1}(\varepsilon)|\}\to0$
uniformly as $\varepsilon\downarrow0$.
For fixed $L$, the $C^1(B_L)$ approximation bounds
$|E(u;B_L(y))-E(g(e\cdot x+b);B_L)|$ by
$C_6\varepsilon|B_L|$ after enlarging $C_6$ if necessary.
Rotational invariance of $B_L$ gives
$E(g(e\cdot x+b);B_L)=E(g(x_3+b);B_L)$.
For fixed $L$, $b\to0$ uniformly in the selected centres as
$\varepsilon\downarrow0$. Uniform continuity of $g$ and $g'$ on
$[-L-1,L+1]$ gives $E(g(x_3+b);B_L)\to E(g(x_3);B_L)$. Dividing by $L^2$ yields
\[
\frac{E(u;B_L(y))}{L^2}
\ge\frac{E(g(x_3);B_L)}{L^2}-o_\varepsilon(1),
\]
uniformly for all the chosen $y$.
For $R>S+L$, the inclusion $B_{R-S}(y)\subset B_R(x)$ and the monotonicity in \eqref{general:eq:monotone} at centre $y$ give
\[
\frac{E(u;B_R(x))}{R^2}\ge
\frac{(R-S)^2}{R^2}\frac{E(u;B_L(y))}{L^2}
\quad\text{for }x\in Z_u.
\]
First take $R\to\infty$ with $S$ fixed, then
$\varepsilon\downarrow0$ and $L\to\infty$.
Since
$L^{-2}E(g(x_3);B_L)
=\pi\int_{-L}^L(1-t^2/L^2)g'(t)^2\dd t\to\pi\sigma_W$,
this proves \eqref{general:eq:uniform-nodal-lower}.

For each integer $j$, take $L=j$ and an approximation tolerance tending to zero. For the chosen $L$ and tolerance, denote the corresponding
selection radius by $S_j$. Since $Z_u$ is unbounded, take
$x_j\in Z_u$ with $|x_j|>S_j+j$. The preceding argument gives
$y_j\in Z_u\cap B_{S_j}(x_j)$ outside the covering balls, so
$|y_j|>j$. The approximating functions have the form $g(e_j\cdot x+b_j)$ with $b_j\to0$ and $e_j\in\sphere^2$. Choose a subsequence with $e_j\to e\in\sphere^2$.
Since the approximation holds on $B_j$ with error tending to zero
and $b_j\to0$, on each fixed ball $u(y_j+\cdot)$ converges in
$C^1$ to $g(e\cdot x)$. The precompactness of translates in
$C^2_{\rm loc}$ gives a further subsequence converging in that
topology to the same function. Since $|y_j|\to\infty$,
$g(e\cdot x)\in\mathcal T_\infty(u)$.
For each fixed $t\in\R$, convergence of $u(y_j+te)$ to $g(t)$
gives $\inf u\le g(t)\le\sup u$. Letting $t\to\pm\infty$
and using $|u|<1$ gives $\sup u=1$ and $\inf u=-1$.
Finally \eqref{general:eq:monotone} ensures a limit of
$R^{-2}E(u;B_R(a))$ at each fixed centre, possibly
infinite. Inclusions between balls of radii
$R-|a-b|$ and $R+|a-b|$ imply equality of the limits
at any fixed $a,b$. Taking $b\in Z_u$ and using
\eqref{general:eq:uniform-nodal-lower} proves the last
assertion in (ii). This completes the proof.
\end{proof}

\section{Dirichlet energy and exterior sign}
Define
\[
D=\int_{\R^3}|\nabla u|^2\dd x,\qquad F(s)=W(0)-W(s).
\]
By \eqref{general:eq:potential}, $W(s)\le W(0)$ for $s\in[-1,1]$, so $F(s)\ge0$ on this interval.

\begin{lemma}\label{general:thm:energy-alternative}
Let $u$ be a bounded classical entire solution of $-\Delta u=f(u)$
in $\R^3$, where $f$ is $C^1$ on a closed interval containing its range.
If $\ind(u)<\infty$, exactly one of the following alternatives holds.
There are $R_1>1$ and $C_1>0$ such that
\[\label{general:eq:finite-energy-alternative}
\int_{\R^3}|\nabla u|^2\dd x<\infty,
\qquad
\int_{|x|>R}|\nabla_\tau u|^2\dd x\le C_1R^{-2}
\quad\text{for }R\ge R_1;
\]
or there are $R_1>1$ and $C_2>0$ such that
\[\label{general:eq:quadratic-alternative}
\int_{R<|x|<\mathrm e R}|\nabla_\tau u|^2\dd x\ge C_2R^2
\quad\text{for }R\ge R_1.
\]
In particular, $\liminf_{R\to\infty}R^{-2}
\int_{B_R}|\nabla u|^2\dd x=0$ implies
$\int_{\R^3}|\nabla u|^2\dd x<\infty$.
\end{lemma}

For the following lemmas and the proof of Lemma~\ref{general:thm:energy-alternative}, $I\subset\R$ is a closed interval,
$f\in C^1(I)$, and $u$ is a bounded entire solution of
$-\Delta u=f(u)$ in $\R^3$ with $u(\R^3)\subset I$.
For $x\ne0$ write $r=|x|$, $u_{\mathrm{rad}}(x)=(x/r)\cdot\nabla u(x)$ and $\nabla_\tau u(x)=\nabla u(x)-(x/r)u_{\mathrm{rad}}(x)$.
Let $g_{\sphere^2}$ be the round metric induced on $\sphere^2$.
The symbol $\nabla_{\sphere^2}$ denotes the gradient on functions
and the covariant derivative on vector fields; $\Delta_{\sphere^2}$
is the Laplace--Beltrami operator. Norms of spherical vectors and
tensors are taken with respect to $g_{\sphere^2}$.
In polar formulas, spherical derivatives of $u$ act on
$\theta\mapsto u(r\theta)$ with $r>0$ fixed.
We write
\[\label{general:eq:polar-energies}
A(r)=\int_{\sphere^2}u_{\mathrm{rad}}(r\theta)^2\dd S(\theta),
\qquad
S(r)=\int_{\sphere^2}|\nabla_{\sphere^2}(u(r\,\cdot))(\theta)|^2\dd S(\theta)
\quad\text{for }r>0.
\]
Thus the radial and tangential contributions to the Dirichlet integral
are respectively $\int_0^\infty r^2A(r)\dd r$ and
$\int_0^\infty S(r)\dd r$.

\begin{lemma}\label{general:lem:weighted-halfline}
Let $\sigma\in C^1((T,\infty))$ be positive and satisfy
\[\label{general:eq:weighted-gap}
\int_T^\infty\sigma\eta^2\dd t
\le\int_T^\infty\sigma\eta'^2\dd t
\quad\text{for }\eta\in C_c^1((T,\infty)).
\]
There exist $T_1>T$ and $C_1>0$ such that exactly one of the following
estimates holds:
\[\label{general:eq:weight-alternative}
\int_t^\infty\sigma(s)\dd s\le C_1\mathrm e^{-2t}
\quad\text{for }t\ge T_1,
\qquad\text{or}\qquad
\int_t^\infty\frac{\dd s}{\sigma(s)}\le C_1\mathrm e^{-2t}
\quad\text{for }t\ge T_1.
\]
\end{lemma}

\begin{proof}
Fix $a>T$ and solve
\[\label{general:eq:weighted-ode}
-(\sigma h')'=\sigma h\ \text{for }t>a,
\qquad h(a)=0,\qquad \sigma(a)h'(a)=1.
\]
We first prove $h>0$ on $(a,\infty)$. If $b>a$ were its first
subsequent zero, positivity on $(a,b)$ and uniqueness for
\eqref{general:eq:weighted-ode} would give $h'(b)<0$. Extend $h|_{(a,b)}$ by zero and denote the extension by
$H$ on $(T,\infty)$. By \eqref{general:eq:weighted-ode},
$\int_T^\infty\sigma(H'^2-H^2)\dd t=0$. Choose a nonnegative smooth function
$\zeta$ supported near $b$, away from $a$, with $\zeta(b)>0$.
Integration by parts gives
\[\label{general:eq:weighted-flux}
\int_T^\infty\sigma(H'\zeta'-H\zeta)\dd t
=\sigma(b)h'(b)\zeta(b)<0.
\]
For $H+\varepsilon\zeta$, the difference between the right- and left-hand sides
of \eqref{general:eq:weighted-gap} is
$2\varepsilon\sigma(b)h'(b)\zeta(b)+
\varepsilon^2\int_T^\infty\sigma(\zeta'^2-\zeta^2)\dd t$.
By \eqref{general:eq:weighted-flux}, the coefficient of $\varepsilon$
is strictly negative, so the quadratic form of $H+\varepsilon\zeta$
is negative for sufficiently small $\varepsilon>0$.
Compactly supported $H^1$ tests are admissible here by approximation,
since $\sigma$ is bounded above and below by positive constants on
their supports. Thus $h(t)>0$ for every $t>a$.

Define $\beta(t)=\sigma(t)h'(t)/h(t)$ for $t>a$. By
\eqref{general:eq:weighted-ode},
\[\label{general:eq:riccati}
\beta'=-\sigma-\frac{\beta^2}{\sigma}
\quad\text{for }t>a.
\]
If $\beta(t)>0$ for every $t>a$, \eqref{general:eq:riccati} gives
$\beta'\le-2\beta$ and $-\beta'\ge\sigma$. For $L>t\ge T_1>a$, integration gives
$\int_t^L\sigma(s)\dd s\le\beta(t)-\beta(L)\le\beta(t)$ and
$\beta(t)\le\beta(T_1)\mathrm e^{-2(t-T_1)}$.
Letting $L\to\infty$ gives
$\int_t^\infty\sigma(s)\dd s\le C_1\mathrm e^{-2t}$ with
$C_1=\beta(T_1)\mathrm e^{2T_1}$. Otherwise $\beta$ is negative on some half-line, since
\eqref{general:eq:riccati} makes it strictly decreasing. Put $d=-\beta>0$
on that half-line. Then
\[\label{general:eq:reciprocal-weight}
d'=\sigma+\frac{d^2}{\sigma}\ge2d,
\qquad
\left(\frac1d\right)'\le-\frac1\sigma
\quad\text{for }t\ge T_1.
\]
By \eqref{general:eq:reciprocal-weight},
$d(t)\ge d(T_1)\mathrm e^{2(t-T_1)}$ and
$\int_t^L\sigma(s)^{-1}\dd s\le d(t)^{-1}-d(L)^{-1}\le d(t)^{-1}$.
Letting $L\to\infty$ yields the second estimate in
\eqref{general:eq:weight-alternative}, with
$C_1=\mathrm e^{2T_1}/d(T_1)$.
Finally, Cauchy--Schwarz gives
$(L-t)^2\le(\int_t^L\sigma)(\int_t^L\sigma^{-1})$ for $L>t$.
If both integrals in \eqref{general:eq:weight-alternative} were finite,
the right-hand side would remain bounded as $L\to\infty$, a contradiction. Thus precisely one
alternative holds.
\end{proof}

\begin{lemma}\label{general:lem:angular-total}
Suppose that $u$ is stable outside a ball. If
$\int_a^\infty S(r)\dd r<\infty$ for some $a>0$, then
$\int_{\R^3}|\nabla u|^2\dd x<\infty$.
\end{lemma}

\begin{proof}
Increase $a$ so that $u$ is stable on $\{|x|>a\}$.
Let $P$ be an antiderivative of $f$ on $I$ and set
\[\label{general:eq:spherical-hamiltonian}
\mathcal H(r)=\frac12A(r)-\frac{S(r)}{2r^2}
+\int_{\sphere^2}P(u(r\theta))\dd S(\theta)
\quad\text{for }r>a.
\]
Differentiating \eqref{general:eq:spherical-hamiltonian} and using
$\partial_r u_{\mathrm{rad}}+2u_{\mathrm{rad}}/r+r^{-2}\Delta_{\sphere^2}u+f(u)=0$ gives
\[\label{general:eq:hamiltonian-derivative}
\mathcal H'(r)=-\frac{2A(r)}r+\frac{S(r)}{r^3}
\quad\text{for }r>a.
\]
The gradient of $u$ is uniformly bounded by interior estimates on
unit balls. Since $S(r)/r^2=\int_{\sphere^2}|\nabla_\tau u(r\theta)|^2\dd S(\theta)$,
we have $S(r)/r^2\le4\pi\|\nabla u\|_\infty^2$. Also $P(u)$ is bounded
on the bounded range of $u$. These bounds and $A(r)\ge0$ give a uniform
lower bound for $\mathcal H(r)$ on $r>a$. Since $\int_a^\infty S(r)\dd r$
is finite, integration of \eqref{general:eq:hamiltonian-derivative} yields
\[\label{general:eq:radial-weighted-initial}
\int_a^\infty\frac{A(r)}r\dd r<\infty.
\]

Define $L_u=-\Delta-f'(u)$. Differentiation of the polar equation gives
\[\label{general:eq:polar-jacobi}
L_u(u_{\mathrm{rad}})=-\frac{2u_{\mathrm{rad}}}{r^2}-\frac2{r^3}\Delta_{\sphere^2}u
\quad\text{for }r>a.
\]
Let $\eta\in C_c^{0,1}((a,\infty))$ and define
$\widehat\eta(x)=\eta(|x|)$ for $|x|>a$, extended by zero on $\overline B_a$.
Test \eqref{general:eq:polar-jacobi} with $u_{\mathrm{rad}}\widehat\eta^2$.
Using $\int_{\sphere^2}u_{\mathrm{rad}}\Delta_{\sphere^2}u\dd S(\theta)=-S'/2$
and integrating in $r$, exterior stability applied to
$u_{\mathrm{rad}}\widehat\eta$ gives
\[\label{general:eq:polar-stability}
\begin{split}
0\le Q_u(u_{\mathrm{rad}}\widehat\eta)
={}&\int_a^\infty A(r)(r^2\eta'^2-2\eta^2)\dd r\\
&+\int_a^\infty S(r)
\left(\frac{\eta^2}{r^2}-\frac{2\eta\eta'}r\right)\dd r
\end{split}
\quad\text{for }\eta\in C_c^{0,1}((a,\infty)).
\]
Local elliptic estimates give $u\in W^{3,p}_{\mathrm{loc}}$ for
every $1<p<\infty$, which justifies the weak differentiation leading to \eqref{general:eq:polar-jacobi} and the test $u_{\mathrm{rad}}\widehat\eta^2$ under $f\in C^1$.

Choose a smooth function $\chi$ equal to zero near $[0,a]$ and to
one on $[2a,\infty)$. For $R>2a$, define
\[\label{general:eq:decaying-cutoff}
m_R(r)=
\begin{cases}
r,&\text{for }0<r\le R,\\
R^{3/2}r^{-1/2},&\text{for }r\ge R.
\end{cases}
\]
First use $\eta=\chi m_R\vartheta_{R_2}$ in
\eqref{general:eq:polar-stability}, where $R_2>2R$, $\vartheta_{R_2}=1$ on
$[0,R_2]$, $\vartheta_{R_2}=0$ on $[2R_2,\infty)$ and
$|\vartheta_{R_2}'|\le C_1/R_2$. For fixed $R$, the errors on $[R_2,2R_2]$
are bounded by
\[\label{general:eq:outer-errors}
C_2R^3\int_{R_2}^{2R_2}\frac{A(r)}r\dd r
+C_2R^3\int_{R_2}^{2R_2}\frac{S(r)}{r^3}\dd r
\to0\quad\text{as }R_2\to\infty.
\]
For fixed $R$, the integral of $A(r)/r$ over $[R_2,2R_2]$
tends to zero by \eqref{general:eq:radial-weighted-initial}.
Since $S\ge0$ and $\int_a^\infty S(r)\dd r<\infty$,
$\int_{R_2}^{2R_2}S(r)r^{-3}\dd r\le
R_2^{-3}\int_a^\infty S(r)\dd r\to0$ as $R_2\to\infty$. On $[2a,R]$ the integrand
in \eqref{general:eq:polar-stability} is $-r^2A-S$; on $[R,\infty)$
it is $-7R^3A/(4r)+2R^3S/r^3$. On $[a,2a]$, the test equals $r\chi(r)$ for every $R>2a$ and
$R_2>2R$, so both terms in \eqref{general:eq:polar-stability}
on this interval are independent of $R,R_2$. Passing to the limit
in the right-hand sides of the compact-test identities as
$R_2\to\infty$, we obtain
\[\label{general:eq:full-energy-bound}
\begin{split}
\int_{2a}^R(r^2A+S)\dd r
+\frac74R^3\int_R^\infty\frac A r\dd r
&\le C_3+2R^3\int_R^\infty\frac S{r^3}\dd r\\
&\le C_3+2\int_R^\infty S\dd r
\end{split}
\quad\text{for }R>2a.
\]
Dropping $\frac74R^3\int_R^\infty A(r)/r\dd r$ from the left of
\eqref{general:eq:full-energy-bound} and using $\int_a^\infty S(r)\dd r<\infty$
bounds $\int_{2a}^R(r^2A+S)\dd r$ uniformly in $R$.
Monotone convergence and regularity of $u$ on $\overline B_{2a}$
then give the assertion, since $\int_{\R^3}|\nabla u|^2\dd x
=\int_0^\infty(r^2A+S)\dd r$.
\end{proof}

\begin{proof}[Proof of Lemma~\ref{general:thm:energy-alternative}]
Put $t=\log r$ and $w(t,\theta)=\mathrm e^{t/2}u(\mathrm e^t\theta)$.
By Lemma~\ref{lem:stable}, choose $T$ so that $u$ is stable for
$r>\mathrm e^T$. Direct differentiation and the substitution
$\xi(r\theta)=r^{-1/2}\psi(\log r,\theta)$ give
\[\label{general:eq:cylinder-equation}
-w_{tt}-\Delta_{\sphere^2}w+\frac14w
=\mathrm e^{5t/2}f(\mathrm e^{-t/2}w)
\quad\text{for }(t,\theta)\in(T,\infty)\times\sphere^2.
\]
Define $c(t,\theta)=1/4-\mathrm e^{2t}f'(u(\mathrm e^t\theta))$ for $(t,\theta)\in(T,\infty)\times\sphere^2$.
In terms of $\psi$, the stability inequality is
\[\label{general:eq:cylinder-stability}
Q_{\mathrm{cyl}}(\psi):=
\int_{(T,\infty)\times\sphere^2}
\bigl(|\psi_t|^2+|\nabla_{\sphere^2}\psi|^2+c\psi^2\bigr)
\dd t\dd S(\theta)\ge0
\]
for every compactly supported $H^1$ function $\psi$ on the cylinder.
The radial derivative of $\xi$ is
$r^{-3/2}(\psi_t-\psi/2)$ and the spherical part of its Euclidean
gradient has length $r^{-3/2}|\nabla_{\sphere^2}\psi|$.
Since $r^2\dd r=r^3\dd t$, the cross term
$-\int\psi_t\psi\dd t\dd S$ vanishes by compact support in $t$.

Set $Y_w=\nabla_{\sphere^2}w$, $q_{\mathrm{cyl}}=|Y_w|$ and
$\sigma(t)=\int_{\sphere^2}q_{\mathrm{cyl}}(t,\theta)^2\dd S(\theta)$ for $t>T$.
Commuting the angular gradient through \eqref{general:eq:cylinder-equation}
uses $\operatorname{Ric}_{\sphere^2}=g_{\sphere^2}$ and yields
$-(Y_w)_{tt}-\Delta^{\mathrm{rough}}_{\sphere^2}Y_w+(c+1)Y_w=0$.
Here $\Delta^{\mathrm{rough}}$ is the trace of the second covariant
derivative on tangent vector fields. Testing the equation for $Y_w$ with $Y_w\eta^2$ and comparing with
\eqref{general:eq:cylinder-stability} for $q_{\mathrm{cyl}}\eta$ gives
\[\label{general:eq:angular-bochner}
\begin{split}
0\le Q_{\mathrm{cyl}}(q_{\mathrm{cyl}}\eta)
={}&\int_T^\infty\sigma\eta'^2\dd t\\
&-\int_{(T,\infty)\times\sphere^2}(q_{\mathrm{cyl}}^2+K_{\mathrm{cyl}})\eta^2\dd t\dd S(\theta)
\end{split}
\quad\text{for }\eta\in C_c^1((T,\infty)),
\]
where the following identity and inequality hold almost everywhere on
$(T,\infty)\times\sphere^2$:
\[\label{general:eq:kato-terms}
\begin{aligned}
K_{\mathrm{cyl}}={}&|(Y_w)_t|^2-|(q_{\mathrm{cyl}})_t|^2\\
&+|\nabla_{\sphere^2}Y_w|^2-|\nabla_{\sphere^2}q_{\mathrm{cyl}}|^2\ge0.
\end{aligned}
\]
The function $q_{\mathrm{cyl}}=|Y_w|$ is locally Lipschitz.
Where $Y_w\ne0$, differentiation gives
$\partial_t q_{\mathrm{cyl}}=\langle Y_w,(Y_w)_t\rangle/|Y_w|$
and, for each unit tangent vector $e$,
$\partial_e q_{\mathrm{cyl}}=\langle Y_w,\nabla_eY_w\rangle/|Y_w|$.
Cauchy--Schwarz gives \eqref{general:eq:kato-terms} there;
on $\{Y_w=0\}$ the weak derivatives of $q_{\mathrm{cyl}}$ vanish almost everywhere. Thus \eqref{general:eq:angular-bochner} holds also
where $q_{\mathrm{cyl}}=0$ and proves \eqref{general:eq:weighted-gap} for $\sigma$.

If $\sigma(a)=\sigma(b)=0$ for $T<a<b$, then $Y_w$ and $q_{\mathrm{cyl}}$ have
zero traces at $t=a$ and $t=b$ on $(a,b)\times\sphere^2$.
Test the vector equation for $Y_w$ with the zero extension of
$Y_w|_{(a,b)\times\sphere^2}$ and apply \eqref{general:eq:cylinder-stability}
to the zero extension of $q_{\mathrm{cyl}}|_{(a,b)\times\sphere^2}$. We obtain
$0\le-\int_{(a,b)\times\sphere^2}(q_{\mathrm{cyl}}^2+K_{\mathrm{cyl}})\dd t\dd S(\theta)$.
Since $K_{\mathrm{cyl}}\ge0$ and $Y_w$ is continuous,
$\sigma(t)=0$ for every $t\in[a,b]$.
If $\{t>T:\sigma(t)=0\}$ is unbounded above, fix $a>T$ with
$\sigma(a)=0$. For each $t>a$, choose $b>t$ with $\sigma(b)=0$.
The inequality obtained by testing with the zero extensions on
$(a,b)\times\sphere^2$ gives $\sigma=0$ on $[a,b]$,
and hence $\sigma(t)=0$.
If the zero set is bounded above (or empty), $\sigma(t)>0$
for every sufficiently large $t$.

If $\sigma$ vanishes on a half-line, then $\nabla_\tau u=0$
for all sufficiently large $|x|$. Thus $\int_{\R^3}|\nabla_\tau u|^2\dd x<\infty$ and
$\int_{|x|>R}|\nabla_\tau u|^2\dd x=0$ for sufficiently large $R$. If $\sigma$ is positive
on a half-line, apply Lemma~\ref{general:lem:weighted-halfline} after increasing $T$. Since $\sigma(t)=\mathrm e^t S(\mathrm e^t)$ and
$\int_{R<|x|<\rho}|\nabla_\tau u|^2\dd x=\int_R^\rho S(r)\dd r$,
the substitution $r=\mathrm e^t$ gives
\[\label{general:eq:angular-change}
\int_{R<|x|<\rho}|\nabla_\tau u|^2\dd x
=\int_{\log R}^{\log\rho}\sigma(t)\dd t
\quad\text{for }\mathrm e^T<R<\rho.
\]
The bound $\int_t^\infty\sigma(s)\dd s\le C_1\mathrm e^{-2t}$ in
\eqref{general:eq:weight-alternative} and \eqref{general:eq:angular-change} give
$\int_{|x|>R}|\nabla_\tau u|^2\dd x\le C_1R^{-2}$ for sufficiently large $R$. If $\sigma$ vanishes on a half-line or the first estimate in
\eqref{general:eq:weight-alternative} holds, Lemma~\ref{general:lem:angular-total}
gives $\int_{\R^3}|\nabla u|^2\dd x<\infty$ as asserted in
\eqref{general:eq:finite-energy-alternative}.
For the second estimate in \eqref{general:eq:weight-alternative},
Cauchy--Schwarz yields
\[\label{general:eq:angular-lower}
1\le\left(\int_t^{t+1}\sigma(s)\dd s\right)
\left(\int_t^{t+1}\sigma(s)^{-1}\dd s\right)
\le C_1\mathrm e^{-2t}\int_t^{t+1}\sigma(s)\dd s
\quad\text{for }t\ge T_1.
\]
Combining \eqref{general:eq:angular-change} and
\eqref{general:eq:angular-lower} proves \eqref{general:eq:quadratic-alternative}.
The alternatives are mutually exclusive: \eqref{general:eq:finite-energy-alternative} bounds the annular integral by $C_1R^{-2}$, whereas \eqref{general:eq:quadratic-alternative} bounds it below by $C_2R^2$.
Applying \eqref{general:eq:quadratic-alternative} at radius $R/\mathrm e$
gives $R^{-2}\int_{B_R}|\nabla u|^2\dd x\ge C_2\mathrm e^{-2}$ for large $R$,
which proves the final assertion.
\end{proof}

\begin{proposition}\label{general:prop:finite-energy-limit}
Under \eqref{general:eq:potential}, every solution of \eqref{general:eq:pde} with
finite Dirichlet energy satisfies
\[\label{general:eq:finite-energy-limit}
u\in L^6(\R^3)\cap\mathcal D^{1,2}(\R^3),\qquad
\lim_{R\to\infty}\sup_{|x|>R}|u(x)|=0.
\]
If, in addition, $\ind(u)<\infty$, then $W''(0)=0$.
\end{proposition}

\begin{proof}
Sobolev--Poincar\'e on balls gives a constant $C_1$, independent of
$R$, such that
\[\label{general:eq:mean-sobolev}
\left(\int_{B_R}|u-u_{B_R}|^6\dd x\right)^{1/3}
\le C_1\int_{B_R}|\nabla u|^2\dd x,
\qquad
u_{B_R}=\frac1{|B_R|}\int_{B_R}u\dd x
\quad\text{for }R>0.
\]
Since $|u_{B_R}|\le1$, choose $R_j\to\infty$ such that
$u_{B_{R_j}}\to a\in[-1,1]$. For each fixed $r>0$, Fatou's lemma
and \eqref{general:eq:mean-sobolev} give
$(\int_{B_r}|u-a|^6\dd x)^{1/3}\le
C_1\int_{\R^3}|\nabla u|^2\dd x$. Letting $r\to\infty$ by monotone convergence gives
$\|u-a\|_{L^6(\R^3)}^2\le C_1D$, so $u-a\in L^6(\R^3)$.

Interior estimates on unit balls give a uniform bound for
$|\nabla u|$. If $u$ failed to converge uniformly to $a$ at
infinity, there would be $\varepsilon>0$ and a sequence $(x_j)$ in $\R^3$
with $|x_j|\to\infty$ and $|u(x_j)-a|\ge\varepsilon$.
With $M=1+\|\nabla u\|_{L^\infty(\R^3)}$ and $r_1=\varepsilon/(2M)$,
the gradient bound gives $|u(x)-a|\ge\varepsilon/2$ for
$x\in B_{r_1}(x_j)$ and every $j$.
An escaping sequence admits a subsequence with pairwise disjoint
$B_{r_1}(x_j)$. Each ball contributes at least
$|B_{r_1}|(\varepsilon/2)^6$ to $\int|u-a|^6$, contradicting finiteness.
Hence $u(x)\to a$ uniformly as $|x|\to\infty$.
For any sequence $x_j\in\R^3$ with $|x_j|\to\infty$,
the functions $u(x_j+\cdot)$ converge locally uniformly to $a$.
For $\zeta\in C_c^\infty(\R^3)$, passing to the limit in
$-\int u(x_j+y)\Delta\zeta(y)\dd y=\int f(u(x_j+y))\zeta(y)\dd y$
gives $0=f(a)\int\zeta$. Hence $f(a)=0$, and
\eqref{general:eq:potential} gives $a\in\{-1,0,1\}$.

Suppose $a=1$ or $a=-1$ and put $h=|u-a|$.
The strict bound in \eqref{general:eq:pde} makes $h$ a positive $C^2$
function. Set $c(x)=W'(u(x))/(u(x)-a)$. By $W''(a)=2$,
$\Delta h=c(x)h$ and $c(x)\to2$ as $|x|\to\infty$.
Choose $R_1$ such that $c(x)\ge1$ for $|x|\ge R_1$ and
$C_2>0$ such that $h(x)\le C_2\mathrm e^{-R_1}/R_1$ on $\partial B_{R_1}$.
Comparison for $-\Delta+1$ gives
\[\label{general:eq:well-decay}
0<h(x)\le C_2\frac{\mathrm e^{-|x|}}{|x|}
\quad\text{for }|x|\ge R_1.
\]
Indeed, $(-\Delta+1)h=(1-c)h\le0$ outside $\overline B_{R_1}$,
and both $h$ and the comparison function tend to zero at infinity.
For $\varepsilon>0$, choose an outer radius $L$ so large that $h\le\varepsilon$
on $\partial B_L$. The function
$h-C_2\mathrm e^{-|x|}/|x|-\varepsilon$ is nonpositive on both boundary spheres
and satisfies $(-\Delta+1)(h-C_2\mathrm e^{-|x|}/|x|-\varepsilon)\le0$.
Apply the maximum principle in the annulus, then let $L\to\infty$
and $\varepsilon\downarrow0$.
On unit balls at large $|x|$, interior estimates for
$\Delta h=c(x)h$ and \eqref{general:eq:well-decay} give
$|\nabla u(x)|=|\nabla h(x)|\le C_4\mathrm e^{-|x|}/|x|$.
Since $W(a)=W'(a)=0$, Taylor's formula gives $W(u)\le C_5 h^2$.
Consequently, $|\nabla u|^2$ and $W(u)$ are integrable outside
$B_{R_1+2}$. Continuity of both integrands on $\overline B_{R_1+2}$
also gives integrability on this ball.

\revision{The Pohozaev identity~\cite{Pohozaev} follows here by multiplying
\eqref{general:eq:pde} by $x\cdot\nabla u$ and integrating by parts:}
\[\label{general:eq:pohozaev-well}
\frac12\int_{B_R}|\nabla u|^2\dd x
+3\int_{B_R}W(u)\dd x
=R\int_{\partial B_R}\bigl(e_u-u_{\mathrm{rad}}^2\bigr)\dd S
\quad\text{for }R>0.
\]
The bounds on $h$, $|\nabla u|$ and $W(u)$ above give
$R\int_{\partial B_R}|e_u-u_{\mathrm{rad}}^2|\dd S\le C_6 R\mathrm e^{-2R}$
for large $R$, so the right-hand side of \eqref{general:eq:pohozaev-well}
tends to zero.
Since $|\nabla u|^2\ge0$ and $W(u)\ge0$, the identity would imply
$u\equiv a\in\{-1,1\}$, contrary to $|u|<1$. Hence $a=0$.

The estimates $u\in L^6(\R^3)$ and $\nabla u\in L^2(\R^3)$ give $u\in\mathcal D^{1,2}(\R^3)$. Suppose now that $\ind(u)<\infty$.
If $f'(0)>0$, uniform convergence to zero
would give $f'(u)\ge C_3>0$ outside $\overline B_{R_2}$ for some $R_2>0$.
For nonzero $\xi\in C_c^\infty(B_1)$, choose $L$ so large that
$L\int|\nabla\xi|^2-C_3 L^3\int\xi^2<0$.
If $B_L(y)\subset\R^3\setminus\overline B_{R_2}$,
the test $\xi((x-y)/L)$ satisfies
$Q_u(\xi((\cdot-y)/L))\le L\int|\nabla\xi|^2-C_3L^3\int\xi^2<0$.
One can choose arbitrarily many pairwise disjoint balls $B_L(y)$ in
$\R^3\setminus\overline B_{R_2}$. The corresponding tests span a
negative definite subspace by disjointness of their supports,
contradicting finite Morse index as in Lemma~\ref{lem:stable}.
Thus $f'(0)\le0$. Since \eqref{general:eq:potential} gives $f'(0)\ge0$,
we obtain $W''(0)=-f'(0)=0$.
\end{proof}
For $0<\delta<1$, define
\[
I_+(\delta)=\int_0^\delta\frac{f(s)}{s^4}\dd s,\qquad
I_-(\delta)=\int_0^\delta\frac{-f(-s)}{s^4}\dd s .
\]
For $0<\delta_1<\delta_2<1$, both integrands are continuous
on $[\delta_1,\delta_2]$. Their integrals over this interval are finite,
so convergence at zero is independent of the choice of $\delta$. For an exterior solution $v$ define
\[
\lambda_v(R)=
\inf_{\substack{0\ne\xi\in C_c^\infty(\R^3\setminus\overline B_R)}}
\frac{Q_v(\xi)}{\displaystyle\int_{\R^3}|x|^{-2}\xi^2\dd x}
\]
whenever its domain contains $\R^3\setminus\overline B_R$.

\begin{theorem}\label{general:thm:sign}
Assume \eqref{general:eq:potential}.

\begin{enumerate}
\item[(i)] If a nonzero entire solution $u$ of \eqref{general:eq:pde}
has finite Morse index and is nonnegative outside a ball,
then it is strictly positive there, after increasing the
radius if necessary. Moreover,
\[
\lim_{|x|\to\infty}u(x)=0,\qquad
\int_{\R^3}|\nabla u|^2\dd x<\infty,\qquad I_+(\delta)<\infty.
\]
For a nonpositive solution outside a ball, the corresponding
assertions hold with $-u$ and $I_-(\delta)$.

\item[(ii)] There exists a positive solution of $-\Delta v=f(v)$
outside a ball, with $0<v<1$ and $v(x)\to0$ at infinity,
if and only if $I_+(\delta)<\infty$.
If $I_+(\delta)<\infty$, for every $a>0$ there are $R_a>0$
and a positive radial solution $v_a(x)=U_a(|x|)$ on
$\{|x|>R_a\}$ such that
\[\label{general:eq:radial-coulomb}
rU_a(r)\to a,\qquad r^2U_a'(r)\to-a
\quad\text{as }r\to\infty.
\]
It is stable outside a sufficiently large ball and satisfies
\[\label{general:eq:hardy-limit}
\lim_{R\to\infty}\lambda_{v_a}(R)=\frac14 .
\]
The analogous negative exterior solutions are obtained under
$I_-(\delta)<\infty$.
\end{enumerate}
\end{theorem}

The integral condition for positive exterior supersolutions
was established by Alarc\'on, Garc\'ia-Meli\'an and
Quaas~\cite{AGQ}. We give the radial-minimum argument for
necessity and construct radial exterior solutions whose
Jacobi fields are positive. In particular, if both $I_+$
and $I_-$ diverge, every nonzero finite-index solution has
both signs arbitrarily far away.

\begin{proof}[Proof of Theorem~\ref{general:thm:sign}]
Suppose that $u\ge0$ outside $B_b$. Testing the equation
with $(u-1)\eta^2$, for a compactly supported cutoff in
$\R^3\setminus\overline B_b$, gives
$\int\eta^2|\nabla u|^2\le4\int|\nabla\eta|^2$ because
$f(u)(u-1)\le0$. Cutoffs equal to one between a fixed
inner radius and radius $R$, with outer transition on
$R<|x|<2R$, give $\int_{B_R}|\nabla u|^2\le C_1(R+1)$.
Since $R^{-2}\int_{B_R}|\nabla u|^2\le C_1(R+1)/R^2\to0$,
Lemma~\ref{general:thm:energy-alternative} implies $D<\infty$, and
Proposition~\ref{general:prop:finite-energy-limit} gives $u\to0$.
Define $a_u(x)=\int_0^1 f'(tu(x))\dd t$ for $x\in\R^3$.
Then $-\Delta u=a_u u$ with $a_u$ bounded. The Harnack inequality
on the connected exterior domain $\{|x|>b\}$ for $u\ge0$
gives either $u>0$ there or $u\equiv0$ there; in the latter
case unique continuation~\cite{Aronszajn} gives $u\equiv0$
on $\R^3$.

To prove necessity of the integral condition, consider a positive exterior solution $v$ tending to zero at infinity. Set $w(t)=\min_{|x|=1/t}v(x)$ for sufficiently
small $t>0$, and $w(0)=0$. Harmonic radial comparison on
annuli gives concavity of $w$: the function affine in
$|x|^{-1}$ interpolating its boundary minima lies below $v$,
since $-\Delta v=f(v)>0$. If a $C^2$ function $\psi$
touches $w$ from below at $t$, then $\psi(|x|^{-1})$
touches $v$ from below at some point of the corresponding
sphere. Since $\Delta(\psi(|x|^{-1}))=|x|^{-4}\psi''(|x|^{-1})$,
we obtain $-\psi''(t)\ge t^{-4}f(w(t))$.
The inequality for lower touching functions implies the distributional inequality
$-w''\ge t^{-4}f(w)$: on any compact subinterval,
subtract from $w$ a function with second derivative
$-t^{-4}f(w(t))$; the resulting continuous function is
concave by the lower-test characterization of concavity
(which follows by comparison with chords perturbed by
a strictly convex quadratic).

Fix a sufficiently small $t_*>0$ with $w(t_*)>0$.
By $w(t)\to0$ as $t\downarrow0$, choose $t_0<t_*$ with
$w(t_0)<w(t_*)$. Concavity bounds $w'_+(t)$ below by
$(w(t_*)-w(t_0))/(t_*-t_0)>0$ for $0<t<t_0$. Concavity gives
$w(t)\ge tw'_+(t)$. At almost every such $t$,
\[
\frac{f(w(t))w'(t)}{w(t)^4}
\le\frac{-w''_{\mathrm{ac}}(t)}{w'(t)^3}.
\]
Here $w''_{\mathrm{ac}}$ is the density of the absolutely
continuous part of the second derivative measure.
The right-hand side is the density of the absolutely
continuous part of the derivative of the nondecreasing
function $1/(2w'_+(t)^2)$. For $0<\varepsilon<t_1<t_0$, integrating the absolutely continuous
density gives an upper bound of $1/(2w'_+(t_1)^2)$, because the
remaining part of the derivative measure is nonnegative.
The concave function $w$ is locally Lipschitz and strictly increasing
on $(0,t_0)$. Substitution $s=w(t)$ in the left-hand integral yields
$\int_{w(\varepsilon)}^{w(t_1)} f(s)s^{-4}\dd s
\le 1/(2w'_+(t_1)^2)$ for $0<\varepsilon<t_1<t_0$. Letting $\varepsilon\downarrow0$ proves
$I_+(w(t_1))<\infty$.

To construct exterior solutions, fix $a>0$ and let the
parameter $b$ vary in a compact interval contained in
$(0,\infty)$ with $a$ in its interior. Assume $I_+(\delta)<\infty$.
For $m\in C([0,\delta])$ with $1/2\le m\le1$, set
\[
H_m(s)=\int_0^s\frac{\dd\tau}{m(\tau)},\qquad
(\mathcal T_b m)(s)=
\left(1-2b^2\int_0^s\frac{f(\tau)}{H_m(\tau)^4}\dd\tau\right)^{1/2}.
\]
Since $s\le H_m(s)\le2s$, the integral $\int_0^s f(\tau)H_m(\tau)^{-4}\dd\tau$ is bounded by $I_+(s)$. Moreover, for $m,n\in C([0,\delta])$ with $1/2\le m,n\le1$
on $[0,\delta]$ and $0<s\le\delta$,
$|H_m(s)-H_n(s)|\le4s\|m-n\|_\infty$, and hence
$|H_m(s)^{-4}-H_n(s)^{-4}|\le16s^{-4}\|m-n\|_\infty$.
Let $b_*$ be the maximum of the fixed parameter interval.
Since $I_+(\delta)\to0$ as $\delta\downarrow0$, choose $\delta$ so that
$2b_*^2 I_+(\delta)\le3/4$ and $32b_*^2 I_+(\delta)<1$.
By $2b_*^2I_+(\delta)\le3/4$, the argument of the square root
in $(\mathcal T_b m)(s)$ lies in $[1/4,1]$ for $0\le s\le\delta$
and every admissible $b,m$. On $[1/4,1]$, the square root
has Lipschitz constant at most one.
The estimate for $H_m^{-4}-H_n^{-4}$ then gives a contraction
constant at most $32b_*^2 I_+(\delta)$ in the supremum norm.
Thus $\mathcal T_b$ maps the closed set
$\{m\in C([0,\delta]):1/2\le m\le1\}$ into itself and is a strict
contraction, uniformly in $b$. Its fixed point $m_b$
satisfies $m_b(0)=1$. The map $(b,m)\mapsto\mathcal T_b m$ is continuously Fr\'echet differentiable on a neighbourhood of $(b,m_b)$:
the derivatives of the integrands are dominated by
a constant times $f(s)s^{-4}$, and the radicand stays
positive. Since $\|D_m\mathcal T_b(m_b)\|\le32b_*^2I_+(\delta)<1$, the operator
$\mathrm{Id}-D_m\mathcal T_b(m_b)$ on $C([0,\delta])$ is invertible
by the Neumann series. The implicit function theorem applied to
$m-\mathcal T_bm=0$ therefore gives continuous differentiability
of $m_b$ with respect to $b$.
Applying the differentiated fixed-point equation on
$[0,s]$ gives
$\|\partial_bm_b\|_{C([0,s])}\le C_2 I_+(s)$
for $s\le\delta$ after decreasing $\delta$ once more;
indeed the term containing $\partial_bm_b$ has operator
norm at most $C_3I_+(s)<1/2$.

Define $t_b(s)=H_{m_b}(s)/b$, and let $w_b$ be its
inverse. Then $w_b'=b m_b(w_b)$ and differentiation
of the fixed-point equation gives
\[
w_b''(t)=-t^{-4}f(w_b(t))\quad\text{for }0<t<t_b(\delta).
\]
Thus $U_b(r)=w_b(1/r)$ solves the radial equation
$-U_b''-2U_b'/r=f(U_b)$ for sufficiently large $r$.
Since $m_b(0)=1$, $t_b(s)/s\to1/b$ as $s\downarrow0$, and
$w_b(t)/t\to b$. Thus $rU_a(r)=w_a(1/r)/(1/r)\to a$;
also $r^2U_a'(r)=-w_a'(1/r)=-a m_a(w_a(1/r))\to-a$.
These are \eqref{general:eq:radial-coulomb}.
Differentiating $t_b(s)=b^{-1}H_{m_b}(s)$ in $b$ gives
$\partial_bt_b(s)=-b^{-2}H_{m_b}(s)-b^{-1}
\int_0^s m_b(\tau)^{-2}\partial_bm_b(\tau)\dd\tau$.
The bound on $\partial_bm_b$ gives $\partial_bt_b(s)=-s/b^2+o(s)$.
Since $\partial_st_b(s)=1/(b m_b(s))$,
implicit differentiation at $s=w_b(1/r)$ yields
$J_b(r)=\partial_b U_b(r)=-\partial_bt_b(U_b(r))/\partial_st_b(U_b(r))
=(1+o(1))/r$.
On a fixed compact radial interval contained in the domains of $U_{b'}$ for all parameters $b'$ sufficiently close to $b$, differentiating the radial equation with respect to $b$ gives $-J_b''-2J_b'/r=f'(U_b)J_b$.
In particular, $J_a>0$ for sufficiently large $r$ and
integration by parts gives the ground state identity
\[
Q_{v_a}(\xi)=\int J_a^2|\nabla(\xi/J_a)|^2\dd x
\]
for tests supported there. For $\eta=\xi/J_a$, the
one-dimensional Hardy inequality
$\int_0^\infty |\partial_r\eta|^2\dd r\ge
\tfrac14\int_0^\infty r^{-2}\eta^2\dd r$,
integrated over directions, and $rJ_a(r)\to1$
give $\liminf_{R\to\infty}\lambda_{v_a}(R)\ge1/4$.
To obtain the upper bound on the Hardy quotient, take radial tests with
$\eta(r)=r^{1/2}\chi((\log r-T)/L)$, where
$0\ne\chi\in C_c^\infty((0,1))$, $L>0$ and $T>\log R$.
For radial $\eta$, the quotient is
$\int r^2J_a^2|\eta'|^2\dd r/\int r^2J_a^2r^{-2}\eta^2\dd r$,
since the common factor $4\pi$ cancels. The weight $r^2J_a(r)^2$
approaches one uniformly on $r\ge\mathrm e^T$. For fixed $L>0$,
the quotient thus converges as $T\to\infty$ to
$\int|\eta'|^2\dd r/\int r^{-2}\eta^2\dd r$.
With $t=\log r$, integration of the cross term
$\int\chi\chi'=0$ gives $\int|\eta'|^2\dd r/\int r^{-2}\eta^2\dd r$ as
$1/4+L^{-2}\int|\chi'|^2/\int\chi^2$.
The tests $J_a\eta$ are admissible by $H^1$ approximation.
Let $T\to\infty$ and then $L\to\infty$ to prove
\eqref{general:eq:hardy-limit}. Reflection $u\mapsto-u$ replaces
$f(s)$ by $-f(-s)$ and proves the negative case.
\end{proof}

\subsection{Nodal measure and local limits}
Throughout this subsection, $W$ satisfies \eqref{general:eq:potential}, and $u$ solves \eqref{general:eq:pde} with $\ind(u)<\infty$.
\begin{lemma}\label{attached:lem:translation-small-K}
For every $\varepsilon>0$, there are $L>2$ and $\delta>0$
with the following property. If $v:B_L\to(-1,1)$ solves
$-\Delta v=f(v)$, is stable in $B_L$, and satisfies
\[
\int_{B_2}K_v\dd x\le\delta,
\]
then some $v_0\in\mathcal F\cup\{0\}$ satisfies
\[\label{attached:eq:translation-profile-approximation}
\|v-v_0\|_{C^1(B_1)}<\varepsilon.
\]
Here $\|w\|_{C^1(B_1)}=\sup_{B_1}|w|+\sup_{B_1}|\nabla w|$.
\end{lemma}

\begin{proof}
If the statement failed for some $\varepsilon>0$, there would be
stable solutions $v_j:B_j\to(-1,1)$, $j\ge3$, with
$\int_{B_2}K_{v_j}\dd x\le1/j$ and
$\|v_j-v_0\|_{C^1(B_1)}\ge\varepsilon$ for every
$v_0\in\mathcal F\cup\{0\}$.
Interior elliptic estimates and a diagonal subsequence give
$v_j\to v_\infty$ in $C^2_{\mathrm{loc}}(\R^3)$, where
$v_\infty:\R^3\to[-1,1]$ solves $-\Delta v_\infty=f(v_\infty)$.
For every compactly supported smooth test, stability on $B_j$
passes to the limit since $f'(v_j)\to f'(v_\infty)$ uniformly
on the support.
For $x\in B_2$ with $|\nabla v_\infty(x)|>0$,
the formula $\nabla q_{v_\infty}=D^2v_\infty\nabla v_\infty/|\nabla v_\infty|$
and $C^2$ convergence give $K_{v_j}(x)\to K_{v_\infty}(x)$.
By Fatou's lemma and $\int_{B_2}K_{v_j}\le1/j$,
$\int_{B_2\cap\{\nabla v_\infty\ne0\}}K_{v_\infty}=0$. On $\{\nabla v_\infty=0\}\cap B_2$, the weak gradient of
each $\partial_i v_\infty$ vanishes almost everywhere, because
$\partial_i v_\infty=0$ on that set. Thus $D^2v_\infty=0$
and $K_{v_\infty}=0$ almost everywhere there. Thus
$\int_{B_2}K_{v_\infty}=0$.
Lemma~\ref{general:lem:translation-zero-K} gives
$v_\infty\in\mathcal F\cup\{0\}$, contrary to the failure of
\eqref{attached:eq:translation-profile-approximation}.
\end{proof}

\begin{lemma}\label{attached:lem:translation-nodal-measure}
Define the distribution $\mu_u$ by
\[\label{attached:eq:translation-nodal-measure}
\langle\mu_u,\zeta\rangle
=\int_{\R^3}\bigl(|u|\Delta\zeta+|f(u)|\zeta\bigr)\dd x
\quad\text{for }\zeta\in C_c^\infty(\R^3).
\]
Then $\mu_u$ is a nonnegative Radon measure supported on $Z_u$.
On each relatively open subset of $Z_u$ on which $\nabla u\ne0$,
$\dd\mu_u=2|\nabla u|\,\dd\mathcal H^2$.
For every $a>0$ there is $C_1(a)>0$ such that
\[\label{attached:eq:translation-nodal-local-mass}
\mu_u(B_a(x))\le C_1(a)
\quad\text{for }x\in\R^3.
\]
Moreover,
\[\label{attached:eq:translation-nodal-caccioppoli}
\int\eta^2|\nabla u|^2\dd x
\le2\int\eta^2\dd\mu_u+4\int|\nabla\eta|^2\dd x
\quad\text{for }\eta\in C_c^\infty(\R^3).
\]
\end{lemma}

\begin{proof}
Set $\operatorname{sgn}(0)=0$ and
$\operatorname{sgn}(s)=s/|s|$ for $s\ne0$.
For $\Phi_\epsilon(s)=(s^2+\epsilon^2)^{1/2}$ with $\epsilon>0$,
$\Phi_\epsilon''(s)\ge0$ and
$\Delta\Phi_\epsilon(u)=-\Phi_\epsilon'(u)f(u)
+\Phi_\epsilon''(u)|\nabla u|^2$. Letting $\epsilon\downarrow0$ gives
\[
\Delta|u|+\operatorname{sgn}(u)f(u)\ge0
\]
in distributions. Since $\operatorname{sgn}(u)f(u)=|f(u)|$,
\eqref{attached:eq:translation-nodal-measure} gives
$\langle\mu_u,\zeta\rangle\ge0$ for every nonnegative
$\zeta\in C_c^\infty(\R^3)$. The nonnegative distribution $\mu_u$
is therefore a Radon measure. On $\{u\ne0\}$, differentiating $|u|$ gives $\Delta|u|=-|f(u)|$, so $\mu_u$ vanishes there. On a regular nodal patch, choose the normal $\nu=\nabla u/|\nabla u|$
pointing into $\{u>0\}$. The traces of $\partial_\nu|u|$ from
the positive and negative sides are $|\nabla u|$ and $-|\nabla u|$,
respectively. Integration by parts on the two sides therefore gives
$\dd\mu_u=2|\nabla u|\dd\mathcal H^2$ on that patch.

Fix $\chi\in C_c^\infty(B_2)$ with $0\le\chi\le1$ and $\chi=1$ on $B_1$.
For $a>0$, choose the cutoff $\chi((y-x)/a)$; its Laplacian is bounded
by $a^{-2}\|\Delta\chi\|_\infty$ and its support lies in $B_{2a}(x)$. Testing
\eqref{attached:eq:translation-nodal-measure} against
$\chi((\cdot-x)/a)$, and using
the uniform bounds for $u$ and $f(u)$, gives
$\mu_u(B_a(x))\le C_2(a+a^3)$, with $C_2$ independent of $a$
and $x$. Taking $C_1(a)=C_2(a+a^3)$ proves
\eqref{attached:eq:translation-nodal-local-mass}.

Put $\rho=|u|$. Test
$-\Delta\rho=|f(u)|-\mu_u$ with $(\rho-1)\eta^2$.
The test is justified by uniform and local $H^1$
approximation of $\rho$ by smooth mollifications. Since
$\rho=0$ on $\supp\mu_u$, we obtain
\[
\begin{split}
\int\eta^2|\nabla\rho|^2\dd x
+2\int\eta(\rho-1)\nabla\rho\cdot\nabla\eta\dd x
&=\int(\rho-1)|f(u)|\eta^2\dd x
+\int\eta^2\dd\mu_u\\
&\le\int\eta^2\dd\mu_u.
\end{split}
\]
Since $0\le\rho\le1$, Young's inequality gives
$2|\eta(\rho-1)\nabla\rho\cdot\nabla\eta|
\le\eta^2|\nabla\rho|^2/2+2|\nabla\eta|^2$.
Absorb $\frac12\int\eta^2|\nabla\rho|^2\dd x$ into the left-hand side and use
$|\nabla\rho|=|\nabla u|$ almost everywhere.
This proves \eqref{attached:eq:translation-nodal-caccioppoli}.
\end{proof}

\begin{lemma}\label{attached:lem:translation-one-sign}
If $u\ge0$ outside a ball or $u\le0$ outside a ball, then
$\int_{\R^3}|\nabla u|^2\dd x<\infty$.
If instead $\int_{\R^3}|\nabla u|^2\dd x=\infty$, there
are $C_1>0$ and $R_1>0$ such that
\[\label{attached:eq:translation-nodal-annulus}
\mu_u(B_{2\mathrm e R}\setminus\overline B_{R/2})\ge C_1R^2
\quad\text{for }R\ge R_1.
\]
In particular, each of these annuli meets $Z_u$.
\end{lemma}

\begin{proof}
Suppose that $u\ge0$ outside $B_a$. Testing the equation
with $(u-1)\eta^2$, where $\eta$ is supported outside
$\overline B_a$, gives
\[
\int\eta^2|\nabla u|^2\dd x
\le4\int|\nabla\eta|^2\dd x,
\]
because $f(u)(u-1)\le0$ there. A fixed inner cutoff and an
outer cutoff at radius $R$ yield
$\int_{B_R}|\nabla u|^2\dd x\le C_2(R+1)$.
In particular, $R^{-2}\int_{B_R}|\nabla u|^2\dd x\to0$ as
$R\to\infty$, so Lemma~\ref{general:thm:energy-alternative}
gives $\int_{\R^3}|\nabla u|^2\dd x<\infty$.
If $u\le0$ outside $B_a$, testing with $(u+1)\eta^2$ gives
the same estimate because $f(u)(u+1)\le0$ there.

In the infinite-energy case, take a radial cutoff equal to
one on $B_{\mathrm e R}\setminus B_R$, supported in
$B_{2\mathrm e R}\setminus\overline B_{R/2}$, and with
$|\nabla\eta|\le C_3/R$. Lemma~\ref{general:thm:energy-alternative}
and \eqref{attached:eq:translation-nodal-caccioppoli} give
\[
C_4R^2
\le\int\eta^2|\nabla u|^2\dd x
\le2\mu_u(B_{2\mathrm e R}\setminus\overline B_{R/2})+C_5R.
\]
Choose $R_1$ sufficiently large that the preceding estimates hold and $C_5R\le C_4R^2/2$ for $R\ge R_1$. Then \eqref{attached:eq:translation-nodal-annulus} follows with $C_1=C_4/4$.
\end{proof}
\begin{proposition}\label{attached:prop:translation-well-decay}
If $0\notin\mathcal T_\infty(u)$, there are $R_0,C_1,C_2>0$
such that, with
$d(x)=\operatorname{dist}(x,Z_u\cup\overline B_{R_0})$,
\[\label{attached:eq:translation-well-decay}
1-|u(x)|+|\nabla u(x)|+|D^2u(x)|\le C_1\mathrm e^{-C_2d(x)}
\quad\text{for }x\in\R^3.
\]
\end{proposition}

\begin{proof}
Choose $R_0$ so that $u$ is stable outside
$\overline B_{R_0}$. If $d(x_j)\to\infty$, for every $r>0$ one has
$B_r(x_j)\subset\R^3\setminus(Z_u\cup\overline B_{R_0})$
for sufficiently large $j$. After passing to a subsequence, $u(x_j+\cdot)$ converges in
$C^2_{\mathrm{loc}}(\R^3)$ to a stable entire solution $v$.
On each fixed ball, $u(x_j+\cdot)$ has a constant sign for large $j$;
choosing a subsequence according to the sign of $u(x_j)$ gives
either $v\ge0$ or $v\le0$ on $\R^3$.
By Lemma~\ref{general:lem:translation-stable-one-sign} and
$0\notin\mathcal T_\infty(u)$, $v\equiv1$ or $v\equiv-1$. Thus $1-|u(x)|\to0$ uniformly as
$d(x)\to\infty$.

By $W''(\pm1)=2$ and $W'(\pm1)=0$, continuity gives $L>0$
such that $v=1-|u|$ is positive and of class $C^2$ on $\{d>L\}$.
Set $c_0(x)=-\operatorname{sgn}(u(x))W'(u(x))/(1-|u(x)|)$ there.
The mean value theorem and uniform convergence of $|u|$ to one as
$d\to\infty$ give
\[
\Delta v=c_0(x)v,\qquad 1\le c_0(x)\le3
\quad\text{on }\{d>L\}.
\]
For $d(x)>L+2$, the ball of radius
$r=d(x)-L-1$ centred at $x$ lies in $\{d>L\}$. Compare $v$ on $B_r(x)$ with the solution $b$ of
$\Delta b=b$ having boundary value $2$.
By $(-\Delta+1)v\le0$ and the maximum principle,
\[
v(x)\le b(x)=\frac{2r}{\sinh r}\le C_1\mathrm e^{-r/2}.
\]
On $\{d\le L+2\}$, $v\le1$ and the exponential factor
$\mathrm e^{-d/2}$ is bounded below by $\mathrm e^{-(L+2)/2}$.
Increasing $C_1$ gives $v(x)\le C_1\mathrm e^{-d(x)/2}$ on $\R^3$.

For $d(x)>L+3$, the distance $d(y)$ satisfies
$d(y)\ge d(x)-1$ for $y\in B_1(x)$. Interior $W^{2,p}$ estimates,
with $p>3$, for $\Delta v=c_0v$ and Sobolev embedding therefore give
$|\nabla v(x)|\le C_3\mathrm e^{-C_2d(x)}$, after choosing
$C_2>0$ sufficiently small. Since $f\in C^1$ with bounded derivative,
the $C^{0,\alpha}(B_{1/2}(x))$ norm of $f(u)$ is bounded by $C_4\mathrm e^{-C_2d(x)}$ for each fixed $0<\alpha<1$ and sufficiently large $d(x)$. Interior Schauder
estimates \cite{GT} give the bound for $|D^2u|$.
This proves \eqref{attached:eq:translation-well-decay}.
\end{proof}

\begin{corollary}\label{attached:prop:translation-centered-front}
If $0\notin\mathcal T_\infty(u)$, there are
$x_j\in Z_u$, $|x_j|\to\infty$, and $e\in\sphere^2$
such that
\[\label{attached:eq:translation-centered-front}
u(x_j+\cdot)\to g(e\cdot x)
\quad\text{in }C^2_{\mathrm{loc}}(\R^3).
\]
Consequently,
\[
\sup_{\R^3}u=1,\qquad\inf_{\R^3}u=-1.
\]
\end{corollary}

\begin{proof}
By the second alternative of Theorem~\ref{general:thm:macro}, there is a sequence $|y_j|\to\infty$ such that $u(y_j+\cdot)\to g(e\cdot x)$ locally in $C^2$. For every fixed $\varepsilon>0$, $g(-\varepsilon)<0<g(\varepsilon)$;
local uniform convergence gives $u(y_j-\varepsilon e)<0<
u(y_j+\varepsilon e)$ for sufficiently large $j$.
For each integer $k\ge1$, choose strictly increasing integers $J_k\ge k$ so
that these inequalities hold with $\varepsilon=1/k$ for every $j\ge J_k$.
Discard the indices $j<J_1$. For $J_k\le j<J_{k+1}$, the intermediate value theorem gives
$t_j\in(-1/k,1/k)$ with $u(y_j+t_je)=0$. Thus $t_j\to0$
as $j\to\infty$. Take $x_j=y_j+t_je$. Then $|x_j|\to\infty$, and
$t_j\to0$ together with local $C^2$ convergence of $u(y_j+\cdot)$
gives $u(x_j+\cdot)\to g(e\cdot x)$ in $C^2_{\rm loc}(\R^3)$,
by uniform continuity of $g(e\cdot x)$ and its first two derivatives
on compact sets. Since $g(t)\to\pm1$ as $t\to\pm\infty$ and $|u|<1$, the locally uniform convergence gives $\sup_{\R^3}u=1$ and $\inf_{\R^3}u=-1$.
\end{proof}

\begin{corollary}\label{attached:cor:translation-excursion}
Assume \eqref{general:eq:potential}--\eqref{general:eq:pde} and $\ind(u)<\infty$.
For every $v\in\mathcal T_\infty(u)$,
\[
\mathcal T_\infty(v)\subset\mathcal T_\infty(u).
\]
If $0\notin\mathcal T_\infty(u)$, then for every $a\in(0,1)$
there are $L,R_1>0$ such that
\[\label{attached:eq:translation-excursion}
\sup_{B_L(x)}u>a,\qquad \inf_{B_L(x)}u<-a
\quad\text{for }x\in Z_u,\ |x|>R_1.
\]
\end{corollary}

\begin{proof}
Write $u(x_j+\cdot)\to v$ and $v(y_k+\cdot)\to w$ in
$C^2_{\mathrm{loc}}$, with $|x_j|,|y_k|\to\infty$.
Choose increasing indices $j(k)$ such that
\[
|x_{j(k)}|>2|y_k|+k,\qquad
\|u(x_{j(k)}+\cdot)-v\|_{C^2(B_{|y_k|+k})}<1/k.
\]
Then $|x_{j(k)}+y_k|>k$ by the reverse triangle inequality.
For each fixed $M>0$ and $k>M$, the triangle inequality gives
$\|u(x_{j(k)}+y_k+\cdot)-w\|_{C^2(B_M)}
\le1/k+\|v(y_k+\cdot)-w\|_{C^2(B_M)}\to0$.
Hence $u(x_{j(k)}+y_k+\cdot)\to w$ in
$C^2_{\mathrm{loc}}(\R^3)$. Since $|x_{j(k)}+y_k|\to\infty$, we have
$w\in\mathcal T_\infty(u)$, proving
$\mathcal T_\infty(v)\subset\mathcal T_\infty(u)$.

Suppose that \eqref{attached:eq:translation-excursion} fails for some
$a\in(0,1)$. There are $x_j\in Z_u$, $|x_j|>j$, such that,
after taking a subsequence, either
$\sup_{B_j(x_j)}u\le a$ for every $j$ or
$\inf_{B_j(x_j)}u\ge-a$ for every $j$.
A translated limit $v$ is stable, satisfies $v(0)=0$, and is
nonconstant because $0\notin\mathcal T_\infty(u)$.
The strong maximum principle gives $|v|<1$.
The inclusion just proved gives $0\notin\mathcal T_\infty(v)$.
Corollary~\ref{attached:prop:translation-centered-front}, applied to $v$,
therefore gives $\sup v=1$ and $\inf v=-1$.
By local convergence on the growing balls, either $v\le a$ throughout
$\R^3$ or $v\ge-a$ throughout $\R^3$. Since $a<1$, each possibility
contradicts $\sup_{\R^3}v=1$ and $\inf_{\R^3}v=-1$.
\end{proof}

\section{Finite Dirichlet energy for solutions separated from the wells}
\begin{lemma}\label{general:cent:strict-modica}
Let $u$ satisfy \eqref{general:eq:potential}--\eqref{general:eq:pde}, and suppose that
$M=\|u\|_{L^\infty(\R^3)}<1$. Define
\[\label{general:cent:constants}
m_0=\min_{s\in[-M,M]}W(s)>0,\qquad
\delta=\frac{m_0}{W(0)}>0.
\]
Then
\[\label{general:cent:strict-gap}
|\nabla u|^2\le2\bigl(W(u)-m_0\bigr),\qquad
P_u:=1-\frac{|\nabla u|^2}{2W(u)}\ge\delta
\quad\text{in }\R^3.
\]
\end{lemma}

\begin{proof}
Set $V(s)=W(s)-m_0$ for $s\in[-1,1]$.
We apply the gradient-estimate argument of Modica~\cite{Modica} to $V$.
Every translate $u(x+\cdot)$ takes values in $[-M,M]$, as does
every locally uniform limit of such translates. By the definition
of $m_0$, $V(s)\ge0$ for $s\in[-M,M]$. Moreover $V'=W'$.

Use $q_u=|\nabla u|$ from \eqref{general:eq:translation-K} and put
$p=q_u^2/2-V(u)$. The equation is
$\Delta u=V'(u)$. Local elliptic regularity gives
$u\in W^{3,r}_{\mathrm{loc}}$ for every $1<r<\infty$, and differentiating $p=|\nabla u|^2/2-V(u)$ in the weak sense,
using $\Delta u=V'(u)$ and $\nabla\Delta u=V''(u)\nabla u$, yields
\[\label{general:cent:p-identities}
\nabla p=D^2u\,\nabla u-V'(u)\nabla u,\qquad
\Delta p=|D^2u|^2-V'(u)^2.
\]
In particular, $p\in W^{2,r}_{\mathrm{loc}}$ for every $1<r<\infty$.
By \eqref{general:cent:p-identities},
$D^2u\,\nabla u=\nabla p+V'(u)\nabla u$. Substituting into
$|D^2u\,\nabla u|^2\le q_u^2|D^2u|^2$ and dividing by $q_u^2$
on $\{q_u>0\}$ gives
\[\label{general:cent:p-inequality}
\Delta p-\frac{2V'(u)}{q_u^2}\nabla u\cdot\nabla p
\ge\frac{|\nabla p|^2}{q_u^2}\ge0
\quad\text{on }\{q_u>0\}.
\]

The bound $\|\nabla u\|_{L^\infty(\R^3)}<\infty$ from interior
elliptic estimates and $V(u)\ge0$ give
$\gamma:=\sup_{\R^3}p\le\|\nabla u\|_{L^\infty(\R^3)}^2/2<\infty$.
Suppose that $\gamma>0$. Choose $x_j\in\R^3$ such that
$p(x_j)\to\gamma$ and use the local elliptic estimates for the bounded solutions $u(x_j+\cdot)$ to extract a subsequence converging in $C^2_{\mathrm{loc}}(\R^3)$ to a solution $v$ of $\Delta v=V'(v)$. Set $p_v=|\nabla v|^2/2-V(v)$. Local $C^2$ convergence gives $p_v\le\gamma$ and
$p_v(0)=\gamma$. Since $V(v)\ge0$, one has
$|\nabla v(0)|^2\ge2\gamma>0$.
Let $G_0$ be the connected component of $\{|\nabla v|>0\}$ containing the origin. Inequality \eqref{general:cent:p-inequality} holds with $v$ in place of $u$. On any compact subset of $G_0$, $|\nabla v|$ has a positive minimum,
so the coefficient $-2V'(v)\nabla v/|\nabla v|^2$ of $\nabla p_v$
is bounded there. Since $p_v$ attains its maximum $\gamma$ at zero, the strong maximum principle gives $p_v=\gamma$ in $G_0$. Consequently
$|\nabla v|^2=2(V(v)+\gamma)\ge2\gamma$ on $G_0$.
For each $x\in\overline G_0$, continuity gives $|\nabla v(x)|^2\ge2\gamma>0$. Thus $\overline G_0\subset\{|\nabla v|>0\}$; since a connected component is relatively closed in its ambient set, $\overline G_0=G_0$. Since $G_0$ is both open
and closed in $\R^3$, it equals $\R^3$.

The vector field $Y=\nabla v/|\nabla v|^2$ is locally Lipschitz on
$\R^3$ and satisfies $|Y(x)|\le(2\gamma)^{-1/2}$ for $x\in\R^3$.
For any initial point $x(0)\in\R^3$, the equation $x'(t)=Y(x(t))$
has a unique maximal solution. On its interval of existence,
$|x(t)-x(0)|\le(2\gamma)^{-1/2}|t|$.
In particular, $x(t)$ remains in a compact ball on every bounded
time interval. The ODE continuation theorem gives existence for
all $t\in\R$. Along $x(t)$,
\[\label{general:cent:flow-contradiction}
\frac{d}{dt}v(x(t))=\nabla v(x(t))\cdot Y(x(t))=1,
\]
Integration gives $v(x(t))=v(x(0))+t$, contradicting $|v|\le M$ as $t\to\infty$. Thus $\gamma\le0$.
Since $p\le0$, we have $|\nabla u|^2\le2(W(u)-m_0)$.
By $0<W(u)\le W(0)$ in $\R^3$, the definition of $P_u$ gives
$P_u\ge m_0/W(u)\ge m_0/W(0)=\delta$.
\end{proof}
\begin{lemma}\label{general:cent:sparse-superlevels}
Suppose that $u$ satisfies \eqref{general:eq:potential}--\eqref{general:eq:pde},
$\ind(u)<\infty$, and $\|u\|_{L^\infty(\R^3)}<1$.
For every $\varepsilon>0$ there is a constant $C_1(\varepsilon)$ such that
\[\label{general:cent:superlevel-volume}
\bigl|\{y:|u(y)|\ge\varepsilon\}\cap B_R(x)\bigr|
\le C_1(\varepsilon)(R+1)
\quad\text{for }x\in\R^3,\ R\ge1.
\]
\end{lemma}

\begin{proof}
The condition $\|u\|_{L^\infty(\R^3)}<1$ excludes alternative (ii) of Theorem~\ref{general:thm:macro}, which requires $\sup u=1$ and $\inf u=-1$. Thus \eqref{general:eq:sublinear-exception} applies. For every $\varepsilon>0$,
\[
\{|u|\ge\varepsilon\}
\subset\{u^2+|\nabla u|^2>\varepsilon^2/4\}.
\]
By \eqref{general:eq:sublinear-exception} with $\varepsilon/2$,
$\sup_{x\in\R^3}|\{u^2+|\nabla u|^2>\varepsilon^2/4\}\cap B_R(x)|=o(R)$
as $R\to\infty$. Hence there is $R_\varepsilon\ge1$ such that
$|\{|u|\ge\varepsilon\}\cap B_R(x)|\le R$ for every $x\in\R^3$
and $R\ge R_\varepsilon$. For $1\le R\le R_\varepsilon$,
$|\{|u|\ge\varepsilon\}\cap B_R(x)|\le|B_{R_\varepsilon}|$.
Taking $C_1(\varepsilon)\ge\max\{1,|B_{R_\varepsilon}|\}$
gives \eqref{general:cent:superlevel-volume}.
\end{proof}
\begin{lemma}\label{general:cent:finite-energy}
Let $u$ satisfy \eqref{general:eq:potential}--\eqref{general:eq:pde}, and suppose that
\[\label{general:cent:theorem-assumptions}
\ind(u)<\infty,\qquad \|u\|_{L^\infty(\R^3)}<1.
\]
Assume in addition that there is $s_0\in(0,1)$ such that
\[\label{general:cent:monotonicity}
f'(s)\ge0\quad\text{for }|s|<s_0.
\]
Then
\[\label{general:cent:finite-dirichlet}
\int_{\R^3}|\nabla u|^2\dd x<\infty.
\]
\end{lemma}
\begin{proof}
Let $M,m_0,\delta$ and $P_u$ be as in Lemma~\ref{general:cent:strict-modica}; in particular, $P_u\ge\delta>0$. Set
\[\label{general:cent:gauge}
h(s)=\sqrt{2W(s)}\quad\text{for }s\in[-M,M],\qquad
L_u=-\Delta-f'(u).
\]
Since $M<1$ and $W>0$ on $(-1,1)$, $h$ extends by the same formula
$h(s)=\sqrt{2W(s)}$ to a positive $C^2$ function on $(-1,1)$.
In particular, $h(s)\ge\sqrt{2m_0}$ for $s\in[-M,M]$.
Since
\[\label{general:cent:gauge-derivatives}
h'(s)=-\frac{f(s)}{h(s)},\qquad
h''(s)=-\frac{f'(s)}{h(s)}-\frac{f(s)^2}{h(s)^3},
\]
the chain rule gives
$L_u(h(u))=h'(u)f(u)-h''(u)|\nabla u|^2-f'(u)h(u)$.
Multiplying by $h(u)$ and using \eqref{general:cent:gauge-derivatives}
and $h(u)^2=2W(u)$ yields
\[\label{general:cent:gauge-equation}
h(u)L_u(h(u))
=-\bigl(2W(u)f'(u)+f(u)^2\bigr)P_u.
\]
For $\eta\in C_c^\infty(\R^3)$, testing $L_u(h(u))$ with
$h(u)\eta^2$ and expanding $|\nabla(h(u)\eta)|^2$ gives, by \eqref{general:cent:gauge-equation},
\[\label{general:cent:gauge-form}
Q_u(h(u)\eta)
=\int_{\R^3}2W(u)|\nabla\eta|^2\dd x
-\int_{\R^3}\bigl(2W(u)f'(u)+f(u)^2\bigr)P_u\eta^2\dd x.
\]
Identity \eqref{general:cent:gauge-form} extends to compactly supported
$H^1(\R^3)$ functions $\eta$ by smooth approximation. Indeed,
$h(u)\in W^{1,\infty}(\R^3)$ by the bounds on $h,h'$ on $[-M,M]$
and the global bound for $\nabla u$, and
$(2W(u)f'(u)+f(u)^2)P_u\in L^\infty(\R^3)$.

Choose $a\in(0,s_0)$ and define
$a_W(s)=2W(s)f'(s)+f(s)^2$ for $s\in[-1,1]$.
On $|u|<a$, equations \eqref{general:cent:strict-gap} and
\eqref{general:cent:monotonicity} give $a_W(u)P_u\ge\delta f(u)^2$.
On $\{|u|\ge a\}$, the estimate $0\le P_u\le1$
gives $a_W(u)P_u-\delta f(u)^2\ge
-\sup_{[-M,M]}|a_W|-\delta\sup_{[-M,M]}f^2$. Choosing $C_1\ge\delta\sup_{[-M,M]}f^2+\sup_{[-M,M]}|a_W|$ therefore gives
\[\label{general:cent:coefficient-lower}
a_W(u)P_u\ge\delta f(u)^2-C_1\mathbf1_{\{|u|\ge a\}}
\quad\text{in }\R^3.
\]

Choose $a_0>0$ so that $u$ is stable outside
$\overline B_{a_0}$ by Lemma~\ref{lem:stable}. Let $\chi$ be smooth,
vanish near $\overline B_{a_0}$, equal one outside $B_{2a_0+1}$,
and satisfy $0\le\chi\le1$. Set $\eta_R=\chi\vartheta_R$,
where $\vartheta_R\in C_c^\infty(B_{2R})$, $\vartheta_R=1$ on
$B_R$, $0\le\vartheta_R\le1$, and $|\nabla\vartheta_R|\le C_8/R$. Since $h(u)\eta_R$ is a compactly supported $H^1$ function in
$\R^3\setminus\overline B_{a_0}$, approximation by smooth tests
in that open set gives $Q_u(h(u)\eta_R)\ge0$ by exterior stability. By \eqref{general:cent:gauge-form} and \eqref{general:cent:coefficient-lower},
\[\label{general:cent:reaction-cutoff}
\delta\int f(u)^2\eta_R^2\dd x
\le
\int2W(u)|\nabla\eta_R|^2\dd x
+C_1\bigl|\{|u|\ge a\}\cap B_{2R}\bigr|
\le C_2(R+1).
\]
Since $0\le\chi,\vartheta_R\le1$,
$|\nabla\eta_R|^2\le2|\nabla\chi|^2+2|\nabla\vartheta_R|^2$.
The function $|\nabla\chi|^2$ is supported in $\overline B_{2a_0+1}$
independently of $R$, and
$\int|\nabla\vartheta_R|^2\dd x\le C_8^2R^{-2}|B_{2R}|$.
Using $W(u)\le W(0)$ gives
$\int_{\R^3}2W(u)|\nabla\eta_R|^2\dd x\le C_9(R+1)$ for $R\ge1$,
and Lemma~\ref{general:cent:sparse-superlevels} gives
$|\{|u|\ge a\}\cap B_{2R}|\le \widetilde C_1(a)(2R+1)$,
where $\widetilde C_1(a)$ is the constant of the superlevel-set estimate,
distinct from $C_1$ in \eqref{general:cent:coefficient-lower}.
Since $\eta_R=1$ on $B_R\setminus B_{2a_0+1}$ and $|f(u)|\le\sup_{[-M,M]}|f|$,
we have $\int_{B_R} f(u)^2\dd x\le
\int f(u)^2\eta_R^2\dd x+|B_{2a_0+1}|\sup_{[-M,M]}|f|^2$.
By \eqref{general:cent:reaction-cutoff}, this gives
\[\label{general:cent:reaction-square}
\int_{B_R}f(u)^2\dd x\le C_3(R+1)\quad\text{for }R\ge1.
\]

For each $\varepsilon>0$, the contribution to $\int_{B_{2R}}u^2$
from $\{|u|<\varepsilon\}$ is at most $\varepsilon^2|B_{2R}|$.
The contribution from $\{|u|\ge\varepsilon\}$ is at most
$M^2|\{|u|\ge\varepsilon\}\cap B_{2R}|$.
By Lemma~\ref{general:cent:sparse-superlevels}, enlarging
the constant $C_1(\varepsilon)$ if necessary gives
\[\label{general:cent:solution-square}
\int_{B_{2R}}u^2\dd x
\le C_4\varepsilon^2R^3+C_1(\varepsilon)(R+1).
\]
The constant $C_3$ in \eqref{general:cent:reaction-square} has already been
fixed and does not depend on this $\varepsilon$.
Take $\xi_R\in C_c^\infty(B_{2R})$ with $\xi_R=1$ on $B_R$,
$0\le\xi_R\le1$, and $|\nabla\xi_R|\le C_5/R$.
Testing $-\Delta u=f(u)$ with $u\xi_R^2$ gives
$\int\xi_R^2|\nabla u|^2=\int f(u)u\xi_R^2-2\int u\xi_R\nabla u\cdot\nabla\xi_R$.
By Young's inequality,
$2|\int u\xi_R\nabla u\cdot\nabla\xi_R|
\le\frac12\int\xi_R^2|\nabla u|^2+2\int u^2|\nabla\xi_R|^2$.
Absorbing $\frac12\int\xi_R^2|\nabla u|^2$ into the left-hand side
and applying
Cauchy--Schwarz, \eqref{general:cent:reaction-square} and
\eqref{general:cent:solution-square} yields
\[\label{general:cent:dirichlet-estimate}
\begin{split}
\int_{B_R}|\nabla u|^2\dd x
&\le
2\|u\|_{L^2(B_{2R})}\|f(u)\|_{L^2(B_{2R})}
+\frac{C_6}{R^2}\int_{B_{2R}}u^2\dd x\\
&\le C_7\varepsilon R^2+O_\varepsilon(R)
\quad\text{as }R\to\infty.
\end{split}
\]
Indeed, for fixed $\varepsilon>0$ and $R\ge1$,
\eqref{general:cent:solution-square} bounds $\|u\|_{L^2(B_{2R})}$
by $\sqrt{C_4}\varepsilon R^{3/2}+O_\varepsilon(R^{1/2})$,
whereas \eqref{general:cent:reaction-square} bounds
$\|f(u)\|_{L^2(B_{2R})}$ by $\sqrt{3C_3}R^{1/2}$.
Consequently $C_7$ is independent of $\varepsilon$.
By \eqref{general:cent:dirichlet-estimate},
$\limsup_{R\to\infty}R^{-2}\int_{B_R}|\nabla u|^2\dd x
\le C_7\varepsilon$ for every $\varepsilon>0$.
Since $C_7$ is independent of $\varepsilon$, letting
$\varepsilon\downarrow0$ gives
\[\label{general:cent:subquadratic}
\lim_{R\to\infty}R^{-2}
\int_{B_R}|\nabla u|^2\dd x=0.
\]
If \eqref{general:eq:quadratic-alternative} held with constant $\widetilde C_2>0$, its application at
radius $R/\mathrm e$ would give
$R^{-2}\int_{B_R}|\nabla u|^2\dd x\ge\widetilde C_2\mathrm e^{-2}>0$
for all sufficiently large $R$, contrary to \eqref{general:cent:subquadratic}. Lemma~\ref{general:thm:energy-alternative} therefore gives \eqref{general:cent:finite-dirichlet}.
\end{proof}
\begin{remark}\label{attached:cent:sign-limitation}
The conditions in \eqref{general:eq:potential} permit reactions $f=-W'$ for which $f'$ changes sign arbitrarily close to zero. Fix $s_1\in(0,1)$ sufficiently small and prescribe
\[\label{attached:cent:oscillatory-reaction}
f(s)=s^3\bigl(2+\sin(10\log s)\bigr)\quad\text{for }0<s<s_1.
\]
Choose a positive smooth extension of $f$ on $(0,1)$, taking $f(s)=2(1-s)$
near $s=1$. Extend $f$ oddly to $[-1,1]$ and set $f(0)=0$.
For $0<s<s_1$, differentiation gives
$f'(s)=s^2(6+3\sin(10\log s)+10\cos(10\log s))$.
Since $f(s)/s\to0$ and $f'(s)\to0$ as $s\downarrow0$,
the odd extension belongs to $C^1([-1,1])$ with $f'(0)=0$; moreover
$W(s)=\int_s^1 f(t)\dd t$ for $s\in[-1,1]$ satisfies
\eqref{general:eq:potential}. For integers $j\ge1$ sufficiently large that
$s_j=\exp(-(2j+1)\pi/10)<s_1$,
$f'(s_j)=-4s_j^2$ and
$2W(s_j)f'(s_j)+f(s_j)^2=-8W(s_j)s_j^2+4s_j^6<0$
for all large $j$, since $W(s_j)\to W(0)>0$ and $s_j\to0$.
Thus $a_W(s_j)<0$ for arbitrarily small positive $s_j$, where
$a_W(s)=2W(s)f'(s)+f(s)^2$ is the coefficient in
\eqref{general:cent:gauge-form}.
\end{remark}

Recall $K_u=|D^2u|^2-|\nabla|\nabla u||^2$ almost everywhere from \eqref{general:eq:translation-K}. Define
\[\label{attached:cent:D_u-definition}
D_u(x)=2W(u(x))-|\nabla u(x)|^2
\quad\text{for }x\in\R^3.
\]

\begin{lemma}\label{attached:cent:D_u-identities}
Assume \eqref{general:eq:potential}--\eqref{general:eq:pde}. Then
$D_u\in C^1(\R^3)\cap W^{2,p}_{\mathrm{loc}}(\R^3)$ for every
$1<p<\infty$, and
\[\label{attached:cent:D_u-laplacian}
\Delta D_u=2f(u)^2-2|D^2u|^2
\quad\text{in the sense of distributions}.
\]
Moreover,
\[\label{attached:cent:D_u-gradient}
|\nabla D_u|^2\le8|\nabla u|^2K_u
\quad\text{almost everywhere in }\R^3.
\]
If $\ind(u)<\infty$, there is $C_1>0$ such that
\[\label{attached:cent:D_u-energy}
\int_{B_R(x)}|\nabla D_u|^2\dd y\le C_1(R+1)
\quad\text{for }x\in\R^3,\ R\ge1.
\]
If $M=\|u\|_{L^\infty(\R^3)}<1$, then also
$D_u\ge2\min_{[-M,M]}W>0$.
\end{lemma}

\begin{proof}
Since $f\in C^1([-1,1])$, local elliptic regularity gives
$u\in W^{3,p}_{\mathrm{loc}}$ for every $1<p<\infty$.
Applying the weak product and chain rules to $2W(u)-|\nabla u|^2$ gives $D_u\in C^1(\R^3)\cap W^{2,p}_{\mathrm{loc}}(\R^3)$ for $1<p<\infty$. The weak Bochner identity and $\Delta u=-f(u)$ yield
\[
\Delta|\nabla u|^2
=2|D^2u|^2-2f'(u)|\nabla u|^2,
\qquad
\Delta(2W(u))
=-2f'(u)|\nabla u|^2+2f(u)^2.
\]
Subtracting the identity for $\Delta|\nabla u|^2$ from that for
$\Delta(2W(u))$ cancels the two terms $-2f'(u)|\nabla u|^2$
and proves \eqref{attached:cent:D_u-laplacian}.

At a point where $q_u>0$, choose an orthonormal frame whose last vector
is $\nu=\nabla u/q_u$, and write
\[
D^2u=
\begin{pmatrix}
B&c\\ c^{\mathsf T}&a
\end{pmatrix},
\qquad b=\operatorname{tr}B.
\]
Here $B$ is a symmetric $2\times2$ matrix, $c\in\R^2$, $a\in\R$ and $a+b=-f(u)$. Write $I_{3\times3}$ for the identity matrix.
In this frame,
\[
K_u=|B|^2+|c|^2,\qquad
\nabla D_u=-2(f(u)I_{3\times3}+D^2u)\nabla u
=2q_u\,(b\nu-c),
\]
where the two coordinates of $c$ are taken in the first two frame directions, so $c\perp\nu$.
Since $b^2\le2|B|^2$, we obtain
$|\nabla D_u|^2=4q_u^2(b^2+|c|^2)\le8q_u^2K_u$.
At each point with $\nabla u=0$, the identity $\nabla D_u=-2(f(u)I_{3\times3}+D^2u)\nabla u$ gives $\nabla D_u=0$. This proves \eqref{attached:cent:D_u-gradient}.

If $\ind(u)<\infty$, Lemma~\ref{general:lem:translation-K-growth} gives
$\int_{B_R(x)}K_u\dd y\le C_2(R+1)$, uniformly in the center, as in
\eqref{general:eq:translation-K-growth}.
By \eqref{attached:cent:D_u-gradient},
$\int_{B_R(x)}|\nabla D_u|^2\dd y\le
8\|\nabla u\|_{L^\infty(\R^3)}^2C_2(R+1)$.
Taking $C_1=1+8\|\nabla u\|_{L^\infty(\R^3)}^2C_2$,
which is independent of $x,R$, proves \eqref{attached:cent:D_u-energy}.
If $M=\|u\|_{L^\infty(\R^3)}<1$, \eqref{general:cent:strict-gap} gives $D_u\ge2m_0$ with $m_0=\min_{[-M,M]}W>0$.
\end{proof}

\begin{lemma}\label{general:lem:separation}
Let $\mathcal M$ be a connected manifold with $H_1(\mathcal M;\mathbb Z)=0$, let
$h:\mathcal M\to\R$ be continuous, and put $Z=\{h=0\}$. Suppose that every
neighbourhood of every point of $Z$ contains both a positive and a
negative value of $h$. Let $U\subset \mathcal M$ be open. If precisely $P<\infty$
components of $\{h>0\}$ and $N<\infty$ components of $\{h<0\}$ meet $U$,
then at most $PN$ connected components of $Z$ meet $U$.
\end{lemma}

\begin{proof}
We first prove the following path property using
$H_1(\mathcal M;\mathbb Z)=0$: if $a,b$ can be joined by paths
avoiding each of two disjoint closed sets separately, then they
can be joined by a path avoiding their union. Let $A,B\subset \mathcal M$ be disjoint
closed sets, and let $a,b\in \mathcal M\setminus(A\cup B)$. Set
$V=\mathcal M\setminus A$ and $T=\mathcal M\setminus B$. Since $V\cup T=\mathcal M$, the
Mayer--Vietoris sequence \cite[Section~2.2]{Hatcher} contains
\[\label{general:eq:mayer-vietoris}
H_1(\mathcal M;\mathbb Z)\to H_0(V\cap T;\mathbb Z)
\to H_0(V;\mathbb Z)\oplus H_0(T;\mathbb Z).
\]
By exactness and $H_1(\mathcal M;\mathbb Z)=0$, the map from $H_0(V\cap T;\mathbb Z)$ to $H_0(V;\mathbb Z)\oplus H_0(T;\mathbb Z)$ is injective. If $a,b$ can be joined by a path in $V$ and by a path in $T$,
their homology classes agree in $H_0(V;\mathbb Z)$ and
$H_0(T;\mathbb Z)$. Therefore the class $[a]-[b]$ in
$H_0(V\cap T;\mathbb Z)$ maps to zero under the injective map
in \eqref{general:eq:mayer-vietoris} and must vanish.
The open set $V\cap T$ is locally path connected, so a path in
$\mathcal M\setminus(A\cup B)$ joins $a$ to $b$.

Now let $a,b$ lie in different components of $\mathcal M\setminus Z$.
Let $\mathcal C$ consist of closed sets $C'\subset Z$ such that no path
in $\mathcal M\setminus C'$ joins $a$ to $b$.
Since $Z\in\mathcal C$, the family is nonempty. Order $\mathcal C$
by reverse inclusion to obtain an inclusion-minimal separating set. The intersection of a chain of closed separating sets still separates $a$ and $b$. Otherwise the image of a path joining $a$ to $b$ in the complement of the intersection would admit a finite subcover by the complements of the chain members. The complements in the finite subcover are totally ordered
by inclusion. Hence some member $C_*\in\mathcal C$ of the chain
has complement $\mathcal M\setminus C_*$ containing the entire path,
contrary to the definition of $\mathcal C$. Thus the intersection is an upper bound in
the reverse-inclusion order.
By Zorn's lemma, there exists an inclusion-minimal member
$C\in\mathcal C$.

If $C=C_1\cup C_2$ for nonempty disjoint relatively closed subsets $C_1,C_2$, then $C_1$ and $C_2$ are closed in $\mathcal M$. Minimality of $C$ gives paths from $a$ to $b$ in both $\mathcal M\setminus C_1$ and $\mathcal M\setminus C_2$. The separation property proved using \eqref{general:eq:mayer-vietoris} then gives a path joining $a$ to $b$ in $\mathcal M\setminus(C_1\cup C_2)$, contrary to the definition of $C$.
Thus $C$ is connected. The connected component $K_0$ of $Z$ containing
$C$ is closed in $\mathcal M$. Since
$\mathcal M\setminus K_0\subset\mathcal M\setminus C$,
no path in $\mathcal M\setminus K_0$ joins $a$ to $b$.

Write the positive and negative components meeting $U$ as
$\Omega_i^+$, $1\le i\le P$, and $\Omega_j^-$, $1\le j\le N$.
For each pair, choose representatives $a_i\in\Omega_i^+$ and
$b_j\in\Omega_j^-$, and choose a component $K_{ij}$ of $Z$ separating
them. The sign components $\Omega_i^+$ and $\Omega_j^-$ are open connected subsets of a manifold and hence path connected. A path between any pair of their points avoiding $K_{ij}$ could therefore be joined to paths inside the sign components to connect $a_i$ and $b_j$ while avoiding $K_{ij}$. Thus no path in $\mathcal M\setminus K_{ij}$ can join a point of
$\Omega_i^+$ to a point of $\Omega_j^-$.
The finite union $\mathcal K=\bigcup_{i,j}K_{ij}$ is closed.

Suppose $z\in (Z\cap U)\setminus\mathcal K$. Since $U\setminus\mathcal K$ is open in the manifold, choose a path-connected open neighbourhood $G\subset U\setminus\mathcal K$ of $z$. The hypothesis on neighbourhoods of zeros gives points of $G$ at which $h>0$ and $h<0$, belonging to some $\Omega_i^+$ and $\Omega_j^-$ respectively. A path in $G$ joining these two points would connect
$\Omega_i^+$ to $\Omega_j^-$ in $\mathcal M\setminus K_{ij}$,
contrary to the choice of $K_{ij}$.
Hence $Z\cap U\subset\mathcal K$.
If a connected component $K$ of $Z$ meets $U$, a point in $K\cap U$
belongs to some $K_{ij}$. Two connected components of $Z$ with
a common point coincide, so $K=K_{ij}$. There are at most $PN$ such
components.
\end{proof}

\section{Renormalized energy and asymptotic behaviour}\label{sec:general-energy}
Recall $D=\int_{\R^3}|\nabla u|^2\dd x$ and $F(s)=W(0)-W(s)$ for $s\in[-1,1]$. By \eqref{general:eq:potential}, $W(s)\le W(0)$ for $s\in[-1,1]$,
so $F(s)\ge0$ there. Since $f=-W'$, we have $F'=f$.

\begin{lemma}\label{general:poh:integrability}
Assume \eqref{general:eq:potential}--\eqref{general:eq:pde} and put
$D=\int_{\R^3}|\nabla u|^2\dd x<\infty$. Then
\[\label{general:poh:mass}
\begin{gathered}
\int_{\R^3}uf(u)\dd x=D=6\int_{\R^3}F(u)\dd x,
\\
0\le\int_{\R^3\setminus B_R}F(u)\dd x
\le\frac12\int_{\R^3\setminus B_R}|\nabla u|^2\dd x
\quad\text{for }R>0.
\end{gathered}
\]
\end{lemma}

\begin{proof}
Since $D<\infty$, Proposition~\ref{general:prop:finite-energy-limit} gives $\sup_{|x|>R}|u(x)|\to0$ as $R\to\infty$. Continuity of $F$ and $F(0)=0$ imply $\sup_{|x|>R}|F(u(x))|\to0$. Choose a nonincreasing smooth function
$\chi:[0,\infty)\to[0,1]$ with $\chi=1$ on $[0,1]$ and
$\chi=0$ on $[2,\infty)$, and set $\chi_R(x)=\chi(|x|/R)$ for $R>0$.
Then $\chi_R$ increases pointwise to one as $R\to\infty$ and
$|\nabla\chi_R|\le C_1/R$. Testing \eqref{general:eq:pde} with
$u\chi_R^2$ gives
\[\label{general:poh:test-u}
\int_{\R^3}\chi_R^2uf(u)\dd x
=\int_{\R^3}\chi_R^2|\nabla u|^2\dd x
+2\int_{\R^3}\chi_Ru\nabla u\cdot\nabla\chi_R\dd x
\quad\text{for }R>0.
\]
By H\"older's inequality, $|\nabla\chi_R|\le C_1/R$, and $u\in L^6(\R^3)$ from
Proposition~\ref{general:prop:finite-energy-limit},
\[\label{general:poh:u-cutoff}
\int_{B_{2R}\setminus B_R}u^2|\nabla\chi_R|^2\dd x
\le C_2\left(\int_{B_{2R}\setminus B_R}|u|^6\dd x\right)^{1/3}
\to0
\quad\text{as }R\to\infty.
\]
By Cauchy--Schwarz and \eqref{general:poh:u-cutoff}, the absolute value
of the mixed term $2\int\chi_Ru\nabla u\cdot\nabla\chi_R\dd x$ in
\eqref{general:poh:test-u} is at most
$2D^{1/2}\|u\nabla\chi_R\|_{L^2(\R^3)}\to0$
as $R\to\infty$. Since $uf(u)\ge0$, monotone convergence proves
$\int_{\R^3}uf(u)\dd x=D$.

For $R>0$, write
\[\label{general:poh:radial-integrals}
I_1(R)=\int_{B_R}|\nabla u|^2\dd x,
\qquad I_2(R)=\int_{B_R}F(u)\dd x,
\qquad I_3(R)=\int_{\partial B_R}u_{\mathrm{rad}}^2\dd S.
\]
\revision{The following local calculation is the Pohozaev identity~\cite{Pohozaev}, with primitive $F$ and the sign convention $-\Delta u=f(u)$.}
Here $u_{\mathrm{rad}}(x)=(x/|x|)\cdot\nabla u(x)$ for $x\ne0$ (the spherical radial derivative).
Differentiation under the radial integral gives
$I_1'(R)=\int_{\partial B_R}|\nabla u|^2\dd S$ and
$0\le I_3(R)\le I_1'(R)$. The vector field
\[
(x\cdot\nabla u)\nabla u
-x\left(\frac12|\nabla u|^2-F(u)\right)
\quad\text{for }x\in\R^3
\]
has divergence $-\frac12|\nabla u|^2+3F(u)$, by
\eqref{general:eq:pde}. Integrating over $B_R$ therefore gives
\[\label{general:poh:local}
R I_2'(R)-3I_2(R)
=\frac R2I_1'(R)-R I_3(R)-\frac12I_1(R)
\quad\text{for }R>0.
\]
For any $\varepsilon>0$, choose $L>0$ such that
$0\le F(u(x))\le\varepsilon$ for $|x|>L$.
For $T>L$, we have $0\le I_2(T)/T^3\le I_2(L)/T^3+
\varepsilon|B_1|$. It follows that $\limsup_{T\to\infty}I_2(T)/T^3\le\varepsilon|B_1|$
for every $\varepsilon>0$. Since $I_2(T)\ge0$, letting
$\varepsilon\downarrow0$ gives $I_2(T)/T^3\to0$ as $T\to\infty$. Divide \eqref{general:poh:local} by $R^4$ and integrate the derivative of
$I_2(r)/r^3$ over $r\in[R,\infty)$. The bounds $I_1(r)\le D$ and
$|I_3(r)-I_1'(r)/2|\le I_1'(r)/2$ show that the integrals
of $I_1(r)r^{-4}$ and $|I_3(r)-I_1'(r)/2|r^{-3}$
over $[R,\infty)$ are at most $D/(3R^3)$ and
$(D-I_1(R))/(2R^3)$, respectively. Thus the integrated identity is
\[\label{general:poh:integrated}
\frac{I_2(R)}{R^3}
=\int_R^\infty\frac{I_3(r)-I_1'(r)/2}{r^3}\dd r
+\frac12\int_R^\infty\frac{I_1(r)}{r^4}\dd r
\quad\text{for }R>0.
\]
The term containing $I_3-I_1'/2$ in \eqref{general:poh:integrated} satisfies
\[\label{general:poh:error}
R^3\left|\int_R^\infty\frac{I_3(r)-I_1'(r)/2}{r^3}\dd r\right|
\le\frac12\bigl(D-I_1(R)\bigr)
\quad\text{for }R>0.
\]
Since $I_1(R)\le I_1(r)\le D$ for $r\ge R$ and
$\int_R^\infty r^{-4}\dd r=1/(3R^3)$, we obtain
\[\label{general:poh:squeeze}
\frac{I_1(R)}6
\le\frac{R^3}{2}\int_R^\infty\frac{I_1(r)}{r^4}\dd r
\le\frac D6
\quad\text{for }R>0.
\]
By \eqref{general:poh:integrated}--\eqref{general:poh:squeeze},
$I_1(R)/6-(D-I_1(R))/2\le I_2(R)\le
D/6+(D-I_1(R))/2$.
Since $I_1(R)\to D$ as $R\to\infty$, both bounds for $I_2(R)$
tend to $D/6$. By $F\ge0$ and monotone convergence, we obtain $\int_{\R^3}F(u)\dd x=D/6$, completing the integral identities in \eqref{general:poh:mass}.

Integrating $\int_R^\infty I_1(r)r^{-4}\dd r$ by parts, using $I_1(r)\le D$, gives
\[\label{general:poh:tail-identity}
I_2(R)=\frac{I_1(R)}6
+R^3\int_R^\infty\frac{I_3(r)-I_1'(r)/3}{r^3}\dd r
\quad\text{for }R>0.
\]
Using $I_3\ge0$, $R^3/r^3\le1$ for $r\ge R$, and $\int_{\R^3}F(u)\dd x=D/6$, we deduce from \eqref{general:poh:tail-identity} that
\[
\int_{\R^3\setminus B_R}F(u)\dd x
\le\frac{D-I_1(R)}6+\frac{D-I_1(R)}3
=\frac12\bigl(D-I_1(R)\bigr)
\quad\text{for }R>0.
\]
Since $D-I_1(R)=\int_{\R^3\setminus B_R}|\nabla u|^2\dd x$, this is the tail bound in \eqref{general:poh:mass}.
\end{proof}

\begin{lemma}\label{general:lem:interior-stable-bound}
There is a constant $C_1$ such that a bounded stable solution
$z$ of $-\Delta z=\widehat f(z)$ with a $C^1$ reaction $\widehat f$ on an interval containing the range of $z$, defined
on $\{1/8<|y|<8\}$, satisfies
\[
\sup_{1\le|y|\le2}|z(y)|\le C_1(\|z\|_{L^1(A)}+
\|\nabla z\|_{L^2(A)}),\qquad A=\{1/4<|y|<4\}.
\]
On a ball $B_{3d}(y_0)$, the corresponding estimate is
\[
\sup_{B_d(y_0)}|z|\le C_1(d^{-3}\|z\|_{L^1(B_{2d}(y_0))}
+d^{-1/2}\|\nabla z\|_{L^2(B_{2d}(y_0))}).
\]
\end{lemma}
\begin{proof}
For smooth stable solutions, apply Cabr\'e's interior bound~\cite[Theorem~1.1, (1.8)]{Cabre} on fixed annular and ball domains; the ball estimate follows by translation and dilation. For a $C^1$ reaction, choose a smooth connected domain $\Omega$ with
$\overline A\subset\Omega\Subset\{1/8<|y|<8\}$ in the annular case,
or $\overline B_{2d}(y_0)\subset\Omega\Subset B_{3d}(y_0)$ in the ball case. Stability on the original annulus or ball gives a nonnegative first
Dirichlet eigenvalue there for $-\Delta-\widehat f'(z)$.
By strict domain monotonicity, $\lambda_1(-\Delta-\widehat f'(z),\Omega)>0$. Extend the reaction
to a $C^1$ function on an open interval containing the
range, and approximate it in $C^1$ by smooth functions.
On $\Omega$, the positive first eigenvalue
of $-\Delta-\widehat f'(z)$ excludes a nonzero Dirichlet kernel.
The Dirichlet elliptic estimates and the Fredholm alternative give
invertibility from $W^{2,p}(\Omega)\cap W^{1,p}_0(\Omega)$
to $L^p(\Omega)$ for $p>3$. The implicit function theorem, applied to perturbations of $z$ in $W^{2,p}\cap W^{1,p}_0$ for $p>3$, gives solutions $z_j\in W^{2,p}(\Omega)$ of
$-\Delta z_j=\widehat f_j(z_j)$ on $\Omega$, with
$z_j-z\in W^{1,p}_0(\Omega)$ and $z_j\to z$ in $W^{2,p}(\Omega)$,
where $\widehat f_j$ are the smooth approximations of $\widehat f$.
By Sobolev embedding for $p>3$ and $C^1$ convergence of $\widehat f_j$,
$\|\widehat f_j'(z_j)-\widehat f'(z)\|_{L^\infty(\Omega)}\to0$.
By the Rayleigh quotient, the first Dirichlet eigenvalues of
$-\Delta-\widehat f_j'(z_j)$ and $-\Delta-\widehat f'(z)$ on $\Omega$
differ by at most $\|\widehat f_j'(z_j)-\widehat f'(z)\|_{L^\infty(\Omega)}$.
Thus $-\Delta-\widehat f_j'(z_j)$ has a positive first eigenvalue
on $\Omega$ for large $j$. For large $j$, the positive eigenvalue gives stability of $z_j$ on
$\Omega$, and interior elliptic regularity gives smoothness of $z_j$.
Apply the smooth interior estimate to $z_j$ with target
$\{y:1\le|y|\le2\}$ or $B_d(y_0)$, respectively.
The convergence in $W^{2,p}(\Omega)$ gives uniform convergence on the target
and convergence in $L^1$ and $W^{1,2}$ on $A$ or $B_{2d}(y_0)$, respectively. The constant in the cited interior estimate depends only on the fixed domains, not on $z$ or $\widehat f$. Rescaling from $B_3(0)$ to $B_{3d}(y_0)$ gives the factors $d^{-3}$ and $d^{-1/2}$ in the ball estimate.
\end{proof}
For a solution with $f(u)\in L^1(\R^3)$ also define
$q=(4\pi)^{-1}\int_{\R^3}f(u)\dd x$.

\begin{theorem}\label{general:thm:finite-mass}
Let $W$ satisfy \eqref{general:eq:potential}, and let $u$ solve \eqref{general:eq:pde} with $D<\infty$.
Then $u\to0$ uniformly at infinity and
\[\label{general:eq:finite-identities}
\begin{gathered}
\int_{\R^3}uf(u)\dd x=D,\qquad
\int_{\R^3}F(u)\dd x=\frac D6,\\
\int_{\R^3}\partial_i u\,\partial_j u\dd x
=\frac D3\delta_{ij}\quad\text{for }1\le i,j\le3,
\end{gathered}
\]
where $\delta_{ij}$ is the Kronecker symbol. Consequently,
\[
E(u;B_R)=W(0)|B_R|+\frac D3+o(1)
\quad\text{as }R\to\infty.
\]
If also $\ind(u)<\infty$ and $f(u)\in L^1(\R^3)$, then
\[\label{general:eq:monopole}
\lim_{R\to\infty}
\sup_{|x|=R}|Ru(x)-q|=0,
\qquad
E(u;B_R)=W(0)|B_R|+\frac D3-\frac{2\pi q^2}{R}+o(R^{-1})
\quad\text{as }R\to\infty .
\]
In particular, when $q\ne0$, $Z_u$ is compact.
\end{theorem}

\begin{proof}
By $D<\infty$ and Proposition~\ref{general:prop:finite-energy-limit}, $u(x)\to0$ uniformly as $|x|\to\infty$. Lemma~\ref{general:poh:integrability} gives $\int uf(u)\dd x=D$ and $\int F(u)\dd x=D/6$. Define
$S_{ij}=\partial_i u\partial_j u-(|\nabla u|^2/2-F(u))\delta_{ij}$.
Since $|\partial_i u\partial_j u|\le|\nabla u|^2$,
the conditions $D<\infty$ and $F(u)\in L^1(\R^3)$ give
$S_{ij}\in L^1(\R^3)$ for $1\le i,j\le3$. The equation $-\Delta u=f(u)=F'(u)$ gives $\sum_i\partial_i S_{ij}=0$ for every $j$. Testing this divergence identity with $x_k\chi_R$, where $\chi_R=1$ on
$B_R$, vanishes outside $B_{2R}$ and $|\nabla\chi_R|\le C_1/R$,
gives $\int S_{kj}\chi_R=-\int S_{ij}x_k\partial_i\chi_R$
(with summation over $i$). On $\operatorname{supp}\nabla\chi_R\subset\overline B_{2R}\setminus B_R$,
$|x_k\partial_i\chi_R|\le2C_1$. Thus the absolute value of the
right-hand side is at most $2C_1\sum_i\int_{B_{2R}\setminus B_R}|S_{ij}|\dd x$,
which tends to zero by integrability of each $S_{ij}$. Dominated convergence on the left gives $\int S_{kj}=0$; inserting the definition of $S_{kj}$ gives
$\int_{\R^3}\partial_k u\,\partial_j u\dd x
=(D/2-D/6)\delta_{kj}=(D/3)\delta_{kj}$,
the last identity in \eqref{general:eq:finite-identities}.
In the identity $E(u;B_R)-W(0)|B_R|=I_1(R)/2-I_2(R)$, the limit of the right-hand side is $D/2-D/6=D/3$.

Assume in addition that $f(u)\in L^1(\R^3)$ and $\ind(u)<\infty$.
Write $\rho=f(u)$ and $K(x)=1/(4\pi|x|)$. The function
$V=K*\rho$ is bounded and tends to zero at infinity.
For $h\in L^1(\R^3)\cap L^\infty(\R^3)$, the Newtonian potential satisfies
$\|K*h\|_\infty\le C_2\|h\|_\infty^{1/3}\|h\|_1^{2/3}$. Indeed, splitting at distance $\ell>0$ from $x$ gives
$|(K*h)(x)|\le (\ell^2/2)\|h\|_\infty+(4\pi\ell)^{-1}\|h\|_1$.
For $h\ne0$, choose $\ell=(\|h\|_1/\|h\|_\infty)^{1/3}$;
the estimate is immediate when $h=0$. Apply this estimate to $h=\rho\mathbf1_{\R^3\setminus B_L}$; since $\rho\in L^1\cap L^\infty$, its potential tends to zero uniformly as $L\to\infty$. For each fixed $L$ and $|x|>2L$,
$|K*(\rho\mathbf1_{B_L})(x)|\le\|\rho\|_{L^1(B_L)}/(2\pi|x|)$.
For each $L>0$, the preceding two estimates give
$\limsup_{|x|\to\infty}|V(x)|\le
C_2\|\rho\mathbf1_{\R^3\setminus B_L}\|_\infty^{1/3}
\|\rho\|_{L^1(\R^3\setminus B_L)}^{2/3}$.
Letting $L\to\infty$ gives $V(x)\to0$ as $|x|\to\infty$. The Newtonian kernel satisfies $-\Delta K=\delta_0$ in distributions,
where $\delta_0$ is the unit point mass at zero. Thus $-\Delta V=\rho$
in distributions, and $u-V$ is a bounded weakly harmonic function
on $\R^3$. Weyl's lemma and Liouville's theorem give that $u-V$ is constant. Since $u(x)$ and $V(x)$ both tend to zero as $|x|\to\infty$, the harmonic constant is zero and $u=V$.

Let $A=\{y:1/4<|y|<4\}$. By scaling,
$R u(Ry)=\int K(y-z/R)\rho(z)\dd z$. The functions
$K(\cdot-z/R)$ converge to $K$ in $L^1(A)$ for fixed $z$ as $R\to\infty$. Moreover, for any $\zeta\in\R^3$,
$\int_A |K(y-\zeta)|\dd y\le\int_{B_1}K(y)\dd y+|A|/(4\pi)$,
by splitting at $|y-\zeta|=1$. This is a uniform bound
for $\zeta=z/R$. The triangle inequality gives
$\|Ru(R\cdot)-q/|\cdot|\|_{L^1(A)}\le
\int_{\R^3}|\rho(z)|\|K(\cdot-z/R)-K\|_{L^1(A)}\dd z$.
The integrand tends to zero for each fixed $z$ and is bounded
by a constant times $|\rho(z)|$. Dominated convergence therefore
gives $Ru(R\cdot)\to q/|\cdot|$ in $L^1(A)$ as $R\to\infty$.
The same kernel estimates apply on $\{y:a<|y|<b\}$ for
any fixed $0<a<b<\infty$. In particular, $\|Ru(R\cdot)\|_{L^1(\{1/8<|y|<8\})}$
is bounded for large $R$. Changing variables $x=Ry$ gives
$\int_{R/8<|x|<8R}|u|\dd x\le C_3R^2$ for sufficiently large $R$.

Write $M_R=\sup_{R/8<|x|<8R}|u|$. Choose a smooth cutoff $\eta_R$ supported in $\{R/8<|x|<8R\}$, equal to one on $\{R/4<|x|<4R\}$, with $0\le\eta_R\le1$ and $|\nabla\eta_R|\le C_4/R$. Testing $-\Delta u=\rho$ with $u\eta_R^2$ gives
$\int\eta_R^2|\nabla u|^2=\int\rho u\eta_R^2-
2\int u\eta_R\nabla u\cdot\nabla\eta_R$.
Young's inequality bounds $2|\int u\eta_R\nabla u\cdot\nabla\eta_R|$ by
$\frac12\int\eta_R^2|\nabla u|^2+2\int u^2|\nabla\eta_R|^2$.
Since $|u|\le M_R$ on the support of the cutoff and
$u^2\le M_R|u|$, this gives, after enlarging $C_4$ if necessary,
\[
\int_{R/4<|x|<4R}|\nabla u|^2\dd x
\le C_4M_R\left(\int_{R/8<|x|<8R}|\rho|\dd x+
R^{-2}\int_{R/8<|x|<8R}|u|\dd x\right)
\le C_5 M_R .
\]
Set $z_R(y)=u(Ry)$. The function $z_R$ solves $-\Delta_y z_R=R^2f(z_R)$
on $\{1/8<|y|<8\}$ and is stable there for sufficiently large $R$.
Indeed, for each test $\phi$ supported in $\{1/8<|y|<8\}$,
the test $\phi(x/R)$ is supported outside the ball of exterior stability
from Lemma~\ref{lem:stable}. The change of variables $x=Ry$ gives
$Q_u(\phi(\cdot/R))=R\int(|\nabla_y\phi|^2-R^2f'(z_R)\phi^2)\dd y\ge0$.
Dividing by $R>0$ gives stability of $z_R$ for the reaction $R^2f$. On $A=\{1/4<|y|<4\}$, $\|z_R\|_{L^1(A)}=R^{-3}\int_{RA}|u|\dd x$ and $\|\nabla z_R\|_{L^2(A)}^2=R^{-1}\int_{RA}|\nabla u|^2\dd x$. Lemma~\ref{general:lem:interior-stable-bound}, the preceding annular gradient estimate and the bound $\int_{R/8<|x|<8R}|u|\dd x\le C_3R^2$ give
\[
\sup_{R\le|x|\le2R}|u|\le C_6(R^{-1}+R^{-1/2}M_R^{1/2}).
\]
For integers $j\ge0$, set $h_j=2^j\sup_{2^j\le|x|\le2^{j+1}}|u|$. For $R=2^j$ with $j\ge4$, the annulus defining $M_R$ is covered by
the dyadic annuli indexed by $j-3,\ldots,j+2$.
Hence $2^jM_{2^j}\le8\max_{|i-j|\le4}h_i$.
Multiplying the preceding pointwise estimate by $2^j$ gives
$h_j\le C_7(1+\sqrt{\max_{|i-j|\le4}h_i})$
for every $j\ge J$, with $J\ge4$ chosen sufficiently large.
The sequence $(h_j)$ is bounded. Otherwise choose an initial index $j_0$ for which $h_{j_0}>\max(4C_7,8C_7^2)$ and $h_{j_0}>\max_{0\le i<J}h_i$. The recurrence gives an index $j_1$ with $|j_1-j_0|\le4$ and $h_{j_1}\ge h_{j_0}^2/(4C_7^2)>2h_{j_0}$. Iteration gives indices $j_n$ with $|j_{n+1}-j_n|\le4$ and $h_{j_{n+1}}\ge h_{j_n}^2/(4C_7^2)$; every $j_n$ is at least $J$, since $h_{j_n}\ge h_{j_0}>
\max_{0\le i<J}h_i$. Thus $h_{j_n}\ge4C_7^2(h_{j_0}/(4C_7^2))^{2^n}$, whereas $h_{j_n}\le2^{j_n}\le2^{j_0+4n}$. This is a contradiction. Hence $|u(x)|\le C_8/|x|$ outside a ball.
Substitution of the pointwise decay estimate into the annular Dirichlet estimate gives
$\int_{R<|x|<2R}|\nabla u|^2\dd x\le C_9/R$.

Set $v_R(y)=Ru(Ry)$ and $v(y)=q/|y|$ for $y\ne0$.
On any compact annulus away from zero, the pointwise bound
$|u(x)|\le C_8/|x|$ gives a uniform bound for $|v_R-v|$ for large $R$.
For $A_{a,b}=\{y:a<|y|<b\}$ with $0<a<b<\infty$,
$\|v_R-v\|_{L^2(A_{a,b})}^2\le
\|v_R-v\|_{L^\infty(A_{a,b})}\|v_R-v\|_{L^1(A_{a,b})}\to0$
as $R\to\infty$. Moreover
$-\Delta v_R=R^3\rho(Ry)\to0$ in $L^1$ on compact
annuli because for any $0<a<b<\infty$,
$\int_{a<|y|<b}R^3|\rho(Ry)|\dd y
=\int_{aR<|x|<bR}|\rho(x)|\dd x\to0$.
On a fixed annulus away from zero, $v$ is harmonic, so $-\Delta(v_R-v)=R^3\rho(R\cdot)$. For a smooth cutoff $\eta$ supported in the annulus, testing with $\eta^2(v_R-v)$ and applying Young's inequality bounds $\int\eta^2|\nabla(v_R-v)|^2$ by $2\int\eta^2|v_R-v|R^3|\rho(Ry)|\dd y+4\int (v_R-v)^2|\nabla\eta|^2\dd y$. The first integral is at most
$2\|\eta\|_\infty^2\|v_R-v\|_{L^\infty(\operatorname{supp}\eta)}
\int_{\operatorname{supp}\eta}R^3|\rho(Ry)|\dd y$,
which tends to zero.
The second is at most
$4\|\nabla\eta\|_\infty^2\|v_R-v\|_{L^2(\operatorname{supp}\eta)}^2\to0$. Given $0<a'<b'<\infty$, choose the cutoff on a larger annulus
so that $\eta=1$ on $\{a'\le|y|\le b'\}$. The two vanishing bounds
and $L^2$ convergence imply $v_R\to v$ strongly in $H^1(\{a'<|y|<b'\})$.
For any fixed ball with $\overline B_{3d}(y_0)\subset\R^3\setminus\{0\}$,
the function $w_R=v_R-v(y_0)$ is stable for large $R$, since $RB_{3d}(y_0)$ lies outside the stability ball. It solves $-\Delta w_R=R^3 f((w_R+v(y_0))/R)$, with a $C^1$ reaction.
Lemma~\ref{general:lem:interior-stable-bound}, applied on the
ball, shows that
\[
\limsup_{R\to\infty}\sup_{B_d(y_0)}|v_R-v(y_0)|
\le C_{10}\left(d^{-3}\int_{B_{2d}(y_0)}|v-v(y_0)|
+d^{-1/2}\|\nabla v\|_{L^2(B_{2d}(y_0))}\right).
\]
For $y_0\in\sphere^2$ and $d<1/6$, the function $v(y)=q/|y|$ has a uniform gradient bound on $B_{2d}(y_0)$. In fact $|v(y)-v(y_0)|\le 2d\sup_{B_{2d}(y_0)}|\nabla v|$
on $B_{2d}(y_0)$, and its volume is $|B_2|d^3$.
Thus $d^{-3}\int_{B_{2d}(y_0)}|v-v(y_0)|$ is bounded by
$2|B_2|d\sup_{B_{2d}(y_0)}|\nabla v|$, and
$d^{-1/2}\|\nabla v\|_{L^2(B_{2d}(y_0))}$ is bounded by
$d^{-1/2}|B_2|^{1/2}d^{3/2}\sup_{B_{2d}(y_0)}|\nabla v|$.
Both bounds are $O(d)$ uniformly in $y_0\in\sphere^2$. For fixed $d\in(0,1/6)$, choose finitely many $y_i\in\sphere^2$
such that $\sphere^2\subset\bigcup_i B_d(y_i)$.
On $B_d(y_i)$ use
$|v_R(y)-v(y)|\le|v_R(y)-v(y_i)|+|v(y_i)-v(y)|$.
Taking the maximum over the finitely many balls and then the upper limit
as $R\to\infty$ gives $\limsup_{R\to\infty}\sup_{|y|=1}|v_R(y)-v(y)|\le C_{11}d$. Let $d\downarrow0$ to obtain the first assertion of \eqref{general:eq:monopole}.

The bound $\int_{s<|x|<2s}|\nabla u|^2\dd x\le C_9/s$ gives $\int_{2^j<|y|<2^{j+1}}|\nabla v_R|^2\dd y\le C_9 2^{-j}$ for large $R$ and $j\ge0$. For each integer $m\ge1$, strong $H^1$ convergence on
$1\le|y|\le2^m$ gives convergence of the gradient integrals there.
The sum of the energy bounds for $j\ge m$ is at most $2C_9 2^{-m}$,
uniformly for large $R$; the corresponding tail for $v=q/|y|$ is
$4\pi q^2 2^{-m}$. Let $R\to\infty$ and then $m\to\infty$ to obtain
\[
R\int_{|x|>R}|\nabla u|^2\dd x
\longrightarrow\int_{|y|>1}|\nabla v|^2\dd y=4\pi q^2 .
\]
Use \eqref{general:poh:tail-identity}, with the notation
$I_1,I_2,I_3$ of Lemma~\ref{general:poh:integrability}. Multiplying
the expression for $D/6-I_2(R)$ by $R$ gives
\[
R\int_{|x|>R}F(u)\dd x
=\frac R6\int_{|x|>R}|\nabla u|^2\dd x
-\int_{|y|>1}|y|^{-3}
\left((\partial_r v_R)^2-\frac13|\nabla v_R|^2\right)\dd y .
\]
On each fixed annulus the strong $H^1$ convergence gives $L^1$
convergence of both squared derivatives in the integrand.
For $2^j<|y|<2^{j+1}$, the absolute value of the weighted integral
is at most $(4/3)2^{-3j}C_9 2^{-j}$. Summing over $j\ge m$
gives a bound tending to zero as $m\to\infty$, uniformly in large $R$.
Since $v=q/|y|$ is radial, the weighted integral therefore tends to
$\frac23\int_{|y|>1}|y|^{-3}|\nabla v|^2\dd y=2\pi q^2/3$.
By the Dirichlet tail limit, $\frac R6\int_{|x|>R}|\nabla u|^2\dd x$ tends to
$4\pi q^2/6=2\pi q^2/3$, exactly the limit of the weighted integral.
Subtracting the two limits gives
$R\int_{|x|>R}F(u)\dd x\to0$ as $R\to\infty$.
The finite integral identities give $E(u;B_R)-W(0)|B_R|=D/3-\frac12\int_{|x|>R}|\nabla u|^2\dd x+\int_{|x|>R}F(u)\dd x$. Substitution of $\int_{|x|>R}|\nabla u|^2\dd x=4\pi q^2/R+o(R^{-1})$
and $\int_{|x|>R}F(u)\dd x=o(R^{-1})$ gives the energy expansion
in \eqref{general:eq:monopole}. If $q\ne0$, the first assertion gives $|Ru(x)|\ge |q|/2$ on every sufficiently large sphere $|x|=R$, so $Z_u$ is closed and bounded.
\end{proof}

\section{Jacobi fields and finite-end criteria}\label{sec:kelvin-jacobi}
\begin{proposition}\label{attached:poh:negative}
Every nonconstant solution satisfying the hypotheses of
Lemma~\ref{general:poh:integrability} has Morse index at least one.
Write $D=\int_{\R^3}|\nabla u|^2\dd x$.
More precisely, let $w_0(x)=x\cdot\nabla u(x)$ for $x\in\R^3$,
choose $\chi\in C_c^\infty(B_2)$ with $0\le\chi\le1$ and
$\chi=1$ on $B_1$, and set $\chi_R(x)=\chi(x/R)$ for $R>0$.
Then
\[\label{attached:poh:negative-limit}
\lim_{R\to\infty}Q_u(\chi_R w_0)=-D<0.
\]
\end{proposition}

\begin{proof}
\revision{The negative direction is obtained from dilation and the Pohozaev identity~\cite{Pohozaev}; the cutoff calculation below justifies its use under the stated integrability assumptions.}
Define $u_\lambda(x)=u(\lambda x)$ for $\lambda>0$ and $x\in\R^3$. Differentiating $-\Delta u_\lambda=\lambda^2 f(u_\lambda)$ at $\lambda=1$ gives
\[\label{attached:poh:jacobi}
L_u w_0=2f(u)
\quad\text{in }\R^3.
\]
Since $f\in C^1([-1,1])$, differentiation of the equation is
justified in distributions by $u\in W^{3,p}_{\rm loc}(\R^3)$
for finite $p>1$. Also $\nabla w_0=\nabla u+D^2u\,x$ locally,
so $w_0\in H^1_{\rm loc}(\R^3)$.
Testing \eqref{attached:poh:jacobi} with $\chi_R^2 w_0$ yields
\[\label{attached:poh:tested}
Q_u(\chi_R w_0)
=2\int_{\R^3}\chi_R^2 w_0 f(u)\dd x
+\int_{\R^3}w_0^2|\nabla\chi_R|^2\dd x
\quad\text{for }R>0.
\]
Since $F(s)=\int_0^s f(t)\dd t$, we have $w_0f(u)=x\cdot\nabla F(u)$. Hence integration
by parts in \eqref{attached:poh:tested} gives
\[\label{attached:poh:expanded}
\begin{aligned}
Q_u(\chi_R w_0)
={}&-6\int_{\R^3}\chi_R^2F(u)\dd x
-4\int_{\R^3}\chi_R(x\cdot\nabla\chi_R)F(u)\dd x\\
&+\int_{\R^3}w_0^2|\nabla\chi_R|^2\dd x
\quad\text{for }R>0.
\end{aligned}
\]
The sum of the absolute values of the two integrals containing $\nabla\chi_R$ in \eqref{attached:poh:expanded} is bounded by
\[
C_1\int_{B_{2R}\setminus B_R}
\bigl(F(u)+|\nabla u|^2\bigr)\dd x
\quad\text{for }R>0,
\]
since $|x\cdot\nabla\chi_R|\le C_2$ and
$w_0^2|\nabla\chi_R|^2\le C_2|\nabla u|^2$ on $B_{2R}\setminus B_R$.
By Lemma~\ref{general:poh:integrability},
$\int_{B_{2R}\setminus B_R}(F(u)+|\nabla u|^2)\dd x\to0$
as $R\to\infty$.
By dominated convergence and Lemma~\ref{general:poh:integrability},
the integral $-6\int\chi_R^2 F(u)$ converges to $-6\int_{\R^3}F(u)\dd x=-D$.
Since $u$ is nonconstant, $D>0$. Hence $Q_u(\chi_R w_0)<0$ for all sufficiently large $R$.
For such a fixed $R$, approximate $\chi_R w_0$ in $H^1$ by functions in
$C_c^\infty(B_{2R+1})$. The boundedness of $f'(u)$ ensures convergence
of their quadratic forms to $Q_u(\chi_R w_0)$, so \eqref{general:eq:index}
gives $\ind(u)\ge1$.
\end{proof}

\subsection{Nodal domains of Jacobi fields generated by Euclidean isometries}
A nodal domain of a continuous real function is a connected component
of the open set on which it is nonzero.

For $b\in\R^3$ and a real skew-symmetric $3\times3$ matrix $A$, define
\[\label{attached:kill:field}
X(x)=b+Ax,\qquad w_X(x)=X(x)\cdot\nabla u(x)
\quad\text{for }x\in\R^3.
\]

Let $V\in L^\infty_{\mathrm{loc}}(\R^3)$ be real. For
$\phi,\psi\in H^1_{\mathrm{loc}}(\R^3)$ with at least one compactly
supported, and for compactly supported $\eta\in H^1(\R^3)$, set
\[\label{attached:kill:form}
B_V(\phi,\psi)=\int_{\R^3}
  \bigl(\nabla\phi\cdot\nabla\psi-V\phi\psi\bigr)\dd x,
\qquad Q_V(\eta)=B_V(\eta,\eta).
\]
The index of $Q_V$ is the supremum of the dimensions of subspaces of
$C_c^\infty(\R^3)$ on which $Q_V$ is negative definite. On any fixed compact support, local boundedness of $V$ gives continuity
of $Q_V$ in the $H^1$ norm; compactly supported $H^1$ tests are therefore
admissible by smooth approximation.

\begin{theorem}\label{attached:kill:cutoff-courant}
Suppose that $Q_V$ has finite index $m$, and let
$w\in H^1_{\mathrm{loc}}(\R^3)$ be a nonzero real weak solution of
\[\label{attached:kill:jacobi}
-\Delta w-Vw=0\quad\text{in }\R^3.
\]
If
\[\label{attached:kill:annular-smallness}
\lim_{R\to\infty}\frac1{R^2}
  \int_{B_{2R}\setminus B_R}w^2\dd x=0,
\]
then $w$ has at most $m+1$ global nodal domains.
\end{theorem}

\begin{proof}
By the local Sobolev embedding, $w$ and $Vw$ belong to $L^6_{\rm loc}(\R^3)$.
Interior estimates for \eqref{attached:kill:jacobi} give
$w\in W^{2,6}_{\rm loc}(\R^3)$ and hence a continuous representative.
Choose linearly independent $e_1,\ldots,e_m\in C_c^\infty(\R^3)$
whose span $E$ is negative definite for $Q_V$. When $m=0$, take $E=\{0\}$.
For $m>0$, the matrix $(B_V(e_i,e_j))_{1\le i,j\le m}$ is negative definite, hence invertible.
Moreover,
\[\label{attached:kill:complement}
Q_V(\phi)\ge0
\quad\text{if }\phi\in H^1(\R^3)\text{ has compact support and }
B_V(\phi,e)=0\text{ for every }e\in E.
\]
Indeed, if $Q_V(\phi)<0$ under the orthogonality condition,
then $\phi\notin E$: otherwise $B_V(\phi,\phi)=0$.
For $e\in E$ and $t\in\R$, we have
$Q_V(e+t\phi)=Q_V(e)+t^2Q_V(\phi)$, which is negative unless
$e=t=0$. This gives an $(m+1)$-dimensional negative definite
space. Approximation of $\phi$ in $H^1$ on a fixed bounded
support preserves negative definiteness of its form matrix,
contradicting the definition of $m$.

Suppose that $w$ has at least $m+2$ nodal domains. Select distinct
domains $D_1,\ldots,D_{m+2}$, using only the first $m+1$ in the construction below. For $1\le i\le m+1$, set $w_i=w\mathbf1_{D_i}$.
Let $s_i\in\{-1,1\}$ be the constant sign of $w$ in $D_i$.
For $\varepsilon>0$, define $w_{i,\varepsilon}=
s_i(|w|-\varepsilon)_+\mathbf1_{D_i}$ on $\R^3$.
Since $w=0$ on $\partial D_i$, $w_{i,\varepsilon}$ vanishes near
$\partial D_i$ on each compact set. The Sobolev chain rule gives
$\nabla w_{i,\varepsilon}=\mathbf1_{D_i\cap\{|w|>\varepsilon\}}\nabla w$
almost everywhere. By dominated convergence,
$w_{i,\varepsilon}\to w_i$ in $H^1_{\mathrm{loc}}$ as $\varepsilon\downarrow0$. Thus
\[
 w_i\in H^1_{\mathrm{loc}}(\R^3),\qquad
\nabla w_i=\mathbf1_{D_i}\nabla w\ \text{ almost everywhere}
\quad\text{for }1\le i\le m+1.
\]

Choose $\chi_R\in C_c^\infty(B_{2R})$ with
$0\le\chi_R\le1$, $\chi_R=1$ on $B_R$, and
$|\nabla\chi_R|\le C_1/R$. Testing \eqref{attached:kill:jacobi} with
$\chi_R^2w_i$ gives
\[\label{attached:kill:piece}
Q_V(\chi_Rw_i)=\int_{\R^3}w_i^2|\nabla\chi_R|^2\dd x.
\]
The functions $\chi_Rw_i$ are mutually orthogonal for $B_V$, since
their values and gradients have disjoint supports up to null sets.
Choose real coefficients $a_{i,R}$ satisfying
\[\label{attached:kill:coefficients}
\sum_{i=1}^{m+1}a_{i,R}^2=1,\qquad
\psi_R=\sum_{i=1}^{m+1}a_{i,R}\chi_Rw_i,\qquad
B_V(\psi_R,e_j)=0\quad\text{for }1\le j\le m.
\]
The conditions $B_V(\psi_R,e_j)=0$ for $1\le j\le m$ constitute
$m$ homogeneous linear equations in $m+1$ unknowns. The matrix of the system has rank at most $m$, so its kernel
in $\R^{m+1}$ contains a nonzero vector. Normalizing that vector
to have Euclidean norm one gives the coefficients in
\eqref{attached:kill:coefficients}.
By \eqref{attached:kill:complement}, $Q_V(\psi_R)\ge0$; by
\eqref{attached:kill:piece} and mutual $B_V$-orthogonality,
the upper bound follows from $\sum_i a_{i,R}^2=1$ and
\eqref{attached:kill:annular-smallness}:
\[\label{attached:kill:vanishing-energy}
0\le Q_V(\psi_R)
\le\frac{C_2}{R^2}\int_{B_{2R}\setminus B_R}w^2\dd x
\to0.
\]
By compactness of the unit sphere in $\R^{m+1}$, choose a sequence $R_j\to\infty$ such
that $a_{i,R_j}\to a_i$ for $1\le i\le m+1$.
On each fixed compact set, $\chi_{R_j}=1$ for all sufficiently large $j$.
Since $w_i\in H^1_{\mathrm{loc}}(\R^3)$ and $a_{i,R_j}\to a_i$,
it follows that $\psi_{R_j}\to\psi=\sum_{i=1}^{m+1}a_iw_i$
in $H^1_{\mathrm{loc}}(\R^3)$. Since $\sum_i a_i^2=1$, some $a_i\ne0$; on $D_i$ we have
$\psi=a_iw\ne0$.

Fix $h\in C_c^\infty(\R^3)$. For $m=0$ set $h_E=0$; for $m>0$, by invertibility of the matrix
$(B_V(e_i,e_j))$, there is a unique $h_E\in E$ such that
$h_\perp=h-h_E$ is $B_V$-orthogonal to $E$.
Both $h_\perp$ and $\psi_{R_j}$ are compactly supported and
$B_V$-orthogonal to $E$. By \eqref{attached:kill:complement}, Cauchy--Schwarz
for $B_V$ on the space of compactly supported $H^1$ functions satisfying $B_V(\phi,e)=0$ for every $e\in E$ gives
\[\label{attached:kill:weak-equation}
|B_V(\psi_{R_j},h)|^2
=|B_V(\psi_{R_j},h_\perp)|^2
\le Q_V(\psi_{R_j})Q_V(h_\perp)\to0
\quad\text{as }j\to\infty.
\]
On a ball containing $\operatorname{supp}h$, the local $H^1$
convergence of $\psi_{R_j}$ to $\psi$ and boundedness of $V$
give $B_V(\psi_{R_j},h)\to B_V(\psi,h)$ by Cauchy--Schwarz.
Hence \eqref{attached:kill:weak-equation} implies $B_V(\psi,h)=0$. Thus $\psi$ solves \eqref{attached:kill:jacobi} throughout
$\R^3$. By construction, $\psi=0$ on the open nodal domain $D_{m+2}$, so unique
continuation for a locally bounded Schr\"odinger potential
\cite{Aronszajn} gives
$\psi\equiv0$, a contradiction.
\end{proof}

\begin{remark}\label{attached:kill:sequence}
The bound of $m+1$ nodal domains remains valid when
\eqref{attached:kill:annular-smallness} holds along a sequence $R_j\to\infty$. Every quadratic-form
calculation in the proof uses compactly supported functions.
\end{remark}

\begin{corollary}\label{attached:kill:euclidean}
Let $u$ satisfy \eqref{general:eq:potential}--\eqref{general:eq:pde}, and suppose that
\[\label{attached:kill:energy-index}
\int_{\R^3}|\nabla u|^2\dd x<\infty,\qquad
m=\ind(u)<\infty.
\]
Every nonzero $w_X$ has at most $m+1$ global nodal domains.
\end{corollary}

\begin{proof}
Recall $X(x)=b+Ax$ and $w_X=X\cdot\nabla u$ from
\eqref{attached:kill:field}. The vector field $X$ generates Euclidean
isometries. Since $A^T=-A$ and the Hessian of $u$ is symmetric,
$\sum_{i,j}A_{ij}\partial_{ij}u=0$. Thus
$\Delta(X\cdot\nabla u)=X\cdot\nabla\Delta u$, and differentiating
\eqref{general:eq:pde} gives
\[\label{attached:kill:field-equation}
-\Delta w_X-f'(u)w_X=0\quad\text{in }\R^3.
\]
These weak differentiations are justified by
$u\in W^{3,p}_{\mathrm{loc}}(\R^3)$ for every finite $p$.

For $x\ne0$, the spherical tangential gradient is $\nabla_\tau u=\nabla u-(x\cdot\nabla u)x/|x|^2$.
By the finite Dirichlet energy hypothesis in \eqref{attached:kill:energy-index},
Lemma~\ref{general:thm:energy-alternative} gives $C_1,R_1>0$ such that
\[\label{attached:kill:angular-tail}
\int_{|x|>R}|\nabla_\tau u|^2\dd x\le C_1R^{-2}
\quad\text{for }R\ge R_1.
\]
Since $x\cdot Ax=0$ by skew symmetry, $Ax$ is tangent to
$\partial B_{|x|}$ for $x\ne0$. Hence, with $\|A\|$ denoting the
operator norm,
\[\label{attached:kill:field-annulus}
\begin{split}
\int_{B_{2R}\setminus B_R}w_X^2\dd x
&\le
2|b|^2\int_{B_{2R}\setminus B_R}|\nabla u|^2\dd x\\
&\quad+
8\|A\|^2R^2\int_{|x|>R}|\nabla_\tau u|^2\dd x
\le o(1)+8C_1\|A\|^2
\quad\text{as }R\to\infty.
\end{split}
\]
For $V=f'(u)$, the form $Q_V=Q_u$ has index $m$ by
\eqref{attached:kill:energy-index}. Dividing \eqref{attached:kill:field-annulus} by $R^2$ gives
\eqref{attached:kill:annular-smallness} for $w=w_X$. If $w_X\not\equiv0$,
\eqref{attached:kill:field-equation} now permits application of
Theorem~\ref{attached:kill:cutoff-courant}.
\end{proof}

\begin{corollary}
If $u$ is stable on $\R^3$, $\|u\|_\infty<1$, and $f'\ge0$ near zero, then $u\equiv0$.
\end{corollary}
\begin{proof}
Lemma~\ref{general:cent:finite-energy} gives finite Dirichlet energy.
Since stability gives $\ind(u)=0$, Proposition~\ref{attached:poh:negative}
implies that $u$ is constant. For $u\equiv c\in(-1,1)$,
\eqref{general:eq:pde} gives $f(c)=0$; hence $c=0$ by
\eqref{general:eq:potential}.
\end{proof}
\subsection{The Kelvin transformation}
For a relatively closed set $A\subset B_\rho\setminus\{0\}$, where $\rho>0$,
an end approaching zero is a compatible family of connected components of
$A\cap B_r$ for all sufficiently small $r>0$, each with zero in its closure.
Writing $C_r$ for the selected component of $A\cap B_r$, compatibility
means $C_s\subset C_r$ whenever $0<s<r$ and both components are defined.
We identify families that agree for all sufficiently small $r$.

\begin{lemma}\label{attached:lem:critical-energy}
Suppose that, for some $R_0>0$ and $C_1>0$, a bounded classical function
$u$ satisfies $-\Delta u=C_1u^5$ in
$G=\R^3\setminus\overline B_{R_0}$ and
\[\label{attached:eq:critical-stability}
\int_G\bigl(|\nabla\xi|^2-5C_1u^4\xi^2\bigr)\dd x\ge0
\quad\text{for }\xi\in C_c^\infty(G).
\]
If $u$ is $C^2$ on $\R^3$, then
$u\in L^6(\R^3)\cap\mathcal D^{1,2}(\R^3)$.
\end{lemma}

\begin{proof}
For $0\le\eta\le1$ in $C_c^\infty(G)$, test the equation with
$u\eta^6$ and \eqref{attached:eq:critical-stability} with $u\eta^3$.
Expanding both expressions gives
\[\label{attached:eq:critical-test}
4C_1\int_Gu^6\eta^6\dd x
\le9\int_Gu^2\eta^4|\nabla\eta|^2\dd x
\quad\text{for }0\le\eta\le1,\ \eta\in C_c^\infty(G).
\]
Set $I_\eta=\int_Gu^6\eta^6\dd x$. By H\"older's inequality,
\[
4C_1I_\eta\le9I_\eta^{1/3}
\left(\int_G|\nabla\eta|^3\dd x\right)^{2/3}.
\]
Division by $I_\eta^{1/3}$ for $I_\eta>0$ yields
\[\label{attached:eq:l6}
\int_Gu^6\eta^6\dd x
\le\left(\frac9{4C_1}\right)^{3/2}
\int_G|\nabla\eta|^3\dd x
\quad\text{for }0\le\eta\le1,\ \eta\in C_c^\infty(G);
\]
the inequality also holds when $I_\eta=0$.

Choose $\eta_R\in C_c^\infty(G)$ with $0\le\eta_R\le1$,
$\eta_R=1$ on $B_R\setminus B_{2R_0+2}$,
$\eta_R=0$ outside $B_{2R}$, and
$|\nabla\eta_R|\le C_2/R$ on $B_{2R}\setminus B_R$, for $R>2R_0+2$.
The inner cutoff on $B_{2R_0+2}$ is independent of $R$, and
$\int_G|\nabla\eta_R|^3\dd x\le C_2$, independently of $R$.
By Fatou's lemma and \eqref{attached:eq:l6},
$u\in L^6(\R^3\setminus B_{2R_0+2})$. Since $u$ is bounded,
$\int_{B_{2R_0+2}}|u|^6\dd x<\infty$, and consequently
$u\in L^6(\R^3)$.

Next, take $\zeta_R=\eta_R$ and test the equation with
$u\zeta_R^2$. Young's inequality gives
\[\label{attached:eq:gradient-energy}
\int_G\zeta_R^2|\nabla u|^2\dd x
\le2C_1\int_Gu^6\zeta_R^2\dd x
+4\int_Gu^2|\nabla\zeta_R|^2\dd x
\quad\text{for }R>2R_0+2.
\]
The integral of $u^2|\nabla\zeta_R|^2$ on $G\cap B_{2R_0+2}$
is bounded independently of $R$, since the inner cutoff is fixed.
On $B_{2R}\setminus B_R$, H\"older's inequality gives
\[\label{attached:eq:outer-error}
\int_{B_{2R}\setminus B_R}u^2|\nabla\zeta_R|^2\dd x
\le C_3
\left(\int_{B_{2R}\setminus B_R}|u|^6\dd x\right)^{1/3}
\to0\quad\text{as }R\to\infty.
\]
By \eqref{attached:eq:gradient-energy} and Fatou's lemma,
$\nabla u\in L^2(\R^3\setminus B_{2R_0+2})$. Since $u$ is $C^2$
on $\R^3$, its Dirichlet integral on $B_{2R_0+2}$ is finite as well.
Choose smooth cutoffs $\chi_R$ equal to one on $B_R$, supported in
$B_{2R}$, with $|\nabla\chi_R|\le C_3/R$. The $L^2$ tail of $\nabla u$
and the estimate for $u\nabla\chi_R$ as in \eqref{attached:eq:outer-error}
give $\|\nabla(u\chi_R-u)\|_{L^2(\R^3)}\to0$.
Mollifying $u\chi_R$ for each fixed $R$ proves $u\in\mathcal D^{1,2}(\R^3)$.
\end{proof}

\begin{lemma}\label{attached:lem:kelvin}
Let $u\in L^6(\R^3)\cap\mathcal D^{1,2}(\R^3)$ satisfy
$-\Delta u=C_1u^5$ weakly outside $\overline B_{R_0}$, with
$C_1,R_0>0$.
The function
\[\label{attached:eq:kelvin}
v(y)=|y|^{-1}u\!\left(\frac{y}{|y|^2}\right)
\quad\text{for }y\in\R^3\setminus\{0\}
\]
extends to a real analytic solution of $-\Delta v=C_1v^5$ in
$B_{R_0^{-1}}$.
\end{lemma}

\begin{proof}
For $x=y/|y|^2$, we have $\dd y=|x|^{-6}\dd x$ and $v(y)=|x|u(x)$; hence the Kelvin change of variables preserves the $L^6$ integral.
For a smooth compactly supported function supported away from zero, changing variables
in the Dirichlet integral adds
$\int_{\R^3}\operatorname{div}(u^2x/|x|^2)\dd x=0$.
Since a point in $\R^3$ has zero $H^1$ capacity, smooth functions compactly supported away from zero are dense in $\mathcal D^{1,2}(\R^3)$. Density therefore proves preservation of the Dirichlet norm on
$\mathcal D^{1,2}(\R^3)$. Consequently $v\in H^1(B_{R_0^{-1}})$.
Changing variables in the weak equation gives
\[\label{attached:eq:kelvin-pde}
-\Delta v=C_1v^5
\quad\text{for }0<|y|<R_0^{-1}.
\]

Fix $\phi\in C_c^\infty(B_{R_0^{-1}})$. Let
$\chi_\varepsilon$ vanish on $B_\varepsilon$, equal one outside
$B_{2\varepsilon}$, and satisfy
$|\nabla\chi_\varepsilon|\le C_2/\varepsilon$.
Using $\phi\chi_\varepsilon$ in \eqref{attached:eq:kelvin-pde}, the additional
gradient term is bounded by
\[\label{attached:eq:capacity}
\left|\int_{B_{R_0^{-1}}}
\phi\nabla v\cdot\nabla\chi_\varepsilon\dd y\right|
\le C_3\varepsilon^{1/2}\|\phi\|_{L^\infty(B_{R_0^{-1}})}
\|\nabla v\|_{L^2(B_{2\varepsilon})}
\to0\quad\text{as }\varepsilon\downarrow0.
\]
The integrals of $\chi_\varepsilon\nabla v\cdot\nabla\phi$ and $\chi_\varepsilon v^5\phi$ converge by dominated convergence, since
$\nabla v\in L^2(B_{R_0^{-1}})$ and $v^5\in L^{6/5}(B_{R_0^{-1}})$.
Thus \eqref{attached:eq:kelvin-pde} holds weakly on the
whole ball.

We use the truncation argument of Brezis and Kato~\cite{BK} to improve
the integrability of $v$. Put
$a=C_1v^4\in L^{3/2}(B_{R_0^{-1}})$, and choose a Sobolev constant
$C_4$ such that
$\|\psi\|_{L^6(\R^3)}^2
\le C_4\int_{\R^3}|\nabla\psi|^2\dd y$ for compactly supported
$H^1$ functions on $\R^3$. Absolute continuity of the $L^6$ integral
allows us to choose $\rho>0$ with
$\overline B_\rho\subset B_{R_0^{-1}}$ and
\[\label{attached:eq:smallness}
\|a\|_{L^{3/2}(B_\rho)}\le\frac5{72C_4}.
\]
All integrals in the following truncation calculation are over $B_\rho$.
For $L>0$, define $t_L=\min(|v|,L)$ and $w_L=vt_L^2$ there.
Take $0\le\eta\le1$ in $C_c^\infty(B_\rho)$, with
$\eta=1$ on $B_{\rho/2}$. The function $\eta^2vt_L^4$ is an admissible
$H^1_0$ test, since its dependence on $v$ is Lipschitz for fixed $L$.
Writing
\[
I_L=\int\eta^2t_L^4|\nabla v|^2\dd y,\qquad
J_L=\int_{\{|v|<L\}}\eta^2t_L^4|\nabla v|^2\dd y
\quad\text{for }L>0,
\]
the tested equation and Young's inequality give
\[\label{attached:eq:truncation-one}
I_L+4J_L
\le2\int a(\eta w_L)^2\dd y
+4\int w_L^2|\nabla\eta|^2\dd y
\quad\text{for }L>0.
\]
The chain rule gives
$\int\eta^2|\nabla w_L|^2\dd y=I_L+8J_L\le(9/5)(I_L+4J_L)$.
It follows from \eqref{attached:eq:truncation-one} that
\[\label{attached:eq:truncation-two}
\int|\nabla(\eta w_L)|^2\dd y
\le\frac{36}{5}\int a(\eta w_L)^2\dd y
+\frac{82}{5}\int w_L^2|\nabla\eta|^2\dd y
\quad\text{for }L>0.
\]
By H\"older's inequality, Sobolev's inequality and
\eqref{attached:eq:smallness}, the coefficient multiplying $\|\eta w_L\|_{L^6}^2$ after applying Sobolev's inequality is at most $(36/5)C_4\|a\|_{L^{3/2}(B_\rho)}\le1/2$; hence $\frac12\|\eta w_L\|_{L^6(B_\rho)}^2$ can be absorbed
into the left-hand side of the Sobolev estimate.
Since $w_L^2\le|v|^6$, we obtain
\[\label{attached:eq:l18}
\|\eta w_L\|_{L^6(B_\rho)}^2
\le\frac{164}{5}C_4\int|v|^6|\nabla\eta|^2\dd y
\quad\text{for }L>0.
\]
Letting $L\to\infty$ in \eqref{attached:eq:l18} proves
$v\in L^{18}(B_{\rho/2})$. Hence $v^5\in L^{18/5}(B_{\rho/2})$, and interior
elliptic estimates give $v\in W^{2,18/5}_{\rm loc}(B_{\rho/2})$.
Sobolev embedding gives local boundedness, and the polynomial equation
then gives smoothness by successive interior estimates. At each point of $B_{R_0^{-1}}$, absolute continuity of the integral of $|v|^6$ permits a ball on which the bound in \eqref{attached:eq:smallness} holds. The preceding argument gives smoothness on a smaller concentric ball.
Analytic elliptic regularity~\cite[Section~5.8, Theorem~5.8.6]{Morrey}
now gives real analyticity, because the principal part is the Laplacian
and the nonlinearity is a polynomial.
\end{proof}

\begin{lemma}\label{attached:lem:analytic-ends}
If $v$ is real analytic on a neighbourhood of $\overline B_\rho$,
then $\{v=0\}\cap(B_r\setminus\{0\})$ has finitely many
connected components for every $0<r<\rho$. Its end space approaching
zero is finite as well.
\end{lemma}

\begin{proof}
If $v(0)\ne0$, continuity makes the zero set empty near zero.
For any fixed $0<r<\rho$, simultaneously triangulate
$A_r=\{v=0\}\cap\overline B_r$, $A_r\cap\partial B_r$, and
$A_r\cap\{0\}$ by the semianalytic triangulation theorem
\cite[Theorems~1--2]{Loj}. The compact set $A_r$ corresponds to
a finite complex, and $A_r\cap\partial B_r$ and $A_r\cap\{0\}$ correspond to subcomplexes.
Deleting the subcomplexes corresponding to $A_r\cap\partial B_r$ and $A_r\cap\{0\}$ leaves a finite union of simplex
interiors. Each simplex interior is connected, so
$\{v=0\}\cap(B_r\setminus\{0\})$ has finitely many connected
components.

To count the ends approaching zero, suppose $v(0)=0$ and put
$A=\{v=0\}\cap\overline B_{\rho/2}$. The simultaneous triangulation
theorem of \L ojasiewicz~\cite[Theorems~1--2]{Loj} gives a triangulation
of $A$ compatible with $\{0\}$. Compactness of $A$ makes the corresponding
subcomplex finite, and the point corresponding to zero is a vertex $p$.
Let $J$ be the link of the vertex $p$ in this finite simplicial complex,
and let $|J|$ denote its geometric realisation.

In the geometric realisation of the complex, the truncated stars
\[
N_t=\{p\}\cup\{(1-s)p+sz:z\in|J|,\ 0<s<t\}
\quad\text{for }0<t<1
\]
form a neighbourhood basis at $p$. Moreover,
$N_t\setminus\{p\}$ is homeomorphic to $|J|\times(0,t)$.
If $J_1,\ldots,J_m$ are the connected components of $|J|$,
the components of $N_t\setminus\{p\}$ are the images of
$J_i\times(0,t)$ under $(z,s)\mapsto(1-s)p+sz$.
For $0<t'<t$, the image of $J_i\times(0,t')$ is contained in
the image of $J_i\times(0,t)$ for the same $i$. Under the triangulation homeomorphism, the images of $N_t$ form
a neighbourhood basis of zero in $A$, as do the sets $A\cap B_r$. We bound the number of components meeting arbitrarily small
neighbourhoods of zero by the number $m$ of components of $|J|$.
More precisely, let $C$ be a component of $A\cap(B_r\setminus\{0\})$
with zero in its closure. Write $\Theta$ for the triangulation homeomorphism onto $A$.
Choose $t_r>0$ such that $\Theta(N_{t_r})\subset B_r$.
Since the closure of $C$ contains zero, there are points of $C$
in $\Theta(N_t\setminus\{p\})$ for arbitrarily small $t>0$.
Choose a sequence of points of $C$ in $\Theta(N_{t_j}\setminus\{p\})$
with $t_j\downarrow0$ and $t_j<t_r$. Since $1\le i\le m$, a subsequence
of the chosen points lies in the images of $J_i\times(0,t_j)$
under the truncated-star parametrization followed by $\Theta$, for one fixed $i$.
The connected set $\Theta(\{(1-s)p+sz:z\in J_i,\ 0<s<t_r\})$
lies in $A\cap(B_r\setminus\{0\})$ and meets $C$, hence lies in $C$.
Distinct components $C$ cannot contain the same connected set.
Thus at most $m$ components of $A\cap(B_r\setminus\{0\})$
have zero in their closure, for every sufficiently small $r$.
If $m+1$ distinct ends existed, a sufficiently small common radius
would distinguish all $m+1$ selected components by compatibility,
contradicting the upper bound $m$ on the number of components
whose closures contain zero.
\end{proof}

\begin{theorem}\label{attached:thm:critical}
Assume \eqref{general:eq:potential}--\eqref{general:eq:pde} and $\ind(u)<\infty$.
If there exist $C_1>0$ and $R_1>0$ such that
\[\label{attached:eq:critical-exterior}
-\Delta u=C_1u^5
\quad\text{for }x\in\R^3\setminus\overline B_{R_1},
\]
then $N_u(R)<\infty$ for every sufficiently large $R$, and
$Z_u$ has finitely many ends.
\end{theorem}

\begin{proof}
By Lemma~\ref{lem:stable}, choose $R_0\ge R_1$ such that $u$ is stable
on $G=\R^3\setminus\overline B_{R_0}$. If $u$ is constant on $G$,
\eqref{attached:eq:critical-exterior} gives $u=0$ there. Thus
$N_u(R)=1$ for every $R\ge R_0$, and the exterior zero set has one end.

Otherwise, $I=u(G)$ is an interval containing more than one
point, because $G$ is connected and $u$ is continuous.
By \eqref{general:eq:pde} and \eqref{attached:eq:critical-exterior},
$f(s)=C_1s^5$ for every $s\in I$. Differentiating on $I^\circ$ and
using continuity at any attained endpoints gives
\[\label{attached:eq:critical-linearization}
f'(u(x))=5C_1u(x)^4
\quad\text{for }x\in G.
\]
Thus exterior stability is exactly
\eqref{attached:eq:critical-stability}. Lemma~\ref{attached:lem:critical-energy} gives
$u\in L^6(\R^3)\cap\mathcal D^{1,2}(\R^3)$, and
Lemma~\ref{attached:lem:kelvin} gives an
analytic extension of $v$ in \eqref{attached:eq:kelvin} across zero.
By Lemma~\ref{attached:lem:analytic-ends}, the zero set of $v$ has finitely many
connected components in every sufficiently small punctured ball,
and finitely many ends approaching zero. The inversion $y=x/|x|^2$ maps
$Z_u\setminus\overline B_R$ onto $\{v=0\}\cap(B_{R^{-1}}\setminus\{0\})$
homeomorphically. With $r=R^{-1}$, inclusion of components as $R$ increases
corresponds exactly to inclusion of components as $r$ decreases; unboundedness
of a component in the $x$-variables is equivalent to zero being
in the closure of its image. Hence the two end spaces are in bijection.
\end{proof}
\begin{lemma}\label{attached:lem:bounded-potential-ends}
Let $a\in L^\infty(B_s;\R)$ and let $v\in H^1(B_s;\R)$ be a nonzero
weak solution of
\[\label{attached:eq:bounded-potential}
\Delta v+a(y)v=0\quad\text{for }y\in B_s,
\]
where $s>0$. The zero set of the continuous representative of $v$ has
finitely many ends approaching zero.
\end{lemma}

\begin{proof}
Choose $r_0\in(0,s)$ so small that
$r_0^2\|a\|_{L^\infty(B_s)}/6\le1/3$. The Dirichlet inverse $G_{r_0}$ of
$-\Delta$ on $B_{r_0}$ has norm at most $r_0^2/6$ on $L^\infty$,
by comparison with $(r_0^2-|y|^2)/6$. The map
$p\mapsto1+G_{r_0}(ap)$ has Lipschitz constant at most $1/3$ on
$L^\infty(B_{r_0})$. For its fixed point,
$\|p-1\|_\infty\le (1/3)(1+\|p-1\|_\infty)$, so
$\|p-1\|_\infty\le1/2$. Therefore
\[\label{attached:eq:positive-gauge}
\Delta p+ap=0,\qquad \frac12\le p\le\frac32
\quad\text{for }y\in B_{r_0}.
\]
Interior $W^{2,q}$ estimates for any finite $q>3$ imply that $p$ is
$C^{1,\alpha}$ on $B_{r_0/2}$ for some $\alpha>0$.
Interior elliptic estimates also give $v\in W^{2,6}_{\rm loc}(B_s)$, since $av\in L^6_{\rm loc}(B_s)$; in particular $v$ is continuous. Set $z(y)=v(y)/p(y)$ for $y\in B_{r_0/2}$. Testing the equations for $v$ and $p$ with
$p\phi$ and $v\phi$, respectively, for
$\phi\in C_c^\infty(B_{r_0/2})$, and subtracting gives
\[\label{attached:eq:gauge-equation}
\operatorname{div}(p^2\nabla z)=0.
\]
Write $I_{3\times3}$ for the $3\times3$ identity matrix.
Since $p\in C^{1,\alpha}(B_{r_0/2})$ with bounded first derivatives there,
$p^2I_{3\times3}$ is Lipschitz, and \eqref{attached:eq:positive-gauge}
gives $\frac14|\xi|^2\le p(y)^2|\xi|^2\le\frac94|\xi|^2$
for $y\in B_{r_0/2}$ and $\xi\in\R^3$.
Since $p>0$ and $z=v/p$, $\{z=0\}=\{v=0\}$ and
$\operatorname{sgn}z=\operatorname{sgn}v$ on $B_{r_0/2}$.

If $z(0)\ne0$, continuity gives a neighbourhood of zero without zeros of $v$. Suppose $z(0)=0$.
Choose $d>0$ so that \eqref{attached:eq:gauge-equation} holds on a neighbourhood
of $\overline B_{10d}$, and put $\widetilde z(y)=z(dy)$ for $y\in B_{10}$.
\revision{If $\sup_{B_2}|\widetilde z|=0$, then $v=pz$ vanishes on an open ball; unique continuation for $\Delta v+av=0$~\cite{Aronszajn} would give $v\equiv0$, contrary to the hypothesis. Thus $\sup_{B_2}|\widetilde z|>0$.} Thus
$D_0=\log(\sup_{B_4}|\widetilde z|/\sup_{B_2}|\widetilde z|)$ is finite.
The local doubling estimates of Lin and Lin~\cite[Section~2]{LL}
give a constant $C_1<\infty$, depending on $D_0$ and the ellipticity and Lipschitz bounds
of the rescaled matrix $p(dy)^2I_{3\times3}$, such that
\[\label{attached:eq:full-doubling}
\sup_{B_s(b)}|\widetilde z|
\le C_1\sup_{B_{s/2}(b)}|\widetilde z|
\quad\text{for }s>0\text{ and }B_s(b)\subset B_2.
\]
For $0<r<d/10$, set $z_r(y)=z(ry)$ on $B_{10}$.
Because $z_r(y)=\widetilde z((r/d)y)$ and $(r/d)B_8\subset B_2$, \eqref{attached:eq:full-doubling} gives
$\sup_{B_s(b)}|z_r|\le C_1\sup_{B_{s/2}(b)}|z_r|$
for $0<r<d/10$, $s>0$ and $B_s(b)\subset B_8$. For $0<r<d/10$, the bounds $1/2\le p\le3/2$ on $B_{r_0/2}$
give $\frac14|\xi|^2\le p(ry)^2|\xi|^2\le\frac94|\xi|^2$
for $y\in B_{10}$ and $\xi\in\R^3$. Also
$|\nabla_y(p(ry)^2)|\le 2r\|p\|_{L^\infty(B_{r_0/2})}
\|\nabla p\|_{L^\infty(B_{r_0/2})}$, which is bounded independently of $r$.
The nodal-domain estimate of Lin and Lin~\cite[Corollary~3.3]{LL}
therefore gives $r_1>0$ and an integer $T_0<\infty$ such that
\[\label{attached:eq:local-domain-count}
\#\{\text{components of }B_{4r}\setminus\{z=0\}
       \text{ meeting }B_r\}\le T_0
\quad\text{for }0<r<r_1.
\]
The strong maximum principle and unique continuation for
\eqref{attached:eq:gauge-equation} imply that every zero of $z$ has both signs
in each neighbourhood. Removing the point zero leaves every sign
domain unchanged, since $z(0)=0$. Apply Lemma~\ref{general:lem:separation} on
$\mathcal M=B_{4r}\setminus\{0\}$ with $U=B_r\setminus\{0\}$.
The homotopy $y\mapsto ((1-t)|y|+2rt)y/|y|$, $0\le t\le1$,
retracts $\mathcal M$ onto $\partial B_{2r}$. Thus
$H_1(\mathcal M;\mathbb Z)=H_1(\sphere^2;\mathbb Z)=0$. Write $P_r$ and $N_r$ for the numbers of components of $\{z>0\}\cap B_{4r}$ and $\{z<0\}\cap B_{4r}$
meeting $U$, respectively. By
\eqref{attached:eq:local-domain-count}, $P_r+N_r\le T_0$, and
Lemma~\ref{general:lem:separation} gives
\[\label{attached:eq:local-zero-count}
\#\{\text{components of }\{z=0\}\cap(B_{4r}\setminus\{0\})
       \text{ meeting }B_r\}
\le P_rN_r\le\left\lfloor\frac{T_0^2}{4}\right\rfloor
\quad\text{for }0<r<r_1.
\]

For each end approaching zero, denote its selected component of
$\{z=0\}\cap(B_s\setminus\{0\})$ by $C_s$ for sufficiently small $s>0$.
Since $0\in\overline C_s$, $C_s\cap B_t\ne\varnothing$ for every $0<t<s$.
For a finite collection of distinct ends, choose for each pair a radius
at which the two corresponding components differ. Take $4r$ smaller
than all these radii and within the domain of definition of every
chosen end. Compatibility under inclusion implies that the selected
components of $\{z=0\}\cap(B_{4r}\setminus\{0\})$ remain pairwise distinct:
each is contained in the component selected at the larger radius.
Since zero belongs to the closure of each selected component, each
meets $B_r$. Hence a collection
of more than $\lfloor T_0^2/4\rfloor$ ends would contradict
\eqref{attached:eq:local-zero-count}. This proves the lemma.
\end{proof}

\begin{theorem}\label{attached:thm:fifth-order}
Assume \eqref{general:eq:potential}--\eqref{general:eq:pde} and
\[\label{attached:eq:fifth-energy}
\int_{\R^3}|\nabla u|^2\dd x<\infty.
\]
Suppose that there are $C_1>0$ and $\delta\in(0,1)$ such that
\[\label{attached:eq:fifth-growth}
|W'(s)|\le C_1|s|^5\quad\text{for }|s|\le\delta.
\]
Then $Z_u$ has finitely many ends.
\end{theorem}

\begin{proof}
By Proposition~\ref{general:prop:finite-energy-limit}, $u$ tends uniformly to
zero at infinity and belongs to $L^6(\R^3)\cap\mathcal D^{1,2}(\R^3)$.
Define $v$ by \eqref{attached:eq:kelvin}. The Kelvin transformation preserves the $L^6$ norm and the
$\mathcal D^{1,2}$ norm, as shown in Lemma~\ref{attached:lem:kelvin}.
In particular, $\nabla v\in L^2(\R^3)$ and $v\in L^6(\R^3)$.
H\"older's inequality gives $\|v\|_{L^2(B_s)}\le
|B_s|^{1/3}\|v\|_{L^6(B_s)}$, so $v\in H^1(B_s)$ for every $s>0$. Choose $s>0$ small
enough that $|y|\,|v(y)|\le\delta$ for $0<|y|<s$.
For $0<|y|<s$, define
\[\label{attached:eq:fifth-coefficient}
a(y)=
\begin{cases}
|y|^{-4}\dfrac{f(|y|v(y))}{|y|v(y)},&\text{for }v(y)\ne0,\\[6pt]
0,&\text{for }v(y)=0.
\end{cases}
\]
Assign any value to $a(0)$. Kelvin covariance and
\eqref{attached:eq:fifth-growth} give
\[\label{attached:eq:fifth-equation}
-\Delta v=av,\qquad |a(y)|\le C_1|v(y)|^4
\quad\text{for }0<|y|<s.
\]
Thus $a\in L^{3/2}(B_s)$ and $av\in L^{6/5}(B_s)$.
The cutoff estimate at the origin in \eqref{attached:eq:capacity} extends the weak equation
across zero.

The critical integrability estimate uses the coefficient bound in
\eqref{attached:eq:fifth-equation}. Choose $\rho\in(0,s)$ so that
$\|a\|_{L^{3/2}(B_\rho)}\le5/(72C_2)$, where $C_2$ is a Sobolev
constant. Take $\eta\in C_c^\infty(B_\rho)$ with $0\le\eta\le1$
and $\eta=1$ on $B_{\rho/2}$. With $t_L=\min(|v|,L)$ and
$w_L=vt_L^2$, the test $\eta^2vt_L^4$ gives
\eqref{attached:eq:truncation-two} with $|a|$ in place of $a$.
The term $(36/5)\int|a|(\eta w_L)^2$ is bounded by
$(36/5)\|a\|_{L^{3/2}(B_\rho)}\|\eta w_L\|_{L^6(B_\rho)}^2$.
After applying Sobolev's inequality, its coefficient is at most
$(36/5)C_2\|a\|_{L^{3/2}(B_\rho)}\le1/2$.
Absorbing $\frac12\|\eta w_L\|_{L^6(B_\rho)}^2$ into the
left-hand side of the Sobolev estimate and using $w_L^2\le|v|^6$ gives
\[\label{attached:eq:fifth-l18}
\|\eta w_L\|_{L^6(B_\rho)}^2
\le\frac{164C_2}{5}\int_{B_\rho}|v|^6|\nabla\eta|^2\dd y
\quad\text{for }L>0.
\]
Letting $L\to\infty$ in \eqref{attached:eq:fifth-l18} proves
$v\in L^{18}(B_{\rho/2})$. By \eqref{attached:eq:fifth-equation},
$av\in L^{18/5}(B_{\rho/2})$, so interior $W^{2,18/5}$ estimates and
Sobolev embedding give $v\in L^\infty(B_{\rho/4})$.
The inequality $|a|\le C_1|v|^4$ in \eqref{attached:eq:fifth-equation}
now gives $a\in L^\infty(B_{\rho/4})$.

If $v\equiv0$ on $B_{\rho/4}$, then $u\equiv0$ on
$\R^3\setminus\overline B_{4/\rho}$ by \eqref{attached:eq:kelvin}, and
$Z_u$ has one end. Otherwise
Lemma~\ref{attached:lem:bounded-potential-ends} gives finitely many ends of
$\{v=0\}$ approaching zero. Inversion identifies these compatible
components with the ends of $Z_u$, as in the proof of
Theorem~\ref{attached:thm:critical}.
\end{proof}

\begin{theorem}\label{attached:an:odd-analytic}
Assume \eqref{general:eq:potential}--\eqref{general:eq:pde} and
$\int_{\R^3}|\nabla u|^2\dd x<\infty$.
Suppose that $f$ is odd and real analytic on $(-\delta,\delta)$
for some $\delta\in(0,1)$, and that
$|f(s)|\le C_1|s|^5$ for $|s|<\delta$.
Then there is $R_0>0$ such that
$Z_u\setminus\overline B_R$ has finitely many connected
components for every $R\ge R_0$.
\end{theorem}

\begin{proof}
By the estimates \eqref{attached:eq:fifth-equation}--\eqref{attached:eq:fifth-l18}
in the proof of Theorem~\ref{attached:thm:fifth-order}, the Kelvin transform $v$
defined in \eqref{attached:eq:kelvin} belongs to $H^1(B_{r_1})\cap L^\infty(B_{r_1})$
for some $r_1>0$. Since $f$ is odd and analytic and $|f(s)|\le C_1|s|^5$ near zero, there are real numbers $a_{2k+1}$, $k\ge2$, such that
\[\label{attached:an:series}
f(s)=\sum_{k=2}^\infty a_{2k+1}s^{2k+1}
\quad\text{for }|s|<\delta_1,
\]
where the series converges absolutely for $|s|<\delta_1$
for some $\delta_1\in(0,\delta]$.
For $y\ne0$, Kelvin covariance and \eqref{attached:an:series} give
\[\label{attached:an:kelvin-series}
-\Delta v
=\sum_{k=2}^\infty
a_{2k+1}(y_1^2+y_2^2+y_3^2)^{k-2}v^{2k+1}
\quad\text{when }|y|\,|v(y)|<\delta_1.
\]
The right-hand side of \eqref{attached:an:kelvin-series} equals $G(y,v(y))$, where
\[\label{attached:an:G}
G(y,t)=\sum_{k=2}^\infty
a_{2k+1}(y_1^2+y_2^2+y_3^2)^{k-2}t^{2k+1}
\]
defines a real analytic function near $(0,t_0)$ for every fixed
$t_0\in\R$. Indeed, choose $M>|t_0|+1$ and $r_*>0$ with
$\sqrt{3}r_*M<\delta_1$. On the complex polydisc $|y_i|<r_*$,
$|t|<M$, the absolute value of the $k$th term is bounded by
$|a_{2k+1}|(3r_*^2)^{k-2}M^{2k+1}$.
With $b=\sqrt3r_*M<\delta_1$, the sum of the bounds equals
$(3r_*^2)^{-2}M\sum_{k=2}^\infty |a_{2k+1}|(\sqrt3r_*M)^{2k}$,
which converges by absolute convergence of \eqref{attached:an:series}
at $s=b>0$. Hence $G$ is holomorphic on the polydisc and real analytic
on its real part. The cutoff argument in \eqref{attached:eq:capacity} extends
$-\Delta v=G(y,v)$ weakly across zero. Since $v$ is bounded and
$G$ is real analytic on a neighbourhood of its graph for sufficiently
small $|y|$, interior elliptic estimates give smoothness of $v$ there.
Analytic elliptic regularity
\cite[Section~5.8, Theorem~5.8.6]{Morrey} makes $v$ real analytic
near zero. By Lemma~\ref{attached:lem:analytic-ends}, the set
$\{v=0\}\cap(B_r\setminus\{0\})$ has finitely many connected
components for every sufficiently small $r>0$. Inversion maps
these sets homeomorphically onto
$Z_u\setminus\overline B_{1/r}$, which proves the theorem.
\end{proof}

\subsection{Decay in the presence of an unbounded zero component}

If $\Gamma$ is an unbounded connected component of $Z_u$, then
$\{|x|:x\in\Gamma\}$ is an unbounded interval. Thus for all sufficiently
large $r$, $h_r(\theta)=u(r\theta)$ for $\theta\in\sphere^2$ vanishes
at some point of $\sphere^2$. We estimate $\|h_r\|_\infty$ in terms
of $S(r)=\int_{\sphere^2}|\nabla_{\sphere^2}h_r|^2\dd S$
from \eqref{general:eq:polar-energies}.

\begin{lemma}\label{attached:lem:log-sphere}
Let $h$ be a Lipschitz function on $\sphere^2$ that vanishes at some
point, and set
\[
E=\int_{\sphere^2}|\nabla_{\sphere^2}h|^2\dd S(\theta),
\qquad L=\|\nabla_{\sphere^2}h\|_{L^\infty(\sphere^2)}.
\]
There is a universal constant $C_1>0$ such that
\[\label{attached:eq:log-sphere}
\|h\|_{L^\infty(\sphere^2)}^2
\le C_1E\log\left(\mathrm e+\frac{C_1L^2}{E}\right)
\quad\text{for }E>0.
\]
If $E=0$, then $h=0$ on $\sphere^2$.
\end{lemma}

\begin{proof}
Write $\bar h=(4\pi)^{-1}\int_{\sphere^2}h\dd S(\theta)$ and let $d(\theta,y)$ denote geodesic distance between
$\theta,y\in\sphere^2$. The mean-zero Green function of
$-\Delta_{\sphere^2}$ is
\[
G(\theta,y)=\frac{\log2-1-\log(1-\theta\cdot y)}{4\pi}
\quad\text{for }\theta,y\in\sphere^2,\ \theta\ne y.
\]
Here $\nabla_y$ and $\Delta_y$ act on the sphere in the second
variable, and $\delta_\theta$ is the unit Dirac mass at $\theta$.
The function $G$ satisfies
$-\Delta_yG=\delta_\theta-(4\pi)^{-1}$ and
$|\nabla_yG|=(4\pi)^{-1}\cot(d(\theta,y)/2)\le C_2/d(\theta,y)$.
The Green representation, justified for Lipschitz functions by
smooth approximation, gives
\[
h(\theta)-\bar h
=\int_{\sphere^2}\nabla_yG(\theta,y)\cdot\nabla_{\sphere^2}h(y)\dd S(y)
\quad\text{for }\theta\in\sphere^2.
\]
Split the Green representation into $d(\theta,y)<\varepsilon$
and $d(\theta,y)\ge\varepsilon$. In the first region, integrate
$C_2L/d(\theta,y)$; in the second, apply Cauchy--Schwarz. For
$0<\varepsilon\le\frac12$, integration in geodesic polar coordinates
gives $\int_{d<\varepsilon}d^{-1}\dd S\le C_3\varepsilon$
and $\int_{d\ge\varepsilon}d^{-2}\dd S\le C_3(1+|\log\varepsilon|)$,
where $d=d(\theta,y)$. Thus
\[\label{attached:eq:green-sphere-split}
|h(\theta)-\bar h|
\le C_4L\varepsilon
+C_4E^{1/2}(1+|\log\varepsilon|)^{1/2}
\quad\text{for }\theta\in\sphere^2,\ 0<\varepsilon\le\tfrac12.
\]
For $E>0$ we have $L>0$. Take $\varepsilon=\min(1/2,E^{1/2}/L)$ in
\eqref{attached:eq:green-sphere-split}. If $E^{1/2}/L\ge1/2$, then
$L\le2E^{1/2}$; if $E^{1/2}/L<1/2$, then $L\varepsilon=E^{1/2}$.
Thus \eqref{attached:eq:green-sphere-split} bounds
$\|h-\bar h\|_{L^\infty(\sphere^2)}^2$ by the right-hand side of
\eqref{attached:eq:log-sphere}, after adjusting the constant.
Choose $\theta_0\in\sphere^2$ with $h(\theta_0)=0$. Then
$|\bar h|=|h(\theta_0)-\bar h|\le\|h-\bar h\|_{L^\infty(\sphere^2)}$,
which proves \eqref{attached:eq:log-sphere} after increasing $C_1$.
If $E=0$, $h$ is constant on the connected sphere and $h(\theta_0)=0$.
\end{proof}

For a solution with finite Dirichlet energy, define
\[\label{attached:eq:dirichlet-tail}
E_u(R)=\int_{|x|>R}|\nabla u(x)|^2\dd x
\quad\text{for }R>0.
\]

\begin{lemma}\label{attached:lem:stable-finite-energy-decay}
Under \eqref{general:eq:potential}, let $u$ solve \eqref{general:eq:pde} with
$\ind(u)<\infty$ and $\int_{\R^3}|\nabla u|^2\dd x<\infty$.
Then
\[\label{attached:eq:stable-finite-energy-decay}
|u(x)|=o(|x|^{-1/2})\quad\text{as }|x|\to\infty.
\]
\end{lemma}

\begin{proof}
By Proposition~\ref{general:prop:finite-energy-limit}, $u\in L^6(\R^3)$.
Fix the annuli in $\R^3$
$\Omega_0=\{y:1/8<|y|<8\}$,
$\Omega_1=\{y:1/4<|y|<4\}$ and
$\Omega_2=\{y:1/3<|y|<3\}$.
Cabr\'e's interior estimate~\cite[Theorem~1.1, (1.8)]{Cabre},
applied on $\Omega_2$ with boundary-layer width $1/2$, gives
\[\label{attached:eq:cabre-fixed-annulus}
\sup_{1\le|y|\le2}|z(y)|
\le C_1\left(\|z\|_{L^1(\Omega_2)}
+\|\nabla z\|_{L^2(\Omega_2)}\right)
\]
for smooth stable solutions of $-\Delta z=\widehat f(z)$ on $\Omega_2$.
The constant $C_1$ depends only on $\Omega_2$, the dimension,
and the chosen boundary-layer width, independently of the $C^1$
function $\widehat f$.

Set $z_R(y)=u(Ry)$ and $f_R(s)=R^2f(s)$ for
$y\in\Omega_0$ and $s\in[-1,1]$.
Choose $R_2$ with $R_2/8$ larger than the exterior stability radius
from Lemma~\ref{lem:stable}. For $R\ge R_2$ and
$\phi\in C_c^\infty(\Omega_0)$, the test $\phi(x/R)$ lies in
the exterior stability region. Its quadratic form equals
$R\int_{\Omega_0}(|\nabla\phi|^2-f_R'(z_R)\phi^2)\dd y$,
which is nonnegative. Thus $z_R$ solves
$-\Delta z_R=f_R(z_R)$ and is stable on $\Omega_0$.
We justify \eqref{attached:eq:cabre-fixed-annulus} at the present regularity.
For each fixed $R$, strict domain monotonicity gives a positive first
Dirichlet eigenvalue for
$L_R=-\Delta-f_R'(z_R)$ on $\Omega_1$, since its first eigenvalue
on $\Omega_0$ is nonnegative.
Approximate $f_R$ in $C^1$ on a neighbourhood of
$z_R(\overline\Omega_1)$ by smooth functions $f_{R,j}$.
The invertibility of $L_R$ and the implicit-function theorem on
$W^{2,p}(\Omega_1)\cap W^{1,p}_0(\Omega_1)$, with $p>3$,
give solutions $z_{R,j}$ with the boundary values of $z_R$ and
$z_{R,j}\to z_R$ in $W^{2,p}(\Omega_1)$.
For fixed $R$, Sobolev embedding and convergence in $W^{2,p}(\Omega_1)$
give uniform convergence of $z_{R,j}$ to $z_R$.
Together with $C^1$ convergence of $f_{R,j}$, this gives
$\|f_{R,j}'(z_{R,j})-f_R'(z_R)\|_{L^\infty(\Omega_1)}\to0$.
By the Rayleigh quotient, the first eigenvalues of the corresponding
Dirichlet operators converge to the positive first eigenvalue of $L_R$. Thus $z_{R,j}$ is stable on $\Omega_1$ for sufficiently large $j$.
Since $f_{R,j}$ is smooth, interior elliptic regularity gives
smoothness of $z_{R,j}$ on a neighbourhood of $\overline\Omega_2$.
Applying \eqref{attached:eq:cabre-fixed-annulus} to $z_{R,j}$ and letting
$j\to\infty$ gives \eqref{attached:eq:cabre-fixed-annulus} with $z=z_R$.
The constant $C_1$ is independent of $R$ since the estimate is
on the fixed annulus $\Omega_2$.

Since $\Omega_2\subset\Omega_1$, the right-hand side of
\eqref{attached:eq:cabre-fixed-annulus} for $z=z_R$ is bounded by
$C_1(\|z_R\|_{L^1(\Omega_1)}+\|\nabla z_R\|_{L^2(\Omega_1)})$.
Under $x=Ry$, $\|z_R\|_{L^1(\Omega_1)}=
R^{-3}\|u\|_{L^1(R\Omega_1)}$ and
$\|\nabla z_R\|_{L^2(\Omega_1)}=
R^{-1/2}\|\nabla u\|_{L^2(R\Omega_1)}$.
Since $R\Omega_1\subset\{|x|>R/4\}$, the gradient norm
$R^{-1/2}\|\nabla u\|_{L^2(R\Omega_1)}$ is at most
$R^{-1/2}E_u(R/4)^{1/2}$. Hence
\[\label{attached:eq:cabre-rescaled}
\sup_{R\le|x|\le2R}|u(x)|
\le C_2\biggl(
R^{-3}\int_{R/4<|x|<4R}|u|\dd x
+R^{-1/2}E_u(R/4)^{1/2}\biggr)
\quad\text{for }R\ge R_2.
\]
By H\"older's inequality, the right-hand side is at most
\[
C_3R^{-1/2}\left(
\|u\|_{L^6(\{|x|>R/4\})}+E_u(R/4)^{1/2}\right)
\quad\text{for }R\ge R_2.
\]
By global integrability, $\|u\|_{L^6(\{|x|>R/4\})}\to0$ and $E_u(R/4)\to0$ as $R\to\infty$.
Since \eqref{attached:eq:cabre-rescaled} holds for every sufficiently large
$R$, this proves \eqref{attached:eq:stable-finite-energy-decay}.
\end{proof}

In the next proposition, $v$ is defined from $u$ by the formula
\eqref{attached:eq:kelvin}.

\begin{proposition}\label{attached:prop:persistent-zero-integrability}
Under \eqref{general:eq:potential}, let $u$ solve \eqref{general:eq:pde} with
$\ind(u)<\infty$ and $\int_{\R^3}|\nabla u|^2\dd x<\infty$.
Suppose that $Z_u$ has an unbounded connected component.
There are $C_1,C_2,C_3,C_4>0$ and $R_1>2$ such that
\[\label{attached:eq:persistent-zero-l2}
\int_{R<|x|<2R}u^2\dd x\le C_1\log R,
\qquad
\int_{B_R}u^2\dd x\le C_2(1+\log^2R)
\quad\text{for }R\ge2.
\]
For every $R\ge R_1$, there exists $\rho_R\in[R,2R]$ satisfying
\[\label{attached:eq:persistent-zero-sphere}
\sup_{|x|=\rho_R}|u(x)|
\le C_3R^{-3/2}\sqrt{\log R}.
\]
Moreover, $u\in L^p(\R^3)$ for every $p>2$, and
\[\label{attached:eq:persistent-zero-kelvin}
\begin{gathered}
\int_{0<|y|<1}|y|^{-4+\varepsilon}v(y)^2\dd y<\infty
\quad\text{for every }\varepsilon>0,\\
\int_{B_\rho}v(y)^2\dd y
\le C_4\rho^4\log(1/\rho)
\quad\text{for }0<\rho\le R_1^{-1}.
\end{gathered}
\]
\end{proposition}

\begin{proof}
For an unbounded connected component $\Gamma\subset Z_u$, the set
$\{|x|:x\in\Gamma\}$ is an unbounded interval. Choose $R_1>2$ such
that $\Gamma\cap\partial B_r\ne\varnothing$ for every $r\ge R_1$.
Increase $R_1$ so that \eqref{general:eq:finite-energy-alternative} and
\eqref{attached:eq:cabre-rescaled} hold for every $R\ge R_1$.
Interior estimates give $\|\nabla u\|_{L^\infty(\R^3)}<\infty$, so the
spherical Lipschitz constant of
$h_r(\theta)=u(r\theta)$, defined for $\theta\in\sphere^2$, is at
most $r\|\nabla u\|_{L^\infty(\R^3)}$.
By Lemma~\ref{attached:lem:log-sphere} and
\eqref{general:eq:finite-energy-alternative},
\[\label{attached:eq:persistent-zero-angular}
\begin{gathered}
\|h_r\|_{L^\infty(\sphere^2)}^2
\le C_5S(r)\log\left(\mathrm e+\frac{C_5r^2}{S(r)}\right),\\
\int_r^\infty S(s)\dd s\le C_6r^{-2}
\end{gathered}
\quad\text{for }r\ge R_1.
\]
The expression $S(r)\log(\mathrm e+C_5r^2/S(r))$ is assigned
its limiting value zero when $S(r)=0$.

For $\lambda>0$, define
$\Phi_\lambda(s)=s\log(\mathrm e+\lambda/s)$ for $s>0$ and
$\Phi_\lambda(0)=0$. For $s>0$, $\Phi_\lambda'(s)>0$ and
$\Phi_\lambda''(s)=-\lambda^2/[s(\mathrm e s+\lambda)^2]<0$.
For $R\le r\le2R$ and $s\ge0$, $\Phi_{C_5r^2}(s)\le\Phi_{4C_5R^2}(s)$.
Moreover, \eqref{attached:eq:persistent-zero-angular} gives
$R^{-1}\int_R^{2R}S(r)\dd r\le C_6R^{-3}$.
Applying Jensen's inequality to the increasing concave function
$\Phi_{C_7R^2}$ with $C_7\ge4C_5$, and using
$R\Phi_{C_7R^2}(C_6R^{-3})=O(R^{-2}\log R)$, gives
\[\label{attached:eq:persistent-zero-average}
\begin{aligned}
\int_R^{2R}\|h_r\|_{L^\infty(\sphere^2)}^2\dd r
&\le C_7R\Phi_{C_7R^2}
\left(\frac1R\int_R^{2R}S(r)\dd r\right)\\
&\le C_8R^{-2}\log R
\end{aligned}
\quad\text{for }R\ge R_1.
\]
Since $u(r\theta)=h_r(\theta)$, polar coordinates give
$\int_{R<|x|<2R}u^2\dd x\le
16\pi R^2\int_R^{2R}\|h_r\|_{L^\infty(\sphere^2)}^2\dd r$.
By \eqref{attached:eq:persistent-zero-average}, the preceding polar-coordinate
bound gives $\int_{R<|x|<2R}u^2\dd x\le16\pi C_8\log R$
for $R\ge R_1$.
Summing the annular bounds $C_1\log(2^j)$ for
$1\le j\le\lceil\log_2 R\rceil$ and adding the integral on $B_2$
gives the second estimate in \eqref{attached:eq:persistent-zero-l2}.
Increasing $C_1,C_2$ includes $2\le R\le R_1$.
By \eqref{attached:eq:persistent-zero-average}, some $\rho_R\in[R,2R]$
satisfies $\|h_{\rho_R}\|_\infty^2\le R^{-1}\int_R^{2R}\|h_r\|_\infty^2\dd r
\le C_8R^{-3}\log R$, which proves \eqref{attached:eq:persistent-zero-sphere}.

For $x=y/|y|^2$ and $r=|x|$, one has $v(y)=ru(x)$ and
$\dd y=r^{-6}\dd x$. Therefore
\[\label{attached:eq:persistent-zero-kelvin-weight}
\int_{0<|y|<1}|y|^{-4+\varepsilon}v^2\dd y
=\int_{|x|>1}|x|^{-\varepsilon}u^2\dd x<\infty
\quad\text{for every }\varepsilon>0,
\]
where finiteness follows from \eqref{attached:eq:persistent-zero-l2} and
$\sum_{j\ge0}2^{-j\varepsilon}(1+j)<\infty$.
For $R=\rho^{-1}$, use $x=y/|y|^2$,
$v(y)=|x|u(x)$ and $\dd y=|x|^{-6}\dd x$ to obtain
\[
\begin{aligned}
\int_{B_\rho}v^2\dd y
&=\int_{|x|>R}|x|^{-4}u^2\dd x\\
&\le C_9R^{-4}\sum_{j=0}^\infty
2^{-4j}(\log R+j\log2)
\le C_4\rho^4\log(1/\rho)
\end{aligned}
\quad\text{for }0<\rho\le R_1^{-1}.
\]
This proves \eqref{attached:eq:persistent-zero-kelvin}.

Finally, applying \eqref{attached:eq:persistent-zero-l2} on the four annuli $2^jR<|x|<2^{j+1}R$ for $j=-2,-1,0,1$ and using Cauchy--Schwarz in
\eqref{attached:eq:cabre-rescaled} yields
\[\label{attached:eq:persistent-zero-uniform}
\sup_{R\le|x|\le2R}|u(x)|
\le C_{10}\left(R^{-3/2}\sqrt{\log R}
+R^{-1/2}E_u(R/4)^{1/2}\right)
\quad\text{for }R\ge4R_1.
\]
By \eqref{attached:eq:stable-finite-energy-decay}, increase $R_1$ so that
$|u(x)|\le|x|^{-1/2}$ for $|x|\ge R_1$.
For each $p>2$, the bound $|u(x)|\le|x|^{-1/2}$ for $|x|\ge R_1$
and \eqref{attached:eq:persistent-zero-l2} give
\[
\begin{aligned}
\int_{R<|x|<2R}|u|^p\dd x
&\le \left(\sup_{R\le|x|\le2R}|u(x)|\right)^{p-2}
\int_{R<|x|<2R}u^2\dd x\\
&\le C_{11}R^{-(p-2)/2}\log R
\end{aligned}
\quad\text{for }R\ge R_1,
\]
where $C_{11}$ may depend on $p$.
For sufficiently large fixed $R_1$, the sum of the bounds for
$R=2^jR_1$, $j\ge0$, is finite because
$\sum_{j\ge0}2^{-j(p-2)/2}(1+j)<\infty$.
The integral on $B_{R_1}$ is finite by boundedness of $u$. Thus $u\in L^p(\R^3)$ for every $p>2$.
\end{proof}

\begin{theorem}\label{attached:thm:power-finite-ends}
Assume \eqref{general:eq:potential}--\eqref{general:eq:pde}, $\ind(u)<\infty$, and
\[
\int_{\R^3}|\nabla u|^2\dd x<\infty.
\]
Suppose that there are $p>7/3$, $C_1>0$, and $\delta\in(0,1)$ such that
\[\label{attached:eq:power-growth}
|W'(s)|\le C_1|s|^p\quad\text{for }|s|\le\delta.
\]
Then $Z_u$ has finitely many ends.
\end{theorem}

\begin{proof}
If $u\equiv0$, then $Z_u=\R^3$ has one end.
If every connected component of $Z_u$ is bounded, then $Z_u$ has no ends.
Hence it suffices to consider $u\not\equiv0$ and an unbounded
connected component of $Z_u$, as in Proposition~\ref{attached:prop:persistent-zero-integrability}. In particular,
$u\in L^q(\R^3)$ for every $q>2$. By decreasing $p$ in
\eqref{attached:eq:power-growth}, we may assume $7/3<p<5$.
Set $v(y)=|y|^{-1}u(y/|y|^2)$ for $y\ne0$. By
Proposition~\ref{general:prop:finite-energy-limit}, $u$ tends uniformly to zero
at infinity and belongs to $L^6(\R^3)\cap\mathcal D^{1,2}(\R^3)$.
Thus $v\in H^1(B_b)\cap L^6(B_b)$ for every $b>0$.
Choose $b_0>0$ so small that $|y|\,|v(y)|\le\delta$ for $0<|y|<b_0$.
For $0<|y|<b_0$ put $a(y)=|y|^{-4}f(|y|v(y))/(|y|v(y))$ if $v(y)\ne0$, and $a(y)=0$ otherwise; set $a(0)=0$. By \eqref{attached:eq:power-growth},
\[\label{attached:eq:power-coefficient}
|a(y)|\le C_2|y|^{p-5}|v(y)|^{p-1}
\quad\text{for }0<|y|<b_0.
\]
Since $p>1$, \eqref{attached:eq:power-growth} implies $f'(0)=0$, so the assigned
value $a(y)=0$ at zeros of $v$ agrees with the limit of the quotient
at every point different from the origin.

Under inversion, $\dd y=|x|^{-6}\dd x$ and
$|a(y)|^{3/2}=|x|^6|f(u(x))/u(x)|^{3/2}$. Consequently,
\[\label{attached:eq:power-critical-coefficient}
\begin{split}
\int_{B_{b_0}}|a|^{3/2}\dd y
&=\int_{|x|>b_0^{-1}}
\left|\frac{f(u(x))}{u(x)}\right|^{3/2}\dd x\\
&\le C_3\int_{|x|>b_0^{-1}}|u|^{3(p-1)/2}\dd x<\infty.
\end{split}
\]
Here $f(u(x))/u(x)$ is set equal to zero whenever $u(x)=0$,
as in the corresponding definition of $a(y)$ when $v(y)=0$. The final inequality follows from $3(p-1)/2>2$ and
Proposition~\ref{attached:prop:persistent-zero-integrability}.
Since $av\in L^{6/5}(B_{b_0})$, the point-cutoff calculation in
\eqref{attached:eq:capacity} extends the Kelvin equation to the full ball:
\[\label{attached:eq:power-kelvin-equation}
-\Delta v=av\quad\text{for }y\in B_{b_0},
\]
in the weak sense.

To improve the integrability of $v$, we test the Kelvin equation with truncated powers. For a real exponent $k\ge1$ and $L>0$, set
$t_L=\min(|v|,L)$ and $w_L=vt_L^{k-1}$. Testing
\eqref{attached:eq:power-kelvin-equation} with $\eta^2vt_L^{2k-2}$ and applying
Young's inequality gives
\[\label{attached:eq:power-bk-test}
\int_{B_{b_0}}|\nabla(\eta w_L)|^2\dd y
\le4k\int_{B_{b_0}} |a|(\eta w_L)^2\dd y
+10k^2\int_{B_{b_0}}w_L^2|\nabla\eta|^2\dd y
\quad\text{for }\eta\in C_c^1(B_{b_0}).
\]
Indeed, the coefficient of $\eta^2|\nabla w_L|^2$ in the tested
identity is at least $(2k-1)/k^2\ge1/k$.
For $\Lambda>0$, write $|a|=|a|\mathbf1_{\{|a|\le \Lambda\}}+
|a|\mathbf1_{\{|a|>\Lambda\}}$. By \eqref{attached:eq:power-critical-coefficient},
$\||a|\mathbf1_{\{|a|>\Lambda\}}\|_{L^{3/2}(B_{b_0})}\to0$
as $\Lambda\to\infty$. For each fixed $k$, choose $\Lambda$ sufficiently large that
$4kC_{18}\||a|\mathbf1_{\{|a|>\Lambda\}}\|_{L^{3/2}(B_{b_0})}
\le\frac12$, where $\|\varphi\|_{L^6(\R^3)}^2\le
C_{18}\int_{\R^3}|\nabla\varphi|^2\dd y$ for
$\varphi\in C_c^1(\R^3)$. By Sobolev and H\"older inequalities, the contribution from
$\{|a|>\Lambda\}$ is at most
$4kC_{18}\||a|\mathbf1_{\{|a|>\Lambda\}}\|_{3/2}
\|\eta w_L\|_6^2\le\frac12\|\eta w_L\|_6^2$.
On $\{|a|\le\Lambda\}$ the corresponding contribution is at most
$4kC_{18}\Lambda\int\eta^2w_L^2\dd y$.
Absorbing $\frac12\|\eta w_L\|_6^2$ into the left-hand side gives
\[\label{attached:eq:power-bk-iteration}
\|\eta w_L\|_{L^6(B_{b_0})}^2
\le C_4\int_{B_{b_0}}w_L^2(\eta^2+|\nabla\eta|^2)\dd y
\quad\text{for }L>0.
\]
If $v\in L^{2k}(\operatorname{supp}\eta)$, then
$w_L^2\le|v|^{2k}$ bounds the right-hand side of
\eqref{attached:eq:power-bk-iteration} independently of $L$.
Fatou's lemma as $L\to\infty$ gives
$\int_{\{\eta=1\}}|v|^{6k}\dd y<\infty$. For a prescribed finite $q$, choose a positive integer $j$ such that
$6\cdot3^j\ge q$. Set $r_i=b_0(1-i/(2j))$ for $0\le i\le j$.
At step $i$ take $k=3^i$ and a cutoff supported in $B_{r_{i-1}}$
equal to one on $B_{r_i}$. Starting from $v\in L^6(B_{b_0})$,
the estimate gives $v\in L^{6\cdot3^i}(B_{r_i})$ successively
for $1\le i\le j$. Since $r_j=b_0/2$, we have
$v\in L^{6\cdot3^j}(B_{b_0/2})$. By H\"older's inequality on $B_{b_0/2}$, this proves
\[\label{attached:eq:power-all-lq}
v\in L^q(B_{b_0/2})\quad\text{for every finite }q\ge1.
\]
The constants may depend on $q$; in \eqref{attached:eq:power-bk-iteration},
$C_4$ may depend on the fixed exponent $k$.

By \eqref{attached:eq:persistent-zero-kelvin},
\[\label{attached:eq:power-weighted-l2}
\int_{B_{b_0/2}}|y|^{-d}v^2\dd y<\infty
\quad\text{for every }d<4.
\]
Choose $d<4$ sufficiently close to $4$ that
\[
d>\frac32(5-p),\qquad d>\frac{2(5-p)}{p-1}.
\]
Such a choice is possible because $p>7/3$ makes both right-hand
sides smaller than $4$. Choose $s$ with
$3/2<s<d/(5-p)$ and set
\[\label{attached:eq:power-interpolation-exponents}
\theta=\frac{(5-p)s}{d},\qquad
q=\frac{(p-1)s-2\theta}{1-\theta}.
\]
Then $0<\theta<1$, and the numerator defining $q$ is positive.
Taking $s$ sufficiently close to $d/(5-p)$ gives $q\ge1$.
In view of \eqref{attached:eq:power-coefficient},
\eqref{attached:eq:power-all-lq}, and \eqref{attached:eq:power-weighted-l2},
H\"older's inequality yields
\[\label{attached:eq:power-above-critical}
\begin{split}
\int_{B_{b_0/2}}|a|^s\dd y
&\le C_5\int_{B_{b_0/2}}
\bigl(|y|^{-d}v^2\bigr)^\theta
|v|^{q(1-\theta)}\dd y\\
&\le C_5
\left(\int_{B_{b_0/2}}|y|^{-d}v^2\dd y\right)^\theta
\left(\int_{B_{b_0/2}}|v|^q\dd y\right)^{1-\theta}<\infty.
\end{split}
\]
Thus $a\in L^s(B_{b_0/2})$ for some $s>3/2$.

The interior $L^\infty$ estimate obtained by Moser iteration for
\eqref{attached:eq:power-kelvin-equation} gives
\[\label{attached:eq:power-local-bound}
\|v\|_{L^\infty(B_\rho)}
\le C_6\rho^{-3/2}\|v\|_{L^2(B_{2\rho})}
\quad\text{for all sufficiently small }\rho>0.
\]
The constant is uniform because the coefficient $\rho^2 a(\rho y)$ of the equation for $v(\rho y)$ on $B_2$ has $L^s(B_2)$ norm satisfying
\[
\rho^{2-3/s}\|a\|_{L^s(B_{2\rho})}\to0
\quad\text{as }\rho\downarrow0.
\]
Moser iteration uses $|v|$, which satisfies
$-\Delta|v|\le |a|\,|v|$ weakly, so \eqref{attached:eq:power-local-bound}
holds for sign-changing $v$. By
\eqref{attached:eq:persistent-zero-kelvin} and \eqref{attached:eq:power-local-bound},
\[\label{attached:eq:power-half-order}
\|v\|_{L^\infty(B_\rho)}
\le C_7\rho^{1/2}\sqrt{\log(1/\rho)}
\quad\text{for all sufficiently small }\rho>0.
\]
Moreover, \eqref{attached:eq:power-all-lq} and
\eqref{attached:eq:power-above-critical} give $av\in L^t(B_{b_0/2})$
by H\"older's inequality, where $q$ is finite and sufficiently large that
$1/t=1/s+1/q<2/3$.
Interior $W^{2,t}$ regularity therefore gives a continuous
representative of $v$ with $v(0)=0$. From
\eqref{attached:eq:power-half-order},
\[\label{attached:eq:power-initial-order}
|v(y)|\le C_8|y|^\alpha
\quad\text{for }0<\alpha<1/2
\text{ and all sufficiently small }|y|.
\]
Here $C_8$ may depend on $\alpha$.

Set $h_v(y)=a(y)v(y)$ for $y\in B_{b_0/2}$. The equation and \eqref{attached:eq:power-growth} imply
\[\label{attached:eq:power-rhs}
-\Delta v=h_v,\qquad
|h_v(y)|\le C_9|y|^{p-5}|v(y)|^p
\quad\text{for }0<|y|<b_0/2.
\]
Set $\alpha_*=(3-p)/(p-1)$ and choose
$\max(0,\alpha_*)<\alpha_0<1/2$, which is possible because $p>7/3$.
Suppose that $\alpha>\alpha_*$ and
$|v(y)|\le C_{10}|y|^\alpha$ for $|y|$ sufficiently small.
By \eqref{attached:eq:power-rhs},
$|h_v(y)|\le C_{11}|y|^{p-5+p\alpha}$ near zero, where
$C_{10}$ and $C_{11}$ may depend on $\alpha$.
For every exponent
\[
\alpha<\widetilde\alpha<\min\{1,p\alpha+p-3\},
\]
choose $t>1$ such that $2-3/t>\widetilde\alpha$ and
$t(p-5+p\alpha)>-3$ when $p-5+p\alpha<0$. Then $h_v\in L^t$
near zero. Interior $W^{2,t}$ estimates and Sobolev embedding give
$v\in C^{0,\widetilde\alpha}$ near zero. Since $v(0)=0$, the H\"older estimate gives
$|v(y)|\le \widetilde C_{10}|y|^{\widetilde\alpha}$ for $|y|$ sufficiently small,
with a constant depending on $\widetilde\alpha$.
The difference $p\alpha+p-3-\alpha$ is positive for
$\alpha>\alpha_*$. While $p\alpha_n+p-3\le1$, choose
$\alpha_{n+1}=\alpha_n+(p-1)(\alpha_n-\alpha_*)/2$.
Since $\alpha_{n+1}-\alpha_*=(p+1)(\alpha_n-\alpha_*)/2$ and
$\alpha_0>\alpha_*$, finitely many steps give $p\alpha_n+p-3>1$.
Once $p\alpha+p-3>1$, the bound
$|h_v(y)|\le C_{11}|y|^{p-5+p\alpha}$ gives
$h_v\in L^t$ locally for some $t>3$. Hence
\[\label{attached:eq:power-c1}
v\in C^{1,\gamma}\text{ near zero for some }\gamma>0.
\]

If $\nabla v(0)\ne0$, the implicit-function theorem represents
$\{v=0\}$ near zero as one $C^1$ hypersurface. The punctured hypersurface has one end approaching zero. Inversion identifies it with one end of $Z_u$.

Suppose that $\nabla v(0)=0$. First,
\eqref{attached:eq:power-c1} and $v(0)=0$ give $|v(y)|\le C_{12}|y|$.
By \eqref{attached:eq:power-rhs},
\[
|h_v(y)|\le C_{13}|y|^{2p-5}
\quad\text{for all sufficiently small }|y|>0.
\]
Since $p>7/3>9/4$, one has $6(2p-5)>-3$.
Thus $\int_0^r s^{2+6(2p-5)}\dd s<\infty$ for every $r>0$,
and $h_v\in L^6$ near zero.
Thus $v\in W^{2,6}$ on a smaller ball about zero and hence
$v\in C^{1,1/2}$ there. By $v(0)=0$ and $\nabla v(0)=0$,
$|v(y)|\le C_{14}|y|^{3/2}$ for $|y|$ sufficiently small.
It follows from \eqref{attached:eq:power-rhs} that
\[
|h_v(y)|\le C_{15}|y|^{5p/2-5}
\quad\text{for all sufficiently small }|y|>0.
\]
Because $5p/2-5>0$, $h_v\in L^\infty$ near zero.
For each $0<\varepsilon<1$, choose $t>3/\varepsilon$.
Interior $W^{2,t}$ estimates and Sobolev embedding give
$v\in C^{1,1-\varepsilon}$ on a smaller ball about zero.
Since $v(0)=0$ and $\nabla v(0)=0$, integration of
$\nabla v(sy)\cdot y$ for $0\le s\le1$ implies
\[\label{attached:eq:power-second-order}
|v(y)|\le C_{16}|y|^{2-\varepsilon}
\quad\text{for }0<\varepsilon<1
\text{ and all sufficiently small }|y|.
\]
For each fixed $\varepsilon$, $C_{16}$ may depend on $\varepsilon$.
Choose $0<\varepsilon<\min\{1,(3p-7)/(p-1)\}$.
Equations \eqref{attached:eq:power-coefficient} and
\eqref{attached:eq:power-second-order} yield
\[
|a(y)|\le C_{17}|y|^{3p-7-(p-1)\varepsilon}
\quad\text{for all sufficiently small }|y|>0.
\]
Since $3p-7-(p-1)\varepsilon>0$, the estimate gives
$a\in L^\infty$ on a sufficiently small ball about zero.

If $v$ is identically zero on a neighbourhood of zero, the exterior
zero set of $u$ is an exterior region and has one end. Otherwise
Lemma~\ref{attached:lem:bounded-potential-ends} gives finitely many ends of
$\{v=0\}$ approaching zero. Inversion identifies these ends with
the ends of $Z_u$.
\end{proof}

\begin{corollary}\label{attached:comb:monotone-power}
Assume \eqref{general:eq:potential}--\eqref{general:eq:pde},
$\ind(u)<\infty$, and $\|u\|_{L^\infty(\R^3)}<1$.
If there are $\delta\in(0,1)$, $C_1>0$, and $p>7/3$ such that
\[\label{attached:comb:monotone-growth}
f'(s)\ge0,\qquad |f(s)|\le C_1|s|^p
\quad\text{for }|s|<\delta,
\]
then $Z_u$ has finitely many ends.
\end{corollary}

\begin{proof}
Since $f'\ge0$ near zero, Lemma~\ref{general:cent:finite-energy} gives
$\int_{\R^3}|\nabla u|^2\dd x<\infty$. The bound $|W'(s)|=|f(s)|\le C_1|s|^p$, with $p>7/3$, allows us to apply Theorem~\ref{attached:thm:power-finite-ends}.
\end{proof}

\begin{proof}[Proof of Theorem~\ref{general:thm:analytic}]
If $u\equiv0$, then $D=0$, $Z_u=\R^3$, and $N_u(R)=1$ for $R>0$, so the assertions hold. Otherwise, since $\|u\|_\infty<1$, Theorem~\ref{general:thm:macro} gives $W''(0)=0$. By real
analyticity and the sign of $f$, there are an odd integer
$p\ge3$ and $a>0$ such that $f(s)=as^p+O(s^{p+1})$
as $s\to0$. Analyticity also gives
$f'(s)=ap s^{p-1}+O(|s|^p)$. Since $p$ is odd and $ap>0$,
$f'(s)\ge0$ for all sufficiently small $|s|$.
Lemma~\ref{general:cent:finite-energy} gives $D<\infty$, and
Proposition~\ref{general:prop:finite-energy-limit} gives
$\sup_{|x|\ge R}|u(x)|\to0$ as $R\to\infty$. Since $s^2f'(s)-sf(s)=a(p-1)s^{p+1}+O(|s|^{p+2})$
and $p+1$ is even, we obtain
\[
s^2f'(s)-sf(s)>0\quad\text{for }0<|s|<\delta
\]
for some $\delta>0$. Choose $R_0$ outside the radius of
stability such that $|u|<\delta$ and $W$ is analytic on a
neighbourhood of the range of $u$ there. Analytic elliptic
regularity~\cite{Morrey} makes $u$ analytic in that exterior.

Fix $R\ge R_0$ and a connected component $G$ of
$\{u\ne0\}\cap\{|x|>R\}$. Suppose $G$ is disjoint
from $R<|x|<R+1$. Extend the restriction of $u$ to $G$ by zero, writing $w=u\mathbf1_G$. Then $w\in H^1_{\mathrm{loc}}(\R^3)$ and
$\nabla w=\mathbf1_G\nabla u$ almost everywhere.
Indeed, $u=0$ on $\partial G$, and the zero extension of this locally Lipschitz restriction is locally Lipschitz. By Proposition~\ref{general:prop:finite-energy-limit},
$u\in L^6(\R^3)$ and $\nabla u\in L^2(\R^3)$.
Since $|w|\le|u|$ and $|\nabla w|\le|\nabla u|$ almost everywhere,
$w\in L^6(\R^3)$ and $\nabla w\in L^2(\R^3)$. Thus $w\in\mathcal D^{1,2}(\R^3)$. Let $\eta_T$
be a smooth cutoff equal to one on $B_T$, supported in
$B_{2T}$, with $|\nabla\eta_T|\le C_1/T$.
Since $G$ is disjoint from the collar $R<|x|<R+1$,
$w\eta_T$ and $w\eta_T^2$ have compact support in the stable exterior
$\{|x|>R\}$. Testing the equation with $w\eta_T^2$ and stability
with $w\eta_T$ gives
\[
\int_G\eta_T^2(u^2f'(u)-uf(u))\dd x
\le\int_G u^2|\nabla\eta_T|^2\dd x .
\]
By H\"older's inequality,
$\int_G u^2|\nabla\eta_T|^2\dd x\le C_2(\int_{|x|>T}|u|^6\dd x)^{1/3}\to0$.
For a fixed closed ball $\overline B\subset G$, we have $\eta_T=1$ on $B$
for all large $T$. Since $s^2f'(s)-sf(s)>0$ for $0<|s|<\delta$,
the integrand $u^2f'(u)-uf(u)$ is positive throughout $G$.
In particular, $\int_B(u^2f'(u)-uf(u))\dd x>0$, contradicting
the bound tending to zero as $T\to\infty$. Hence every such $G$
meets the collar $R<|x|<R+1$. Increase $R_0$ so that $u$ is analytic on a neighbourhood of
$\{R\le|x|\le R+1\}$ for every $R\ge R_0$.
On that neighbourhood the sets $\{u>0\}\cap\{R<|x|<R+1\}$
and $\{u<0\}\cap\{R<|x|<R+1\}$ are defined by strict analytic
inequalities and have compact closures. The semianalytic
triangulation theorem~\cite{Loj} gives finitely many connected
components of each set. Every connected component of $\{u>0\}\cap\{|x|>R\}$ contains
a connected component of the positive set in the collar; the analogous
inclusion holds for $u<0$. Thus both exterior sign sets have finitely
many connected components.
Define $V_u(x)=f(u(x))/u(x)$ when $u(x)\ne0$ and $V_u(x)=f'(0)$
when $u(x)=0$. Since $f\in C^1([-1,1])$ and $f(0)=0$, $V_u$ is bounded.
If either $u\ge0$ or $u\le0$ in a neighbourhood of a zero, the Harnack
inequality for the nonnegative solution $u$ or $-u$ of
$-\Delta u=V_u u$ gives $u=0$ there. Unique
continuation~\cite{Aronszajn} would then give $u\equiv0$.
Consequently both signs occur in every neighbourhood of each zero.
Apply Lemma~\ref{general:lem:separation} on
$\R^3\setminus\overline B_R$, whose first integral
homology vanishes, taking $U=\R^3\setminus\overline B_R$. This proves \eqref{general:eq:analytic-components}. The Taylor expansion also yields $|f(s)|\le C_2|s|^3$ near zero. The finite Dirichlet integral and Theorem~\ref{attached:thm:power-finite-ends}, with $p=3$, give finitely many ends of $Z_u$.
\end{proof}
\section{Explicit solutions and continuation}\label{attached:sec:examples}
\subsection{Solutions obtained from the sphere}\label{attached:sec:sphere-examples}

\leavevmode We use spherical solutions to obtain finite-index examples whose zero sets are a punctured torus
or two intersecting surfaces, including solutions for which $u=0$ and
$\nabla u=0$ along an entire line. Each potential $W$ constructed
below satisfies \eqref{general:eq:potential}.

\begin{lemma}\label{attached:lem:hardy-index}
Let $V$ be locally bounded on $\R^3$. If, for some
$0\le\theta<1/4$ and $R_0>0$,
\[
V(x)\le\theta|x|^{-2}
\quad\text{for }|x|\ge R_0,
\]
then $\xi\mapsto\int_{\R^3}(|\nabla\xi|^2-V\xi^2)\dd x$ has
finite negative index on $C_c^\infty(\R^3)$.
\end{lemma}

\begin{proof}
Hardy's inequality in dimension three gives a constant $C_1>0$ such that
\[\label{attached:eq:hardy-form}
\int_{\R^3}(|\nabla\xi|^2-V\xi^2)\dd x
\ge(1-4\theta)\int_{\R^3}|\nabla\xi|^2\dd x
-C_1\int_{B_{R_0}}\xi^2\dd x
\quad\text{for }\xi\in C_c^\infty(\R^3).
\]
The restriction map
$T:\mathcal D^{1,2}(\R^3)\to L^2(B_{R_0})$ is compact: if $(\xi_j)$ is bounded in $\mathcal D^{1,2}(\R^3)$, Sobolev's inequality
bounds $\|\xi_j\|_{L^6(\R^3)}$, hence $\|\xi_j\|_{H^1(B_{R_0+1})}$.
The Rellich theorem gives a subsequence converging strongly in $L^2(B_{R_0})$. Hence the nonnegative compact operator
$T^*T$ has only finitely many eigenvalues exceeding
$(1-4\theta)/C_1$. Let $E_0\subset\mathcal D^{1,2}(\R^3)$ be the
sum of the eigenspaces of $T^*T$ corresponding to eigenvalues
$\lambda>(1-4\theta)/C_1$. For $\xi\in E_0^\perp\cap C_c^\infty(\R^3)$, the spectral theorem gives
$C_1\|T\xi\|_{L^2(B_{R_0})}^2\le(1-4\theta)\|\nabla\xi\|_{L^2(\R^3)}^2$.
By \eqref{attached:eq:hardy-form}, the form is nonnegative on
$E_0^\perp\cap C_c^\infty(\R^3)$. Every negative definite subspace intersects $E_0^\perp$
only at zero, so its dimension is at most $\dim E_0$.
\end{proof}

Fix $\chi\in C^\infty([0,1])$ with $0\le\chi\le1$,
$\chi=1$ on $[0,1/2]$, and $\chi=0$ on $[3/4,1]$. Define
\[\label{attached:eq:fixed-potential}
\begin{aligned}
f_*(s)&=3s^5\chi(s)+2(1-s)(1-\chi(s))
&&\text{for }0\le s\le1,\\
W_*(s)&=\int_{|s|}^1f_*(t)\dd t
&&\text{for }-1\le s\le1.
\end{aligned}
\]
Since $f_*>0$ on $(0,1)$, $f_*(s)=3s^5$ on $[0,1/2]$, and
$f_*(s)=2(1-s)$ on $[3/4,1]$, $W_*$ is smooth and even.
By \eqref{attached:eq:fixed-potential}, $W_*$ satisfies \eqref{general:eq:potential},
and $W_*'(s)=-3s^5$ for $|s|\le1/2$.

\begin{lemma}\label{attached:lem:sphere}
There are smooth functions $v_1,v_2$ on the unit sphere $\sphere^2$
such that
\[\label{attached:eq:sphere-pde}
-\Delta_{\sphere^2}v_j+\frac3{16}v_j=\frac34v_j^5
\quad\text{on }\sphere^2,\ \text{for }j\in\{1,2\},
\]
and
\[\label{attached:eq:sphere-zeros}
\{v_1=0\}=\{y_3=0\},\qquad
\{v_2=0\}=\{y_1y_2=0\}
\quad\text{as subsets of }\sphere^2.
\]
One has $\nabla_{\sphere^2}v_1(y)\ne0$ for $y\in\{v_1=0\}$ and
$\nabla_{\sphere^2}v_2(y)=0$ for $y\in\{(0,0,1),(0,0,-1)\}$.
\end{lemma}

\begin{proof}
Set $D_1=\{y\in\sphere^2:y_3>0\}$ and
$D_2=\{y\in\sphere^2:y_1>0,\ y_2>0\}$.
For $D_2$, compare the right-lune construction in
\cite[Appendix~A.1, (A.2)]{CHS2026Tower}, where the minimization is carried
out in a closed convex cone. The minimization below is over the full
space $H^1_0(D_2)$ and supplies the positivity and odd reflection
symmetries needed here.
For $j\in\{1,2\}$,
consider
\[\label{attached:eq:quotient}
\mu_j=\inf_{\substack{w\in H^1_0(D_j)\\\int_{D_j}|w|^6\dd S=1}}
\int_{D_j}\left(|\nabla_{\sphere^2}w|^2+\frac3{16}w^2\right)\dd S.
\]
The hemisphere $D_1$ and the spherical quadrant $D_2$ have Lipschitz
boundary in $\sphere^2$. The embedding $H^1_0(D_j)\hookrightarrow L^6(D_j)$ is
compact. A minimizing sequence in \eqref{attached:eq:quotient} is bounded
in $H^1_0(D_j)$ and has a subsequence converging weakly in $H^1_0(D_j)$
and strongly in $L^6(D_j)$. Strong $L^6(D_j)$ convergence preserves the constraint. Weak lower
semicontinuity of the quadratic functional in \eqref{attached:eq:quotient}
gives a minimizer $w_j$ with $\int_{D_j}|w_j|^6\dd S=1$.
Replacing $w_j$ by $|w_j|$ preserves both the constraint and the minimum.
The Euler equation for $w_j$ is
$-\Delta_{\sphere^2}w_j+3w_j/16=\mu_jw_j^5$ on $D_j$.
Since $w_j\ge0$ and $\int_{D_j}w_j^6\dd S=1$,
interior regularity and the strong maximum principle give $w_j>0$
on $D_j$. Therefore
$\widehat v_j=(4\mu_j/3)^{1/4}w_j$ solves
\eqref{attached:eq:sphere-pde} on $D_j$.

Extend $\widehat v_1$ oddly across $y_3=0$ and
$\widehat v_2$ oddly across both $y_1=0$ and $y_2=0$.
Denote the resulting functions on $\sphere^2$ by $v_1$ and $v_2$,
respectively. Since $\widehat v_j\in H^1_0(D_j)$, the traces agree across each reflecting
arc and equal zero there. Thus $v_j\in H^1(\sphere^2)$. To verify the weak equation for the
second extension, fix $\psi\in C^\infty(\sphere^2)$ and use
\[
\Psi(y)=\sum_{\varepsilon_1,\varepsilon_2\in\{-1,1\}}
\varepsilon_1\varepsilon_2
\psi(\varepsilon_1y_1,\varepsilon_2y_2,y_3)
\quad\text{for }y\in D_2
\]
as a test on $D_2$. Pairing the terms with opposite values of $\varepsilon_1$
on $\{y_1=0\}$ and opposite values of $\varepsilon_2$ on $\{y_2=0\}$
shows that $\Psi\in H^1_0(D_2)$. Changing variables by the four
reflections in the weak equation for $\widehat v_2$ yields
\eqref{attached:eq:sphere-pde} for $v_2$ on $\sphere^2$.
For $\widehat v_1$, use
$\psi(y_1,y_2,y_3)-\psi(y_1,y_2,-y_3)$ on $D_1$.

In two dimensions, $H^1(\sphere^2)$ embeds into every finite
$L^p(\sphere^2)$. Consequently $v_j^5\in L^p(\sphere^2)$ for every finite $p\ge1$.
Elliptic regularity in \eqref{attached:eq:sphere-pde} gives
$v_j\in W^{2,p}(\sphere^2)$ for $1<p<\infty$, and successive elliptic
estimates make $v_j$ smooth. Positivity of $w_j$ on $D_j$
and odd reflection give \eqref{attached:eq:sphere-zeros}. Hopf's boundary lemma on
the equator gives $|\nabla_{\sphere^2}v_1|>0$ there. At $y=(0,0,\pm1)$, use $(y_1,y_2)$ as local coordinates.
Oddness in $y_1$ and $y_2$ gives $v_2(y_1,0)=v_2(0,y_2)=0$
in the local coordinates $(y_1,y_2)$. Differentiation along the two
coordinate axes gives $\partial_{y_1}v_2(0,0)=\partial_{y_2}v_2(0,0)=0$
in each of the charts at $(0,0,\pm1)$.
\end{proof}

\begin{lemma}\label{attached:lem:lift}
Let $v$ be a smooth solution of
$-\Delta_{\sphere^2}v+3v/16=3v^5/4$ on $\sphere^2$.
For any $p\in\sphere^3$, the construction below gives a smooth
bounded solution $U$ of $-\Delta U=3U^5$ on $\R^3$ with finite
Morse index.
\end{lemma}

\begin{proof}
Identify $\sphere^3$ with the unit sphere in $\C^2$, equipped with
its standard round metric $g_{\sphere^3}$.
\hopfrevision{To apply the Hopf reduction for semilinear elliptic equations
\cite[Section~3.1]{ClappPistoiaHopf}, in its spherical form
\cite{FernandezPalmasPetean}, define the Hopf map}
$H:\sphere^3\to\sphere^2$ by
\[\label{attached:eq:hopf}
H(z_1,z_2)=
\bigl(2\operatorname{Re}(z_1\overline z_2),
2\operatorname{Im}(z_1\overline z_2),
|z_1|^2-|z_2|^2\bigr)
\quad\text{for }(z_1,z_2)\in\sphere^3.
\]
Let $\delta_{ij}$ be the Kronecker symbol. Direct differentiation
of the quadratic coordinates of $H$ gives
\[\label{attached:eq:hopf-identities}
\Delta_{\sphere^3}H_i=-8H_i,\qquad
\nabla_{\sphere^3}H_i\cdot\nabla_{\sphere^3}H_j
=4(\delta_{ij}-H_iH_j)
\quad\text{for }i,j\in\{1,2,3\}.
\]
By the chain rule and \eqref{attached:eq:hopf-identities},
$\Delta_{\sphere^3}(v\circ H)=4(\Delta_{\sphere^2}v)\circ H$.
Thus $\varphi=v\circ H$ satisfies
\[\label{attached:eq:s3}
\left(-\Delta_{\sphere^3}+\frac34\right)\varphi=3\varphi^5
\quad\text{on }\sphere^3.
\]

With $q=3^{1/4}\varphi$, equation~\eqref{attached:eq:s3} becomes
$(-\Delta_{\sphere^3}+3/4)q=q^5$, the normalization used in
\cite[Section~3.1, (3.2)]{CHS2026Counterexample} and
\cite[Section~2.2, (2.6)]{CHS2026Tower}.
Likewise, $h=3^{1/4}v$ satisfies
$(-4\Delta_{\sphere^2}+3/4)h=h^5$.
These constant rescalings preserve the zero sets, the vanishing orders,
and the sets on which the functions and their gradients both vanish.

Choose an orthonormal basis $e_1,e_2,e_3$ of the tangent space at $p$,
and define
\[\label{attached:eq:stereo}
\Pi_p(x)=
\frac{2\sum_{j=1}^3x_je_j+(|x|^2-1)p}{1+|x|^2},
\qquad
\Omega(x)=\frac2{1+|x|^2}
\quad\text{for }x\in\R^3.
\]
Let $g_{\mathrm E}$ be the Euclidean metric on $\R^3$.
Then $\Pi_p$ is a diffeomorphism from $\R^3$ onto
$\sphere^3\setminus\{p\}$, with
$\Pi_p^*g_{\sphere^3}=\Omega^2g_{\mathrm E}$. Define
$U(x)=\Omega(x)^{1/2}\varphi(\Pi_p(x))$ for $x\in\R^3$.
Writing $\varphi\circ\Pi_p=\widehat\varphi$, the formula
$\Delta_{\Omega^2g_{\mathrm E}}\widehat\varphi
=\Omega^{-2}(\Delta\widehat\varphi+\Omega^{-1}\nabla\Omega\cdot\nabla\widehat\varphi)$
holds in dimension three. The product rule for
$-\Delta(\Omega^{1/2}\widehat\varphi)$ and
$-\Delta\Omega^{1/2}=3\Omega^{5/2}/4$ then give
\[\label{attached:eq:conformal}
-\Delta\bigl(\Omega^{1/2}\varphi\circ\Pi_p\bigr)
=\Omega^{5/2}
\left[\left(-\Delta_{\sphere^3}+\frac34\right)\varphi\right]\circ\Pi_p
\quad\text{on }\R^3.
\]
Equations \eqref{attached:eq:s3} and \eqref{attached:eq:conformal} yield
$-\Delta U=3U^5$. By \eqref{attached:eq:stereo}, $U$ is smooth on $\R^3$ and
$|U(x)|\le\sqrt2\|\varphi\|_{L^\infty(\sphere^3)}$ for $x\in\R^3$.

For a related compactness argument for the negative spectral
subspace of the Euclidean stationary profiles, see
\cite[Section~7.1.3]{CHS2026Tower}. We give the quadratic-form proof on
$\sphere^3$ for the full space of compactly supported variations.
For $\xi\in C_c^\infty(\R^3)$, define $\psi$ on
$\sphere^3\setminus\{p\}$ by $\xi=\Omega^{1/2}\psi\circ\Pi_p$.
If $\operatorname{supp}\xi\subset B_M$ for some $M>0$, then
$\psi=0$ on $\Pi_p(\R^3\setminus\overline B_M)$, a punctured
neighbourhood of $p$. Extend $\psi$ by zero at $p$.
Applying \eqref{attached:eq:conformal} with $\psi$ in place of $\varphi$,
using $U=\Omega^{1/2}\varphi\circ\Pi_p$ and $\dd S=\Omega^3\dd x$
under $\Pi_p$, gives
\[\label{attached:eq:conformal-form}
\int_{\R^3}\bigl(|\nabla\xi|^2-15U^4\xi^2\bigr)\dd x
=\int_{\sphere^3}
\left(|\nabla_{\sphere^3}\psi|^2+
\left(\frac34-15\varphi^4\right)\psi^2\right)\dd S
\quad\text{for }\xi\in C_c^\infty(\R^3).
\]
The quadratic form on the right of \eqref{attached:eq:conformal-form}
is bounded below by
$\|\psi\|_{H^1(\sphere^3)}^2
-(1/4+15\|\varphi\|_{L^\infty(\sphere^3)}^4)
\|\psi\|_{L^2(\sphere^3)}^2$.
The embedding $H^1(\sphere^3)\hookrightarrow L^2(\sphere^3)$ is compact.
Let $T:H^1(\sphere^3)\to L^2(\sphere^3)$ be the compact operator
defined by $T\psi=\psi$
and put $C_1=1/4+15\|\varphi\|_{L^\infty(\sphere^3)}^4$.
Let $E_0$ be the sum of the eigenspaces of $T^*T$ with eigenvalues
greater than $1/C_1$. As in Lemma~\ref{attached:lem:hardy-index},
$E_0$ is finite dimensional, and $C_1\|T\psi\|_2^2\le\|\psi\|_{H^1}^2$
for $\psi\in E_0^\perp$. The lower bound for the right-hand side of
\eqref{attached:eq:conformal-form} gives nonnegativity on $E_0^\perp$.
Every negative definite subspace intersects $E_0^\perp$ only at zero,
so its dimension is at most $\dim E_0$. Since $\xi\mapsto\psi$ is injective,
\eqref{attached:eq:conformal-form} proves finite Morse index for $U$.
\end{proof}

\begin{proposition}\label{attached:prop:regular-torus}
For the potential $W_*$ in \eqref{attached:eq:fixed-potential}, there is a
nonconstant solution $u$ satisfying \eqref{general:eq:pde} and
$\ind(u)<\infty$ whose zero set is a smooth surface diffeomorphic to a torus with one
point removed. The zero set has one end, and there is $C_1>0$ such that
\[\label{attached:eq:gradient-limit}
\lim_{\substack{|x|\to\infty\\x\in Z_u}}
|x|^3|\nabla u(x)|=C_1.
\]
\end{proposition}

\begin{proof}
Use $v=v_1$ from Lemma~\ref{attached:lem:sphere} in Lemma~\ref{attached:lem:lift}.
By \eqref{attached:eq:sphere-zeros} and \eqref{attached:eq:hopf}, the zero set of
$\varphi=v_1\circ H$ is
$T=\{|z_1|=|z_2|=1/\sqrt2\}$, a smooth torus.
Moreover, \eqref{attached:eq:hopf-identities} gives
$|\nabla_{\sphere^3}\varphi|=2|\nabla_{\sphere^2}v_1|\circ H>0$
on $T$.

In real coordinates on $\C^2$, take
$p=(1,0,1,0)/\sqrt2$,
$e_1=(1,0,-1,0)/\sqrt2$, $e_2=(0,1,0,0)$ and
$e_3=(0,0,0,1)$. Substitution into \eqref{attached:eq:stereo} gives
\[\label{attached:eq:torus-polynomial}
\{U=0\}=
\{x\in\R^3:x_1(|x|^2-1)+x_2^2-x_3^2=0\}.
\]
The restriction of $\Pi_p$ to $\{U=0\}$ is a diffeomorphism onto
$T\setminus\{p\}$.
A punctured neighbourhood of $p$ in the smooth torus is a punctured
disc, so the surface has one end.

Let $a\in\R^3$ be the coordinates of
$\nabla_{\sphere^3}\varphi(p)$ in the chosen tangent basis and put
$b=2\sqrt2\,a$. Since $\varphi(p)=0$ and $a\ne0$, Taylor expansion
in \eqref{attached:eq:stereo} gives
\[\label{attached:eq:torus-expansion}
\begin{split}
U(x)&=\frac{b\cdot x}{|x|^3}+O(|x|^{-3}),\\
\nabla U(x)&=\frac b{|x|^3}
-\frac{3(b\cdot x)x}{|x|^5}+O(|x|^{-4})
\end{split}
\quad\text{as }|x|\to\infty.
\]
The remainders in \eqref{attached:eq:torus-expansion} are uniform in $x/|x|$.
For $x\in\{U=0\}$, the expansion of $U$ gives $b\cdot x=O(1)$.
Hence the gradient expansion gives
$|x|^3\nabla U(x)\to b$ as $|x|\to\infty$ in $\{U=0\}$.

For $\lambda>0$, set $u(x)=\lambda^{1/2}U(\lambda x)$.
Choose $\lambda>0$ so that $\lambda^{1/2}\|U\|_{L^\infty(\R^3)}<1/2$.
Then $-\Delta u=3u^5=-W_*'(u)$ by
\eqref{attached:eq:fixed-potential}. For $\xi_\lambda(x)=\xi(\lambda x)$ with
$\xi\in C_c^\infty(\R^3)$, the change of variables $y=\lambda x$ gives
$Q_u(\xi_\lambda)=\lambda^{-1}
\int_{\R^3}(|\nabla\xi|^2-15U^4\xi^2)\dd y$.
Since $\xi\mapsto\xi_\lambda$ is bijective on $C_c^\infty(\R^3)$,
Lemma~\ref{attached:lem:lift} gives $\ind(u)<\infty$.
Since $Z_u=\lambda^{-1}\{U=0\}$, dilation preserves its
smoothness, topology and number of ends. For $x\in Z_u$,
$|x|^3\nabla u(x)=\lambda^{-3/2}|\lambda x|^3\nabla U(\lambda x)$.
The limit in \eqref{attached:eq:torus-expansion} therefore gives
\eqref{attached:eq:gradient-limit} with $C_1=\lambda^{-3/2}|b|$.
\end{proof}

\begin{proposition}\label{attached:prop:singular-line}
For $W_*$ defined in \eqref{attached:eq:fixed-potential}, there is
a nonconstant solution $u$
satisfying \eqref{general:eq:pde} and $\ind(u)<\infty$ whose zero set has
one end and satisfies
\[\label{attached:eq:singular-line}
u(t,0,0)=0,\qquad \nabla u(t,0,0)=0
\quad\text{for }t\in\R.
\]
At every point of $\{(t,0,0):t\in\R\}$, the zero set is locally
the union of two smooth surfaces meeting transversely.
\end{proposition}

\begin{proof}
Use $v=v_2$ from Lemma~\ref{attached:lem:sphere}.
The spherical construction with these two odd reflection
symmetries has been established in Chen, Holmer and
Shen~\cite[Section~3.1 and Theorem~A.1]{CHS2026Counterexample}.
Their subsequent paper~\cite[Sections~2.1--2.2 and Appendix~A.1]{CHS2026Tower}
gives a variational construction on a right spherical lune, followed by
odd reflections and the Hopf lift. We use the normalization in
Lemma~\ref{attached:lem:lift}.
\currentrevision{Take}
$p=(1,0,0,0)$, $e_1=(0,1,0,0)$, $e_2=(0,0,1,0)$,
$e_3=(0,0,0,1)$ in Lemma~\ref{attached:lem:lift}.
\currentrevision{The two Clifford tori meeting transversely along two
Hopf fibres, their quadratic nodal crossings, and the choice of a
stereographic pole on a crossing fibre are described in
\cite[Section~2.2]{CHS2026Tower}. We record this geometry in our coordinates.}
By \eqref{attached:eq:sphere-zeros},
$\{\varphi=0\}=\{H_1=0\}\cup\{H_2=0\}$.
For $i=1,2$, the real quadratic form $H_i$ has eigenvalues $1,1,-1,-1$.
An orthogonal change of coordinates thus identifies $\{H_i=0\}$ with
$\{|z_1|=|z_2|=1/\sqrt2\}$. The intersection
$\{H_1=H_2=0\}$ is
$\{z_1=0\}\cup\{z_2=0\}$. Equation
\eqref{attached:eq:hopf-identities} gives $|\nabla_{\sphere^3}H_i|=2$ for $i=1,2$ and
$\nabla_{\sphere^3}H_1\cdot\nabla_{\sphere^3}H_2=0$ on
$\{H_1=H_2=0\}$, proving transversality.

The circles $\{z_2=0\}$ and $\{z_1=0\}$ are mapped by $H$ to
$(0,0,1)$ and $(0,0,-1)$, respectively. By Lemma~\ref{attached:lem:sphere}
and the chain rule for $\varphi=v_2\circ H$,
$\varphi=0$ and $\nabla_{\sphere^3}\varphi=0$ on both circles.
For the chosen $p$ and $(e_1,e_2,e_3)$,
$\Pi_p^{-1}$ maps the circle $\{z_2=0\}\setminus\{p\}$ to the line
$\{(t,0,0):t\in\R\}$ and $\{z_1=0\}$ to
$\{x_1=0,\ x_2^2+x_3^2=1\}$.
Since $U=\Omega^{1/2}\varphi\circ\Pi_p$ and
$\varphi=\nabla_{\sphere^3}\varphi=0$ on the two circles,
$U=\nabla U=0$ on their images under $\Pi_p^{-1}$. Each image $\Pi_p^{-1}(\{H_i=0\}\setminus\{p\})$ has one end,
because a neighbourhood of $p$ in either torus is a disc.
For all sufficiently large $R$, the unbounded components of these
two images outside $\overline B_R$ intersect along
$\{(t,0,0):|t|>R\}$. Hence the union has one end.

\currentrevision{To apply this construction to the potential $W_*$ in
\eqref{attached:eq:fixed-potential}, set} $u(x)=\lambda^{1/2}U(\lambda x)$ with
$\lambda>0$ small enough that $\|u\|_\infty<1/2$.
As in Proposition~\ref{attached:prop:regular-torus},
\eqref{attached:eq:fixed-potential} gives the equation for $W_*$ and
Lemma~\ref{attached:lem:lift} gives finite index. Dilation preserves the line
and transverse intersection, proving \eqref{attached:eq:singular-line}.
\end{proof}

\begin{proposition}\label{attached:prop:unbounded-kelvin}
There are potentials satisfying \eqref{general:eq:potential} and positive
finite-index solutions $u$ of \eqref{general:eq:pde} such that
$u\in L^6(\R^3)\cap\mathcal D^{1,2}(\R^3)$ and the function $v$
defined by \eqref{attached:eq:kelvin} tends to $+\infty$ at zero.
\end{proposition}

\begin{proof}
Fix $\sqrt2-1/2<\alpha<1$ and $0<A<1/4$. Define
\[\label{attached:eq:radial-example}
u(x)=A(1+|x|^2)^{-\alpha/2}
\quad\text{for }x\in\R^3.
\]
For $s\ge0$, put
\[\label{attached:eq:radial-f}
f_\alpha(s)=
\alpha(1-\alpha)A^{-2/\alpha}s^{1+2/\alpha}
+\alpha(\alpha+2)A^{-4/\alpha}s^{1+4/\alpha}.
\]
Direct differentiation gives
\[\label{attached:eq:radial-linearization}
\begin{split}
-\Delta u&=f_\alpha(u),\\
f_\alpha'(u(x))
&=\frac{(\alpha+2)(1-\alpha)}{1+|x|^2}
+\frac{(\alpha+2)(\alpha+4)}{(1+|x|^2)^2}
\end{split}
\quad\text{for }x\in\R^3.
\]
Choose a smooth cutoff $\chi_\alpha:[0,1]\to[0,1]$ equal to one
on a neighbourhood of $[0,A]$ and zero near one. Set
$\widehat f_\alpha(s)=\chi_\alpha(s)f_\alpha(s)
+(1-\chi_\alpha(s))2(1-s)$ for $0\le s\le1$, and define
$W_\alpha(s)=\int_{|s|}^1\widehat f_\alpha(t)\dd t$ for $|s|\le1$.
The powers in \eqref{attached:eq:radial-f} are greater than one, so the odd
extension of $\widehat f_\alpha$ is $C^1$ at zero. Positivity on $(0,1)$
and the formula near one prove \eqref{general:eq:potential}.
Since $u(\R^3)=(0,A]$ and $\widehat f_\alpha=f_\alpha$ on a
neighbourhood of $[0,A]$, the equation and linearization in
\eqref{attached:eq:radial-linearization} hold with $f=-W_\alpha'$.

Since $\alpha>\sqrt2-1/2$, we have
$(\alpha+2)(1-\alpha)<1/4$. Multiplying the identity for $f_\alpha'(u(x))$ in
\eqref{attached:eq:radial-linearization} by $|x|^2$ gives
$|x|^2f_\alpha'(u(x))\to(\alpha+2)(1-\alpha)$ as $|x|\to\infty$.
Choose $\theta$ with $(\alpha+2)(1-\alpha)<\theta<1/4$.
By the limit of $|x|^2f_\alpha'(u(x))$,
$f_\alpha'(u(x))\le\theta|x|^{-2}$ for all sufficiently large $|x|$. By
Lemma~\ref{attached:lem:hardy-index}, $u$ has finite Morse index.
Since $\alpha>1/2$, $u(x)=O(|x|^{-\alpha})$ and
$|\nabla u(x)|=O(|x|^{-\alpha-1})$ as $|x|\to\infty$.
The integrals $\int_1^\infty r^{2-6\alpha}\dd r$ and
$\int_1^\infty r^{-2\alpha}\dd r$ converge because $\alpha>1/2$.
Thus $u\in L^6(\R^3)$ and $\nabla u\in L^2(\R^3)$.
Cutoffs equal to one on $B_R$, supported in $B_{2R}$ and with
gradient bounded by $C_1/R$ approximate $u$ in the Dirichlet norm:
indeed, the integral of $u^2|\nabla\chi_R|^2$ over
$B_{2R}\setminus B_R$ is bounded by a constant times
$R^{-2}\int_R^{2R}r^{2-2\alpha}\dd r=O(R^{1-2\alpha})$,
where $\chi_R$ denotes such a cutoff. The remaining squared gradient error is bounded by a constant
times $\int_{|x|>R}|\nabla u|^2\dd x$. Consequently
$u\in\mathcal D^{1,2}(\R^3)$.

Writing $\rho=|y|$, the Kelvin transform is exactly
\[\label{attached:eq:singular-kelvin}
v(y)=A\rho^{\alpha-1}(1+\rho^2)^{-\alpha/2}
\to+\infty\quad\text{as }\rho\downarrow0.
\]
By \eqref{attached:eq:singular-kelvin} and $\alpha>1/2$, one has
$v\in H^1(B_1)$. Kelvin covariance gives
$-\Delta v=a(y)v$ for $y\ne0$, where
\[\label{attached:eq:kelvin-coefficient}
a(y)=
\frac{\alpha(1-\alpha)}{\rho^2(1+\rho^2)}
+\frac{\alpha(\alpha+2)}{(1+\rho^2)^2}
\quad\text{for }\rho=|y|>0.
\]
In particular,
$a(y)\sim\alpha(1-\alpha)|y|^{-2}$ as $y\to0$.
By \eqref{attached:eq:radial-example}, $u(x)>0$ for every $x\in\R^3$,
so $Z_u=\varnothing$.
\end{proof}

If $u>0$ solves $-\Delta u=f(u)$, Kelvin inversion
\eqref{attached:eq:kelvin} gives $-\Delta v=a(y)v$, where
$a(y)=|y|^{-4}f(u(y/|y|^2))/u(y/|y|^2)$ for $y\ne0$.
The next construction gives $\limsup_{y\to0}|y|^2a(y)=+\infty$
for a finite-index solution. 

\begin{proposition}\label{attached:prop:unbounded-coefficient}
There exist an even potential $W\in C^2([-1,1])$ satisfying
\eqref{general:eq:potential} and a positive radial solution $u(x)=U(|x|)$ of
\eqref{general:eq:pde} such that $\ind(u)<\infty$,
$\int_{\R^3}|\nabla u|^2\dd x<\infty$, and
\[\label{attached:eq:unbounded-coefficient}
\limsup_{r\to\infty}r^2\frac{-W'(U(r))}{U(r)}=+\infty.
\]
\end{proposition}

\begin{proof}
Choose numbers $\alpha,\varepsilon>0$ and define $\beta,\lambda$ by
\[\label{attached:eq:spike-parameters}
\sqrt2-\frac12<\alpha<1,\qquad
\beta=\alpha+\frac12,\qquad
\lambda=\beta^2\mathrm e^{-2\varepsilon}>2.
\]
For any $\alpha\in(\sqrt2-1/2,1)$, one has $\beta^2>2$; choosing
$0<\varepsilon<\frac12\log(\beta^2/2)$ gives $\lambda>2$. Fix
$\psi\in C_c^\infty((-1,1))$ with $0\le\psi\le1$ and $\psi(0)=1$,
and put $I_\psi=\int_{-1}^1\psi(t)\dd t>0$.
For integers $j\ge3$, define
\[\label{attached:eq:spike-function}
t_j=j^2,\qquad
\ell_j=\frac{\varepsilon2^{-j}}{jI_\psi},\qquad
p(t)=\sum_{j=3}^\infty j\psi\!\left(\frac{t-t_j}{\ell_j}\right)
\quad\text{for }t\in\R.
\]
Choose $\varepsilon$ in \eqref{attached:eq:spike-parameters} small enough
that the intervals $(t_j-\ell_j,t_j+\ell_j)$ are disjoint and
lie in $(1,\infty)$. Since $t_j\to\infty$ and $\ell_j\to0$, each compact interval intersects only finitely many
supports in \eqref{attached:eq:spike-function}. In particular,
$p$ is smooth, $p(t_j)=j$, and
\[\label{attached:eq:spike-mass}
p(t)\ge0\ \text{for }t\in\R,\qquad
\int_\R p(t)\dd t
=\varepsilon\sum_{j=3}^\infty2^{-j}<\varepsilon.
\]
Choose a smooth function $q$ with $q=1$ on $(-\infty,0]$,
$q>-2$ on $\R$, and $q(t)=-\alpha-1+p(t)$ for $t\ge1$.

For $k>0$, define $w:(0,\infty)\to(0,\infty)$ and $U$ by
\[\label{attached:eq:spike-profile}
\frac{rw'(r)}{w(r)}=q(\log r),\qquad w(1)=k,\qquad
U(r)=\int_r^\infty w(s)\dd s
\quad\text{for }r>0.
\]
For $0<r\le1$, the equation for $w$ gives $w(r)=kr$.
For $t\ge1$, put $P(t)=\int_1^t p(s)\dd s$. By
\eqref{attached:eq:spike-mass} and integration of \eqref{attached:eq:spike-profile},
\[\label{attached:eq:spike-asymptotic}
w(r)=C_1r^{-\alpha-1}\mathrm e^{P(\log r)},\qquad
0\le P(\log r)<\varepsilon
\quad\text{for }r\ge\mathrm e.
\]
By \eqref{attached:eq:spike-mass}, $P(t)\to P_\infty=\int_1^\infty p(s)\dd s$.
Integrating the asymptotic $w(r)\sim C_1\mathrm e^{P_\infty}r^{-\alpha-1}$
gives $C_2=C_1\mathrm e^{P_\infty}/\alpha>0$ such that
$U(r)\sim C_2r^{-\alpha}$ and
$w(r)\sim\alpha C_2r^{-\alpha-1}$ as $r\to\infty$.
In particular, $U(0):=\int_0^\infty w(s)\dd s<\infty$ and
$U(r)=U(0)-kr^2/2$ for $0\le r\le1$. The solution of the first equation in \eqref{attached:eq:spike-profile}
is $w(r)=k\exp(\int_1^r q(\log s)\dd s/s)$.
Hence $U(0)$ is a finite positive multiple of $k$, with the
multiplier independent of $k$. Choose $k>0$ sufficiently small
that $U(0)<1/4$.
The function $u(x)=U(|x|)$ is smooth, positive and bounded.
Moreover, $\alpha>1/2$ gives
$4\pi\int_0^\infty r^2w(r)^2\dd r<\infty$.

Because $U$ is strictly decreasing, the formula
\[\label{attached:eq:spike-reaction}
f(U(r))=\frac{w(r)}r\bigl(q(\log r)+2\bigr)>0
\quad\text{for }r>0
\]
defines $f$ on $(0,U(0))$. The radial equation and differentiation
of \eqref{attached:eq:spike-reaction} give
\[\label{attached:eq:spike-derivative}
-\Delta u=f(u),\qquad
r^2f'(U(r))=2-q(\log r)^2-q(\log r)-q'(\log r)
\quad\text{for }r>0.
\]
For $\log r\in[t_j-\ell_j,t_j+\ell_j]$, the definitions of $q,p$
give $|q(\log r)|\le\alpha+1+j$ and
$|q'(\log r)|\le j\|\psi'\|_\infty/\ell_j$.
By \eqref{attached:eq:spike-function},
$q(\log r)^2+|q'(\log r)|\le C_3j^2 2^j$
for $\log r\in[t_j-\ell_j,t_j+\ell_j]$, $j\ge3$.
Also $r^{-2}\le\mathrm e^{2\ell_j}\mathrm e^{-2j^2}$, where
$\sup_{j\ge3}\mathrm e^{2\ell_j}<\infty$. By enlarging $C_3$, the factor $\sup_{j\ge3}\mathrm e^{2\ell_j}$
and the terms $2+|q(\log r)|$ can be absorbed in the subsequent estimate. For $r\ge\mathrm e$ with
$\log r\notin\bigcup_{j\ge3}[t_j-\ell_j,t_j+\ell_j]$,
we have $q(\log r)=-\alpha-1$.
For $j\ge3$ and $\log r\in[t_j-\ell_j,t_j+\ell_j]$,
\eqref{attached:eq:spike-derivative} gives
$|f'(U(r))|\le C_3(1+j^2 2^j)\mathrm e^{-2j^2}$,
whose right-hand side tends to zero as $j\to\infty$.
For $r\ge\mathrm e$ with $\log r\notin\bigcup_{j\ge3}[t_j-\ell_j,t_j+\ell_j]$, $f'(U(r))=(2-(\alpha+1)^2+\alpha+1)r^{-2}$
for $r\ge\mathrm e$. Hence $f'(U(r))\to0$ as $r\to\infty$.
In addition, \eqref{attached:eq:spike-asymptotic}--\eqref{attached:eq:spike-reaction} imply
\[\label{attached:eq:spike-zero-extension}
0<\frac{f(U(r))}{U(r)}
\le C_4r^{-2}\bigl(1+|q(\log r)|\bigr)\to0
\quad\text{as }r\to\infty.
\]
Thus $f$ extends to a $C^1$ function at zero with $f(0)=f'(0)=0$.
For $U(1)<s<U(0)$, \eqref{attached:eq:spike-reaction} gives $f(s)=3k$,
because $w(r)=kr$ and $q(\log r)=1$ for $0<r<1$.
Extend $f$ positively from the interval $(U(1),U(0))$ to $(0,1)$,
joining it smoothly to $2(1-s)$ near $s=1$, and then extend $f$
oddly to $[-1,1]$. Define
\[\label{attached:eq:spike-potential}
W(s)=\int_{|s|}^1f(t)\dd t
\quad\text{for }s\in[-1,1].
\]
The odd $C^1$ extension of $f$ gives $W'=-f$ on $[-1,1]$,
so $W$ is even and $C^2$. Since $f(s)>0$ for $0<s<1$,
$W(s)>0$ for $|s|<1$, and $W'$ has no zero in $(-1,1)$ except zero.
The definition of $W$ gives $W(\pm1)=0$, and
$f(s)=2(1-s)$ near one together with oddness gives
$W'(\pm1)=0$ and $W''(\pm1)=2$.

To establish finite Morse index, we estimate the quadratic form outside a ball. Let $L_u=-\Delta-f'(u)$ and
define $\widehat w(x)=w(|x|)$ for $x\ne0$.
Differentiating the radial equation yields
$L_u\widehat w=-2\widehat w/|x|^2$ for $x\ne0$.
For $\eta\in C_c^\infty(\{|x|>\mathrm e\})$, set
$\phi=\widehat w\eta$ and write
$\widehat\eta(t,\theta)=\eta(\mathrm e^t\theta)$ for
$t>1$ and $\theta\in\sphere^2$. Integration by parts gives
\[\label{attached:eq:spike-form}
\begin{gathered}
Q_u(\phi)=\int_1^\infty\int_{\sphere^2}
\sigma(t)\bigl(|\partial_t\widehat\eta|^2+
|\nabla_{\sphere^2}\widehat\eta|^2-2\widehat\eta^2\bigr)
\dd S(\theta)\dd t,\\
\sigma(t)=C_1^2\mathrm e^{-2\beta t}\mathrm e^{2P(t)}
\quad\text{for }t>1.
\end{gathered}
\]
To estimate the radial term, fix $\theta\in\sphere^2$, put
$b(t)=\mathrm e^{-\beta t}\widehat\eta(t,\theta)$, and integrate the cross
term in $\int_1^\infty|b'+\beta b|^2\dd t$.
Since $b$ has compact support in $(1,\infty)$,
$\int_1^\infty2\beta b'b\dd t=0$. This gives
\[\label{attached:eq:exponential-hardy}
\int_1^\infty \mathrm e^{-2\beta t}|\partial_t\widehat\eta|^2\dd t
\ge\beta^2\int_1^\infty \mathrm e^{-2\beta t}\widehat\eta^2\dd t
\quad\text{for }\widehat\eta(\cdot,\theta)\in C_c^\infty((1,\infty)).
\]
By $1\le \mathrm e^{2P(t)}\le \mathrm e^{2\varepsilon}$ and
\eqref{attached:eq:spike-parameters}, \eqref{attached:eq:exponential-hardy} implies
$\int_1^\infty\sigma|\partial_t\widehat\eta|^2\dd t
\ge\lambda\int_1^\infty\sigma\widehat\eta^2\dd t$.
Consequently, with $\kappa=1-2/\lambda>0$, \eqref{attached:eq:spike-form} implies
\[\label{attached:eq:spike-coercivity}
Q_u(\phi)\ge\kappa\int_{\{|x|>\mathrm e\}}\widehat w^2
\left|\nabla\left(\frac\phi{\widehat w}\right)\right|^2\dd x
\quad\text{for }\phi\in C_c^\infty(\{|x|>\mathrm e\}).
\]

Choose a strictly positive smooth function $h$ on $\R^3$ that equals
$w(|x|)$ for $|x|\ge\mathrm e$. A smooth partition
$\chi_0^2+\chi_1^2=1$, with $\chi_0$ compactly supported and
$\chi_1$ supported in $\{|x|>\mathrm e\}$, gives the identity
\[\label{attached:eq:spike-ims}
Q_u(\phi)=\sum_{i=0}^1Q_u(\chi_i\phi)
-\int_{\R^3}\bigl(|\nabla\chi_0|^2+|\nabla\chi_1|^2\bigr)\phi^2\dd x
\quad\text{for }\phi\in C_c^\infty(\R^3).
\]
Apply \eqref{attached:eq:spike-coercivity} to $\chi_1\phi$ in
\eqref{attached:eq:spike-ims}. For $\zeta=\chi_0\phi/h$,
the remaining term $Q_u(\chi_0\phi)=Q_u(h\zeta)$ is given by
$Q_u(h\zeta)=\int_{\R^3}h^2|\nabla\zeta|^2\dd x
+\int_{\R^3}h(L_uh)\zeta^2\dd x$;
the function $(L_uh)/h$ is bounded on the compact support of $\chi_0$.
Take a ball $B$ containing $\operatorname{supp}\chi_0$ and the
supports of $\nabla\chi_0$ and $\nabla\chi_1$. For $\phi=h\eta$,
the identity $\sum_{i=0}^1|\nabla(\chi_i\eta)|^2
=|\nabla\eta|^2+\eta^2\sum_{i=0}^1|\nabla\chi_i|^2$ in
\eqref{attached:eq:spike-ims} then gives constants $C_5,C_6>0$ such that
\[\label{attached:eq:spike-global-form}
Q_u(h\eta)\ge C_5\int_{\R^3}h^2|\nabla\eta|^2\dd x
-C_6\int_Bh^2\eta^2\dd x
\quad\text{for }\eta\in C_c^\infty(\R^3).
\]

Let $\mathcal H$ be the completion of $C_c^\infty(\R^3)$ in the norm
\[\label{attached:eq:spike-space}
\|\eta\|_{\mathcal H}^2
=\int_{\R^3}h^2|\nabla\eta|^2\dd x+\int_Bh^2\eta^2\dd x.
\]
On $B$, $h$ is bounded above and below by positive constants.
Thus $\|\eta\|_{H^1(B)}\le C_7\|\eta\|_{\mathcal H}$
for $\eta\in C_c^\infty(\R^3)$. The restriction
$K:\mathcal H\to L^2(B,h^2\dd x)$ is consequently compact by
the Rellich theorem. By \eqref{attached:eq:spike-global-form},
\[\label{attached:eq:spike-compact-form}
Q_u(h\eta)\ge C_5\|\eta\|_{\mathcal H}^2
-(C_5+C_6)\|K\eta\|_{L^2(B,h^2\dd x)}^2
\quad\text{for }\eta\in C_c^\infty(\R^3).
\]
The compact operator $K^*K$ has only finitely many eigenvalues above
$C_5/(C_5+C_6)$. Let $E_1$ be the sum of the eigenspaces of $K^*K$ with eigenvalues
greater than $C_5/(C_5+C_6)$. For $\eta\in E_1^\perp$,
$(C_5+C_6)\|K\eta\|_{L^2(B,h^2\dd x)}^2\le C_5\|\eta\|_{\mathcal H}^2$,
so \eqref{attached:eq:spike-compact-form} is nonnegative. Since $h$ is smooth and strictly positive, multiplication by $h$
is a bijection of $C_c^\infty(\R^3)$ onto itself.
If a negative definite subspace for $Q_u$ had dimension
greater than $\dim E_1$, its inverse image under multiplication by $h$
would contain a nonzero element of $E_1^\perp$ by rank-nullity
for the orthogonal projection onto $E_1$, contrary to
\eqref{attached:eq:spike-compact-form}. Thus $\ind(u)\le\dim E_1<\infty$.

Finally, \eqref{attached:eq:spike-asymptotic} gives
$rw(r)/U(r)\to\alpha$. At $r_j=\mathrm e^{j^2}$, equations
\eqref{attached:eq:spike-function} and \eqref{attached:eq:spike-reaction} yield
\[\label{attached:eq:spike-divergence}
r_j^2\frac{f(U(r_j))}{U(r_j)}
=\frac{r_jw(r_j)}{U(r_j)}(j+1-\alpha)\to+\infty
\quad\text{as }j\to\infty.
\]
Since $f=-W'$ and $r_j\to\infty$, \eqref{attached:eq:spike-divergence}
implies $\limsup_{r\to\infty}r^2 f(U(r))/U(r)=+\infty$,
which is \eqref{attached:eq:unbounded-coefficient}.
\end{proof}

\subsection{Radial solutions}

Exterior stability constrains the sign of $U'$ for radial solutions
$u(x)=U(|x|)$ with $f$ of class $C^1$ on a closed interval containing
the range of $u$. We then derive $\nabla u\in L^2(\R^3)$ from
exterior stability. 

\begin{lemma}\label{attached:lem:radial-monotone}
Let $u(x)=U(|x|)$ be a nonconstant bounded entire solution of
$-\Delta u=f(u)$ in $\R^3$ with finite Morse index. Then $U'$ has
a fixed sign for all sufficiently large radii.
\end{lemma}

\begin{proof}
Put $v(r)=U'(r)$ for $r>0$. Differentiating the radial equation gives
\[\label{attached:eq:radial-jacobi}
\left(-\frac{d^2}{dr^2}-\frac2r\frac d{dr}-f'(U)\right)v
=-\frac2{r^2}v
\quad\text{for }r>0.
\]
Every zero of $v$ at a positive radius is simple. Indeed, if
$v(r_0)=v'(r_0)=0$, the radial equation gives $f(U(r_0))=0$,
and uniqueness for the regular ODE at $r_0>0$ makes $U$ constant.
If $a<b$ are successive positive zeros of $v$, define
$\zeta_{a,b}(x)=v(|x|)\mathbf1_{\{a<|x|<b\}}$ for $x\in\R^3$,
with value zero at the origin. This is a compactly supported radial
$H^1$ test. By \eqref{attached:eq:radial-jacobi},
\[\label{attached:eq:radial-negative}
Q_u(\zeta_{a,b})
=-8\pi\int_a^b v(r)^2\dd r<0.
\]
Infinitely many positive zeros would give arbitrarily many tests
$\zeta_{a,b}$ on mutually disjoint annuli. By \eqref{attached:eq:radial-negative},
their span is negative definite for $Q_u$, contrary to finite index. Hence there is $a>0$ such that $v$ has no zeros on $(a,\infty)$.
Continuity then gives a fixed strict sign there.
\end{proof}

\begin{theorem}\label{attached:thm:radial-energy}
Let $f$ be $C^1$ on a closed interval containing the range of a bounded
radial entire solution $u$ of $-\Delta u=f(u)$ in $\R^3$.
If $u$ has finite Morse index, then
\[\label{attached:eq:radial-energy}
\int_{\R^3}|\nabla u|^2\dd x<\infty.
\]
\end{theorem}

\begin{proof}
The assertion holds for constant solutions. Otherwise, by
Lemmas~\ref{lem:stable} and \ref{attached:lem:radial-monotone}, choose
$a>0$ such that $u$ is stable in $\{|x|>a\}$ and
$v=U'$ has a fixed sign on $(a,\infty)$. Since $U$ is bounded and monotone on $(a,\infty)$, the limit
$\ell=\lim_{r\to\infty}U(r)$ exists and
$\int_a^\infty|v|\dd r=|\ell-U(a)|$.
Interior gradient estimates applied on unit balls give a uniform
bound on $|\nabla u|$, since both $u$ and $f(u)$ are bounded.
Consequently
\[\label{attached:eq:radial-unweighted}
\int_a^\infty v(r)^2\dd r<\infty.
\]

For $\eta\in C_c^{0,1}((a,\infty))$, define
$\zeta_\eta(x)=v(|x|)\eta(|x|)$ for $x\in\R^3$, using the zero
extension of $\eta$ to $[0,a]$. Testing \eqref{attached:eq:radial-jacobi}
with $v\eta^2$ and using exterior stability yields
\[\label{attached:eq:radial-cutoff}
0\le Q_u(\zeta_\eta)
=4\pi\int_a^\infty
v^2\bigl(r^2\eta'^2-2\eta^2\bigr)\dd r
\quad\text{for }\eta\in C_c^{0,1}((a,\infty)).
\]
Fix a smooth inner cutoff $\chi$ vanishing near $[0,a]$ and equal
to one on $[2a,\infty)$. For $S>2R>4a$, let $\theta_S$ equal one
on $[0,S]$, vanish on $[2S,\infty)$, and satisfy
$|\theta_S'|\le C_1/S$. In \eqref{attached:eq:radial-cutoff}, use
$\eta(r)=\chi(r)\min(r,R)\theta_S(r)$.
On $[a,2a]$, the cutoff is $\eta(r)=r\chi(r)$ for all
$S>2R>4a$. Its contribution to the radial integral in
\eqref{attached:eq:radial-cutoff} is therefore bounded above by
a constant $C_2$ independent of $R,S$. On $[2a,R]$ the integrand is $-r^2v^2$,
and on $[R,S]$ it is $-2R^2v^2$. Thus
\[\label{attached:eq:capped}
\int_{2a}^Rr^2v^2\dd r+2R^2\int_R^Sv^2\dd r
\le C_2+C_3R^2\int_S^{2S}v^2\dd r
\quad\text{for }S>2R>4a.
\]
For each fixed $R>2a$, \eqref{attached:eq:radial-unweighted} gives
$R^2\int_S^{2S}v(r)^2\dd r\to0$ as $S\to\infty$.
Dropping the nonnegative integral $2R^2\int_R^Sv^2\dd r$ in
\eqref{attached:eq:capped}
and sending $S\to\infty$ yields $\int_{2a}^Rr^2v(r)^2\dd r\le C_2$.
Letting $R\to\infty$ gives $\int_{2a}^\infty r^2v(r)^2\dd r<\infty$.
On $[0,2a]$, $v=U'$ is bounded by the regularity of $u$.
Since $\int_{\R^3}|\nabla u|^2\dd x
=4\pi\int_0^\infty r^2v^2\dd r$, this proves
\eqref{attached:eq:radial-energy}.
\end{proof}

\begin{proposition}\label{attached:prop:radial-consequence}
Under \eqref{general:eq:potential}, every nonconstant radial solution of
\eqref{general:eq:pde} with finite Morse index satisfies $W''(0)=0$ and
\[\label{attached:eq:radial-consequences}
\begin{gathered}
u(x)\to0,\qquad |x|^{1/2}u(x)\to0
\quad\text{as }|x|\to\infty,\\
u\in L^6(\R^3)\cap\mathcal D^{1,2}(\R^3),\qquad
\int_{\R^3}uf(u)\dd x=\int_{\R^3}|\nabla u|^2\dd x<\infty.
\end{gathered}
\]
\end{proposition}

\begin{proof}
By Lemma~\ref{attached:lem:radial-monotone}, $U(r)$ has a limit $\ell$.
The radial equation $(r^2U')'=-r^2f(U)$ shows that $f(\ell)=0$:
if $f(\ell)\ne0$, then $f(U(r))$ has a fixed sign and is bounded
away from zero for large $r$. Integrating $(r^2U')'=-r^2f(U)$
then gives $|U'(r)|\ge C_1r$ with a fixed sign of $U'$ for large $r$,
contradicting boundedness of $U$.
Thus \eqref{general:eq:potential} gives $\ell\in\{-1,0,1\}$.
The radial energy satisfies
\[\label{attached:eq:mechanical}
\frac d{dr}\left(\frac12U'(r)^2-W(U(r))\right)
=-\frac2rU'(r)^2
\quad\text{for }r>0.
\]
Since $U'(0)=0$, the value of the energy in \eqref{attached:eq:mechanical}
at $r=0$ is $-W(U(0))<0$. Boundedness of $u$ and elliptic regularity
give a uniform bound on $|D^2u|$ on $\R^3$, so $U'$ is uniformly
continuous on $(0,\infty)$. Lemma~\ref{attached:lem:radial-monotone} gives
$U'\in L^1((a,\infty))$ for some $a>0$; hence $U'(r)\to0$ as
$r\to\infty$. If $\ell=\pm1$, \eqref{general:eq:potential} would imply
$U'(r)^2/2-W(U(r))\to0$, contradicting \eqref{attached:eq:mechanical}.
Hence $\ell=0$.

If $W''(0)<0$, then $f'(U(r))$ is bounded below by a positive
constant for all large $r$. Choose $c>0$ and $R_0>0$ with $f'(u(x))\ge c$ for $|x|>R_0$.
A smooth compactly supported function with
$\int|\nabla\xi|^2<c\int\xi^2$ exists by dilation of a nonzero test.
Arbitrarily many translates with disjoint supports in $\{|x|>R_0\}$
span negative definite subspaces, contradicting finite index. As
\eqref{general:eq:potential} already gives $W''(0)\le0$, we obtain
$W''(0)=0$.

By Theorem~\ref{attached:thm:radial-energy} and Cauchy--Schwarz,
\[\label{attached:eq:radial-decay}
|U(r)|\le
r^{-1/2}\left(\int_r^\infty t^2U'(t)^2\dd t\right)^{1/2}
=o(r^{-1/2})
\quad\text{as }r\to\infty.
\]
Choose a smooth radial cutoff $\chi_R(x)=\chi(|x|/R)$, where
$0\le\chi\le1$ is nonincreasing, equals one on $[0,1]$ and zero
on $[2,\infty)$. Then $\chi_R\uparrow1$ pointwise as $R\to\infty$.
By \eqref{attached:eq:radial-decay}, $\|u\nabla\chi_R\|_{L^2(\R^3)}\to0$.
By \eqref{attached:eq:radial-energy},
$\|(1-\chi_R)\nabla u\|_{L^2(\R^3)}\to0$ as $R\to\infty$.
Combining this with $\|u\nabla\chi_R\|_{L^2(\R^3)}\to0$ gives
$\nabla(u\chi_R)\to\nabla u$ in $L^2(\R^3)$.
Sobolev's inequality yields $u\in\mathcal D^{1,2}(\R^3)\cap L^6(\R^3)$.
Testing $-\Delta u=f(u)$ with $u\chi_R^2$ gives
$\int_{\R^3}uf(u)\chi_R^2\dd x
=\int_{\R^3}|\nabla u|^2\chi_R^2\dd x
+2\int_{\R^3}u\chi_R\nabla u\cdot\nabla\chi_R\dd x$.
The cross term is bounded in absolute value by
$2\|\nabla u\|_{L^2(\R^3)}\|u\nabla\chi_R\|_{L^2(\R^3)}\to0$
as $R\to\infty$.
Since $uf(u)\ge0$, monotone convergence proves
the integral identity in \eqref{attached:eq:radial-consequences}.
\end{proof}

\subsection{Stable solutions on exterior domains}

In this subsection, set $E=\R^3\setminus\overline B_1$.
For each $\ell\ge1$, we construct a potential $W$ and a stable
solution on $E$ whose zero set has $\ell$ connected components.

\begin{proposition}\label{attached:ext:conical-family}
For every integer $\ell\ge1$, there are an even potential
$W\in C^2([-1,1])$ satisfying \eqref{general:eq:potential} and a classical
solution $u:E\to(-1,1)$ of $-\Delta u=-W'(u)$ such that
\[\label{attached:ext:energy-stability}
\begin{gathered}
\int_E\bigl(|\nabla\xi|^2+W''(u)\xi^2\bigr)\dd x\ge0
\quad\text{for }\xi\in C_c^\infty(E),\\
\int_E|\nabla u|^2\dd x<\infty,
\qquad u\in L^s(E)\quad\text{for every }s\ge2.
\end{gathered}
\]
For every $R\ge1$, the set $\{u=0\}\cap\{|x|>R\}$ consists of
exactly $\ell$ disjoint truncated circular cones. Moreover, with the
quotient defined continuously at zeros,
\[\label{attached:ext:coefficient}
\begin{gathered}
\frac{-W'(u(r\theta))}{u(r\theta)}
=\frac{a(\theta)}{r^2}
\quad\text{for }r>1,\ \theta\in\sphere^2,\\
a\in C(\sphere^2),\quad a\ge0,\quad a\not\equiv0,
\qquad \frac{-W'(u)}u\notin L^{3/2}(E).
\end{gathered}
\]
\end{proposition}

\begin{proof}
Let $Y_\ell(\theta)=P_\ell(\theta_3)$, where $P_\ell$ is the
Legendre polynomial of degree $\ell$ with $P_\ell(1)=1$.
Then $-\Delta_{\sphere^2}Y_\ell=\ell(\ell+1)Y_\ell$, and
$\{Y_\ell=0\}$ consists of $\ell$ regular latitude circles. Fix $q>3$. Let
$\mathcal X_\ell\subset W^{2,q}(\sphere^2)$ be the axisymmetric
subspace of functions satisfying
$h(\theta_1,\theta_2,-\theta_3)=(-1)^\ell h(\theta_1,\theta_2,\theta_3)$
for $\theta\in\sphere^2$, let
$\mathcal X_\ell^0$ be its subspace orthogonal to $Y_\ell$ in
$L^2$, and let $\mathcal Y_\ell\subset L^q(\sphere^2)$ have the
same symmetries. Put $p(\alpha)=1+2/\alpha$ for $\alpha>0$.
For $\psi\in\mathcal X_\ell^0$ and $\varepsilon\in\R$, define
\[\label{attached:ext:implicit-map}
\mathcal G(\alpha,\psi,\varepsilon)
=\bigl(-\Delta_{\sphere^2}-\alpha(\alpha-1)\bigr)(Y_\ell+\psi)
-\varepsilon|Y_\ell+\psi|^{p(\alpha)-1}(Y_\ell+\psi).
\]
The map $\mathcal G$ is $C^1$ into $\mathcal Y_\ell$ near
$(\ell+1,0,0)$. Indeed, $W^{2,q}(\sphere^2)\hookrightarrow C^1(\sphere^2)$;
the scalar derivatives $p|s|^{p-1}$ and $|s|^{p-1}s\log|s|$, assigned value
zero at $s=0$, are continuous uniformly for $p$ in a compact
subinterval of $(1,\infty)$. At $(\alpha,\psi,\varepsilon)=(\ell+1,0,0)$,
\[\label{attached:ext:linearization}
D_{(\alpha,\psi)}\mathcal G(\ell+1,0,0)[b,\eta]
=-(2\ell+1)bY_\ell
+\bigl(-\Delta_{\sphere^2}-\ell(\ell+1)\bigr)\eta.
\]
The axisymmetric eigenspace for $\ell(\ell+1)$ is spanned by
$Y_\ell$. For prescribed $g_0\in\mathcal Y_\ell$, the coefficient of $Y_\ell$
in \eqref{attached:ext:linearization} is fixed by
$b=-\langle g_0,Y_\ell\rangle_{L^2}/((2\ell+1)\|Y_\ell\|_2^2)$.
The remaining right-hand side $g_0+(2\ell+1)bY_\ell$ is orthogonal
to $Y_\ell$. By the Fredholm alternative, there is a unique
$\eta\in\mathcal X_\ell^0$ satisfying
$(-\Delta_{\sphere^2}-\ell(\ell+1))\eta=g_0+(2\ell+1)bY_\ell$.
This proves that \eqref{attached:ext:linearization} is an isomorphism from
$\R\times\mathcal X_\ell^0$ to $\mathcal Y_\ell$.

The implicit function theorem applied to
\eqref{attached:ext:implicit-map} gives a $C^1$ branch
$\varepsilon\mapsto(\alpha(\varepsilon),\psi_\varepsilon)$ with
$\mathcal G(\alpha(\varepsilon),\psi_\varepsilon,\varepsilon)=0$,
$\alpha(0)=\ell+1$, and $\psi_0=0$.
Set $h_\varepsilon=Y_\ell+\psi_\varepsilon$. Then
$h_\varepsilon\to Y_\ell$ in $C^1(\sphere^2)$ as $\varepsilon\to0$,
and elliptic regularity gives $h_\varepsilon\in C^2(\sphere^2)$.
Differentiating the equation $\mathcal G=0$ at $\varepsilon=0$
and projecting onto $Y_\ell$ yields
\[\label{attached:ext:alpha-derivative}
\alpha'(0)
=-\frac{\int_{\sphere^2}|Y_\ell|^{p_0+1}\dd S}
{(2\ell+1)\int_{\sphere^2}Y_\ell^2\dd S}<0,
\qquad p_0=1+\frac2{\ell+1}.
\]
By \eqref{attached:ext:alpha-derivative}, choose $\varepsilon>0$
small enough that $\ell+1/2<\alpha(\varepsilon)<\ell+1$.
Write $\alpha=\alpha(\varepsilon)$ and put
\[\label{attached:ext:homogeneous-solution}
p=1+\frac2\alpha,\qquad
\phi=\varepsilon^{1/(p-1)}h_\varepsilon,\qquad
u(r\theta)=r^{-\alpha}\phi(\theta)
\quad\text{for }r>1,\ \theta\in\sphere^2.
\]
Since $\mathcal G(\alpha,\psi_\varepsilon,\varepsilon)=0$,
\eqref{attached:ext:implicit-map} gives
\[
-\Delta_{\sphere^2}\phi-\alpha(\alpha-1)\phi
=|\phi|^{p-1}\phi
\quad\text{on }\sphere^2.
\]
Since $\alpha(p-1)=2$, polar differentiation gives
$-\Delta u=|u|^{p-1}u$ on $E$. Since $h_\varepsilon$ is axisymmetric, it is a function of
$\theta_3$. Choose disjoint closed intervals in $(-1,1)$ around the $\ell$ simple
zeros of $P_\ell$, with endpoints at which $P_\ell$ has opposite signs
and with $|P_\ell'|$ bounded below by a positive constant on each interval.
In the coordinate $s=\theta_3$ on these intervals, $C^1$ convergence
of $h_\varepsilon$ to $Y_\ell$ gives one simple zero in each interval.
The complement of the interiors of the chosen spherical bands is
compact and contains no zero of $Y_\ell$. The minimum of $|Y_\ell|$
on that complement is positive. By uniform convergence of
$h_\varepsilon$ to $Y_\ell$, $h_\varepsilon$ has no zeros on the
complement for sufficiently small $\varepsilon>0$. Thus $\{h_\varepsilon=0\}$ consists
of $\ell$ regular latitude circles.
By \eqref{attached:ext:homogeneous-solution}, the exterior zero set is
$\{r\theta:r>1,\ h_\varepsilon(\theta)=0\}$.

Since $p\to p_0$ and $h_\varepsilon\to Y_\ell$ in $C^1(\sphere^2)$,
choose and fix $\varepsilon>0$ sufficiently small that
$\|\phi\|_{L^\infty(\sphere^2)}<1/4$ and
$\vartheta=p\varepsilon\|h_\varepsilon\|_{L^\infty(\sphere^2)}^{p-1}<1/4$.
Extend
$f(s)=|s|^{p-1}s$ from an interval containing the range of $u$ to
an odd $C^1$ function on $[-1,1]$, positive on $(0,1)$ and equal
to $2(1-s)$ near one. Then
$W(s)=\int_{|s|}^1f(t)\dd t$ satisfies \eqref{general:eq:potential}.
On the range of $u$,
\[\label{attached:ext:hardy-coefficient}
f'(u(r\theta))
=\frac{p\varepsilon|h_\varepsilon(\theta)|^{p-1}}{r^2}.
\]
By the choice of $\varepsilon$ and \eqref{attached:ext:hardy-coefficient},
$f'(u(x))\le\vartheta|x|^{-2}$ for $x\in E$.
Hardy's inequality in $\R^3$, applied after zero extension of the
compact test, gives
\[
\int_E\bigl(|\nabla\xi|^2-f'(u)\xi^2\bigr)\dd x
\ge(1-4\vartheta)\int_E|\nabla\xi|^2\dd x.
\]

Since $\alpha>3/2$, one has
$\int_1^\infty r^{-2\alpha}\dd r<\infty$ and
$\int_1^\infty r^{2-s\alpha}\dd r<\infty$ for $s\ge2$.
Indeed, $|\nabla u(r\theta)|^2=r^{-2\alpha-2}
(\alpha^2\phi(\theta)^2+|\nabla_{\sphere^2}\phi(\theta)|^2)$ and
$|u(r\theta)|^s=r^{-s\alpha}|\phi(\theta)|^s$.
Polar integration gives the bounds in \eqref{attached:ext:energy-stability}. For constants $C_1,C_2>0$, polar integration also gives
\[\label{attached:ext:tail-estimates}
\int_{|x|>R}|\nabla_\tau u|^2\dd x=C_1R^{1-2\alpha},
\qquad
\int_{R<|x|<2R}u^2\dd x=C_2R^{3-2\alpha}
\quad\text{for }R\ge1.
\]
Finally, \eqref{attached:ext:coefficient} holds with
$a(\theta)=\varepsilon|h_\varepsilon(\theta)|^{p-1}$. Since
$h_\varepsilon\not\equiv0$,
$\int_E(|W'(u)|/|u|)^{3/2}\dd x
=\left(\int_{\sphere^2}a^{3/2}\dd S\right)\int_1^\infty dr/r
=\infty$, where the quotient is extended continuously at zeros.
\end{proof}

\begin{remark}\label{attached:ext:kelvin-scope}
The Kelvin transform of \eqref{attached:ext:homogeneous-solution} is
\[
v(y)=|y|^{\alpha-1}\phi(y/|y|),\qquad
-\Delta v=\frac{a(y/|y|)}{|y|^2}v\quad\text{for }0<|y|<1.
\]
With $v(0)=0$, one has $v\in H^1(B_1)\cap C(B_1)$.
For $\ell=1$, $3/2<\alpha<2$ and the nonzero angular function
$\phi$ give a direction $\theta$ in which
$|v(r\theta)|/r=r^{\alpha-2}|\phi(\theta)|\to\infty$ as $r\downarrow0$.
For $\ell\ge2$, $\alpha>2$ and $|\nabla v(y)|=O(|y|^{\alpha-2})$
as $y\to0$, so $v\in C^1(B_1)$. Each exterior solution has
exactly $\ell$ topological ends, and its exterior Morse index is
zero. The integer $\ell$ can be arbitrarily large, with the potential
$W$ constructed separately for each $\ell$. Lemma~\ref{attached:lem:homogeneous-continuation}
rules out a bounded entire solution for this $W$ that agrees with
$u$ from \eqref{attached:ext:homogeneous-solution} outside a ball.
\end{remark}

\subsection{Small stable crossings for one smooth potential}

\begin{lemma}\label{attached:ext:local-crossings}
For $s\in[-1,1]$, define $W_0$ and $f_0$ by the first two
expressions below. For each integer $m\ge1$, define $P_m$ on $\R^3$:
\[
\begin{gathered}
W_0(s)=\frac{(1-s^4)^2}{16},\qquad
f_0(s)=-W_0'(s)=\frac{s^3-s^7}{2},\\
P_m(y)=\operatorname{Re}\bigl((y_1+iy_2)^m\bigr),\quad
y\in\R^3.
\end{gathered}
\]
The potential $W_0$ satisfies \eqref{general:eq:potential}.
For every integer $m\ge1$ there is $\varepsilon_m>0$ such that,
for every $R\ge1$ and $0<a<\varepsilon_m/R$, there is a smooth
solution $u$ of
\[
-\Delta u=f_0(u)\quad\text{in }B_R,\qquad
u=aP_m(x/R)\quad\text{on }\partial B_R,
\qquad |u|<1.
\]
It satisfies
\[
\int_{B_R}\bigl(|\nabla\xi|^2-f_0'(u)\xi^2\bigr)\dd x
\ge\frac12\int_{B_R}|\nabla\xi|^2\dd x
\quad\text{for }\xi\in C_c^\infty(B_R).
\]
Its zero set in $B_R$ is exactly
$B_R\cap\{x\in\R^3:\operatorname{Re}\bigl((x_1+ix_2)^m\bigr)=0\}$,
the union of the intersections of $B_R$ with the $m$ nodal planes
of $P_m$. If $m\ge2$, then
$\nabla u=0$ on their common axis.
\end{lemma}

\begin{proof}
Write $u(x)=av(x/R)$ and $\lambda=R^2a^2$. The rescaled problem is
\[
-\Delta v=\frac\lambda2(v^3-a^4v^7)
\quad\text{in }B_1,
\qquad v=P_m\quad\text{on }\partial B_1.
\]
Fix $0<\beta<1$. Apply the implicit function theorem to $v-P_m$
in $\{w\in C^{2,\beta}(\overline B_1):w|_{\partial B_1}=0\}$
at $(v,\lambda,a)=(P_m,0,0)$, using invertibility of the Dirichlet operator $-\Delta:\{w\in C^{2,\beta}(\overline B_1):w|_{\partial B_1}=0\}
\to C^{0,\beta}(\overline B_1)$ \revision{by the Dirichlet Schauder theory~\cite[Chapter~6]{GT}.}
The implicit function theorem gives a locally unique branch
$v=v(\lambda,a)$ with $v(0,a)=P_m$ and
$\|v(\lambda,a)-P_m\|_{C^{2,\beta}(\overline B_1)}
\le C_1(m)\lambda$ for small $\lambda\ge0$ and $a\ge0$.
Choose $\varepsilon_m$ so that $\|v\|_\infty\le2$ and
$2a<1$. For reflection $\mathcal R$ across any of the $m$ nodal planes
of $P_m$, the function $-v\circ\mathcal R$ solves the rescaled
problem. Since $-P_m\circ\mathcal R=P_m$, reflection preserves
the $C^{2,\beta}$ distance to $P_m$ (using the rotation-invariant norm).
Thus $-v\circ\mathcal R$ lies in the neighbourhood of $P_m$
where the implicit function theorem gives uniqueness, provided
$\varepsilon_m$ is sufficiently small.
By local uniqueness of $v(\lambda,a)$, $v=-v\circ\mathcal R$ on $B_1$,
so $v=0$ on the reflecting plane.

In $B_1$, the equation is $-\Delta v=cv$ with
$c(y)=\lambda(v(y)^2-a^4v(y)^6)/2$ and
$\|c\|_{L^\infty(B_1)}\le C_2\lambda$. Let $\lambda_1(B_1)$ be the first
Dirichlet eigenvalue of $-\Delta$ on $B_1$. Decrease
$\varepsilon_m$ so that $C_2\lambda<\lambda_1(B_1)$.
For each component $G$ of $B_1\setminus\{P_m=0\}$,
the first Dirichlet eigenvalue of $-\Delta$ is at least
$\lambda_1(B_1)$. Since $v$ vanishes on the planar boundary of $G$
and $v=P_m$ on its spherical boundary, the positive first eigenvalue of $-\Delta-c$ on $G$ permits the
maximum principle. Applying it to $v$ if $P_m>0$ on $G$ and to $-v$
if $P_m<0$ on $G$, followed by the strong maximum principle, gives
the strict sign of $P_m$ in $G$.
It follows that $\{v=0\}\cap B_1=\{P_m=0\}\cap B_1$. For $m\ge2$, at any point on the common axis, oddness across
each reflecting plane implies that the tangential derivatives of $v$
on that plane vanish. The gradient is therefore parallel to the
normal of each of two distinct planes, which forces $\nabla v=0$.

Finally, $f_0'(u)\le3u^2/2\le6a^2$.
For $\xi\in H^1_0(B_R)$, Poincar\'e's inequality gives
$\int_{B_R}\xi^2\le R^2\lambda_1(B_1)^{-1}\int_{B_R}|\nabla\xi|^2$.
Since $aR<\varepsilon_m$, the potential term
$\int_{B_R}f_0'(u)\xi^2$ is at most
$(6\varepsilon_m^2/\lambda_1(B_1))\int_{B_R}|\nabla\xi|^2$.
Imposing $6\varepsilon_m^2/\lambda_1(B_1)\le1/2$ gives
the asserted coercivity.

\end{proof}

\subsection{Nodal components and continuation}

The next example has $N_u(R)=\infty$ for every $R>0$ and
no topological ends, because every connected component of $Z_u$ is
bounded.

\begin{proposition}\label{attached:prop:spherical-components}
There are a smooth even potential satisfying \eqref{general:eq:potential}
and a bounded entire solution of \eqref{general:eq:pde} such that
\[
Z_u=\bigcup_{k=1}^{\infty}\{x\in\R^3:|x|=k\pi\}.
\]
For every $R>0$, the set $Z_u\setminus\overline B_R$ has infinitely
many connected components. The zero set has no ends as defined in Section~\ref{sec:main}, and
the solution has infinite Morse index.
\end{proposition}

\begin{proof}
Fix $0<\delta<1/4$. Choose a smooth odd function $f$ on $[-1,1]$
such that
\[
f(s)=s\quad\text{for }|s|\le\delta,\qquad
f(s)>0\quad\text{for }0<s<1,
\]
and $f(s)=2(1-s)$ near $s=1$. Such a function is obtained by a
smooth positive interpolation on the positive half-interval, followed
by odd reflection. The potential
\[
W(s)=\int_{|s|}^1f(t)\dd t
\]
satisfies \eqref{general:eq:potential}. For $0<A<\delta$, set
\[
u(x)=A\frac{\sin|x|}{|x|}\quad\text{for }x\ne0,
\qquad u(0)=A.
\]
Since $\sin r/r=\sum_{n=0}^\infty(-1)^nr^{2n}/(2n+1)!$,
the definition at $x=0$ makes $u$ smooth on $\R^3$. Direct
radial differentiation gives $-\Delta u=u=f(u)$, and
$|u|\le A<1$. The connected components of $Z_u$ are the spheres
$\{x\in\R^3:|x|=k\pi\}$, $k\ge1$. Each is bounded, so
there is no unbounded component of $Z_u\setminus\overline B_R$
for any $R>0$.

Since $f'(u)=1$ everywhere,
\[
Q_u(\xi)=\int_{\R^3}\bigl(|\nabla\xi|^2-\xi^2\bigr)\dd x.
\]
For fixed nonzero $\xi\in C_c^\infty(\R^3)$, put
$\xi_R(x)=\xi(x/R)$. Then
$Q_u(\xi_R)=R\int_{\R^3}|\nabla\xi|^2\dd x
-R^3\int_{\R^3}\xi^2\dd x<0$ for all sufficiently large $R$. For such a fixed $R$, arbitrarily many translates of $\xi_R$
with pairwise disjoint supports have vanishing cross terms for the
bilinear form associated with $Q_u$; each diagonal term is negative
because $f'(u)=1$ throughout $\R^3$. Their spans therefore have arbitrarily
large dimension. Thus $\ind(u)=\infty$.
\end{proof}

\begin{lemma}\label{attached:lem:homogeneous-continuation}
Let $f\in C^1([-1,1])$, $\alpha>0$, and
$\phi\in C^2(\sphere^2)$. Define
\[
U(r\theta)=r^{-\alpha}\phi(\theta)
\quad\text{for }r>0,\ \theta\in\sphere^2.
\]
Suppose that, for some $0<\delta<1$,
\[
-\Delta U=f(U)
\quad\text{on }D=\{x\ne0:|U(x)|<\delta\},
\]
and that $\phi(\theta_0)=0$ and
$\nabla_{\sphere^2}\phi(\theta_0)\ne0$ at some
$\theta_0\in\sphere^2$. If a bounded entire solution $u$ of
$-\Delta u=f(u)$, with $|u|<1$, agrees with $U$ outside a ball,
then
\[
|\nabla u(r\theta_0)|
=r^{-\alpha-1}|\nabla_{\sphere^2}\phi(\theta_0)|
\quad\text{for every }r>0.
\]
In particular, no such entire solution exists.
\end{lemma}

\begin{proof}
Choose $R$ so large that $|U|<\delta$ and $u=U$ on
$E_R=\{|x|>R\}$. The connected set $E_R$ lies in one connected
component $D_0$ of $D$. Since $U(r\theta_0)=0$ for every $r>0$,
the punctured ray through $\theta_0$ lies in $D_0$: each of its
points can be joined to $E_R$ by a radial segment contained in $D$.

For $x\in D_0$, put $w(x)=u(x)-U(x)$ and
\[
c(x)=\int_0^1 f'\bigl(U(x)+t(u(x)-U(x))\bigr)\dd t
\quad\text{for }x\in D_0.
\]
Then $-\Delta w=c(x)w$ and
$|c(x)|\le\|f'\|_{L^\infty([-1,1])}$. Since $w$ vanishes on
$E_R$, unique continuation for a bounded zeroth-order coefficient
gives $w=0$ on $D_0$; see \cite{Aronszajn}. Since $w=0$ on the open set $D_0$, $\nabla u(r\theta_0)=\nabla U(r\theta_0)$
for every $r>0$. The polar gradient
formula gives
\[
\nabla U(r\theta_0)
=r^{-\alpha-1}\nabla_{\sphere^2}\phi(\theta_0).
\]
Thus $|\nabla u(r\theta_0)|=
r^{-\alpha-1}|\nabla_{\sphere^2}\phi(\theta_0)|$ for $r>0$.
Since $\alpha>0$ and $|\nabla_{\sphere^2}\phi(\theta_0)|>0$,
$r^{-\alpha-1}|\nabla_{\sphere^2}\phi(\theta_0)|\to\infty$ as $r\downarrow0$,
contradicting continuity of $\nabla u$ at the origin.
\end{proof}

\begin{remark}\label{attached:rem:homogeneous-annuli}
The conclusion of Lemma~\ref{attached:lem:homogeneous-continuation} also
holds if $u=U$ is assumed on an open neighbourhood of one point
$r\theta_0$ of the ray for some $r>0$.
Indeed, $w=u-U$ satisfies $-\Delta w=c(x)w$, with
$c(x)=\int_0^1 f'(U(x)+t(u(x)-U(x)))\dd t$ bounded on the
connected component of $D$ containing
$\{r\theta_0:r>0\}$. The function $w$ vanishes on a sufficiently small open neighbourhood of $r\theta_0$
contained in that component. Unique continuation
therefore gives $w=0$ on the entire component.

Suppose $U$ satisfies $-\Delta U=c|U|^{p-1}U$ on an annulus
and has a sign-changing restriction to a sphere in that annulus.
If $u$ solves $-\Delta u=f(u)$ and $u=U$ on the annulus, then
$f(s)=c|s|^{p-1}s$ on an interval containing zero in its interior,
by taking values of $U$ on that sphere. If two such annular models
agree with a solution of the same equation $-\Delta u=f(u)$ on
their respective annuli, their positive coefficients $c_1,c_2$
and exponents $p_1,p_2$ satisfy $c_1s^{p_1}=c_2s^{p_2}$ for all
sufficiently small $s>0$. Taking logarithms gives
$\log(c_1/c_2)+(p_1-p_2)\log s=0$ for all sufficiently small $s>0$.
Varying $s$ gives $p_1=p_2$ and then $c_1=c_2$.
\end{remark}

\begin{proposition}\label{attached:prop:finite-energy-hyperplane}
Let $f$ be locally Lipschitz, with $f(0)=0$, and put
$F(s)=\int_0^sf(t)\dd t$. Suppose that
$u\in C^2(\R^3)$ solves $-\Delta u=f(u)$ and
\[
\int_{\R^3}\bigl(|\nabla u|^2+|F(u)|\bigr)\dd x<\infty.
\]
If $u=0$ on an affine hyperplane, then $u\equiv0$.
\end{proposition}

\begin{proof}
After a rigid motion, the hyperplane is $\{x_3=0\}$. Write
$H=\{x\in\R^3:x_3>0\}$ and
$u_i=\partial_{x_i}u$ for $i\in\{1,2,3\}$. With
$\delta_{ij}$ denoting the Kronecker symbol, define
\[
T_{ij}=u_i u_j-\delta_{ij}
\left(\frac12|\nabla u|^2-F(u)\right).
\]
Since $-\Delta u=f(u)$ and $F'=f$, one has
$\sum_{i=1}^3\partial_{x_i}T_{ij}=0$ for $j\in\{1,2,3\}$. Choose $\chi\in C_c^\infty(B_2)$ with
$0\le\chi\le1$ and $\chi=1$ on $B_1$, and put
$\chi_R(x)=\chi(x/R)$. The divergence theorem in $H$ yields
\[
-\int_{\partial H}\chi_R T_{33}\dd S
=\sum_{i=1}^3\int_H\partial_{x_i}\chi_R\,T_{i3}\dd x
\quad\text{for }R>0.
\]
On $\partial H$, tangential derivatives of $u$ vanish and
$F(u)=F(0)=0$. Hence $T_{33}=u_3^2/2$, and
\[
\frac12\int_{\partial H}\chi_Ru_3^2\dd S
\le\frac{C_1}{R}
\int_{B_{2R}\setminus B_R}
\bigl(|\nabla u|^2+|F(u)|\bigr)\dd x\to0.
\]
For each fixed $a>0$, take $R>a$. Nonnegativity then gives
$\int_{\partial H\cap B_a}u_3^2\dd S=0$. Since $a>0$ is arbitrary and $u_3$ is continuous, $u_3=0$
on $\{x_3=0\}$.

Set $v(x)=u(x)$ for $x\in H$ and $v(x)=0$ for $x\in\R^3\setminus H$.
The traces of $u$ and of all its first derivatives on $\partial H$
vanish, because $u=0$ there and $u_3=0$.
Integration by parts against compactly supported tests shows
$\partial_i v=\mathbf1_H\partial_i u$ and
$\partial_i\partial_k v=\mathbf1_H\partial_i\partial_k u$
in distributions. Hence $v\in H^2_{\rm loc}(\R^3)$ and
$-\Delta v=a(x)v$ weakly on $\R^3$,
where $a(x)=f(u(x))/u(x)$ when $x\in H$ and $u(x)\ne0$, and
$a(x)=0$ otherwise. Since $f$ is locally Lipschitz and $f(0)=0$,
the coefficient $a$ is locally bounded. By unique continuation, $v=0$ on $\R^3$ because $v=0$ on $\{x_3<0\}$.
Thus $u=0$ on $H$. Applying unique continuation to $-\Delta u=b(x)u$,
where $b(x)=f(u(x))/u(x)$ for $u(x)\ne0$ and $b(x)=0$ otherwise,
gives $u=0$ on $\R^3$. The coefficient $b$ is locally bounded by local
Lipschitz continuity of $f$ and $f(0)=0$.
\end{proof}

\begin{remark}
For potentials satisfying \eqref{general:eq:potential}, Lemma~\ref{general:poh:integrability}
with $F(u)=W(0)-W(u)$ supplies the hypothesis
of Proposition~\ref{attached:prop:finite-energy-hyperplane} whenever the
Dirichlet energy is finite. Thus a full affine hyperplane contained in $Z_u$ forces
$u\equiv0$ within that class.
\end{remark}

\begin{proposition}\label{attached:prop:small-stable-dirichlet}
There are an even potential $W\in C^2([-1,1])$ satisfying
\eqref{general:eq:potential}, numbers $R_j\to\infty$, and positive radial
solutions $u_j(x)=U_j(|x|)$ of
\[
-\Delta u_j=-W'(u_j)\quad\text{in }B_{R_j},
\qquad u_j=0\quad\text{on }\partial B_{R_j},
\]
such that $\|u_j\|_\infty\to0$. Moreover, one constant
$\kappa>0$, independent of $j$, satisfies
\[
\int_{B_{R_j}}\bigl(|\nabla\xi|^2+W''(u_j)\xi^2\bigr)\dd x
\ge\kappa\int_{B_{R_j}}|\nabla\xi|^2\dd x
\quad\text{for }\xi\in C_c^\infty(B_{R_j}).
\]
The potential $W$ used for all $j$ satisfies $W''(0)=0$ and, for some
$C_1,C_2,s_0>0$,
\[
C_1s^2\le -W'(s)\le C_2s^2
\quad\text{for }0<s<s_0.
\]
\end{proposition}

\begin{proof}
Choose a smooth nondecreasing function $H:[0,1]\to[0,1]$ which
is zero near zero and one near one. Put $B=\|H'\|_\infty$ and
choose $K>4$ so large that
\[
\kappa:=1-\frac{32B(K-1)}{(2K-3)^2}>0.
\]
Set
\[
\rho=\frac1{4K},\qquad b_1=\frac1{8K},\qquad
b_j=b_1\rho^{j-1},\qquad A_j=Kb_j,\qquad c_j=b_j^2.
\]
Then $A_1=1/8$ and $A_{j+1}=b_j/4$ for $j\ge1$.
The intervals $[b_j,A_j]$ and $[A_{j+1},b_j]$, $j\ge1$,
cover $(0,A_1]$. Define $f$ on $(0,A_1]$ by
\[
f(s)=c_j\quad\text{for }b_j\le s\le A_j,
\]
and
\[
f(s)=c_{j+1}+(c_j-c_{j+1})
H\!\left(\frac{s-A_{j+1}}{b_j-A_{j+1}}\right)
\quad\text{for }A_{j+1}\le s\le b_j.
\]
The definitions agree smoothly at every positive endpoint. Since
$b_j-A_{j+1}=3b_j/4$, they give
\[
\begin{gathered}
f(s)>0,\qquad f'(s)\ge0\quad\text{for }0<s\le A_1,\\
\sup_{0<s\le b_j}f'(s)\le C_3b_j\quad\text{for }j\ge1,
\qquad C_3=\frac{4B}{3}.
\end{gathered}
\]
For $s\in[A_{j+1},A_j]$, one also has $f(s)/s\le4b_j$.
Consequently $f(0)=f'(0)=0$ defines a $C^1$ extension at zero.

Extend $f$ positively and smoothly from its constant value near
$A_1$ to $(0,1)$, with $f(s)=2(1-s)$ near one, and then extend
it oddly to $[-1,1]$. The potential
\[
W(s)=\int_{|s|}^1 f(t)\dd t
\]
is even, belongs to $C^2([-1,1])$, and satisfies
\eqref{general:eq:potential}. The formulas also give
\[
\rho^2s^2\le f(s)\le16s^2
\quad\text{for }0<s\le A_1.
\]
These are the asserted quadratic bounds with $C_1=\rho^2$ and
$C_2=16$. For $s\in[b_j,Kb_j]$, $f(s)=b_j^2$, so
$K^{-2}s^2\le f(s)\le s^2$. On $[A_{j+1},b_j]$,
use $s\in[b_j/4,b_j]$ and
$\rho^2b_j^2\le f(s)\le b_j^2$.

For each $j\ge1$, let $U_j$ solve the radial initial-value problem
\[
-U_j''-\frac2rU_j'=f(U_j),\qquad
U_j(0)=A_j,\quad U_j'(0)=0.
\]
While $b_j\le U_j(r)\le A_j$, the definition of $f$ gives
$f(U_j(r))=c_j$.
Thus
\[
U_j(r)=A_j-\frac{c_jr^2}{6}
\quad\text{for }0\le r\le r_j,
\qquad
r_j^2=\frac{6(A_j-b_j)}{c_j}
=\frac{6(K-1)}{b_j}.
\]
For $r>0$ while $U_j$ remains positive, set $w_j(r)=-U_j'(r)$.
The radial equation and $U_j'(0)=0$ give
$(r^2w_j)'=r^2f(U_j)>0$, hence $w_j(r)>0$.
Integrating from $r_j$, we obtain, while $r\ge r_j$ and
$U_j$ remains positive,
\[
w_j(r)\ge\frac{c_jr_j^3}{3r^2},\qquad
U_j(r)\le b_j-2(A_j-b_j)
\left(1-\frac{r_j}{r}\right).
\]
The upper bound for $U_j(r)$ vanishes at
$r=r_j(2K-2)/(2K-3)$; hence $U_j$ has a first zero $R_j$ satisfying
\[
r_j<R_j\le r_j\frac{2K-2}{2K-3},\qquad
\delta_j:=R_j-r_j\le\frac{r_j}{2K-3}.
\]
Define $u_j(x)=U_j(|x|)$ for $x\in B_{R_j}$.
Then $R_j\to\infty$ and $\|u_j\|_\infty=A_j\to0$.

The coefficient $f'(U_j(r))$ vanishes for $0\le r<r_j$.
For $r_j\le r<R_j$, the estimate $0<U_j(r)\le b_j$ gives
$0\le f'(U_j(r))\le C_3b_j$. The boundary Hardy inequality on a
ball gives
\[
\int_{B_{R_j}}\frac{\xi^2}{(R_j-|x|)^2}\dd x
\le4\int_{B_{R_j}}|\nabla\xi|^2\dd x.
\]
For each $\theta\in\sphere^2$, the function $r\xi(r\theta)$
vanishes at $r=R_j$; the one-dimensional endpoint Hardy inequality
bounds $\int_0^{R_j}r^2\xi(r\theta)^2/(R_j-r)^2\dd r$ by
$4\int_0^{R_j}|\partial_r(r\xi)|^2\dd r$.
Integrate over $\theta\in\sphere^2$ and use
\[
\int_0^{R_j}|\partial_r(r\xi)|^2\dd r
=\int_0^{R_j}r^2|\partial_r\xi|^2\dd r.
\]
For every $\xi\in C_c^\infty(B_{R_j})$, the term
$[r\xi(r\theta)^2]_0^{R_j}$ vanishes. Since
$R_j-r\le\delta_j$ for $r_j\le r<R_j$,
\[
\begin{split}
\int_{B_{R_j}}f'(u_j)\xi^2\dd x
&\le4C_3b_j\delta_j^2
\int_{B_{R_j}}|\nabla\xi|^2\dd x\\
&\le\frac{24C_3(K-1)}{(2K-3)^2}
\int_{B_{R_j}}|\nabla\xi|^2\dd x
=(1-\kappa)\int_{B_{R_j}}|\nabla\xi|^2\dd x.
\end{split}
\]
Since $W''=-f'$, subtracting the estimate for
$\int_{B_{R_j}}f'(u_j)\xi^2\dd x$ from $\int_{B_{R_j}}|\nabla\xi|^2\dd x$
gives the asserted lower bound with coefficient $\kappa$.
\end{proof}

For the solutions in Proposition~\ref{attached:prop:small-stable-dirichlet},
retain the notation $u_j(x)=U_j(|x|)$ and
$A_j=U_j(0)=\|u_j\|_\infty$.

\begin{proposition}\label{attached:prop:small-dirichlet-continuation}
For the potential in Proposition~\ref{attached:prop:small-stable-dirichlet},
each $u_j$ extends to a bounded entire solution
$\widetilde u_j(x)=\widetilde U_j(|x|)$ of \eqref{general:eq:pde}. It satisfies
$|\widetilde u_j|\le A_j<1$, has infinitely many compact nodal
spheres, and has infinite Morse index.
\end{proposition}

\begin{proof}
Let $\widetilde U_j$ be the maximal radial continuation of $U_j$,
and put $F(s)=\int_0^sf(t)\dd t$. On the maximal interval of existence
of $\widetilde U_j$,
the radial energy satisfies
\[
\frac d{dr}\left(\frac12(\widetilde U_j')^2+F(\widetilde U_j)\right)
=-\frac2r(\widetilde U_j')^2\le0.
\]
Since $f$ is odd and positive on $(0,1)$, $F$ is even and
strictly increasing on $[0,1]$. The radial energy starts at $F(A_j)$
and is nonincreasing, so $|\widetilde U_j(r)|\le A_j$ and
$|\widetilde U_j'(r)|^2\le2F(A_j)$ on the interval of existence.
At a finite positive endpoint of the maximal interval, the bounds
$|\widetilde U_j|\le A_j<1$ and
$|\widetilde U_j'|\le\sqrt{2F(A_j)}$ keep the pair
$(\widetilde U_j,\widetilde U_j')$ in a compact subset of
$(-1,1)\times\R$. The continuation theorem for the radial ODE,
whose coefficients are regular at positive radii, extends
$\widetilde U_j$ beyond that endpoint.

Suppose that $\widetilde U_j$ has only finitely many zeros. Oddness
of $f$ allows us to assume $\widetilde U_j>0$ for all sufficiently
large $r$. Set $J_j(r)=-r^2\widetilde U_j'(r)$. Then
$J_j'=r^2f(\widetilde U_j)>0$. Boundedness first forces $J_j>0$
eventually: otherwise $J_j\le0$ for all sufficiently large $r$ and
$\widetilde U_j'=-J_j/r^2\ge0$. Then $\widetilde U_j$ has a limit
in $(0,A_j]$ by boundedness and positivity. If $L_1\in(0,A_j]$ denotes that limit, then continuity and
$f(L_1)>0$ give $f(\widetilde U_j(r))\ge f(L_1)/2$ for sufficiently
large $r$. Hence $J_j'(r)\ge C_1r^2$ with $C_1=f(L_1)/2>0$.
Integration would force $J_j(r)>0$ eventually, a contradiction.
Once $J_j>0$, the function $\widetilde U_j$ decreases to a limit
$L\ge0$. If $L>0$, then $J_j'=r^2f(\widetilde U_j)$ gives
$J_j'(r)\ge C_1r^2$ for some $C_1>0$ and all large $r$,
so $\widetilde U_j'=-J_j/r^2$ would be bounded above by a negative
multiple of $r$, contrary to convergence. Thus
$\widetilde U_j(r)\downarrow0$ as $r\to\infty$. Consequently
\[
\widetilde U_j(r)=\int_r^\infty\frac{J_j(t)}{t^2}\dd t
\ge\frac{J_j(r)}r.
\]
Recall that $\rho=1/(4K)>0$ was fixed in the construction of $f$.
The lower bound $f(s)\ge\rho^2s^2$ for $0<s\le A_1$
from the proof of Proposition~\ref{attached:prop:small-stable-dirichlet} gives
\[
J_j'(r)=r^2f(\widetilde U_j(r))\ge\rho^2r^2\widetilde U_j(r)^2
\ge\rho^2J_j(r)^2.
\]
For any sufficiently large $r_0$ with $J_j(r_0)>0$, integrating
$(1/J_j)'\le-\rho^2$ gives $1/J_j(r)\le1/J_j(r_0)-\rho^2(r-r_0)$
for $r\ge r_0$. The upper bound is negative for
$r>r_0+1/(\rho^2J_j(r_0))$, contradicting $J_j>0$. Thus $\widetilde U_j$ changes sign infinitely
often. Its zero radii cannot accumulate at a finite positive radius,
because an accumulation radius $r_*>0$ would satisfy
$\widetilde U_j(r_*)=\widetilde U_j'(r_*)=0$ by continuity and Rolle's theorem.
Uniqueness of the radial ODE at $r_*$ would give $\widetilde U_j\equiv0$,
contrary to $\widetilde U_j(0)=A_j>0$.

For fixed $j$, put $v(r)=\widetilde U_j'(r)$.
Rolle's theorem between consecutive zero radii of $\widetilde U_j$
gives infinitely many zeros of $v$. Choose pairs $a<b$ of successive
positive zeros of $v$. Differentiation of
the radial equation gives
\[
\left(-\frac{d^2}{dr^2}-\frac2r\frac d{dr}-f'(\widetilde U_j)\right)v
=-\frac2{r^2}v.
\]
Define $\zeta_{a,b}(x)=v(|x|)\mathbf1_{\{a<|x|<b\}}$ for
$x\in\R^3$, with value zero at the origin. It is a nonzero
compactly supported radial $H^1$ test, and integration by parts gives
\[
Q_{\widetilde u_j}(\zeta_{a,b})
=-8\pi\int_a^b v(r)^2\dd r<0.
\]
For arbitrarily many mutually disjoint annuli with endpoints
$a,b$ as above, the corresponding functions $\zeta_{a,b}$ have disjoint supports up to their boundary spheres and span a subspace
on which $Q_{\widetilde u_j}$ is negative definite.
Hence $\ind(\widetilde u_j)=\infty$.
\end{proof}

\begin{remark}
Proposition~\ref{attached:prop:small-stable-dirichlet} concerns variations
with zero trace on a ball. The entire
continuations in Proposition~\ref{attached:prop:small-dirichlet-continuation}
have negative directions on successive annuli between critical
radii, for one fixed admissible potential and amplitudes tending to zero. For each $j$, every connected component of $Z_{\widetilde u_j}$ is a
compact sphere. Thus $Z_{\widetilde u_j}$ has no ends, whereas
$N_{\widetilde u_j}(R)=\infty$ for every $R>0$. 
\end{remark}

\subsection{A heteroclinic with a logarithmic correction}

For $W\in C^2([-1,1])$ satisfying \eqref{general:eq:potential}, let $g$ be the increasing heteroclinic with $g(0)=0$ and
$g(\pm\infty)=\pm1$. Its first integral is $g'=\sqrt{2W(g)}$.
We construct potentials for which
$\mathrm e^{\sqrt2t}(1-g(t))$ is asymptotic to
a positive multiple of $t^{-\beta/2}$, with $\beta\in\{-1,1\}$.
The transition-layer estimates of Wang and Wei~\cite{WWlayers}
are stated for $C^4$ potentials with nondegenerate wells.

\begin{proposition}\label{attached:prop:logarithmic-well-tail}
For each $\beta\in\{-1,1\}$, there is an even potential
$W\in C^2([-1,1])$ satisfying \eqref{general:eq:potential}, with
$W''(0)=-1$, whose increasing heteroclinic $g$, normalized
by $g(0)=0$, satisfies
\[\label{attached:eq:logarithmic-well-tail}
1-g(t)=C_1 \mathrm e^{-\sqrt2t}t^{-\beta/2}
\left(1+O\left(\frac{\log t}{t}\right)\right)
\quad\text{as }t\to\infty
\]
for some $C_1>0$.
The solution $u(x)=g(x_3)$ is stable and has zero set
$\{x_3=0\}$. For $\beta=1$,
$\mathrm e^{\sqrt2t}(1-g(t))\to0$ as $t\to\infty$;
for $\beta=-1$, $\mathrm e^{\sqrt2t}(1-g(t))\to\infty$
as $t\to\infty$.
\end{proposition}

\begin{proof}
For sufficiently small $s_0>0$, define
\[\label{attached:eq:logarithmic-well-potential}
w(s)=s^2\left(1+\frac{\beta}{\log(1/s)}\right)
\quad\text{for }0<s<s_0.
\]
Writing $L=\log(1/s)$, direct differentiation gives
\[
\begin{split}
w'(s)&=s\left(2+\frac{2\beta}{L}
+\frac{\beta}{L^2}\right),\\
w''(s)&=2+\frac{2\beta}{L}
+\frac{3\beta}{L^2}+\frac{2\beta}{L^3}.
\end{split}
\]
Consequently $w$ extends to a $C^2$ function at zero
with $w(0)=w'(0)=0$ and $w''(0)=2$. Decrease $s_0$
so that $w'(s)>0$ on $(0,s_0)$.

Choose a positive function $f$ on $(0,1)$ such that
$f(t)=t$ for all sufficiently small $t>0$ and
$f(t)=w'(1-t)$ for all $t<1$ sufficiently close to one, using a
smooth positive interpolation on the intervening compact
interval. Set $f(0)=f(1)=0$ and extend $f$ oddly to
$[-1,1]$. Then $f\in C^1([-1,1])$,
$f'(0)=1$, and $f'(\pm1)=-2$. Define
\[
W(t)=\int_{|t|}^1 f(r)\dd r.
\]
This potential is even, belongs to $C^2([-1,1])$, and
satisfies \eqref{general:eq:potential}. Near the positive well,
\[
W(1-s)=\int_{1-s}^1w'(1-r)\dd r=w(s).
\]
Also $W''(0)=-f'(0)=-1$.

Let $g$ be the increasing heteroclinic for $W$, normalized
by $g(0)=0$. By $g'=\sqrt{2W(g)}$, for large $t$ put
$s(t)=1-g(t)$ and $L(t)=\log(1/s(t))$. Equation
\eqref{attached:eq:logarithmic-well-potential} gives
\[
L'(t)=\sqrt2\sqrt{1+\frac{\beta}{L(t)}}.
\]
Fix a sufficiently large $t_0>0$ and put $L_0=L(t_0)>1$.
Integration of the equation for $L'$ yields
\[
\sqrt2\,t
=\sqrt2\,t_0+
\int_{L_0}^{L(t)}\left(1+\frac{\beta}{\ell}\right)^{-1/2}
\dd\ell
=L(t)-\frac\beta2\log L(t)+C_3+O(L(t)^{-1})
\quad\text{as }t\to\infty,
\]
where $C_3\in\R$. Since $L(t)\to\infty$ and $\log L(t)/L(t)\to0$,
division of the integrated equation by $L(t)$ gives
$\sqrt2\,t/L(t)\to1$, or equivalently $L(t)/t\to\sqrt2$
as $t\to\infty$.
Consequently $\log L(t)=O(\log t)$, and the integrated equation
for $L'$ yields $L(t)=\sqrt2 t+O(\log t)$.
It follows that $\log L(t)=\log t+\log\sqrt2+O(\log t/t)$
as $t\to\infty$. Substitution into the integrated equation gives a constant
$C_4\in\R$ such that
\[
L(t)=\sqrt2\,t+\frac\beta2\log t+C_4
+O\left(\frac{\log t}{t}\right).
\]
Using $1-g(t)=\mathrm e^{-L(t)}$ and
$\mathrm e^{O(\log t/t)}=1+O(\log t/t)$ gives
\eqref{attached:eq:logarithmic-well-tail}
with $C_1=\mathrm e^{-C_4}>0$.

Set $u(x)=g(x_3)$ for $x\in\R^3$. Differentiating the heteroclinic
equation gives $(-\Delta+W''(u))g'(x_3)=0$, with $g'(x_3)>0$.
For $\xi\in C_c^\infty(\R^3)$, integration by parts gives
\[
Q_u(\xi)=\int_{\R^3}g'(x_3)^2
\left|\nabla\left(\frac{\xi}{g'(x_3)}\right)\right|^2
\dd x\ge0.
\]
Thus $u$ is stable. Since $g$ is strictly increasing and $g(0)=0$,
$Z_u=\{x\in\R^3:x_3=0\}$. By \eqref{attached:eq:logarithmic-well-tail},
$\mathrm e^{\sqrt2t}(1-g(t))=C_1t^{-\beta/2}(1+o(1))$
as $t\to\infty$. This tends to zero for $\beta=1$ and to
$+\infty$ for $\beta=-1$.
\end{proof}

The preceding examples motivate the following question for general potentials.
\begin{question}\label{attached:q:general}
Under \eqref{general:eq:potential}--\eqref{general:eq:pde}, does $\ind(u)<\infty$ imply that $N_u(R_0)<\infty$ for some $R_0>0$?
\end{question}

\begin{remark}
In Question~\ref{attached:q:general}, $N_u(R)$ counts every
connected component of $Z_u\setminus\overline B_R$, including bounded
components. The end space instead counts compatible families of
unbounded components as $R\to\infty$, as defined in Section~\ref{sec:main}. The estimate \eqref{general:eq:analytic-components} in Theorem~\ref{general:thm:analytic}
and Theorem~\ref{attached:an:odd-analytic} give $N_u(R)<\infty$ for every
sufficiently large $R$ under their stated hypotheses.
Theorem~\ref{attached:thm:power-finite-ends} gives finiteness of the
end space under its finite Dirichlet energy and power-growth
hypotheses. Theorem~\ref{thm:growth} gives the number of
components outside every sufficiently large transverse sphere
for the quartic potential. For the general potentials in
\eqref{general:eq:potential}, Theorem~\ref{general:thm:macro}
gives the alternatives for translated limits and
Corollary~\ref{attached:kill:euclidean} bounds the nodal domains of $w_X$
when $\ind(u)<\infty$ and $\int_{\R^3}|\nabla u|^2\dd x<\infty$.
\end{remark}

\end{document}